%% file: main.tex
\documentclass[reqno,12pt]{article}
\input{myPreliminary}
\newcommand{\showName}{1}
\newcommand{\paperTitle}{Difference-based estimation and inference for the long-run variance function}

\begin{document}
\input{myFrontMatters}
\begin{abstract}
The long-run variance function plays a central role in inference for locally stationary time series with an unknown trend.
We propose a class of difference-based locally smoothed estimators.
The proposed estimator is consistent under a broad class of nonstationary time series and mean functions.
We derive a closed-form expression for their asymptotic mean integrated squared error (MISE),
yielding jointly optimal bandwidths for lag truncation and local smoothing. 
These optimal bandwidths, however, complicate direct inference on the long-run variance function as the bias can be of the same order as the standard error.
Motivated by our bias expansion, we develop a class of doubly converging kernel estimators whose leading bias is a known multiple of the long-run variance function.
This multiplicative structure yields asymptotically MISE-optimal bandwidths free of unknown parameters.
A maximum-deviation result, combined with a simple rescaling, yields simultaneous confidence bands for the long-run variance function itself while retaining the optimal bandwidths.
We further introduce the anchored risk contrast for selecting the differencing order.
Using the expectation of the first-order difference-based estimator as a common target, it captures the trade-off between asymptotic efficiency and robustness to mean variation.
We establish the consistency of the selector. 
\end{abstract}

\spacingset{1.6}
\newpage

\section{Introduction}
Locally stationary time series have attracted
attention in both theoretical studies and practical applications because they allow the dependence structure to vary over time.
Suppose we observe
\begin{align}\label{eqt:model}
    X_{i,n} = \mu(i/n) + Z_{i,n}, \quad i = 1, \ldots, n,
\end{align}
where $\mu(t):[0,1] \to \mathbb{R}$ is an unknown mean function and $\{Z_{i,n}\}_{i=1}^n$ is a triangular array of zero-mean locally stationary time series.
Heuristically, local stationarity implies that for each $ t \in [0,1] $,
there exists a stationary time series $ \{\tilde{Z}_i(t)\}_{i=1}^n $ which approximates $ \{Z_{i,n}\}_{i=1}^n $ locally for $ |i/n - t| = o(1) $.
The long-run variance function $v(t)$ is fundamental for statistical inference in model (\ref{eqt:model}). Define
\begin{align}\label{eqt:lrv}
    v(t) = \lim_{n\to\infty} n \Var\left\{ \frac{1}{n}\sum_{i=1}^n \tilde{Z}_i(t)\right\} = \sum_{k\in\mathbb{Z}} \Cov\{\tilde{Z}_0(t),\tilde{Z}_k(t)\}
    \equiv
    \sum_{k\in\mathbb{Z}} \gamma_k(t), \quad t\in[0,1],
\end{align}
provided that the limit exists.
The limit
$v(t)$ serves as a normalizer in many
statistics for inference on $\mu(t)$;
see, e.g., \cite{ZhouWu2010simultaneous}, \cite{ZhangWu2011testing}, \cite{VogtDette2015detecting}, \cite{Zhang2016testing}, and \cite{DetteWu2019detecting}.
Therefore, a mean-robust estimator for $v(t)$ is crucial for inference on the trend.
The function $v(t)$ is also of interest in its own right,
as it characterizes how the long-run variability of the underlying process
evolves over time. It is therefore of interest to assess whether $v(t)$
is constant and, if not, how it varies over time.

Although there is an extensive literature on estimating the long-run variance constant in stationary time series \citep{bartlett1950periodogram, jowett1955the, hannan1957the, carlstein86, kunsch89, chan2017automatic, VatsFlegal2018, chan2024asymptotically},
there are relatively few works on robust estimators of $v(t)$.
Researchers typically use either residual-based or difference-based methods.
The residual-based approach \citep{ZhangWu2011testing, Zhang2016testing, ZhouWu2010simultaneous, ZhangWu2021inference}
requires nonparametric estimation of $\mu(t)$, which introduces additional
tuning parameters and can be challenging in the presence of structural breaks.
Related work on double-kernel estimation of $\int_0^1 v(t)\,\dd t$ includes
\cite{casini2023theory}, \cite{BelottiCasiniCataniaGrassiPerron2023simultaneous}
and \cite{casini2024prewhitened}.
The difference-based approach, commonly used in variance estimation, bypasses direct estimation of $\mu(t)$; see, e.g., \cite{hall1990}, \cite{WuZhao2007inference}, and \cite{chan2022mean, chan2022optimal}.
For locally stationary time series, difference-based procedures have been studied by \cite{DetteWu2019detecting,DetteWu2022prediction} and \cite{BaiWu2024difference}.
{These procedures allow for a nonconstant mean and data-driven
bandwidth selection. They can be interpreted as using first-order
differencing, a Bartlett kernel with a lag truncation bandwidth
and a smoothing kernel with a separate bandwidth to capture
time-varying dependence.

Despite the availability of several estimators of $v(t)$,
three questions remain.
How should we jointly choose the bandwidths for lag truncation and time
smoothing to minimize the asymptotic mean integrated squared error (MISE)?
Can the same bandwidths be used to construct a simultaneous confidence band for $v(t)$ itself, rather than for the expectation of its estimator?
For nonconstant $\mu$, can higher-order differencing improve
efficiency, and how should we select the differencing order?

To address these questions, we propose an $m$th-order
difference-based locally smoothed estimator $\hat{v}_{(m)}(t)$ of $v(t)$;
see \eqref{eqt:diffStat}--\eqref{eqt:gammaHat}.
We apply differencing directly to the observations and use separate
kernels for lag truncation and time smoothing.
Our framework allows for general kernels and arbitrary differencing
orders. The estimator of \citet{DetteWu2019detecting} is asymptotically
equivalent to a slight modification of our estimator with $m=1$ and
the Bartlett kernel;
see Section \ref{sec:DW} of the supplement.
For illustration, under third-order differencing ($m=3$)
with second-order polynomial kernels for truncation and smoothing,
our proposed estimator at an interior point $t$ is given by
\[
    \hat{v}_{(3)}(t)
    \approx\sum_{|k|<\ell}\left\{1-\left(\frac{|k|}{\ell}\right)^2\right\}
    \frac{1}{nb}\sum_{i=3h+|k|+1}^{n}
    \frac{3}{2}\left\{1-4\left(\frac{t-i/n}{b}\right)^2\right\}^{+}
    D_{i,n}D_{i-|k|,n},
\]
where
$D_{i,n} = 0.1942X_{i,n}+0.2809X_{i-h,n}
+0.3832X_{i-2h,n}-0.8582X_{i-3h,n}$,
$\ell=O(n^{1/6})$, $b=O(n^{-1/6})$,
$h=2\ell$, and $x^+=\max(x,0)$.
The approximation $\approx$ arises from simplifying the kernel
weights in \eqref{eqt:gammaHat}.
The optimal choices of $(\ell,b)$ and $m$ are given in
Corollary \ref{coro:optimal_bw} and Section \ref{sec:m_order}.
This difference-based estimator is the building block for our other results.}

\subsection{Summary of results}\label{sec:summary_results}
Our mean squared error analysis of $\hat{v}_{(m)}(t)$ yields the jointly
optimal bandwidths for lag truncation and time smoothing.
More importantly, it motivates two new methodologies, namely, a doubly
converging kernel estimator for direct inference on $v(t)$ and the
anchored risk contrast (ARC) for selecting the differencing order.

\begin{itemize}
    \item \emph{Optimal and robust estimation.}
    We establish the consistency of $\hat{v}_{(m)}(t)$ for a broad class
    of locally stationary processes with nonconstant mean functions $\mu(t)$;
    see Theorems \ref{thm:bias_var} and \ref{thm:robustness}.
    Accounting for the interaction between lag truncation and
    time smoothing, we show that the jointly MISE-optimal bandwidths
    $\ell$ and $b$ depend on two key quantities, the
    dependence-to-nonstationarity ratio and the dependence-and-nonstationarity
    strength; see Corollary \ref{coro:optimal_bw}.
    We construct plug-in bandwidth selectors using high-order
    derivative-and-moment estimators.
    We further show that the difference between the estimators
    with and without differencing measures local mean variability,
    motivating a maximum-type test for
    mean constancy; see Corollary \ref{coro:mst_max}.

    \item {\emph{Data-independent optimal bandwidths and direct inference.}
    The optimal bandwidths derived above depend on unknown features of
    serial dependence and nonstationarity. To avoid estimating these
    quantities, we replace the fixed lag truncation and smoothing kernels
    with kernels that depend on $\ell$ and $b$, respectively.
    The leading bias of the resulting doubly converging kernel estimator
    is a known multiple of $v(t)$; see Theorem \ref{thm:bias_var_CK}.
    Hence, for each fixed $m$, the asymptotically MISE-optimal bandwidths
    are free of unknown parameters; see Corollary \ref{coro:optimal_bw_CK}.
    Although the bias can be of the same order as the standard error,
    we can account for it by a simple rescaling.
    Together with our maximum deviation result, this enables us to
    construct simultaneous confidence bands for $v(t)$ itself
    and to test for long-run heterogeneity
    while retaining the optimal bandwidths;
    see \eqref{eqt:scb_CK} and
    Corollaries \ref{thm:maximum_deviation_CK}--\ref{coro:lrvh_max}.}

    \item {\emph{Optimal differencing order selection.}
    Higher-order differencing can improve asymptotic efficiency
    but may amplify the effect of mean variation.
    Since $\hat{v}_{(1)}(t)$ is the most robust to mean variation
    (see Theorem \ref{thm:robustness}),
    we use $\E\{\hat{v}_{(1)}(t)\}$ as a proxy for $v(t)$.
    ARC measures the scaled change in MISE from order one to order $m$ when
    estimating $\E\{\hat{v}_{(1)}(t)\}$.
    Proposition \ref{prop:diff_order} establishes selection consistency.
    When the effect of mean variation is asymptotically negligible,
    ARC selects the highest candidate order with probability tending to one.
    For a more variable mean, ARC can select a lower order.}
\end{itemize}

The rest of the paper is organized as follows: Section \ref{sec:model} introduces the statistical framework.
Sections \ref{sec:local_diff}--\ref{sec:m_order} develop the estimators and
the differencing order selector. Sections \ref{sec:inference_lrv}
and \ref{sec:inference_mu} study inference on $v(t)$ and $\mu(t)$, respectively.
Section \ref{sec:simulation} reports simulation results and an analysis of
the S\&P 500 Index. Proofs and additional results are in the supplement.
The methods are implemented in the \texttt{R} package \texttt{dlrvf}.\par

\section{Statistical Framework}\label{sec:model}
We begin by introducing the notation.
Denote convergence in probability and convergence in distribution by
``$\inP$'' and ``$\Rightarrow$'', respectively.
For a random variable $W$ and $q\geq 1$, denote
$\lVert W \rVert_q = \{\E(|W|^q)\}^{1/q}$
and write $\lVert \cdot \rVert_2 = \lVert \cdot \rVert$.
For any estimator $\hat{f}$ of $f:[0,1]\to\mathbb{R}$, write
$\Bias\{\hat{f}(t);f(t)\}=\E\{\hat{f}(t)\}-f(t)$ and
$\MSE\{\hat{f}(t);f(t)\}=\E\{\hat{f}(t)-f(t)\}^2$.
{For any interval $\mathcal{I}\subseteq[0,1]$, define
$\MISE_{\mathcal{I}}(\hat{f};f)
=\int_{\mathcal{I}}\MSE\{\hat{f}(t);f(t)\}\dd t$.
We write $\MISE(\hat{f};f)=\MISE_{[0,1]}(\hat{f};f)$
and omit the estimand when there is no confusion.}

Denote the $r$th order derivative of $f(t)$ as $f^{(r)}(t)=\dd^r f (t)/ \dd t^r $ if it exists.
Let $\I(\cdot)$ be the indicator function.
{
Let $\mathcal{C}_{(a,b)}$ be the class of all functions
$f: \mathbb{R}\rightarrow\mathbb{R}$
such that
$f$ is even, Lipschitz continuous on $[a,b]$,
of bounded variation, and
satisfies $f(x)=0$ for all $x\not\in(a,b)$.
}

Let $\mu(t)$ superimpose a Lipschitz continuous function $c(t)$ and a step function $s(t)$:
\begin{align}\label{eqt:mu}
     \mu(t) = c(t) + s(t), \qquad s(t) = \sum_{j=0}^{\mathcal{J}} \xi_j \I(T_j/n \leq t < T_{j+1}/n),
\end{align}
where $\mathcal{J}$ is the number of change-points,
$0 \equiv T_0 < T_1 < \cdots < T_{\mathcal{J}} < T_{\mathcal{J}+1} \equiv n+1$
are the change-point times,
and $\xi_0, \dots, \xi_{\mathcal{J}}$ are the segment levels.
The jump size at $T_j/n$ is $\xi_j-\xi_{j-1}\neq 0$ for $j=1,\dots,\mathcal{J}$.
Denote
\begin{align*}
     \mathcal{C} =  \sup_{0 \leq t < t' \leq 1} \left| \frac{c(t) - c(t')}{t - t'} \right|, \quad
    \mathcal{S} = \sup_{1 \leq j \leq \mathcal{J}} |\xi_j - \xi_{j-1}|, \quad
    \mathcal{G} = \min_{0\leq j \leq \mathcal{J}} (T_{j+1}-T_j),
\end{align*}
and $\vartheta(t) = \{\mu(t)-\bar{\mu}\}^2$,
which quantify the smoothness of $c(t)$, the maximum jump size of $s(t)$, the minimal gap between two consecutive change-points, and the squared difference of $\mu(t)$ to $\bar{\mu} = \int_0^1 \mu(t) \dd t$, respectively.
We write $\mu_i=\mu(i/n)$ for simplicity.

For the noise sequence $ \{Z_{i,n}\}_{i=1}^n $, we adopted the nonparametric framework in \cite{rao2006on} and \cite{DahlhausRichterWu2019toward} for modelling local stationarity.

\begin{assumption}\label{ass:statApprox}
Let $ \zeta > 4 $. For each $ t \in [0,1] $,
let $ \{\tilde{Z}_i(t)\}_{i\in\mathbb{Z}} $ be strictly stationary and ergodic.
For all $i \in \mathbb{Z}$ and $t, t' \in[0,1]$, the following hold:
(i) $\E\{ \tilde{Z}_i(t)\} = 0$ and $\sup_{s \in [0,1]} \lVert \tilde{Z}_i(s) \rVert_\zeta < \infty$.
(ii)
   $\lVert \tilde{Z}_i(t) - \tilde{Z}_i(t') \rVert_\zeta = O( |t - t'|)$ and
   $\| Z_{i,n} - \tilde{Z}_i\left( i/n \right) \|_\zeta = O(n^{-1})$.
(iii) $ t\mapsto \tilde{Z}_i(t) $ is almost surely continuous and $\| \sup_{s\in[0,1]} |\tilde{Z}_i(s)| \|_\zeta < \infty $.
\end{assumption}

Let $\{\varepsilon_i, \varepsilon_i'\}_{i\in\mathbb{Z}}$ be independent and identically distributed random variables.
For all $i \in \mathbb{Z}$, let $\mathcal{F}_i = (\dots,\varepsilon_{i-1},\varepsilon_i)$ and $\mathcal{F}_{i,\{k\}} = (\dots,\varepsilon_{k-1},\varepsilon_k',\varepsilon_{k+1},\dots,\varepsilon_i)$.
Let $W_i(t) = G(t,\mathcal{F}_i)$ and $W_{i,\{0\}}(t) = G\{t,\mathcal{F}_{i,\{0\}}\}$ for some fixed measurable function $G(\cdot,\cdot)$.
For $\zeta\geq 1$,
define the physical dependence measure \citep{wu2005nonlinear} as
$
    \theta_{i,\zeta}^{W(t)} = \lVert W_i(t) - W_{i,\{0\}}(t) \lVert_\zeta.
$

\begin{assumption}\label{ass:stability}
For each $t\in[0,1]$ and for all $i\in\mathbb{Z}$,
there is a measurable function  $G(\cdot,\cdot)$ such that $\tilde{Z}_i(t) = G(t,\mathcal{F}_i)$ and
$\Theta_{0,4}^{\tilde{Z}} \equiv \sum_{i=0}^\infty \theta_{i,4}^{\tilde{Z}} < \infty$,
where
$\theta_{i,\zeta}^{\tilde{Z}} = \sup_{t\in[0,1]} \theta_{i,\zeta}^{\tilde{Z}(t)}$.
\end{assumption}

\begin{assumption}\label{ass:smoothness_gamme}
{
For each $k \in \mathbb{Z}$,
$t\mapsto\gamma_k(t)$ is $r$ times continuously differentiable on $[0,1]$; and
there is $q\in\mathbb{N}$ such that
$\sum_{k\in\mathbb{Z}}(1+|k|^q)\sup_{t\in(0,1)}|\gamma^{(j)}_k(t)|<\infty$ for all $j=0,1,\dots,r$. Assume further that $\inf_{t\in[0,1]}v(t)>0$}.
\end{assumption}

The finiteness of $ \Theta_{0,4}^{\tilde{Z}} $ implies that $\{\tilde{Z}_{i}(t)\}$ is short-range dependent and guarantees
the existence of $v(t)$.
It is satisfied by many commonly used models, such as time-varying autoregressive moving average (ARMA) models and time-varying autoregressive conditional heteroskedasticity (ARCH) models; see \cite{DahlhausRichterWu2019toward}.
Assumption \ref{ass:smoothness_gamme} regulates the strength of dependence and the degree of nonstationarity of $\{X_{i,n}\}_{i=1}^n$, which are crucial for controlling the bias of our estimator of $v(t)$.
We remark that there are other approaches for modeling non-stationary time series,
such as
locally stationary wavelet process \citep{fryzlewicz2003forecasting, cho2012multiscale}
and
piecewise-stationary or piecewise-locally stationary process \citep{Adak1998time, rho2019bootstrap}.
A comprehensive review can be found in \cite{Dahlhaus2012locally}.

\section{Locally smoothed differencing}\label{sec:local_diff}
\subsection{Methodology}
Differencing eliminates the influence of $\mu(\cdot)$ without estimating it.
Denote an $m$th order difference sequence as $\{ d_{j} \in \mathbb{R}\}_{j=0}^m$ which satisfies $\sum_{j=0}^{m}d_{j}=0$ and $\sum_{j=0}^m d_j^2 = 1$ for $m\in\mathbb{N} \equiv \{1,2,\ldots\}$ and set $d_0=1$ for $m=0$.
The $m$th order lag-$h$ difference statistic is defined as
\begin{align}\label{eqt:diffStat}
    D_{i,n} = \sum_{j=0}^{m}d_{j}( X_{i-jh,n} - \bar{X}_{n} ), \qquad i=mh+1,\dots,n,
\end{align}
where $\bar{X}_n = n^{-1}\sum_{i=1}^n X_{i,n}$.
Hence, when $m=0$, $D_{i,n}=X_{i,n} - \bar{X}_{n}$ reduces to the global centering.
For $m\geq 1$, $\E(D_{i,n}) = \sum_{j=0}^m d_{j} \mu_{i-jh} \approx 0$ if $\mu_{i-mh}\approx \cdots \approx \mu_{i}$.

The proposed $m$th order difference-based locally smoothed estimator of $v(t)$ is
\begin{align}\label{eqt:vHat_proposal}
    \hat{v}(t)
        = \sum_{|k|<\ell} K(k/\ell) \hat{\gamma}_k(t^{\circ})
        \qquad \text{with} \qquad
        t^{\circ} = \min\{\max(t, e_n^{\circ}), 1-e_n^{\circ}\} ,
\end{align}
where
$\ell = \ell_n \in \mathbb{Z}\cap[1,n]$, $h\equiv2\ell$, $b = b_n \in (0, 1)$,
$e_n^{\circ} = mh/(2n)$,
\begin{align}\label{eqt:gammaHat}
    \hat{\gamma}_k(t) = \sum_{i=mh+|k|+1}^n w\left(t,i-\frac{mh}{2}\right)D_{i,n}D_{i-|k|,n}
    \quad \text{and} \quad
    w(t,i) = \frac{H\{ (t-i/n)/b \} }{ \sum_{j=1}^n H\left\{ (t- j/n)/b \right\}}.
\end{align}
{
The functions $K$ and $H$ belong to the following classes of functions:
\begin{align*}
    \mathcal{K}_q &= \left\{ K \in\mathcal{C}_{(-1,1)} : K(0)=1, \;\lim_{t \downarrow 0}| K(t) - K(0) |/{t^q} <\infty \right\}, \\
    \mathcal{H}_r &= \left\{ H\in\mathcal{C}_{(-\frac{1}{2},\frac{1}{2})} : \int_\mathbb{R} t^j H(t)\,\dd t = \I_{(j=0)}\;\text{for}\; j =0,\dots,r-1 , \; \int_\mathbb{R} |t^r H(t)|\,\dd t <\infty \right\},
\end{align*}
respectively.
The value of $q$ is called the characteristic exponent \citep{parzen1957on}, while $r$ refers to the order of the kernel in nonparametric regression. Typically, the bias converges to zero faster for larger values of $q$ and $r$.
}
Note that, in (\ref{eqt:vHat_proposal}),
$\hat{v}(t)$ is continuously extrapolated as constants
outside $\mathcal{I}^{\circ} = [e_n^{\circ}, 1-e_n^{\circ}]$.
To emphasize its dependence on different inputs, we write
\[
    \hat{v}(t)
    = \hat{v}_{(m)}(t)
    = \hat{v}(t;\mathbb{X}_n,K,H,\ell,b,\mathbb{d}_m),
\]
where
$\mathbb{X}_n=\{X_{1,n},\dots,X_{n,n}\}$ is the dataset
and
$\mathbb{d}_m = \{d_0,\dots,d_m\}$ is the difference sequence.

The weight $w(t,i)$ in (\ref{eqt:gammaHat}) gives the Nadaraya--Watson kernel;
see Section \ref{lemma:equiv_pc_nw_ll} of the supplement
for
other smoothers, e.g., the local linear smoother \citep{Fan1992design}.
In \eqref{eqt:gammaHat}, one may replace
$D_{i,n}D_{i-|k|,n}$ by
$(D_{i,n}-\bar{D}_n)(D_{i-|k|,n}-\bar{D}_n)$,
where $\bar{D}_n=\sum_{i=mh+1}^n D_{i,n}/n$.
This may improve finite-sample performance without affecting
the first-order asymptotic properties discussed in this paper.
A further refinement of this procedure
to improve finite-sample robustness, which we called the rough centering procedure,
is discussed in Section \ref{sec:rcp}.

Intuitively, the truncation parameter $\ell$ controls the number of local sample autocovariances $\hat{\gamma}_{k}(t)$ included, while the smoothing parameter $b$ determines the nearby $D_{i,n}$'s used to construct $\hat{v}(t)$.
One major contribution of this article is that optimal $\ell^\star$ and $b^\star$ satisfy a constraint related to the dependence to nonstationarity ratio; see Section \ref{sec:optimal_bw_selection}.

\subsection{Stationary approximation}
To develop the asymptotic theory for $\hat{v}(\cdot)$,
we create approximations of $X_{i,n}$ and $D_{i,n}$ by replacing
the non-stationary noise component with its stationary approximation, but retaining the original non-constant component,
as follows:
\[
	\tilde{X}_{i}(t) = \mu_i + \tilde{Z}_{i}(t)
	\qquad \text{and} \qquad
	\tilde{D}_i(t) = \sum_{j=0}^{m}d_{j}\{ \tilde{X}_{i-jh}(t) - \tilde{X}_{n} \} ,
\]
where $\tilde{X}_{n} = \sum_{i=1}^n \tilde{X}_{i}(i/n)/n$.
They are good approximations of $X_{i,n} = \mu_i + Z_{i,n}$ and $D_{i,n}$, respectively,
when $t \approx i/n$.
Consequently,
we define a stationary approximation of $\hat{v}(t)$ as
$
    \tilde{v}(t) = \hat{v}(t; \tilde{\mathbb{X}}_n(t) )
$
for each $t\in(0,1)$, where $\tilde{\mathbb{X}}_n(t) = \{ \tilde{X}_{1}(t),\dots,\tilde{X}_n(t) \}$.

In Proposition \ref{prop:statApprox},
a uniform bound on
a stationary approximation of
$\hat{v}(t) - \E\{ \hat{v}(t) \} $
is derived over $t\in\mathcal{I} := [e_n,1-e_n]$,
where $e_n = mh/(2n)+b/2$.
Note that
$\mathcal{I}\subseteq \mathcal{I}^{\circ}$.

\begin{proposition}\label{prop:statApprox}
Let Assumptions \ref{ass:statApprox}--\ref{ass:stability} hold. If $\mu(t) \equiv 0$, $m\in\mathbb{N}_0$ and $1/\ell + b + \ell/(nb) \to 0$, then
\begin{align}\label{eqt:stat_appro_v}
    \sup_{t\in\mathcal{I}}
    \left\| \hat{v}(t) - \E\{\hat{v}(t)\}- \big[ \tilde{v}(t) - \E\{\tilde{v}(t)\} \big] \right\|
    =
    O\left( \frac{\ell^2}{n} \right) + o\left(\frac{\ell}{nb} \right)^{1/2}.
\end{align}
\end{proposition}

The proof of Proposition~\ref{prop:statApprox} relies on the
approximations $ D_{i,n} \approx \Tilde{D}_i(i/n) \approx \Tilde{D}_i(t) $ for $i/n \approx t$.
These two approximations induce the first and second error terms
on the right-hand side of \eqref{eqt:stat_appro_v}.
The implication of
(\ref{eqt:stat_appro_v}) is that
$\hat{v}(t)- \E\{\hat{v}(t)\}$ can be well approximated by $\tilde{v}(t)-\E \{\tilde{v}(t)\}$.
This simplifies theoretical derivations, such as the variance and the central limit theorem for $\hat{v}(t)$, as it suffices to work with $\tilde{v}(t)$
under the more well-studied stationarity assumption.
A direct consequence of (\ref{eqt:stat_appro_v})
is a concentration inequality for $\hat{v}(t)$:
For any $\epsilon > 0$,
\begin{align*}
    \pr\big[ \left| \hat{v}(t) - \E \{\hat{v}(t)\} \right| \geq \epsilon \big]
    &\leq \pr\big[ \left| \tilde{v}(t) - \E \{\tilde{v}(t)\} \right| \geq \epsilon/2 \big]
    + \frac{1}{(\epsilon/2)^2} \lVert \hat{v}(t) - \tilde{v}(t) \rVert^2,
\end{align*}
where the first term can be bounded by using
concentration inequalities for stationary time series,
such as \cite{xiao2012covariance},
and the second term can be bounded by using Proposition~\ref{prop:statApprox}:
$\lVert \hat{v}(t) - \tilde{v}(t) \rVert =
O( {\ell^2}/{n} ) + o\{ {\ell}/({nb}) \}^{1/2} + |\Bias\{\hat{v}(t)\} - \Bias\{\tilde{v}(t)\}|$.

\subsection{Bias and variance}\label{sec:mse}

Let $\Bias_{\mu}\{\hat{v}(t)\}$ and $\Bias_{0}\{\hat{v}(t)\}$ denote the bias of $\hat{v}(t)$ under the $\mu(t)$ defined in \eqref{eqt:mu} and $\mu(t) \equiv 0$, respectively.
We use the same convention for $\E$, $\Var$, $\Cov$, and $\MSE$.
Define the following kernel-related quantities:
\begin{align}\label{eqt:B_sigmar_Delta}
	B = \lim_{t \downarrow 0} \frac{K(t) - K(0)}{t^q}\in \mathbb{R} \setminus \{0\}, \quad
	\sigma_r = \int_{\mathbb{R}} t^r H(t) \dd t \in \mathbb{R},
	\quad \text{and}  \quad
	\Delta_m = \sum_{|k|\leq m} \delta_k^2,
\end{align}
where
$\delta_{s} = \sum_{j=|s|}^{m} d_{j} d_{j-|s|}$.
For even $r$, we assume that $\sigma_r\neq0$.
Denote $\lambda_g = \int_{\mathbb{R}} g^2(t) \,\dd t$
for any function $g$.
Define the following process-dependent quantities:
\[
    v_q^{(r)}(t) = \sum_{k\in\mathbb{Z}} |k|^q \gamma_k^{(r)}(t)
    \quad \text{and} \quad
    u_q^{(r)}(t) = \sum_{k\in\mathbb{Z}} |k|^q |\gamma_k^{(r)}(t)|
\]
for $q,r \in \mathbb{N}_0\equiv \mathbb{N}\cup\{0\}$.
Our first main result, shown in Theorems \ref{thm:bias_var}--\ref{thm:robustness},
provides an explicit form of the asymptotic mean squared error of $\hat{v}(t)$
under a broad class of non-constant $\mu(\cdot)$.

\begin{theorem}[Consistency]\label{thm:bias_var}
Let $m \in \mathbb{N}_0$, $K\in\mathcal{K}_q$, and $H\in\mathcal{H}_r$ for some
$q,r\in\mathbb{N}$.
Suppose that $\mu(t)\equiv 0$ and Assumptions \ref{ass:statApprox}--
\ref{ass:smoothness_gamme} hold.
If $1/\ell+b+\ell/(nb)+\ell^3b/n\to0$,
then
the following results hold:
\begin{enumerate}
    \item Let $r_{\bias} = o(b^r+1/\ell^{q})+O\{\ell/(nb)+\ell^2/n\}$
    and $r_{\se}^2=o\{\ell/(nb)\}$.
    Uniformly for $t \in \mathcal{I}$,
    \begin{align*}
        \Bias_{0}\{\hat{v}(t)\}
        &= \frac{B v_{q}(t)}{\ell^{q}} + \frac{b^r\sigma_{r} v^{(r)}(t) }{r!}
        + r_{\bias}, \\
        \Var_{0}\{\hat{v}(t)\}
        &= \frac{2\ell\lambda_K\lambda_H\Delta_m v^2(t)}{nb}+r_{\se}^2 .
    \end{align*}

    \item We also have
\begin{align}\label{eqt:uniform_rate}
    \left\lVert \sup_{t\in\mathcal{I}} | \hat{v}(t) - v(t)| \right\rVert
    = O\left[  1/\ell^q + b^r + \{\ell/(nb^2)\}^{1/2} \right].
\end{align}
\end{enumerate}
\end{theorem}

\begin{theorem}[Trend-robustness]\label{thm:robustness}
Suppose the conditions in Theorem \ref{thm:bias_var}(i) hold,
except that $\mu$ is given by \eqref{eqt:mu}.
Assume $\mathcal{G}\gtrsim nb+\ell$.
Let $\vartheta_b(t) = (nb)^{-1}\sum_{i=1}^n H\{(i/n-t)/b\}(\mu_i-\bar{\mu})^2$ and assume
$\kappa = \int_{-1}^1 K(t) \,\dd t \neq 0$.
Then
{\small
\begin{align*}
\sup_{t\in\mathcal{I}}
    \left\vert
    \Bias_\mu \{\hat{v}(t)\} - \Bias_0\{\hat{v}(t)\}
    - \kappa\ell\vartheta_b(t)\I_{(m=0)}
    \right\vert &=
    O\left\{
    (\mathcal{C}+\mathcal{S}\mathcal{J})^2
    \left(
    1+\frac{\ell^2}{nb}
    \right)\right\}\I_{(m=0)}
    + R_{\bias}, \\
\sup_{t\in\mathcal{I}}
    \left\vert
    \Var_\mu^{1/2} \{\hat{v}(t)\}
    - \Var_0^{1/2} \{\hat{v}(t)\}
    \right\vert
    &=
    O\left\{
    \frac{\ell(\mathcal{C}+\mathcal{S}\mathcal{J})}
    {(nb)^{1/2}}
    \right\}\I_{(m=0)}
    + R_{\se},
\end{align*}}
where
\begin{align*}
    R_{\bias}
    =
    O\left(
    \frac{\mathcal{S}^2 \ell m h}{nb}
    +
    \frac{\mathcal{C}^2 m^2 h^2 \ell}{n^2}
    \right) \quad \text{and} \quad
    R_{\se}
    =
    O\left\{
    \frac{\mathcal{C} m h \ell}{(bn^3)^{1/2}}
    +
    \frac{\mathcal{S} m^{1/2} h^{1/2} \ell}{nb}
    \right\}.
\end{align*}
\end{theorem}

Discussions of Theorems \ref{thm:bias_var} and \ref{thm:robustness} are in the sequel:
\begin{enumerate}
    \item The two leading terms of
$\Bias_{0}\{\hat{v}(t)\}$ are
controlled by two process-dependent quantities, $v_q(t)$ and $v^{(r)}(t)$, which measure
the degree of dependence and the degree of nonstationarity,
respectively.
The first term represents the
typically downward bias in long-run variance estimation
arising from applying a kernel weight $K(k/\ell)$
to $\hat{\gamma}_k(t)$ for $k=0,\pm1, \ldots, \pm\ell$
to approximate the infinite sum in $v(t) = \sum_{k=-\infty}^{\infty} \gamma_k(t)$.
The second term captures the additional bias due to local stationarity. It arises because smoothing over time with kernel $H$ averages out fine details of the time-varying dependence structure. The greater the $r$th-order variation of $v(t)$, the more difficult it is to estimate $v(t)$.
By the symmetry of $H$, $\sigma_r=0$ for odd $r$.
In this case, the second bias term vanishes.

    \item The variance $\Var_{0}\{\hat{v}(t)\}$ depends on $v(t)$.
    It is the consequence of
    the stationary approximation in Proposition~\ref{prop:statApprox}:
    $\Var_0\{\hat{v}(t)\}\approx \Var_0\{\tilde{v}(t)\}$.
    {
    Our proposal requires the differencing lag to be $h=2\ell$,
    which ensures that observations used in each $D_{i,n}$ are not too dependent;
    see \cite{wangchan2026tight} for a possible way to relax this specification.
    Consequently, $\Var_{0}\{\hat{v}(t)\}$ depends on the differencing sequence $\{d_j\}$ solely through $\Delta_m$.
    Other choices of $h$ may be possible, but the
    variance expression will be more complicated.
    }
\item The optimal difference sequence $\{d_{j}^{\star}\}_{j=0}^{m}$ is found by
    minimizing $\Delta_m$ subject to the constraints $\sum_{j=0}^m d_j = 0$ and $\sum_{j=0}^m d_j^2 = 1$.
    The solution can be found via the innovation algorithm \citep{brockwell1987time}.
    The optimal $\mathbb{d}_m^\star=\{d_{j}^{\star}\}_{j=0}^{m}$ satisfies $\Delta_m = 1+1/(2m)$.
    For example,
    $\mathbb{d}_1^\star=\{1/\sqrt{2},-1/\sqrt{2}\}$,
    $\mathbb{d}_2^\star=\{0.8090,-0.5,-0.3090\}$, and
    $\mathbb{d}_3^\star=\{0.1942,0.2809,0.3832,-0.8582\}$;
    see Table 1 of \cite{hall1990} for the solution with other values of $m$.
    A larger $m$ improves efficiency; thus, using higher-order differencing has an edge over the common choice of $m=1$.

    \item { The optimal $\ell$ and $b$ exist, i.e.,
    $\ell \asymp n^{r/(2qr+r+q)}$ and $b \asymp n^{-q/(2qr+r+q)}$,
    for $r\in 2\mathbb{N}$.
    The optimal $\mathcal{L}^2$ convergence rate of $\hat{v}(t)$ satisfies
    $\lVert \hat{v}(t) - v(t) \rVert \asymp n^{-rq/(2qr+r+q)}$,
    which converges more slowly than the optimal root mean squared error of order $n^{-q/(1+2q)}$ under stationarity \citep{Andrews1991heteroskedasticity}.
    In particular, when $q=1$ and $r=2$, the cost of modeling local stationarity is
    an inflated root mean squared error from an order of $n^{-1/3}$ to $n^{-2/7}$.}

    \item The first two terms on the right-hand side of~\eqref{eqt:uniform_rate}
            correspond to the bias,
            while the third term represents the standard error.
            We remark that the uniform rate of standard error
            is inflated by a factor of $1/\sqrt{b}$ relative to the pointwise standard error $\Var^{1/2}_0\{\hat{v}(t)\}$. This result is in line with the existing results in~\cite{ZhouWu2010simultaneous} and~\cite{DetteWu2019detecting}.

    \item The estimator $\hat{v}(t)$ with $m\geq 1$ is consistent
    and has the same optimality
    for $\mu(\cdot)$ defined in (\ref{eqt:mu}), provided that
    $R_{\bias}^2 + R_{\se}^2 = o[\MSE_0\{\hat{v}(t)\}]$.
    In this case, we say that $\hat{v}(t)$ is robust or invariant to means.
    Under $\ell \asymp n^{r/(2qr+r+q)}$ and $b \asymp n^{-q/(2qr+r+q)}$ for which $r$ is even,
    $\hat{v}(t)$ is robust to the class of mean functions
    \begin{align}\label{eqt:Mqr}
        \mathcal{M}_{q,r} =
        \left\{
    \mu(\cdot):
    \mathcal{C}^2
    \ll
    n^{\frac{3qr-r+2q}{2qr+r+q}},
    \mathcal{S}^2
    \ll
    n^{\frac{r(q-1)}{2qr+r+q}},
    \mathcal{G}
    \gtrsim
    n^{\frac{r(2q+1)}{2qr+r+q}}
    \right\},
    \end{align}
    which contains $\mu(\cdot)$ with
    divergent Lipschitz constants,
    divergent change-point magnitudes for $q>1$,
    and divergent numbers of change-points. A larger class can be obtained similarly by requiring only that $R_{\bias}^2 + R_{\se}^2 = O[\MSE_0\{\hat{v}(t)\}]$.

    \item When $m=0$, the bias of $\hat{v}_{(0)}(t)$ is inflated by an amount
    of $\kappa\ell\vartheta_b(t)$,
    which is zero when $\mu(t) \equiv \mu_0$ for some $\mu_0 \in \mathbb{R}$.
    In Section \ref{eg:testConstantMean},
    we use
    this property to construct statistics for testing mean constancy.
    The condition $\kappa\neq 0$ required in Theorem \ref{thm:robustness}
    is needed for unique identification of the differencing order $m$,
    because $\hat{v}_{(0)}(t)$ with $\kappa=0$ is asymptotically
    equivalent to $\hat{v}_{(m)}(t)$ with $m\geq 1$ and a different $K$.

    \item Our theory can be extended to piecewise locally stationary
    noise processes of the form
    \[
        \tilde{Z}_i(t)
        = \sum_{l=0}^L G_l(t,\mathcal{F}_i)
        \I(b_l<t\leq b_{l+1}), \quad i=1,\dots,n,
    \]
    where $L\in\mathbb{N}$ is fixed,
    $0=b_0<\cdots<b_{L+1}=1$, and $G_l$ is a fixed measurable
    function for $l=0,\dots,L$.
    In this setting, the derivation of the pointwise asymptotic
    properties of $\hat{v}(t)$ remains largely the same, as the bias
    due to the breakpoints vanishes asymptotically at any fixed
    $t\in(0,1)\setminus\{b_1,\dots,b_L\}$.
    See \cite{casini2024change} for further discussion.
\end{enumerate}

\subsection{Optimal bandwidth selection}\label{sec:optimal_bw_selection}
The leading smoothing bias vanishes whenever $r$ is odd, since
$\sigma_r=0$ for symmetric kernels.
Hence, based on Theorem \ref{thm:bias_var},
the first-order optimal bandwidths only
exist for even $r$.
Throughout this subsection, we assume that $r$ is even
and that $m\geq 1$ if $\mu$ is nonconstant.
{
Our explicit results in Theorem \ref{thm:bias_var} allow us to derive
a detailed and interpretable formula for the asymptotic MISE-optimal bandwidths.
Together with Theorem \ref{thm:robustness}, we know that,
for any
feasible mean functions $\mu\in\mathcal{M}_{q,r}$,
\begin{align*}\label{eqt:mse}
    \MISE_{\mathcal{I}}(\hat{v})
    &\sim
    \frac{B^2V_{2qr}}{\ell^{2q}}
    +
    \frac{2B\sigma_{r}V_{1qr}b^r}{r!\,\ell^q}
    +
    \frac{\sigma_{r}^2V_{0qr}b^{2r}}{(r!)^2}
    +
    \frac{2\ell\lambda_K\lambda_H\Delta_mV_{000}}{nb},
\end{align*}
if $\ell \asymp n^{r/(2qr+r+q)}$ and $b \asymp n^{-q/(2qr+r+q)}$,
where $V_{pqr} =  \int_{0}^{1} \{v_{q}(t)\}^p \{v^{(r)}(t)\}^{2-p} \, \dd t$
for $p\in\{0,1,2\}$.
}
Note that $V_{pqr}$ measures the strength of serial dependence for $p>0$ and
the degree of nonstationarity for $p=0$.
We show below that the optimal bandwidths depend on
\[
    R_{pqr}
    =
    \frac{V_{pqr}}{V_{0qr}}
    \qquad \text{and} \qquad
    S_{pqr}
    =
    \frac{V_{pqr}}{V_{000}} .
\]
Here, the quantity $R_{pqr}$
measures the relative strength of serial dependence $V_{pqr}$
to the degree of nonstationarity $V_{0qr}$.
We call it a dependence-to-nonstationarity ratio.
The quantity $S_{pqr}$
measures the overall normalized strength of serial dependence
and nonstationarity in the unit of $V_{000} = \int_0^1 v^2(t) \, \dd t$.
We call it a dependence-and-nonstationarity strength.

\begin{corollary}\label{coro:optimal_bw}
{
Suppose the conditions in Theorems \ref{thm:bias_var} and
\ref{thm:robustness} hold,
except that $\mu\in\mathcal{M}_{q,r}$ with $q>1$ and $r\in 2\mathbb{N}$.
If
$V_{2qr}V_{0qr}\neq0$ and
$B\sigma_r V_{1qr}>-|B\sigma_r|\sqrt{V_{2qr}V_{0qr}}$,
then (i) the MISE-optimal bandwidths are
$\ell^\star\sim R_{qr}^{1/q}(C_{qr}n)^{r/(2qr+r+q)}$ and
$b^\star\sim(C_{qr}n)^{-q/(2qr+r+q)}$, where
\begin{align*}
    C_{qr}
    &=
    \frac{
        qB^2R_{qr}^{-2}S_{2qr}
        +qBR_{qr}^{-1}S_{1qr}\sigma_r/r!
    }{
        R_{qr}^{1/q}\lambda_K\lambda_H\Delta_m
    }, \\
    R_{qr}
    &=
    \frac{(r-1)!}{2}
    \left\{
        (q-r)R_{1qr}B/\sigma_r
        +\left|B/\sigma_r\right|
        \sqrt{(q-r)^2R_{1qr}^2+4rqR_{2qr}}
    \right\},
\end{align*}
and (ii) the optimal MISE satisfies
\begin{align*}
    &\frac{
        n^{2rq/(2rq+r+q)}
        \MISE_{\mathcal{I}}(\hat{v})
    }{
        \int_0^1 v^2(t)\,\dd{t}
    } \\
    &\quad\rightarrow
    \left\{
        \frac{(1+2q)B^2S_{2qr}}{R_{qr}^2}
        +\frac{2(1+q)B\sigma_r S_{1qr}}{r!R_{qr}}
        +\frac{\sigma_r^2S_{0qr}}{(r!)^2}
    \right\}
    C_{qr}^{-2rq/(2rq+r+q)}.
\end{align*}
}
\end{corollary}

In Corollary \ref{coro:optimal_bw},
$\ell^\star$ and $b^\star$
depend on the data-generating process only
through the dependence-to-nonstationarity ratios $(R_{1qr},R_{2qr})$ and
the dependence-and-nonstationarity strengths $(S_{1qr}, S_{2qr})$.
Denote the optimal estimator as
$\hat{v}^{\star}(t) = \hat{v}(t; \mathbb{X}_n , K,H,\ell^{\star}, b^{\star}, \mathbb{d}_m)$.
Interestingly,
the optimal bandwidths $\ell^\star$ and $b^\star$
always obey the relationship
$\ell^\star(b^\star)^{r/q}\sim R_{qr}^{1/q}$,
meaning that the optimal truncation and smoothing
put a constraint on each other, where
the constraint is determined by $R_{qr}$,
which can be regarded as an adjusted dependence-to-nonstationarity ratio,
whose value is controlled by two dependence-to-nonstationarity ratios
$(R_{1qr}, R_{2qr})$.
For example, when $q=r=2$, we have
$
    R_{22}
    = 2\left|B/\sigma_2\right|\sqrt{R_{222}},
$
which
is proportional to $R_{222}^{1/2}$.
{
Note that
the conditions
$V_{2qr}V_{0qr}\neq0$ and $B\sigma_rV_{1qr}>-|B\sigma_r|\sqrt{V_{2qr}V_{0qr}}$
are needed to ensure the two leading terms of the bias do not cancel out each other;
see Section \ref{sec:CK} for a solution that removes these conditions.
}
The optimal bandwidths $\ell^\star$ and $b^\star$ depend on unknown $v_p(\cdot)$ and $v^{(g)}(\cdot)$.
{Our plug-in approach follows the idea of using pilot estimates
in bandwidth selection, as in \citet{sheather1991a} for
kernel density estimation.}
We propose a difference-based estimator $\hat{v}_p^{(g)}(t)$ of
$v_p^{(g)}(t)=\sum_{k\in\mathbb{Z}} |k|^p \gamma_k^{(g)}(t)$
for any $g,p\in\mathbb{N}_0$:
\begin{align*}
    \hat{v}_{p}^{(g)}(t) &= \sum_{|k|<\ell} |k|^p K\left( \frac{k}{\ell} \right)\hat{\gamma}_{k}^{(g)}(t), \\
    \hat{\gamma}_{k}^{(g)}(t) &= \frac{1}{nb^{g+1}} \sum_{i=mh+|k|+1}^n \bar{H}^{(g)} \left( \frac{t-i/n+mh/(2n)}{b} \right)D_{i,n}D_{i-|k|,n}.
\end{align*}
Here $\ell$ is a bandwidth associated with the kernel
$K\in\mathcal{K}_q$, while $b$ is a bandwidth associated with the derivative kernel
$\bar{H}^{(g)}$, where $\bar{H}\in\mathcal{H}_r$ may depend on $g$
and $\bar{H}=H$ when $g=0$.
We assume that $\bar{H}^{(g)}$ is Lipschitz continuous and that
$\bar{H}^{(j)}(\pm1/2)=0$ for $j=0,\ldots,g-1$.
See \citet{gasser1985kernels} for examples of $\bar{H}^{(g)}$.
In this sense,
$\hat{v}_{0}^{(0)}(t)$,  $\hat{v}_{p}^{(0)}(t)$ and $\hat{v}_{0}^{(g)}(t)$ are estimators for $v(t)$, $v_p(t)$ and $v^{(g)}(t)$, respectively.
Similarly, we may write
$\hat{v}_{p}^{(g)}(t)
= \hat{v}_{p}^{(g)}(t;\mathbb{X}_n,K,\bar{H}^{(g)},\ell,b,\mathbb{d}_m)$ in full.
The asymptotic properties of $\hat{v}_p^{(g)}(t)$ can be found in Section \ref{sec:high_order} of the supplement.

Implementation details for the proposed plug-in bandwidths
$(\hat{\ell}^\star,\hat{b}^\star)$
are provided in Section \ref{sec:pilot_estimation} of the supplement. The proposed procedure is both statistically and computationally more efficient than the two-step sequential bandwidth selection methods and the widely used minimum-volatility approach \citep{PolitisRomanoWolf1999subampling}; see the example below.

\begin{figure}
	\begin{center}
	 \includegraphics[width=0.82\textwidth]{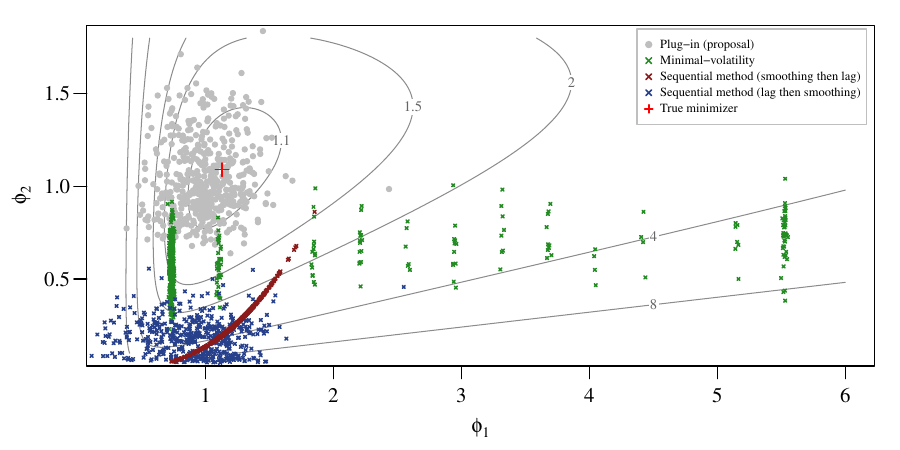}\vspace{-0.4cm}
\caption{Estimated $(\phi_1,\phi_2)$ over 500 replications at $n=400$.
Contours show the rescaled asymptotic MISE $g_{2,2}(\phi_1,\phi_2)$,
and the red dagger marks its minimizer; see
Section \ref{sec:coro_optimal_bw} of the supplement for details.
Green crosses are jittered horizontally by $\Normal(0,0.01^2)$ noise
and vertically by $\Normal(0,0.1^2)$ noise for visualization.}
\label{fig:mise_contour}
	\end{center}
\end{figure}

\begin{example}\label{eg:bw_contour}
Let $X_{i,n} = 0.3 \sin(2\pi i/n) X_{i-1,n} + \varepsilon_i$, where $\varepsilon_i \sim \Normal(0,1)$ independently.
We use $q=r=2$ and $m=3$ for our plug-in bandwidth selector
$(\hat{\ell}^\star,\hat{b}^\star)$ and compare it with the following three methods:
\begin{enumerate}
    \item The minimal‐volatility bandwidth selector \citep{DetteWu2019detecting} across
    a search space of $\ell \times b \in \{2, 3, 4, \ldots, 15\} \times \{0.05, 0.075, 0.1, \ldots, 0.5\}$,
    resulting in $266$ total searches.
    \item The smoothing-then-lag sequential bandwidth selection method adopted by \citet{ZhangWu2011testing}. They first select $\hat{b}^\star_{\textnormal{ZW}}$ using the kernel regression bandwidth selector of \citet{RuppertSheatherWand1995an} on the data $\mathbb{X}_n$, and then set $\hat{\ell}^\star_{\textnormal{ZW}} = \lfloor (n \hat{b}^\star_{\textnormal{ZW}})^{1/3} \rfloor$;
    \item The lag-then-smoothing sequential bandwidth selection method that first selects $\hat{\ell}^\star_{\textnormal{C}}$ by applying the plug-in bandwidth selector of \citet{chan2022optimal} to the data $\mathbb{X}_n$, and then selects $\hat{b}^\star_{\textnormal{C}}$ by the procedure of \citet{RuppertSheatherWand1995an} applied to $\sum_{|k| < \hat{\ell}^\star_{\textnormal{C}}} K(k/ \hat{\ell}^\star_{\textnormal{C}}) D_{i,n} D_{i-|k|,n}$.
\end{enumerate}
Figure \ref{fig:mise_contour} shows the selected bandwidths
over 500 replications at $n=400$.
Our proposed selector is distributed around the true minimizer.
The minimal-volatility approach is
still sensible but more variable, with selections spread over
suboptimally large values of $\ell$, and it tends to underestimate $b$.
In contrast, the lag-then-smoothing approach can select a reasonable
$\ell$ but substantially underestimates $b$.
The smoothing-then-lag
approach is stable in the sense that the selected bandwidths always lie on a line, but it substantially underestimates $b$.
\end{example}

{
\section{Doubly converging kernel estimator}\label{sec:CK}
Corollary \ref{coro:optimal_bw} shows that the optimal bandwidths $\ell^\star$ and $b^\star$ depend on $(V_{2qr},V_{1qr},V_{0qr})$.
The implementation therefore requires estimating quantities involving $v_q(\cdot)$ and $v^{(r)}(\cdot)$.
Theorem \ref{thm:bias_var} traces this dependence as follows:
\begin{align}\label{eqt:biasVarUnit}
    \Bias_0^2\{\hat{v}(t)\}
        \propto \{ v_q(t) + Cv^{(r)}(t)\}^2
    \qquad \text{and} \qquad
    \Var_0\{\hat{v}(t)\}
        \propto v^2(t),
\end{align}
asymptotically, for a process-independent constant $C\in\mathbb{R}$.
Moreover, the optimal bandwidths $\ell^\star$ and $b^\star$
are not well-defined when
$V_{2qr}V_{0qr}=0$
or $B\sigma_rV_{1qr} \leq -|B\sigma_r|\sqrt{V_{2qr}V_{0qr}}$.

To resolve this problem, we propose to alter
the proportionality units $\{v_q(t) + Cv^{(r)}(t)\}^2$ and $v^2(t)$ in (\ref{eqt:biasVarUnit})
so that both squared bias and variance are proportional to the same unit asymptotically.
We achieve this by replacing the fixed kernels $K$ and $H$
by two bandwidth-dependent kernels $K_{\ell}$ and $H_b$, respectively,
so that they converge to $K$ and $H$ at suitable rates.
The proposed estimator is called
a doubly converging kernel estimator defined as
\begin{align*}
    \hat{v}_{\CK}(t)
    &=
    \hat{v}(t; \mathbb{X}_n,K_\ell,H_b, \ell, b, \mathbb{d}_m)
    \quad \text{with} \quad w(t,i) = \frac{H_b\{(t-i/n)/b\}}{\sum_{j=1}^n H\{(t-j/n)/b\}}
\end{align*}
being used for computing $\hat{\gamma}_k(t)$ in (\ref{eqt:gammaHat}),
where the converging kernels $K_{\ell}$ and $H_b$ are
\begin{align}
    K_\ell(t) &= (1+\ell^{-q})K(t)-B|t|^qK(t \sqrt{\ell} ), \label{eqt:convK}\\
    H_b(t) &= (1+b^r/r!)H(t) -\dfrac{\sigma_r (\sqrt{b})^{r+1}}{r!}\bar{H}^{(r)}(t \sqrt{b} ). \label{eqt:convH}
\end{align}
Here $\bar{H}^{(r)}$ is the derivative kernel defined in Section \ref{sec:optimal_bw_selection}.
In the definition of $w(t,i)$, the denominator uses $H$ instead of $H_{b}$
so that the converging factor $(1+b^r/r!)$ in (\ref{eqt:convH}) will not cancel out
with that in the numerator.
In (\ref{eqt:convK})--(\ref{eqt:convH}),
the second terms of $K_\ell$ and $H_b$ correct the
leading bias terms involving $v_q(t)$ and $v^{(r)}(t)$, respectively.
The factors $1+\ell^{-q}$ and $1+b^r/r!$ in the first terms of $K_\ell$ and $H_b$
introduce a leading bias term proportional to $v(t)$.
Let $\mathcal{I}'=[e_n',1-e_n']$, where $e_n' = mh/(2n)+\sqrt{b}/2$.
As shown in Theorem \ref{thm:bias_var_CK}, if
$\ell \asymp n^{r/(2qr+r+q)}$ and
$b \asymp n^{-q/(2qr+r+q)}$,
then uniformly for $t\in\mathcal{I}'$,
\begin{equation}\label{eqt:ck_motive}
    \Bias_0^2\{\hat{v}_{\CK}(t)\}\propto v^2(t)
    \qquad \text{and} \qquad
    \Var_0\{\hat{v}_{\CK}(t)\}\propto v^2(t)
\end{equation}
asymptotically.
Consequently,
the process-dependent quantity $v^2(t)$ and the bandwidths $(\ell,b)$
are asymptotically separable in
$\MSE_0\{\hat{v}_{\CK}(t)\} \sim v^2(t) F(\ell, b)$,
where $F$ is a process-independent function.
An immediate consequence is that optimal bandwidths become process-invariant
because the minimizer of $F$ can be universally found for each $K$, $H$, and $d_{0:m}$.
To emphasize its dependence on different inputs, we similarly write
\[
    \hat{v}_{\CK}(t) = \hat{v}_{\CK,(m)}(t)=\hat{v}_{\CK}(t;\mathbb{X}_n,K,H,\bar{H}^{(r)},\ell,b,\mathbb{d}_m) .
\]

Moreover, $K_\ell(t)\to K(t)$ and $H_b(t)\to H(t)$ pointwise for all $t\in\mathbb{R}$
as $\ell\to\infty$ and $b\to0$, respectively.
Related modifications of the lag-truncation kernel were studied by \cite{chan2024asymptotically} and \cite{liu2025positive}
under the stationarity assumption without the smoothing kernel.
The asymptotic properties of $\hat{v}_{\CK}(t)$ are given below.

\begin{theorem}\label{thm:bias_var_CK}
Let
$r_{\CK,\bias}=o(b^r+\ell^{-q})+O(b^r/\ell^{q})+O\{\ell/(nb)+\ell^2/n\}$
and $r_{\CK,\se}^2=o\{\ell/(nb)\}$.
Suppose Assumptions \ref{ass:statApprox}--\ref{ass:smoothness_gamme} hold.
If $1/\ell+b+\ell/(nb)+\ell^3b/n\to0$ and $m\in\mathbb{N}_0$, then uniformly for $t\in\mathcal{I}'$,
\begin{align*}
\Bias_0\{\hat{v}_{\CK}(t)\}
&=
\left(
\frac{1}{\ell^q}
+
\frac{b^r}{r!}
\right)v(t)
+
r_{\CK,\bias},
\\
\Var_0\{\hat{v}_{\CK}(t)\}
&=\frac{2\ell\lambda_K\lambda_H\Delta_m v^2(t)}{nb}+r_{\CK,\se}^2.
\end{align*}
In addition, if $\mathcal{G} \gtrsim nb+\ell$,
$\kappa \neq 0$, $\ell \asymp n^{r/(2qr+r+q)}$ and $b \asymp n^{-q/(2qr+r+q)}$, then for $m\in\mathbb{N}$, $\mu\in\mathcal{M}_{q,r}$ with $q>1$, and uniformly for $t\in\mathcal{I}'$, $\MSE_\mu\{\hat{v}_{\CK}(t)\}\sim \MSE_0\{\hat{v}_{\CK}(t)\} $
\end{theorem}

By Theorem \ref{thm:bias_var_CK}, we have, for any
feasible mean functions $\mu\in\mathcal{M}_{q,r}$, that
\[
    \MISE_{\mathcal{I}'}(\hat{v}_{\CK})
    \sim F(\ell, b) \int_0^1v^2(t)\dd t,
    \quad \text{where} \quad
    F(\ell, b)
    = \left( \frac{1}{\ell^q} + \frac{b^r}{r!} \right)^2
        +
        \frac{2\lambda_K\lambda_H\Delta_m\ell}{nb}.
\]
if $\ell \asymp n^{r/(2qr+r+q)}$ and $b \asymp n^{-q/(2qr+r+q)}$.
As claimed above, $F(\ell, b)$ is process-independent.

\begin{corollary}\label{coro:optimal_bw_CK}
If the conditions in Theorem~\ref{thm:bias_var_CK} hold and $\mu \in \mathcal{M}_{q,r}$ with $q>1$,
then (i) the MISE-optimal bandwidths are
\[
    \ell_{\CK}^{\star} \sim (C_{\CK}n)^{r/(2qr+r+q)}
    \qquad\text{and}\qquad
    b_{\CK}^{\star} \sim R_{\CK}(C_{\CK}n)^{-q/(2qr+r+q)},
\]
where
$R_{\CK}= \left\{(r-1)!q\right\}^{1/r}$ and
$C_{\CK} = { q(q+r)R_{\CK} }/( r\lambda_K\lambda_H\Delta_m )$,
and (ii) the optimal MISE satisfies
\begin{align*}
    \frac{ n^{2qr/(2qr+r+q)} \MISE_{\mathcal{I}'}(\hat{v}_{\CK})}{\int_0^1v^2(t)\,\dd t}
        \rightarrow \left\{ \left(
                    \frac{q+r}{r} \right)^2 +
                    \frac{2q(q+r)}{r}\right\} C_{\CK}^{-2qr/(2qr+r+q)} .
\end{align*}
\end{corollary}

Discussions of Theorem \ref{thm:bias_var_CK} and
Corollary \ref{coro:optimal_bw_CK}
are given below:
\begin{enumerate}
\item
The optimal bandwidths $\ell^\star_{\CK}$ and
$b^\star_{\CK}$ depend only on the
user specified kernel orders $q$ and $r$,
known kernel constants $\lambda_K$ and $\lambda_H$,
and the quantity $\Delta_m$ related to the differencing operation.
In particular, they do not require estimating
$V_{2qr}$, $V_{1qr}$ and $V_{0qr}$ involved in the optimal bandwidths of $\hat{v}(t)$.
Unlike Corollary \ref{coro:optimal_bw}, Corollary \ref{coro:optimal_bw_CK}
does not require the two technical conditions
$V_{2qr}V_{0qr}\neq0$ and
$B\sigma_r V_{1qr}>-|B\sigma_r|\sqrt{V_{2qr}V_{0qr}}$ to avoid degeneracy.

\item
By Theorem \ref{thm:bias_var_CK},
$\MISE_{\mathcal{I}'}(\hat{v}_{\CK})/ \int_0^1v^2(s)\dd s \sim \MSE\{\hat{v}_{\CK}(t)\}/v^2(t)$ for $t\in\mathcal{I}'$.
Hence, both the MISE- and MSE-optimal bandwidths
of $\hat{v}_{\CK}(t)$ are $(\ell^\star_{\CK} , b^\star_{\CK})$.
In other words,
$\hat{v}_{\CK}^{\star}(t) = \hat{v}_{\CK}(t;\mathbb{X}_n,K,H,\bar{H}^{(r)},\ell^\star_{\CK},b^\star_{\CK},\mathbb{d}_m)$
achieves both global and local asymptotic optimality.
\item
The bandwidths $\ell^\star_{\CK}$ and $b^\star_{\CK}$
exist for all $q,r\in\mathbb{N}$. In contrast, the optimal bandwidths of
$\hat{v}(t)$ exist only for even $r$, since $\sigma_r=0$ for symmetric
kernels when $r$ is odd.

\item
Corollary~\ref{coro:optimal_bw_CK} implies
that $\hat{v}_{\CK}^{\star}(t)$ has a constant risk asymptotically.
The relative performance of
$\hat{v}_{\CK}^{\star}(t)$
and
$\hat{v}^{\star}(t)$ depends on the underlying data-generating
process.
Neither estimator uniformly dominates the other.

\item Asymptotically, $\hat{v}_{\CK}(t)$ has a positive but diminishing
bias proportional to $v(t)$.
Using it for inference leads to conservative result,
which is generally preferable to using
a negatively biased variance estimator that produces overly aggressive results.

\item The bandwidths $\ell^\star_{\CK}$ and $b^\star_{\CK}$ are invariant under transformations of $\{X_{i,n}\}$, such as prewhitening \citep{andrews1992an} for handling strongly dependent data.
\end{enumerate}

}

{
\section{Data-driven choice of the differencing order}\label{sec:m_order}

When the mean is constant,
$m=0$ gives the most efficient estimator,
as it avoids the variance cost of differencing.
When the mean is non-constant,
$m\geq1$ is needed for mean-robustness.
Although increasing $m\geq 1$ reduces $\Delta_m$ and improves asymptotic efficiency,
this degrades the finite-sample de-trending ability.
Similar efficiency--robustness tradeoffs for
difference-based estimators have been observed, e.g.,
by \cite{hall1990} and \cite{dette1998estimating}.

We propose a data-driven selector of $m$
over the finite candidate set $\{1,\ldots,m_{\max}\}$,
where $m_{\max}\in\mathbb{N}$ is prespecified.
Let
$\mathcal{I}_{\max}=[e_{\max,n},1-e_{\max,n}]$,
where
$e_{\max,n}=m_{\max}h/(2n)+b/2$.
We propose a criterion called an anchored risk contrast (ARC):
\begin{align*}
    L_n^\star(m)
    &= \frac{nb}{\ell}
        \MISE_{\mathcal{I}_{\max}}\bigl[\hat{v}_{(m)};\E_{\mu}\{\hat{v}_{(1)}\}\bigr]
       - \frac{nb}{\ell}
        \MISE_{\mathcal{I}_{\max}}\bigl[\hat{v}_{(1)};\E_{\mu}\{\hat{v}_{(1)}\}\bigr],
\end{align*}
where
the same bandwidths $\ell$ and $b$ are used
across $m\in\{1, \ldots, m_{\max}\}$ in the
selection step.
A negative value of $L_n^\star(m)$ means that $\hat{v}_{(m)}$ has
smaller risk than $\hat{v}_{(1)}$ for estimating
the anchor $\E_{\mu}\{\hat{v}_{(1)}\}$, which serves as a proxy for $v(t)$.
We use the first-order estimator as the reference because it is the
most robust to a nonconstant mean $\mu$ in view of
Theorem~\ref{thm:robustness}.

Equivalently, we can write
\begin{align*}
    L_n^\star(m)
    &= \frac{nb}{\ell}\MISE_{\mathcal{I}_{\max}}\{\hat{v}_{(m)}-\hat{v}_{(1)};0\}
       - \frac{2nb}{\ell}\int_{\mathcal{I}_{\max}}
        \Cov_{\mu}\{\hat{v}_{(1)}(t),
                    \hat{v}_{(1)}(t)-\hat{v}_{(m)}(t)\}\,\dd t \\
    &= \frac{nb}{\ell}\MISE_{\mathcal{I}_{\max}}\{\hat{v}_{(m)}-\hat{v}_{(1)};0\}
       - 4\lambda_K\lambda_H(\Delta_1-\Delta_m)
         \int_{\mathcal{I}_{\max}}v^2(t)\,\dd t + o(1),
\end{align*}
where the second equality holds uniformly over $1\leq m\leq m_{\max}$
under the conditions of Proposition \ref{prop:diff_order}.
The first term measures the stability of the estimate when
differencing order $m$ is used in place of order $1$; see
Remark~\ref{rem:compareNeighbor} for a related concept.
The second term accounts for the covariance between the first-order
estimate and its difference from the order-$m$ estimate. For the
optimal difference sequences, $\Delta_m=1+1/(2m)$, so
$\Delta_1-\Delta_m=(m-1)/(2m)$, which is increasing in $m$.
Define the optimal order $m$
with respect to the risk function $m\mapsto L_n^{\star}(m)$
as
$m_{\star}\in\{1,\ldots,m_{\max}\}$ such that
\[
    \liminf_{n\to\infty}\{L_n^\star(m)-L_n^\star(m^{\star})\}>0
    \quad\text{for every }m \in\{1,\ldots,m_{\max}\}\setminus\{m^{\star}\},
\]
provided such $m^{\star}$ exists.
Under suitable conditions on $\mu$,
we show that the following computable criterion approximates
$L_n^\star(m)$:
\begin{align*}
    L_n(m)
    = \frac{nb}{\ell}\int_{\mathcal{I}_{\max}}
        \{\hat{v}_{(m)}(t)-\hat{v}_{(1)}(t)\}^2 \dd t
       - 4\lambda_K\lambda_H(\Delta_1-\Delta_m)
         \int_{\mathcal{I}_{\max}}\hat{v}_{(1)}^2(t) \dd t .
\end{align*}
The proposed selector is
\[
    \hat{m}\in\argmin_{m\in\{1,\ldots,m_{\max}\}} L_n(m).
\]
We prove that $\hat{m}$ is ARC-consistent
in the following proposition
under two cases:
(i) the mean function is not too variable so that
differencing can perfectly handle the non-constancy
asymptotically, and
(ii) the mean function is extremely variable
so that the remainder terms
$R_{\bias}$ and $R_{\se}$
in Theorem \ref{thm:robustness}
can become relevant. Specifically, we allow
\begin{equation}\label{eqt:comparableMean}
    \frac{\mathcal{S}^2\ell^2}{nb}
    + \frac{\mathcal{C}^2\ell^3}{n^2}
    = O\left(\sqrt{\frac{\ell}{nb}}\right).
\end{equation}

\begin{proposition}\label{prop:diff_order}
Suppose that Assumptions~\ref{ass:statApprox}--\ref{ass:smoothness_gamme}
hold and that $\mathcal{G}\gtrsim nb+\ell$ when $\mu$ has jumps.
Use the optimal difference sequences $\mathbb{d}_m^\star$ and
bandwidths $\ell\asymp n^{r/(2qr+r+q)}$ and
$b\asymp n^{-q/(2qr+r+q)}$.
If \eqref{eqt:comparableMean} holds, then
\[
    \max_{1\leq m\leq m_{\max}}
    |L_n(m)-L_n^\star(m)|\inP 0.
\]
Consequently,
\begin{enumerate}
    \item If $\mu(\cdot)$ is a constant function or $\mu\in\mathcal{M}_{q,r}$, then
    $\pr(\hat{m}=m^{\star})\to 1$, where $m^{\star} = m_{\max}$.
    Indeed, for
    $1\leq m\leq m_{\max}$,
    \begin{equation}\label{eqt:first_order_score_limit}
        L_n(m)\inP L^{\star}(m) :=
        2\lambda_K\lambda_H(\Delta_m-\Delta_1)
        \int_0^1 v^2(t)\,\dd t .
    \end{equation}

    \item If $\mu\notin\mathcal{M}_{q,r}$ but it satisfies
    \eqref{eqt:comparableMean} such that $m^{\star}$ exists,
    then $\pr(\hat{m}=m^{\star})\to 1$.
\end{enumerate}
\end{proposition}

The proposition gives a direct interpretation of the selector.
In case 1, where $\mu$ is constant or $\mu \in \mathcal{M}_{q,r}$,
the residual effect of the mean is negligible relative to the
intrinsic estimation error. By \eqref{eqt:first_order_score_limit},
the limiting score $m\mapsto L^{\star}(m)$ is a decreasing function
because $\Delta_m$ decreases with $m$.
Hence, among the positive candidate
orders, $\hat{m}=m_{\max}$ is selected with probability tending to
one.
In case 2, where $\mu\notin\mathcal{M}_{q,r}$ satisfies (\ref{eqt:comparableMean}),
it is an intermediate regime because both terms in $L_n(m)$ are of comparable magnitudes. The selected order
depends on the balance between these two effects.
We illustrate it in Examples \ref{eg:mHat_linear}--\ref{eg:mHat_CP}.

In practice, we propose to implement $L_n(m)$ using
$\ell=\lceil 2n^{r/(2qr+r+q)}\rceil$, $b=n^{-q/(2qr+r+q)}$,
and a
small candidate set such as $\{1,2,3\}$ when mean-robustness is required.
See Remark \ref{rem:m=0} for enlarging the candidate set to include $m=0$.
The following two examples illustrate case 2 with $h=2\ell$, $\kappa\ne0$, and $m_{\max}=3$.

\begin{example}[Linear trend]\label{eg:mHat_linear}
Let $\mu(t)=\beta_0+\beta_n t$, where $\beta_0\in\mathbb{R}$ and
the slope $\beta_n$ may depend on $n$.
For $\mathbb{d}_m^\star$, we have
$\E(D_{i,n}) = - \beta_n h n^{-1}\sum_{j=0}^m j d_j^\star$,
where $(\sum_{j=0}^m j d_j^\star)^2 = (m+1)(2m+1) / 12$.
Thus, the squared mean of the difference statistic increases with $m$.
In this model, we measure the impact of the non-constancy of $\mu(\cdot)$ by
the following limit:
\[
    \frac{\kappa^2\beta_n^4 b\ell^5}
         {2n^3\lambda_K\lambda_H\int_0^1 v^2(t)\,\dd t}
    \to \mathbb{M}\in(0,\infty),
\]
provided the limit exists.
The larger the value of $\mathbb{M}$, the more variable $\mu(\cdot)$ is.
The quantity $\mathbb{M}$ governs the limiting value of $L_n^{\star}(m)$ via
\[
    \frac{L_n^\star(m)}
         {2\lambda_K\lambda_H\int_0^1 v^2(t)\,\dd t}
    \to
    \frac{\mathbb{M}}{9}\{(m+1)(2m+1)-6\}^2
    - \frac{m-1}{2m}.
\]
Suppose $m_{\max}=3$.
Proposition~\ref{prop:diff_order} gives
\[
    \hat{m}\inP
    \begin{cases}
        3, & 0<\mathbb{M}<3/1612,\\
        2, & 3/1612<\mathbb{M}<1/36,\\
        1, & \mathbb{M}>1/36.
    \end{cases}
\]
If $\mathbb{M}=3/1612$ and $\mathbb{M}=1/36$, then
$\pr(\hat{m}\in\{2,3\})\rightarrow 1$ and
$\pr(\hat{m}\in\{1,2\})\rightarrow 1$, respectively.
\end{example}

\begin{example}[Multiple change-points]\label{eg:mHat_CP}
Let $\mu(t)=\sum_{j=0}^{\mathcal{J}}\xi_j
\I(T_j/n\leq t<T_{j+1}/n)$, where the jump at $T_j/n$ has height
$\xi_j-\xi_{j-1}$.
In this case, we measure the impact of the non-constancy of $\mu(\cdot)$ by the
following limit:
\[
    \frac{\kappa^2\ell^3}
         {8nb\lambda_K\lambda_H\int_0^1 v^2(t)\,\dd t}
    \int_0^1
    \left\{
        \sum_{j=1}^{\mathcal{J}}(\xi_j-\xi_{j-1})^2
        H\left(\frac{t-T_j/n}{b}\right)
    \right\}^2\,\dd t
    \to \mathbb{M}\in[0,\infty),
\]
provided the limit exists,
where the square accounts for jumps whose smoothing windows overlap.
Suppose $m_{\max}=3$.
By Proposition~\ref{prop:diff_order}, we have
\[
    \frac{L_n^{\star}(m)}
         {2\lambda_K\lambda_H\int_0^1 v^2(t)\,\dd t}
    \to
    \mathbb{M}(m-1)^2-\frac{m-1}{2m}
    \qquad \text{and} \qquad
    \hat{m}\inP
    \begin{cases}
        3, & 0\leq\mathbb{M}<1/36,\\
        2, & 1/36<\mathbb{M}<1/4,\\
        1, & \mathbb{M}>1/4.
    \end{cases}
\]
If $\mathbb{M}=1/36$ and $\mathbb{M}=1/4$, then
$\pr(\hat{m}\in\{2,3\})\rightarrow 1$ and
$\pr(\hat{m}\in\{1,2\})\rightarrow 1$, respectively.

Since $(\mathcal{J}+1)\mathcal{G}\leq n+1$, the spacing condition
$\mathcal{G}\gtrsim nb+\ell$ implies $\mathcal{J}b=O(1)$.
Under \eqref{eqt:comparableMean}, if $\mathcal{J}b\to0$, then
$\mathbb{M}=0$ and $\pr(\hat{m}=3)\to1$.
This includes a finite number of change-points.
\end{example}

\begin{remark}\label{rem:m=0}
If $m=0$ is included in the candidate set and
$\mu$ is constant,
then $\pr(\hat{m}=0)\to 1$.
So, it avoids unnecessary differencing.
However,
we suggest restricting the candidate set to positive orders
to protect against mis-selection of
a non-robust order of $m=0$.
\end{remark}

\begin{remark}
By Theorems \ref{thm:bias_var} and \ref{thm:bias_var_CK},
$\Var_{0}\{\hat{v}(t)\} \sim \Var_{0}\{\hat{v}_{\CK}(t)\}$. For each estimator, the leading bias under
a constant mean cancels when orders $m$ and $1$ are compared at the
same bandwidths, so the bias difference under a nonconstant mean
reflects the change in mean-induced bias with $m$.
So, we propose using the same $\hat{m}$
for both $\hat{v}(t)$ and $\hat{v}_{\CK}(t)$.
\end{remark}

\begin{remark}\label{rem:compareNeighbor}
Lepski-type selection rules compare estimators across bandwidths to
adapt to the unknown smoothness of the estimand
\citep{lepskii1991problem,goldenshluger2011bandwidth}. Here, we hold
the bandwidths fixed and compare each differencing order $m$ with
order $1$. The aim is to
assess whether the efficiency gain from using a higher order
outweighs its sensitivity to the mean. A large integrated squared
discrepancy between $\hat{v}_{(m)}$ and $\hat{v}_{(1)}$ raises
$L_n(m)$ and can offset the variance reduction from increasing $m$.
\end{remark}

}

\section{Difference-based inference for the long-run variance function}\label{sec:inference_lrv}

\subsection{Weak limit and maximum deviation}\label{eg:CI_v(t)}
Under stationarity, there is extensive literature
on the distributional properties of estimators of long-run variance function;
see, e.g., \cite{wu2007a} and \cite{shao2007asymptotic} for CLT, \cite{woodroofe1967the}, \cite{liu2010asymptotics} and \cite{wu2018asymptotic} for maximum deviations.
To our knowledge,
\cite{yang2022spectral}
is the first to explore the locally stationary case, though it assumes $\mu(t)=0$ and does not
employ the method of differencing.
In what follows,
we derive asymptotic normality and maximum deviations for $\hat{v}(t)$
under local stationarity,
and our results, along with Theorem \ref{thm:robustness}, hold without the constant-mean assumption.
{
\begin{assumption}\label{ass:clt_mean_cond}
Either (i) $\mu\equiv\mu_0\in\mathbb{R}$ with $m\in\mathbb{N}_0$,
or (ii) $\mu$ has the form \eqref{eqt:mu}, $m\in\mathbb{N}$,
$\mathcal{G}\gtrsim nb+\ell$, and $\ell\{\mathcal{C}mh/n+\mathcal{S}\sqrt{mh/(nb)}\}^2\to0$.
\end{assumption}
}

\begin{theorem}[Central limit theorem]\label{thm:clt_v}
Let $K\in\mathcal{K}_q$ and $H\in\mathcal{H}_r$ for some
$q,r\in\mathbb{N}$.
Suppose that Assumptions \ref{ass:statApprox}--\ref{ass:smoothness_gamme} and \ref{ass:clt_mean_cond} hold.
If $1/\ell+b+\ell/(nb)\to 0$ and $\ell^3b/n\to 0$,
then for each fixed $t \in \mathcal{I}$,
$$
    \sqrt{nb/\ell} \left[  \hat{v}(t) -\E\{\hat{v}(t)\} \right] \Rightarrow \Normal\left\{ 0, 2 v^2(t) \lambda_K \lambda_H \Delta_m  \right\}.
$$
\end{theorem}

To perform simultaneous inference of $v(t)$ over
a set of $T_n$ distinct time indices $t_1, \ldots, t_{T_n}\in[e_n, 1-e_n]$ of interest,
such as the construction of simultaneous confidence bands,
Theorem~\ref{thm:clt_v} is insufficient.
We need a probability bound for the
maximum deviation
\[
    \sup_{t\in\mathcal{T}}| \hat{v}(t) - \E \{ \hat{v}(t) \}|,
    \quad \text{where}\quad
    \mathcal{T} = \{ t_i\in[e_n, 1-e_n] : i=1, \ldots, T_n\} .
\]
We impose additional conditions on the magnitude of $\mu$, the strength of dependence, the grid size $T_n$, the bandwidths, and the moments.

{
\begin{assumption}\label{ass:mu_cond}
Either (i) $\mu\equiv\mu_0\in\mathbb{R}$ with $m \in  \mathbb{N}_0$, or
(ii) $\mu$ has the form (\ref{eqt:mu}), $m\in\mathbb{N}$,
$\mathcal{G}\gtrsim nb+\ell$, and
$ (T_n\log T_n) \ell
\{\mathcal{C}mh/n+\mathcal{S}\sqrt{mh/(nb)}\}^2\to0$.
\end{assumption}

\begin{assumption}\label{ass:dependence_con}
Assume $\Theta_{0,\zeta}^{\tilde{Z}}<\infty$ for $\zeta>4$.
Let $\chi = \lfloor (nb)^{\gamma} \rfloor$ for some sufficiently small fixed $\gamma>0$. Define $\Psi_{\chi,4}^{\tilde{Z}}=\{
\sum_{j=\chi}^{\infty}
(\theta^{\tilde{Z}}_{j,4})^2\}^{1/2}$ and $\Upsilon_{\chi,4}^{\tilde{Z}} = \sum_{j=0}^{\infty}
\min(
\theta^{\tilde{Z}}_{j,4},
\Psi_{\chi+1,4}^{\tilde{Z}})$.
The size $T_n$ satisfies
$T_n\log T_n (\Upsilon_{\chi,4}^{\tilde{Z}})^2 \to 0$ and $\Upsilon_{\chi,4}^{\tilde{Z}} = O\{(\log\ell)^{-2}\}$.
\end{assumption}

\begin{assumption}\label{ass:grid_con}
Let
$t_j = e_n + (j-1)(1-2e_n)/(T_n-1)$ for $j=1,\dots,T_n$ such that $T_n\to\infty$, $T_nb = o(\sqrt{\log T_n})$, $T_n\log T_n\ell/(nb)\to0$ and $T_n(\log T_n/\ell)^{\zeta/4}\to0$.
\end{assumption}

\begin{assumption}\label{ass:bw_cond}
Let $\ell \sim \phi_1 n^{\iota_1}$ and $b \sim \phi_2 n^{-\iota_2}$, where $\phi_1,\phi_2>0$ and $0<\iota_1,\iota_2<1$ such that $\ell/(nb)\to0$. In addition, $\zeta>4/(1+\iota_1-\iota_2)$ and $\iota_2<(\zeta-3)(1+\iota_1)/(\zeta+1)$.
\end{assumption}
}
\begin{theorem}[Maximum deviation]\label{thm:maximum_deviation}
Let $K\in\mathcal{K}_q$ and $H\in\mathcal{H}_r$ for some
$q,r\in\mathbb{N}$.
Denote $A_n = 2\log T_n - \log(\pi \log T_n)$.
Suppose Assumptions \ref{ass:statApprox}--\ref{ass:smoothness_gamme} and \ref{ass:mu_cond}--\ref{ass:bw_cond} hold.
Let $m\in\mathbb{N}_0$ and $h=2\ell$.
Then for all $x \in \mathbb{R}$,
\begin{align}\label{eqt:maximum_deviation}
    \pr\left[ \max_{ t \in \mathcal{T} } \frac{nb}{\ell}  \frac{|\hat{v}(t)-\E\{ \hat{v}(t) \} |^2}{2v^2(t)\lambda_K\lambda_H\Delta_m} - A_n \leq x \right] \to \exp(-e^{-x/2}).
\end{align}
\end{theorem}
Discussions of Theorem \ref{thm:maximum_deviation} and Assumptions \ref{ass:mu_cond}--\ref{ass:bw_cond} are given below:
{
\begin{enumerate}
    \item Theorem \ref{thm:maximum_deviation} states that the maximum deviation converges weakly to a Gumbel distribution after suitable standardization. As a consequence,
    \begin{align*}
    \max_{t\in\mathcal{T}} \sqrt{nb/\ell}| \hat{v}(t) - \E\{\hat{v}(t)\} | = O_p(\sqrt{\log T_n}).
    \end{align*}
    \item The proof, provided in Section \ref{proof:max_dev} of the supplement, employs a three-layer approximation strategy: a $ \chi $-dependent approximation, a martingale approximation, and a normal approximation. This strategy involves a truncation and big-block-small-block argument. These control the marginal and joint tail probabilities needed for the
    Gumbel limit.
    \item Assumption \ref{ass:mu_cond} imposes a trade-off between the size of $T_n$ and the degree of mean-robustness of $\hat{v}(t)$,
    whereas Assumption \ref{ass:dependence_con} controls the error of the $\chi$-dependent approximation through the dependence measure $\Upsilon_{\chi,4}^{\tilde{Z}}$.
    Assumption \ref{ass:dependence_con} is satisfied, for example, under the commonly used uniform geometric moment contraction (UGMC) condition \citep{shao2007asymptotic}, i.e., $\theta_{i,4}^{\tilde{Z}} = O(\rho^i)$ for some $0<\rho<1$.
    \item Assumption \ref{ass:grid_con} requires that the grid $\mathcal{T}$ be equally spaced and
    not too dense, in the sense that $T_n b=o(\sqrt{\log T_n})$, while
    still allowing the correlation between
    $\hat{v}(t_i)$ and $\hat{v}(t_{i+1})$ to approach one. In practice, we can choose $ T_n=C\left\lceil b^{-1}(\log n)^{1/3}\right\rceil$ for some fixed $0<C<\infty$, and we set $C=2$ as the default choice.
    Alternatively, it can be replaced by a
    stronger condition that $\min_i |t_i-t_{i-1}|>b\{1-(\log\ell)^{-2}\}$ as in \cite{yang2022spectral}. This condition makes the correlations between $\hat{v}(t_i)$ and $\hat{v}(t_{i+1})$ asymptotically negligible, thereby simplifying
    the proof, at the cost of requiring a sparser $\mathcal{T}$.
    The conditions $T_n\log T_n\,\ell/(nb)\to0$ and
    $T_n(\log T_n/\ell)^{\zeta/4}\to0$ are induced by the effect of differencing and the diagonal term in the quadratic-form statistic, respectively.
    \item Assumption \ref{ass:bw_cond} simplifies the error bounds in the proof.
    The conditions $\zeta>4/(1+\iota_1-\iota_2)$ and
    $\iota_2<(\zeta-3)(1+\iota_1)/(\zeta+1)$ ensure that the truncation
    errors are negligible. At the optimal bandwidths $\ell^\star$ and $b^\star$, a sufficient moment condition for these restrictions and the default grid is $\zeta>\max\{4,4q/r,4/(1+\iota_1-\iota_2)\}$. This reduces to $\zeta>4$ when $q=r=2$.
\end{enumerate}
}

{
Similarly, we establish the weak limit and maximum-deviation result for $\hat{v}_{\CK}(t)$. Let $a_n=1+\ell^{-q}+b^r/r!$ and
$\mathcal{T}'=\{t_i\in[e_n',1-e_n']:i=1,\ldots,T_n\}$.
The following additional mean condition for the maximum-deviation result is needed:
\begin{assumption}\label{ass:mu_cond_CK}
Either (i) $\mu\equiv\mu_0\in\mathbb{R}$ with $m\in\mathbb{N}_0$, or
(ii) $\mu$ has the form \eqref{eqt:mu}, $m\in\mathbb{N}$,
$\mathcal{G}\gtrsim nb+\ell$, and
$\sqrt{nb\ell\log T_n}\{\mathcal{C}mh/n+\mathcal{S}\sqrt{mh/(nb)}\}^2\to0$.
\end{assumption}

\begin{corollary}\label{thm:CLT_CK}
Let $K\in\mathcal{K}_q$ and $H\in\mathcal{H}_r$ for some
$q,r\in\mathbb{N}$.
Suppose that Assumptions \ref{ass:statApprox}--\ref{ass:smoothness_gamme} hold.
Assume either $\mu\equiv\mu_0$ with $m\in\mathbb{N}_0$, or
$\mu\in\mathcal{M}_{q,r}$ with $m\in\mathbb{N}$ and $q>1$.
If $\ell \asymp n^{r/(2qr+r+q)}$ and $b \asymp n^{-q/(2qr+r+q)}$, then for each fixed $t \in \mathcal{I}'$,
$$
    \sqrt{nb/\ell} \left\{  \hat{v}_{\CK}(t) - a_nv(t) \right\} \Rightarrow \Normal\left\{ 0, 2 v^2(t) \lambda_K \lambda_H \Delta_m  \right\}.
$$
\end{corollary}

\begin{corollary}\label{thm:maximum_deviation_CK}
Suppose the same conditions as in Theorem \ref{thm:maximum_deviation} hold,
except that Assumption \ref{ass:smoothness_gamme} holds with $q+1$ and $r+1$,
and $e_n$ is replaced by $e_n'$ in Assumption \ref{ass:grid_con}.
In addition, assume that $K(t)=1+B|t|^q+o(|t|^{q+1})$ as $t\to0$
and that Assumption \ref{ass:mu_cond_CK} holds.
If $\ell\asymp n^{r/(2qr+r+q)}$ and $b\asymp n^{-q/(2qr+r+q)}$,
then for all $x\in\mathbb{R}$,
\begin{align*}
    \pr\left\{ \max_{t\in\mathcal{T}'} \frac{nb}{\ell}
        \frac{|\hat{v}_{\CK}(t)-a_nv(t)|^2}{2v^2(t)\lambda_K\lambda_H\Delta_m} -A_n
        \leq x
        \right\}
    \to \exp(-e^{-x/2}).
\end{align*}
\end{corollary}

In Corollary \ref{thm:maximum_deviation_CK}, Assumption \ref{ass:mu_cond_CK},
the condition $K(t)=1+B|t|^q+o(|t|^{q+1})$ as $t\to0$,
and the higher-order smoothness conditions with $q+1$ and $r+1$
ensure that
$\sqrt{nb\log T_n/\ell}\sup_{t\in\mathcal{I}'}
|\E\{\hat{v}_{\CK}(t)\}-a_nv(t)|\to0$,
so that the remaining bias is negligible at the maximum-deviation scale.
The higher-order smoothness conditions are standard; see, e.g.,
\cite{WuZhao2007inference} and \cite{ZhouWu2010simultaneous}.
The kernel condition is satisfied by many standard kernels,
including the $q$th-order polynomial kernel $K(t)=(1-|t|^q)\I(|t|<1)$, $q\in\mathbb{N}$ \citep{parzen1957on}, and the Tukey--Hanning kernel $K(t)=\{1+\cos(\pi t)\}\I(|t|<1)/2$ for $q=2$ \citep{Andrews1991heteroskedasticity}.
}

\subsection{Confidence intervals and simultaneous confidence bands}\label{sec:ci_scbs}
Let $B_n(\alpha)=2\log T_n - \log(\pi\log T_n) - 2\log\{-\log(\alpha)\}$ and $z_{1-\alpha}$ be the $(1-\alpha)$th quantile of $\Normal(0,1)$.
By Theorem \ref{thm:clt_v},
consistency of $\hat{v}(t)$, and Slutsky's theorem,
an asymptotic $(1-\alpha)$ pointwise confidence interval
for $\E\{ \hat{v}(t) \}$
at a fixed $t \in[e_n, 1-e_n]$ is $\hat{I}^{\ci}_{1-\alpha}(t)$ defined in (\ref{eqt:CI}).
By Theorem \ref{thm:maximum_deviation},
asymptotic $(1-\alpha)$ simultaneous confidence bands (SCBs)
for $\{ \E \{\hat{v}( t_i)\} \}_{i=1}^{T_n}$
are $\{ \hat{I}^{\scb}_{1-\alpha}(t_i) \}_{i=1}^{T_n}$ defined in (\ref{eqt:SCB}):
\begin{align}
    \hat{I}^{\ci}_{1-\alpha}(t)
    &= \hat{v}(t) \pm z_{1-\alpha/2}\{2\ell\lambda_K\lambda_H\Delta_m/(nb)\}^{1/2}\hat{v}(t) , \label{eqt:CI}\\
    \hat{I}^{\scb}_{1-\alpha}(t)
    &= \hat{v}(t) \pm \{2\ell\lambda_K\lambda_H\Delta_m B_n(1-\alpha)/(nb)\}^{1/2} \hat{v}(t)  . \label{eqt:SCB}
\end{align}
The width of $\hat{I}^{\scb}_{1-\alpha}(t)$ is larger than the width of $\hat{I}^{\ci}_{1-\alpha}(t)$ asymptotically.
This is the price for simultaneous inference over $t\in\mathcal{T}$.

{
The confidence intervals and SCBs defined in (\ref{eqt:CI})--(\ref{eqt:SCB})
target $\E\{\hat{v}(t)\}$ rather than $v(t)$ when the optimal bandwidths are
used. This is a well-known issue in nonparametric inference. Common
approaches to address this problem include undersmoothing and jackknife-type
bias correction;
see \cite{wasserman2004all}.

The special multiplicative bias structure of
$\hat{v}_{\CK}(t)$ provides an alternative solution.
The leading bias of $\hat{v}_{\CK}(t)$ is proportional to $v(t)$,
which allows the bias to be removed by a simple rescaling while retaining the
optimal bandwidths. Consequently, confidence intervals and simultaneous
confidence bands for $v(t)$ can be constructed without undersmoothing.

By Corollaries \ref{thm:CLT_CK}--\ref{thm:maximum_deviation_CK}, an asymptotic
$(1-\alpha)$ bias-adjusted pointwise confidence interval for $v(t)$ at a fixed
$t \in [e_n',1-e_n']$ is $\hat{I}^{\ci}_{\CK,1-\alpha}(t)$ defined in
(\ref{eqt:CI_CK}), while an asymptotic $(1-\alpha)$ bias-adjusted simultaneous
confidence band for $\{v(t_i)\}_{i=1}^{T_n}$ is
$\hat{I}^{\scb}_{\CK,1-\alpha}(t)$, given in (\ref{eqt:scb_CK}):
\begin{align}
\hat{I}^{\ci}_{\CK,1-\alpha}(t)
    &= \hat{v}_{\CK}(t)/a_n \pm z_{1-\alpha/2}\{2\ell\lambda_K\lambda_H\Delta_m/(nb)\}^{1/2}\hat{v}_{\CK}(t)/a_n , \label{eqt:CI_CK} \\
\hat{I}^{\scb}_{\CK,1-\alpha}(t)
    &= \hat{v}_{\CK}(t)/a_n
        \pm
        \left\{ 2\ell\lambda_K\lambda_H\Delta_m B_n(1-\alpha) /(nb) \right\}^{1/2}
        \hat{v}_{\CK}(t)/a_n. \label{eqt:scb_CK}
\end{align}

Alternative forms of the confidence interval and the simultaneous confidence
bands can be obtained through variance-stabilizing transformations, such
as the logarithmic transformation, which are straightforward extensions and
are omitted here.

See Section \ref{sec:implementation} in the supplement
for a simulation-based approach for computing
the finite-sample quantile.
Simulation experiments in Section \ref{sec:scb_lrv}
show that the SCBs perform well in finite samples.
}

\subsection{Long-run heterogeneity test}\label{eg:stat_test}
Consider testing
$H_0^{\LRH}: \exists v_0\in\mathbb{R}^+, \, v(t) \equiv v_0$
against
$H_1^{\LRH}:  \exists 0\leq t < t' \leq 1, \, v(t)\neq v(t')$.
The $\mathcal{L}^2$-optimal constant approximation of $v(\cdot)$ is
$
    \bar{v} \equiv \int_0^1 v(t) \,\dd t
    = \argmin_{v' \in \mathbb{R}^+} \int_0^1  \{ v(t) - v'\}^2 \,\dd t.
$
So, we can test $H_0^{\LRH}$ by
comparing $v(t)$ with $\bar{v}$; see
\cite{dette2011a} and \cite{peru2013a}.
{
We estimate $\bar{v}$ by
$\hat{v}_{\CK,(m)} = \sum_{|k|<\ell} K_\ell(k/\ell)\hat{\gamma}_k$,
where $\hat{\gamma}_k = \sum_{i=mh+|k|+1}^n D_{i,n}D_{i-|k|,n}/n$
is based on the $m$th-order difference statistics.
Our proposed test statistic is
\begin{align}\label{eqt:testStat_LRH}
    \hat{\Gamma}_{\CK,(m)}^{\LRH}
    =
    \max_{t\in\mathcal{T}'}
    \frac{
        nb[\hat{v}_{\CK,(m)}(t)-\{a_n/(1+\ell^{-q})\}\hat{v}_{\CK,(m)}]^{2}
    }{
        2\ell\hat{v}_{\CK,(m)}^{2}(t)\lambda_K\lambda_H\Delta_m
    }.
\end{align}
There are two key reasons why we use $\hat{v}_{\CK,(m)}(\cdot)$ instead of $\hat{v}_{(m)}(\cdot)$
in (\ref{eqt:testStat_LRH}):
First,
under $H_0^{\LRH}$, both $\hat{v}_{\CK,(m)}(t)$ and $\{a_n/(1+\ell^{-q})\}\hat{v}_{\CK,(m)}$ have the same leading bias $(a_n-1)v_0$.
Therefore, their biases cancel out in the numerator
of $\hat{\Gamma}_{\CK,(m)}^{\LRH}$.
Second, the optimal bandwidths $\ell^{\star}_{\CK}$ and $b^{\star}_{\CK}$ are always well defined under both $H_0^{\LRH}$ and $H_1^{\LRH}$.
These two properties do not hold if $\hat{v}_{\CK,(m)}(t) - \{a_n/(1+\ell^{-q})\}\hat{v}_{\CK,(m)}$
is replaced by $\hat{v}_{(m)}(t)-\int_0^1 \hat{v}_{(m)}(s) \dd s$ in (\ref{eqt:testStat_LRH}).
In such a case,
we need to remove the resulting
bias that is proportional to
$v_q(t)-\int_0^1 v_q(s) \dd s$, and
perform
a special bandwidth adjustment when
the $\ell^\star$ and $b^\star$ are undefined
under $H_0^{\LRH}$,
which happens when the conditions
in Corollary \ref{coro:optimal_bw} do not hold.
We thank the reviewers for pointing this issue out.
The asymptotic properties of $\hat{\Gamma}_{\CK,(m)}^{\LRH}$ are as follows:

\begin{corollary}\label{coro:lrvh_max}
Under the conditions of Corollary \ref{thm:maximum_deviation_CK},
we have
(i) Under $H_0^{\LRH}$,
$
    \pr\{ \hat{\Gamma}^{\LRH}_{\CK,(m)} - A_n \leq x\} \to \exp(-e^{-x/2} )
$
for all $x\in\mathbb{R}$;
and
(ii) under any fixed alternative in $H_1^{\LRH}$,
$\hat{\Gamma}^{\LRH}_{\CK,(m)}-A_n \inP \infty$.
\end{corollary}
}
We reject $H_0^{\LRH}$ at size $\alpha$ if $\hat{\Gamma}_{\CK,(m)}^{\LRH}> B_n(1-\alpha)$.
This test shows good power and size control in finite samples;
see Section \ref{sec:MC_test_hete}.

\section{Difference-based inference for the trend}\label{sec:inference_mu}

\subsection{Asymptotic effect of locally smoothed differencing}\label{sec:local_diff_effect}
The effect of locally smoothed differencing can be measured by
\begin{align*}
    \hat{\vartheta}_{(m)}(t) = \frac{\hat{v}_{(0)}(t)-\hat{v}_{(m)}(t)}{\ell\kappa},
    \qquad m>0,
\end{align*}
where $\kappa = \int_{-1}^1 K(t) \,\dd t \neq 0$.
This subsection studies its limiting behaviors.
We show that the statistic $\hat{\vartheta}_{(m)}(t)$ measures
the variability of $\mu(t)$.
It is useful for testing mean constancy in Section \ref{eg:testConstantMean}.
Theorem \ref{thm:clt_theta} shows
the probability limit of $\hat{\vartheta}_{(m)}(t)$
under $\mu(t)$ of the form (\ref{eqt:mu}),
the weak limit and maximum deviation of $\hat{\vartheta}_{(m)}(t)$
under $\mu(t)\equiv 0$.

\begin{theorem}\label{thm:clt_theta}
Suppose that Assumptions \ref{ass:statApprox}--\ref{ass:smoothness_gamme} hold.
Let $K\in\mathcal{K}_q$, and $H\in\mathcal{H}_r$ for some
$q,r\in\mathbb{N}$.
Assume that
$1/\ell+b+\ell/(nb)+\ell^3b/n\to0$,
$m\in\mathbb{N}$ and $\mathcal{G}\gtrsim nb+\ell$.
Then we have the following results:
(i) If $\mu(t)$ is defined in (\ref{eqt:mu}),
then uniformly over $t\in\mathcal{I}$,
\begin{align*}
    \E_{\mu}\{\hat{\vartheta}_{(m)}(t)\} - \vartheta_b(t)
    &= O\left\{
    (\mathcal{C}+\mathcal{S}\mathcal{J})^2
    \left(
    \frac{1}{\ell}+\frac{\ell}{nb}
    \right)    +
    \frac{\mathcal{S}^2\ell}{nb}
    +
    \frac{\mathcal{C}^2\ell^2}{n^2}
    \right\}
        + r_{\vartheta,\bias}, \\
    \Var_\mu\{\hat{\vartheta}_{(m)}(t)\} &= O\left\{ \frac{(\mathcal{C}+\mathcal{S}\mathcal{J})^2}{nb} + \frac{1}{nb\ell}  \right\} +r_{\vartheta,\se}^2,
\end{align*}
where $\vartheta_b(t)$ is defined in Theorem \ref{thm:robustness} and
\begin{align*}
    r_{\vartheta,\bias} = o\left(
    \frac{1}{\ell^{q+1}}+\frac{b^r}{\ell}
    \right)
    +
    O\left(
    \frac{1}{nb}+\frac{\ell}{n}
    \right), \quad
    r_{\vartheta,\se}=O\left\{
    \frac{1}{\sqrt{nb}}\left(
    \frac{\mathcal{C}\ell}{n}+\mathcal{S}\sqrt{\frac{\ell}{nb}}
    \right)\right\}.
\end{align*}
(ii) If $\mu(t)\equiv \mu_0 \in \mathbb{R}$
and
$\max\{(nb)^{1/(2q+1)},\,nb^{2r+1}\}\lesssim\ell$, then
$$
    (nb\ell \kappa^2)^{1/2}\{  \hat{\vartheta}_{(m)}(t) -0 \} \Rightarrow \Normal\left\{ 0, 2 \lambda_K \lambda_H(\Delta_m - \Delta_0) v^2(t) \right\}.
$$
(iii)
Suppose Assumptions \ref{ass:mu_cond}--\ref{ass:bw_cond} hold.
Assume further that $K(t)=1+B|t|^q+o(|t|^{q+1})$ as $t\to0$
and Assumption \ref{ass:smoothness_gamme} holds with $q+1$ and $r+1$.
If $\mu(t)\equiv \mu_0 \in \mathbb{R}$,
$\ell \asymp n^{r/(2qr+r+q)}$ and $b \asymp n^{-q/(2qr+r+q)}$, then
\begin{align}\label{eqt:maximum_deviation_theta}
    \pr\left\{ \max_{ t \in \mathcal{T} }  \frac{nb\ell\kappa^2|\hat{\vartheta}_{(m)}(t) -0 |^2}{2v^2(t)\lambda_K\lambda_H(\Delta_m-\Delta_0)} - A_n \leq x \right\} \to \exp(-e^{-x/2}).
\end{align}
\end{theorem}

Theorem \ref{thm:clt_theta} provides a more detailed
limiting behavior of the differencing effect
than Theorem \ref{thm:robustness}
in the sense that
it shows the limit of the difference $\hat{v}_{(0)}(t)-\hat{v}_{(m)}(t)$.
In contrast,
Theorem \ref{thm:robustness} merely reveals
the difference in moment properties of $\hat{v}_{(m)}(\cdot)$
under $\mu(t)\equiv 0$ and $\mu(t)\not\equiv 0$.
The limit of the quantity $\vartheta_b(t)$ can be found in Section \ref{sec:vartheta_limit} of the supplement.

Moreover, the convergence rate of $\Var_\mu\{\hat{\vartheta}_{(m)}(t)\}$ depends on whether $\mu(t)$ is constant.
By Theorem \ref{thm:clt_theta}(i), $\Var_\mu\{\hat{\vartheta}_{(m)}(t)\} = O\{1/(nb)\}$ when $\mathcal{C}, \mathcal{S}, \mathcal{J} \asymp 1$, improving to $O\{1/(nb\ell)\}$ when $\mu(t)$ is constant, demonstrating super-efficiency in the latter case. This property is  useful for testing the constancy of $\mu(t)$.
Under the null hypothesis that $\mu(t)$ is constant and using the optimal bandwidths for $\hat{v}(t)$, $\ell \asymp n^{r/(2qr+r+q)}$ and $b \asymp n^{-q/(2qr+r+q)}$, the $\mathcal{L}^2$-rate of convergence of $\hat{\vartheta}_{(m)}(t)$ becomes $n^{(qr+r)/(2qr+r+q)}$.
In particular, $\hat{\vartheta}_{(m)}(t)$ achieves $\sqrt{n}$-consistency when $q=r=2$ even with kernel smoothing applied.

\subsection{Mean constancy test}\label{eg:testConstantMean}
Inference on trends under local stationarity requires caution
to prevent incorrect assessments of uncertainty.
We propose a new test for mean constancy based on our difference-based estimators.
Consider testing
$H_0^{\MC}: \mu(t) \equiv \mu_0$ for some $\mu_0\in \mathbb{R}$
against
$H_1^{\MC}: \mu(t)\neq \mu(t')$ for some $0\leq t < t' \leq 1$.
Note that
$H_0^{\MC}$ is true if and only if
$\vartheta(t)\equiv 0$.
In view of Theorem \ref{thm:clt_theta},
we propose the maximum-type difference-based test statistic
\begin{align*}
    \hat{\Gamma}^{\MC}_{(m)} =  \max_{ t \in \mathcal{T} }  \frac{nb\ell\kappa^2|\hat{\vartheta}_{(m)}(t) |^2}{2\hat{v}^2_{(m)}(t)\lambda_K\lambda_H(\Delta_m-\Delta_0)},
\end{align*}
where $m\geq 1$.
Corollary \ref{coro:mst_max}
establishes the asymptotic validity and consistency of the test.

\begin{corollary}\label{coro:mst_max}
Suppose the conditions of Theorem \ref{thm:clt_theta}(iii) hold,
except that $\mu$ need not be constant.
Then
(i) under $H_0^{\MC}$,
we have
$
    \pr\{ \hat{\Gamma}^{\MC}_{(m)} - A_n \leq x \} \to \exp(-e^{-x/2})
$
for all $x\in\mathbb{R}$, and
(ii) under any fixed alternative in $H_1^{\MC}$
with $\int_0^1\vartheta(t)\,\dd t>0$, we have
$\hat{\Gamma}^{\MC}_{(m)}-A_n \inP \infty$.
\end{corollary}

We reject $H_0^{\MC}$
at level $\alpha$ if $\hat{\Gamma}^{\MC}_{(m)}>B_n(1-\alpha)$.
We implement $\hat{\Gamma}^{\MC}_{(m)}$ with the proposed plug-in bandwidths
$\hat{\ell}^\star$ and $\hat{b}^\star$.
The test based on $\hat{\Gamma}^{\MC}_{(m)}$ shows promising power and high size accuracy
in the simulation experiments in Section \ref{sec:size_power_got} of the supplement.
See also Section \ref{sec:global_mean} of the supplement
for a global measure of mean variability and an integral-type test for mean constancy.

\section{Simulation studies and real-data application}\label{sec:simulation}
\subsection{Setting}
In this section, we assess the finite-sample performance of (i) the proposed estimators in terms of efficiency and robustness, (ii) SCBs for $v(t)$, and (iii) the long-run  heterogeneity test. Unless otherwise stated, each simulation uses $2^{11}$ replications with $n=400$.
We consider the linear and nonlinear locally stationary time series noise models:
\begin{enumerate}[label={(N\arabic*)}]
\itemsep0em
    \item\label{item:tvARMA11_N1}
    $Z_{i,n} = \alpha(i/n)Z_{i-1,n}+\beta(i/n)\varepsilon_{i-1}+\varepsilon_i$;
    \item \label{item:tvARMA22_N2}
    $Z_{i,n}=\alpha_1(i/n)Z_{i-1,n}+\alpha_2(i/n)Z_{i-2,n}+\beta_1(i/n)\varepsilon_{i-1}+\beta_2(i/n)\varepsilon_{i-2}+\varepsilon_i$;
    \item \label{item:tvBL_N3}
    $Z_{i,n} = \{ \alpha(i/n) + \beta(i/n)\varepsilon_{i} \}Z_{i-1,n}+\varepsilon_i$,
\end{enumerate}
where $\varepsilon_i \sim \Normal(0,1)$ independently.
Models
\ref{item:tvARMA11_N1}, \ref{item:tvARMA22_N2}, and \ref{item:tvBL_N3}
are time-varying ARMA(1,1), ARMA(2,2), and bilinear models,
respectively.
Different mean structures are considered:
\begin{enumerate}[label={(M\arabic*)}]
\itemsep0em
    \item \label{item:mu0_M1} a constant mean,
    $\mu(t)\equiv0$;
    \item \label{item:smooth_M3} a smooth trend,
    $\mu(t)=2\exp(t)$;
    \item \label{item:CP_M4} a smooth trend with abrupt change,
    $\mu(t)=2\exp(t)+6\I(t>0.5)$; and
    \item \label{item:cos_3CP_Xi_M5} a piecewise-smooth trend,
    $\mu(t) = \Xi\{ \cos(\pi t)+0.5\I(t>0.3)-0.5\I(t>0.7)\} $, where $\Xi \in \{0,\dots,5\}$.
\end{enumerate}

We denote the proposed estimators by $\hat{v}_{(m)}^\star(t)$ and $\hat{v}_{\CK,(m)}^\star(t)$.
A summary of
their detailed implementation steps
is provided in Section \ref{sec:implementation} of the supplement, including a rough centering procedure that filters out prominent trends without affecting the asymptotic properties, and a simulation-assisted procedure that improves the finite-sample performance of the proposed inference tools. Additional simulation results are presented in
Section \ref{sec:inference_normalization} of the supplement.

\begin{figure}[!b]
	\begin{center}
	 \includegraphics[width=1\textwidth]{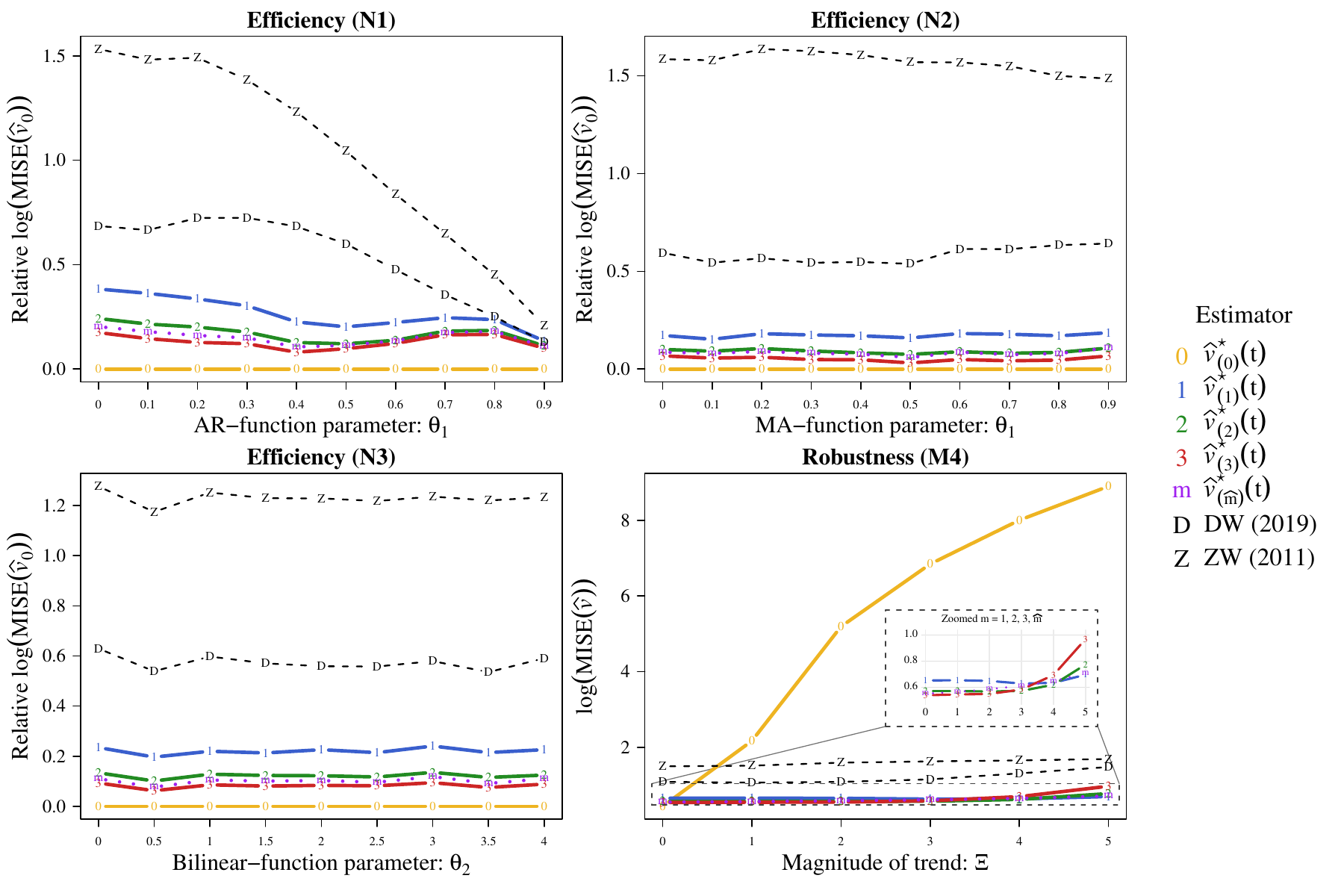}
\caption{
        Efficiency: The values of $\log[\MISE(\cdot) / \MISE\{\hat{v}_{(0)}\}]$ when $\mu(t) \equiv 0$ for \ref{item:tvARMA11_N1}--\ref{item:tvBL_N3}. Robustness: The values of $\log\{\MISE(\cdot)\}$ when $\mu(t)$ is non-constant under \ref{item:tvARMA11_N1} with $\theta=0.5$.}
	 \label{fig:efficiency}
	\end{center}
\end{figure}

\subsection{Efficiency and robustness}\label{sec:efficiency}
The following estimators for $ v(t) $ are assessed:
(i) our proposed $ \hat{v}_{(m)}^\star(t) $ for $ m \in\{ 0, 1, 2, 3, \hat{m}\} $ with $q=r=2$;
(ii) the overlapping batch mean difference-based estimator \citep{DetteWu2019detecting}; and
(iii) the residual-based estimator \citep{ZhangWu2011testing}.
For each iteration and each estimator
$\hat{v}(t)$ of $v(t)$,
the integrated squared error (ISE) is approximated by
$\hat{\text{ISE}} = \sum_{i=1}^n \left\{ \hat{v}(i/n) - v(i/n) \right\}^2/n$,
and the MISE is estimated by the average of $\hat{\text{ISE}}$ over replications.

The efficiency is measured by the MISE of each examined estimator relative to the non-robust estimator
$ \hat{v}^\star_{(0)}(t) $ when $\mu(t) \equiv 0$
under the following noise models:
\begin{itemize}
    \item \ref{item:tvARMA11_N1} with $\alpha(t) = 2\theta_1 t - \theta_1$, $\beta(t) = 0.5$;
    \item \ref{item:tvARMA22_N2} with $\alpha_1(t) = 0.1 + 0.4t$, $\alpha_2(t) = 0.1\sin(2\pi t)$, $\beta_1(t) = \theta_1\cos(\pi t)$, $\beta_2(t) = 0.5$; and
    \item \ref{item:tvBL_N3} with $\alpha(t) = 0.2\exp(t)$, $\beta(t) = 0.1\sin(\theta_2 \pi t)$,
\end{itemize}
where $\theta_1 \in \{0, 0.1, \dots, 0.9\}$ and $\theta_2 \in \{0, 0.5, \dots, 4\}$.
We evaluate robustness using the mean function \ref{item:cos_3CP_Xi_M5}
and the noise model \ref{item:tvARMA11_N1} introduced above with
$\theta_1=0.5$.

The results are shown in Figure \ref{fig:efficiency}.
Difference-based estimators are generally more efficient than residual-based estimators.
In particular, the proposed estimators $\hat{v}_{(m)}^\star(t)$ with
$m\in\{1,2,3,\hat{m}\}$
are more efficient than the competing estimators in most cases.
The efficiency of $ \hat{v}_{(m)}^\star(t) $ increases with $ m $, which aligns with our theoretical calculations.
In addition, $\hat{v}_{(m)}^\star(t)$ is robust to
various magnitudes of $\mu(\cdot)$, especially for $m=1$, which maintains a nearly constant risk across all values of $\Xi$.
{
Besides, the adaptive estimator $\hat{v}_{(\hat{m})}^\star(t)$
is close to either $\hat{v}_{(2)}^\star(t)$ or $\hat{v}_{(3)}^\star(t)$ across all models when the mean is constant,
while, as the trend becomes more variable,
it approaches $\hat{v}_{(1)}^\star(t)$,
i.e., the most efficient estimator in this case.
So, the proposed selection procedure appropriately favors high-order differencing
when there is no apparent trend and selects a small differencing order to mitigate the effect of an obvious trend.}
In contrast, the competing estimators are less robust to a nonconstant mean.

{
\begin{table*}
\caption{Coverage probability ($\%$) of $\hat{I}^{\scb}_{\CK,1-\alpha}(t)$
for $m=1,2,3,\hat{m}$ under \ref{item:tvARMA11_N1}--\ref{item:tvBL_N3}, the stationary models \hyperref[item:tvARMA11_N1]{(N1${}^{\text{s}}$)} and \hyperref[item:tvBL_N3]{(N3${}^{\text{s}}$)},
and mean functions \ref{item:mu0_M1} and \ref{item:cos_3CP_Xi_M5} with $\Xi=1$. The target is $v(t)$. The nominal coverage
probabilities are $90\%$ and $95\%$, and the numbers inside parentheses
are the average half-widths.}
\resizebox{\textwidth}{!}{\begin{tabular}{c c cc cc cc cc}
\toprule
& & \multicolumn{2}{c}{$\hat{v}_{\CK,(1)}^{\star}(t)$}
  & \multicolumn{2}{c}{$\hat{v}_{\CK,(2)}^{\star}(t)$}
  & \multicolumn{2}{c}{$\hat{v}_{\CK,(3)}^{\star}(t)$}
  & \multicolumn{2}{c}{$\hat{v}_{\CK,(\hat{m})}^{\star}(t)$} \\
Mean & Noise & $90\%$ & $95\%$ & $90\%$ & $95\%$ & $90\%$ & $95\%$ & $90\%$ & $95\%$ \\
\midrule
\ref{item:mu0_M1} & \ref{item:tvARMA11_N1} & $89.8(4.1)$ & $94.9(5.6)$ & $90.3(3.4)$ & $95.0(4.5)$ & $90.8(2.8)$ & $94.7(3.8)$ & $90.2(3.0)$ & $94.9(4.0)$ \\
 & \ref{item:tvARMA22_N2} & $89.2(7.4)$ & $95.2(10.1)$ & $88.8(6.1)$ & $94.3(8.0)$ & $87.9(5.1)$ & $94.3(6.9)$ & $87.7(5.4)$ & $94.1(7.2)$ \\
 & \ref{item:tvBL_N3} & $89.7(3.8)$ & $95.1(5.3)$ & $89.6(3.2)$ & $95.1(4.2)$ & $89.9(2.7)$ & $94.9(3.5)$ & $89.6(2.8)$ & $94.7(3.7)$ \\
 & \hyperref[item:tvARMA11_N1]{(N1${}^{\text{s}}$)} & $90.4(4.6)$ & $95.5(6.3)$ & $90.3(3.8)$ & $95.3(5.0)$ & $89.6(3.2)$ & $95.2(4.3)$ & $89.5(3.4)$ & $95.0(4.5)$ \\
 & \hyperref[item:tvBL_N3]{(N3${}^{\text{s}}$)} & $90.9(2.8)$ & $95.5(3.8)$ & $91.4(2.3)$ & $95.4(3.0)$ & $91.0(1.9)$ & $95.3(2.6)$ & $91.0(2.0)$ & $95.2(2.7)$ \\
\midrule
\ref{item:cos_3CP_Xi_M5} & \ref{item:tvARMA11_N1} & $90.7(4.2)$ & $95.8(5.7)$ & $91.9(3.5)$ & $95.6(4.6)$ & $92.3(2.9)$ & $95.5(3.9)$ & $91.6(3.1)$ & $95.5(4.2)$ \\
 & \ref{item:tvARMA22_N2} & $90.6(7.4)$ & $95.4(10.2)$ & $89.6(6.2)$ & $94.9(8.2)$ & $88.4(5.2)$ & $95.1(7.0)$ & $88.6(5.5)$ & $94.7(7.4)$ \\
 & \ref{item:tvBL_N3} & $90.9(3.9)$ & $96.0(5.4)$ & $91.4(3.3)$ & $95.9(4.3)$ & $91.3(2.8)$ & $95.6(3.7)$ & $91.1(2.9)$ & $95.5(3.9)$ \\
 & \hyperref[item:tvARMA11_N1]{(N1${}^{\text{s}}$)} & $91.4(4.6)$ & $95.9(6.4)$ & $90.7(3.9)$ & $95.8(5.1)$ & $91.1(3.3)$ & $95.7(4.4)$ & $90.7(3.5)$ & $95.7(4.7)$ \\
 & \hyperref[item:tvBL_N3]{(N3${}^{\text{s}}$)} & $92.7(2.8)$ & $96.4(3.9)$ & $92.5(2.4)$ & $96.0(3.1)$ & $92.5(2.0)$ & $96.4(2.7)$ & $92.1(2.2)$ & $96.0(2.9)$ \\
\bottomrule
\end{tabular}}
\label{tab:coverage_scb_CK}
\end{table*}
}

{
\subsection{Simultaneous confidence bands}\label{sec:scb_lrv}
The coverage probabilities of $\hat{I}^{\scb}_{\CK,1-\alpha}(t)$ for $v(t)$ discussed in Section \ref{sec:ci_scbs} are evaluated for $m\in\{1,2,3,\hat{m}\}$.
We consider three locally stationary noise models \ref{item:tvARMA11_N1}--\ref{item:tvBL_N3} and two stationary models \hyperref[item:tvARMA11_N1]{(N1${}^{\text{s}}$)} and \hyperref[item:tvBL_N3]{(N3${}^{\text{s}}$)}:
\begin{itemize}
    \item \ref{item:tvARMA11_N1} with $\alpha(t)=t-0.5$ and $\beta(t)=0.5$;
    \item \ref{item:tvARMA22_N2} with $\alpha_1(t)=0.1+0.4t$, $\alpha_2(t)=0.1\sin(2\pi t)$,
$\beta_1(t)=0.3\cos(\pi t)$, and $\beta_2(t)=0.5$;
    \item \ref{item:tvBL_N3} with $\alpha(t)=0.2\exp(t)$ and $\beta(t)=0.1\sin(2\pi t)$;
    \item
    \hyperref[item:tvARMA11_N1]{(N1${}^{\text{s}}$)}, defined as \ref{item:tvARMA11_N1} but with
    stationary $\alpha(t)\equiv 0.4$ and $\beta(t)\equiv 0$; and
    \item \hyperref[item:tvBL_N3]{(N3${}^{\text{s}}$)}, defined as \ref{item:tvBL_N3} but with stationary
    $\alpha(t)\equiv 0.2$ and $\beta(t)\equiv 0.1$.
\end{itemize}

The mean structures \ref{item:mu0_M1} and \ref{item:cos_3CP_Xi_M5} with $\Xi=1$
are investigated.
Table \ref{tab:coverage_scb_CK} presents the simulated coverage probabilities
of $\hat{I}^{\scb}_{\CK,1-\alpha}(t)$.

Under the constant mean structure \ref{item:mu0_M1}, the bands constructed with the optimal bandwidths generally attain
coverage probabilities close to the nominal levels, including when
$m=\hat{m}$, with slight undercoverage for \ref{item:tvARMA22_N2}. At both nominal levels, the average half-widths decrease
as $m$ increases from 1 to 3, consistent with the smaller variance of
higher-order differencing. The average half-widths
with $m=\hat{m}$ are
close to those with $m=3$.
Under the varying mean structure \ref{item:cos_3CP_Xi_M5},
the coverage probabilities are generally slightly inflated.
The average half-widths with $m=\hat{m}$ are generally
close to those with $m=3$ for a moderate trend.
Overall, $\hat{I}^{\scb}_{\CK,1-\alpha}(t)$ achieve coverage close to the
nominal levels across all processes considered.

}

\begin{figure}
	\begin{center}
	 \includegraphics[width=\textwidth]{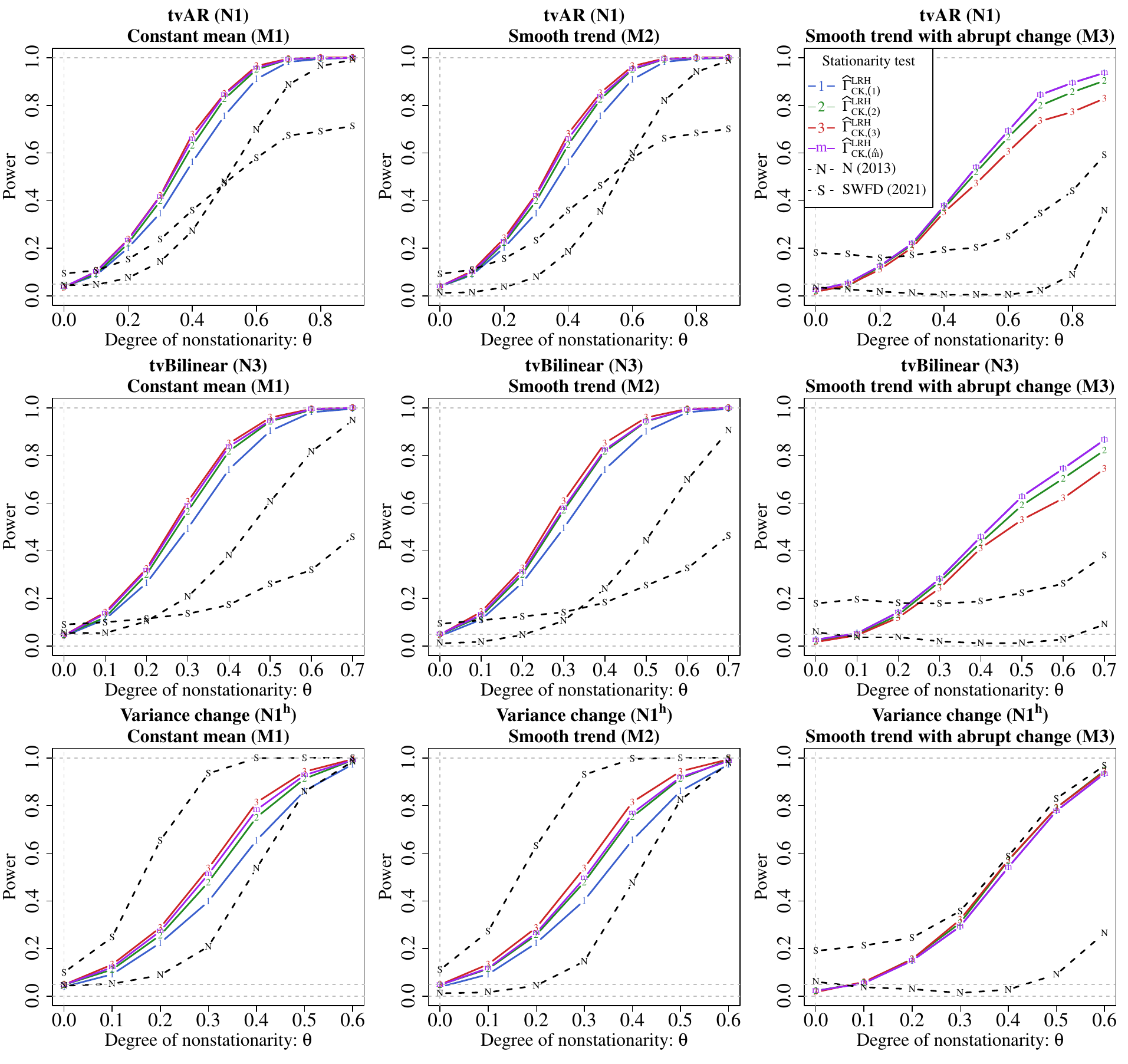}
	 \caption{The power curves of the stationarity tests
      $\hat{\Gamma}^{\LRH}_{\CK,(m)}$ for $m\in\{1,2,3,\hat{m}\}$, \cite{nason2013a} (N2013), and \cite{schmidt2021an} (SWFD2021).
      The mean functions \ref{item:mu0_M1}, \ref{item:smooth_M3} and \ref{item:CP_M4} are used.
	 }
	 \label{fig:size_power_LRVH}
	\end{center}
\end{figure}

\subsection{Long-run heterogeneity test}\label{sec:MC_test_hete}

{
We examine the following
long-run heterogeneity tests:
(i) the proposed $\hat{\Gamma}_{\CK,(m)}^{\LRH}$
for $m\in\{1,2,3,\hat{m}\}$ (see Section~\ref{eg:stat_test});
(ii) the wavelet-based stationarity test \citep{nason2013a}, and
(iii) the marginal variance stationarity test \citep{schmidt2021an}.
We use $n=512$ for test (ii), as it requires $n=2^l$ for some
$l\in\mathbb{N}$, while all other tests use $n=400$.
The nominal size is $\alpha=0.05$.
Three noise models are considered:
\begin{itemize}
    \item \ref{item:tvARMA11_N1} with $\alpha(t)=\theta\cos(2\pi t)$ and $\beta(t)=0.5$;
    \item \ref{item:tvBL_N3} with $\alpha(t)=0.2+\theta\cos(2\pi t)$ and $\beta(t)=0.1$;
and
    \item \hyperref[item:tvARMA11_N1]{(N1${}^{\text{h}}$)}, defined as \ref{item:tvARMA11_N1}
but with heterogeneous independent innovations
$\varepsilon_i\sim\Normal[0,\{1+\theta\cos(2\pi i/n)\}^2]$, $\alpha(t)\equiv0.7$, and $\beta(t)\equiv-0.5$.
\end{itemize}
Three mean structures
\ref{item:mu0_M1}, \ref{item:smooth_M3}, and \ref{item:CP_M4}
are considered.
The power curves are shown in Figure~\ref{fig:size_power_LRVH}.
In general, our proposed tests exhibit
the best size control and
achieve higher power for detecting long-run heterogeneity under noise structures \ref{item:tvARMA11_N1} and \ref{item:tvBL_N3};
moreover, $\hat{\Gamma}_{\CK,(m)}^{\LRH}$ is especially powerful under the abrupt-change structure \ref{item:CP_M4}.
Under the marginal heterogeneity structure \hyperref[item:tvARMA11_N1]{(N1${}^{\text{h}}$)},
$\hat{\Gamma}_{\CK,(m)}^{\LRH}$ is less powerful than
the test of \citet{schmidt2021an},
which is the exact scenario for which their test is designed;
however, their test is generally oversized.
Meanwhile, the test of \citet{nason2013a} is slightly undersized
and has lower power, partly because it involves multiple testing.

Furthermore, we observe that a smaller $m$ provides greater robustness
to trends, whereas a larger $m$ yields higher power under moderate trends.
In particular, $\hat{\Gamma}_{\CK,(\hat{m})}^{\LRH}$ strikes a good
balance between robustness and power.

}

\subsection{S\&P 500 Index analysis}\label{sec:read_data}
We apply the proposed methods to the daily log returns of the S\&P 500 Index
from 2000 to 2026 ($n=6717$). Let $Y_i$ denote the closing price and define the log
return (\%) by $X_i=100\log(Y_i/Y_{i-1})$.
\cite{st2005nonstationarities} argued that a major source of nonstationarity
in $\{X_i\}$ is the time-varying unconditional variance and considered
the log absolute return through the model
\[
    \log|X_i|=\mu(i/n)+\sigma(i/n)\varepsilon_i,
\]
where $\mu:[0,1]\to\mathbb{R}$, $\sigma:[0,1]\to\mathbb{R}^{+}$, and $\{\varepsilon_i\}$ are independent and identically distributed
innovations. We revisit both series under the more general locally stationary framework considered in this paper.
Denote the long-run variance functions of $\{X_i\}$ and $\{\log|X_i|\}$
by $v_{\textnormal{LR}}(t)$ and $v_{\textnormal{LAR}}(t)$, respectively.
We omit three zero returns when computing $\log|X_i|$ and conduct all
tests in this section at the $5\%$ significance level.

\begin{figure}[!t]
    \centering
    \includegraphics[width=\textwidth]{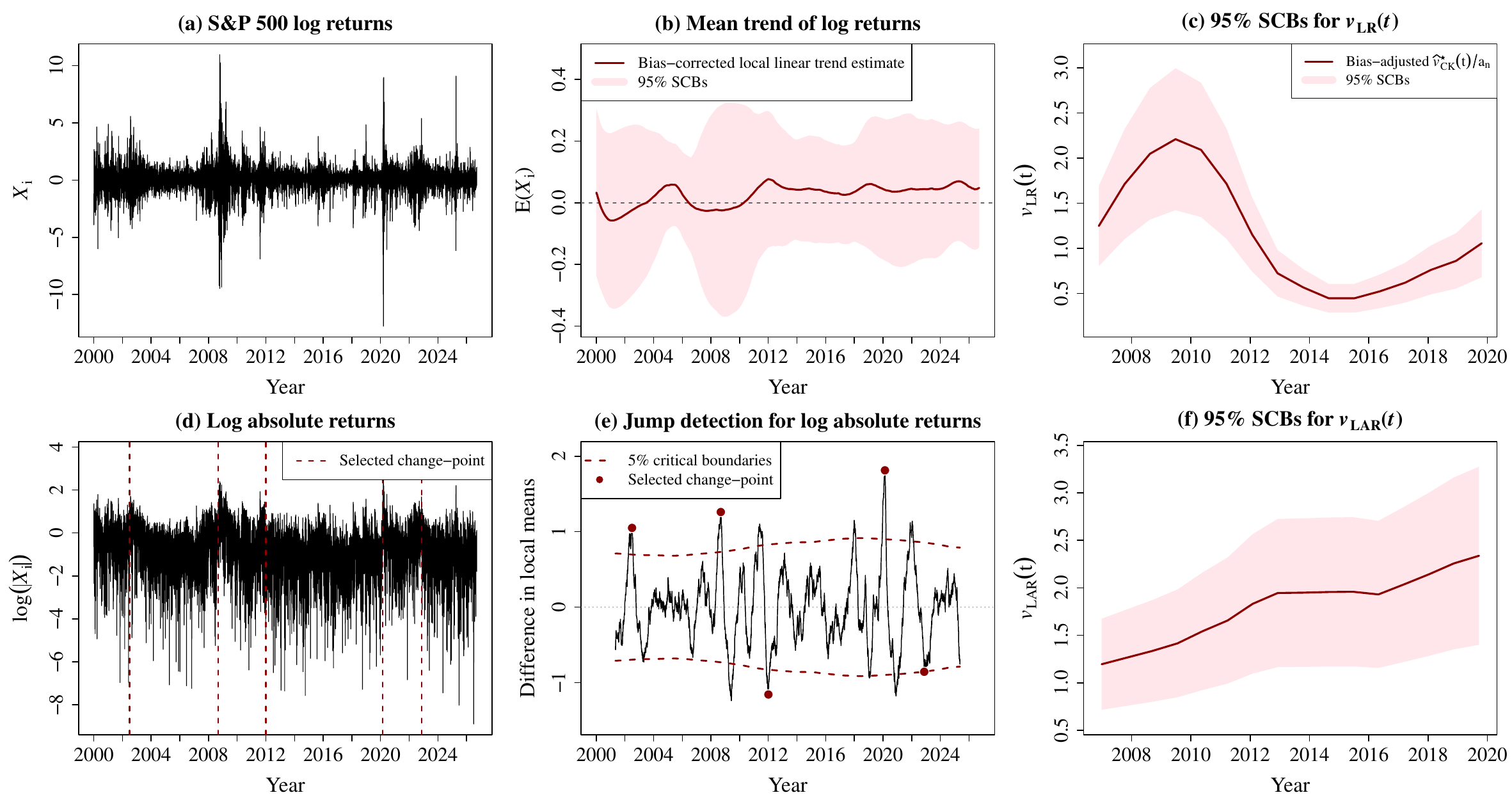}
    \caption{(a) The log returns of the S\&P 500.
    (b) The bias-corrected local linear trend estimate with bandwidth
    $n^{-1/5}\approx 0.172$ and the $95\%$ SCBs for the mean of the log returns.
    (c) The $95\%$ SCBs for $v_{\textnormal{LR}}(t)$.
    (d) The log absolute returns with the estimated change-points in $\mu(\cdot)$.
    (e) The difference between the right and left local mean estimates for the log absolute returns.
    (f) The $95\%$ SCBs for $v_{\textnormal{LAR}}(t)$.
    In (e), dates at which the difference falls outside the $5\%$ critical
    boundaries are candidate change-points. The final change-points are selected by the algorithm of
    \citet{Zhang2016testing}.
    In all plots, $i=1$ ($t=1/n$) and $i=n$ ($t=1$) correspond to
    4 January 2000 and 18 September 2026, respectively.}
    \label{fig:500}
\end{figure}

Figure \ref{fig:500}(a) shows the trace plot of $X_i$.
The KPSS test
\citep{kpss1992testing} rejects level stationarity
under the long-lag rule ($p$-value $=0.0476$) but not under the short-lag
rule ($p$-value $=0.0571$). Even when the KPSS test rejects, it is
unclear whether the mean, the long-run variance, or both vary over time.
Testing the two hypotheses separately, we reject homogeneity of
$v_{\textnormal{LR}}(t)$ ($p$-value $<0.001$) but do not reject mean
constancy ($p$-value $=0.8797$).
Our $95\%$ SCBs for $v(t)$, constructed at the MISE-optimal bandwidths
using \eqref{eqt:scb_CK}, allow us to assess how long-run variability
evolves over time. Figure \ref{fig:500}(c) shows that the long-run
variability of log returns rose substantially during the global financial
crisis, declined thereafter, and began to increase again around 2016.

To see how this variation affects inference,
we construct
$95\%$ SCBs for $\mu(t)$ following \citet{ZhouWu2010simultaneous},
with $\hat{v}^{\star}_{(\hat{m})}(t)$ and $\hat{m}=3$ selected by ARC.
Figure \ref{fig:500}(b) shows that the SCBs contain zero throughout,
suggesting little evidence of a nonzero mean.
But the mean estimate is less precise during the
global financial crisis owing to the higher long-run variability.

Figure \ref{fig:500}(d) shows the trace plot of $\log|X_i|$.
We reject both mean constancy ($p$-value $<0.001$)
and homogeneity of $v_{\textnormal{LAR}}(t)$ ($p$-value $=0.0353$).
Differencing allows us to construct SCBs for $v_{\textnormal{LAR}}(t)$
without estimating $\mu(t)$. Figure \ref{fig:500}(f) shows that
after the transformation $X_i\mapsto\log|X_i|$, the estimated long-run
variance generally increases with $t$.

To test for structural breaks in $\log|X_i|$ while allowing for a smooth
trend, we apply the procedure of \citet{Zhang2016testing} with
$\hat{v}^{\star}_{(\hat{m})}(t)$ and $\hat{m}=1$ selected by ARC.
The test rejects the null hypothesis of no jumps ($p$-value $<0.001$).
Figure \ref{fig:500}(d) shows the five change-points identified
by the procedure at the $5\%$ level, and
Figure \ref{fig:500}(e) shows the corresponding differences
between the right and left local mean estimates, with time-varying critical boundaries proportional to
$\{\hat{v}^{\star}_{(\hat{m})}(t)\}^{1/2}$.
We detect
upward jumps in September 2008 and February 2020, coinciding with the
global financial crisis and the onset of the COVID-19 market turmoil,
respectively.

Our proposed methods provide a unified framework for inference on the mean
and the long-run variance function, allowing for time variation in both.

\vspace{-0.2cm}
\section*{Acknowledgements}
Chan was partially supported by grants GRF-14306421, 14307922, and 14307925 provided
by the Research Grants Council of HKSAR.

\vspace{-0.2cm}
\section*{Statement on AI use}
The authors used ChatGPT to assist with proofreading, language editing, simulations, and checking mathematical proofs.
The authors thoroughly reviewed and verified all material retained in the article and take full responsibility for the final work.

\appendix
\renewcommand{\theHfigure}{\thesection.\arabic{figure}}
\renewcommand{\theHtable}{\thesection.\arabic{table}}
\setcounter{equation}{0}
\setcounter{algorithm}{0}
\setcounter{table}{0}
\setcounter{figure}{0}
\renewcommand{\theequation}{\thesection.\arabic{equation}}
\renewcommand{\theHequation}{\thesection.\arabic{equation}}
\renewcommand{\thealgorithm}{\thesection.\arabic{algorithm}}
\renewcommand{\thetable}{\thesection.\arabic{table}}
\renewcommand{\thefigure}{\thesection.\arabic{figure}}

\section{Additional results}

\subsection{Summary of notation}\label{sec:notation}
{
The goal of this article is to estimate
the long-run variance function $v(t)$
given a locally stationary time series $X_{1,n}, \ldots, X_{n,n}$.
Our proposed estimators are
difference-based
(fixed) kernel estimator and doubly converging kernel estimator:
\begin{align*}
    \hat{v}(t)
    &= \hat{v}_{(m)}(t)
    = \hat{v}(t;\mathbb{X}_n,K,H,\ell,b,\mathbb{d}_m),  \\
    \hat{v}_{\CK}(t)
    &= \hat{v}_{\CK,(m)}(t)
    =\hat{v}_{\CK}(t;\mathbb{X}_n,K,H,\bar{H}^{(r)},\ell,b,\mathbb{d}_m) .
\end{align*}
For ease of reference, we summarize the main notation used in the paper in Table \ref{tab:notation}.

\vspace{0.4cm}
{
\begingroup
\setstretch{1}
\small
\renewcommand{\arraystretch}{1}
\setlength{\extrarowheight}{0pt}
\setlength{\tabcolsep}{3pt}
\setlength{\parindent}{0pt}
\setlength{\parskip}{0pt}
\setlength{\aboverulesep}{1.5pt}
\setlength{\belowrulesep}{1.5pt}
\setlength{\LTpre}{0pt}
\setlength{\LTpost}{0pt}
\begin{xltabular}{\textwidth}{@{} l >{\raggedright\arraybackslash}X l @{}}
\caption{Summary of notation.}\label{tab:notation}\\
\toprule
\textbf{Notation}
& \textbf{Definition or description}
& \textbf{Reference}\\
\midrule
\endfirsthead
\multicolumn{3}{@{}l}{\tablename~\thetable\ (continued)}\\
\toprule
\textbf{Notation}
& \textbf{Definition or description}
& \textbf{Reference}\\
\midrule
\endhead
\midrule
\multicolumn{3}{@{}l}{Continued on the next page}\\
\endfoot
\bottomrule
\endlastfoot

\multicolumn{3}{@{}l}{\textbf{Model, mean and dependence}}\\
$X_{i,n}$, $\mathbb{X}_n$
& Dataset $\mathbb{X}_n=\{X_{1,n}, \ldots, X_{n,n}\}$, where $X_{i,n}=\mu(i/n)+Z_{i,n}$.
& (\ref{eqt:model})\\
$\mu(t)$
& Mean function: $\mu(t)=c(t)+s(t)$.
& (\ref{eqt:mu})\\
$Z_{i,n}$
& Zero-mean locally stationary noise.
& (\ref{eqt:model})\\
$c(t)$, $s(t)$
& Lipschitz continuous and step components of $\mu(t)$.
& (\ref{eqt:mu})\\
$\mathcal{C}$, $\mathcal{J}$, $\mathcal{S}$, $\mathcal{G}$
& Lipschitz constant, number of change-points, maximum jump size, and minimum segment length.
& After (\ref{eqt:mu})\\
$\tilde{Z}_i(t)$
& Stationary approximation at time $t$.
& Assumption \ref{ass:statApprox}\\
$\mathcal{M}_{q,r}$
& Class of well-behaved mean functions
& (\ref{eqt:Mqr}) \\
$\gamma_k(t)$
& Lag-$k$ autocovariance: $\gamma_k(t)=\Cov\{\tilde{Z}_0(t),\tilde{Z}_k(t)\}$.
& (\ref{eqt:lrv})\\
$v(t)$
& Long-run variance function $v(t)=\sum_{k\in\mathbb{Z}}\gamma_k(t)$.
& (\ref{eqt:lrv})\\
$\bar{v}$
& Time-averaged long-run variance: $\bar{v}=\int_0^1v(t)\,\dd t$.
& Section \ref{eg:stat_test}\\
$v_q^{(r)}(t)$
& Process-dependent quantity: $v_q^{(r)}(t)=\sum_{k\in\mathbb{Z}}|k|^q \gamma_k^{(r)}(t)$.
& After (\ref{eqt:B_sigmar_Delta}) \\

\midrule
\multicolumn{3}{@{}l}{\textbf{Differencing and bandwidths}}\\
$m$, $h$, $\mathbb{d}_m$
& Differencing order, lag, and sequence $\mathbb{d}_m=\{d_0,\ldots,d_m\}$.
& (\ref{eqt:diffStat})\\
$\bar{X}_n$
& Sample mean: $\bar{X}_n=n^{-1}\sum_{i=1}^nX_{i,n}$.
& (\ref{eqt:diffStat})\\
$D_{i,n}$
& Difference statistic: $D_{i,n}=\sum_{j=0}^m d_j(X_{i-jh,n}-\bar{X}_n)$ for $m>0$; and $D_{i,n}=X_{i,n}-\bar{X}_n$ for $m=0$.
& (\ref{eqt:diffStat})\\
$\ell$, $b$
& Lag-truncation and time-smoothing bandwidths.
& (\ref{eqt:vHat_proposal}), (\ref{eqt:gammaHat})\\
$K$, $H$
& Lag and time-smoothing kernels, respectively.
& (\ref{eqt:vHat_proposal}), (\ref{eqt:gammaHat})\\
$\bar{H}$, $\bar{H}^{(g)}$
& Kernel and its $g$th derivative, with $\bar{H}=H$ for $g=0$.
& Section \ref{sec:optimal_bw_selection}\\
$q$, $r$
& Characteristic exponent of $K$ and order of $H$, respectively.
& After (\ref{eqt:gammaHat})\\
$B$, $\sigma_r$, $\lambda_K$, $\lambda_H$, $\kappa$
& Kernel-related constants.
& (\ref{eqt:B_sigmar_Delta}), Theorem \ref{thm:robustness}\\
$e_n^\circ$, $\mathcal{I}^\circ$
& Interpolation domain $\mathcal{I}^\circ=[e^\circ_n,1-e^\circ_n]$, where $e_n^\circ=mh/(2n)$.
& After (\ref{eqt:vHat_proposal})\\
$e_n$, $\mathcal{I}$
& Interior domain $\mathcal{I}=[e_n,1-e_n]$, where $e_n=mh/(2n)+b/2$.
& Before (\ref{eqt:stat_appro_v})\\
$e_n'$, $\mathcal{I}'$
& Interior domain $\mathcal{I}'=[e'_n,1-e'_n]$, where $e_n'=mh/(2n)+\sqrt{b}/2$.
& After (\ref{eqt:convH}) \\
$\delta_s$
& Difference-sequence autocorrelation: $\delta_s=\sum_{j=|s|}^m d_jd_{j-|s|}$.
& After (\ref{eqt:B_sigmar_Delta})\\
$\Delta_m$
& Asymptotic variance factor: $\Delta_m=\sum_{s=-m}^m\delta_s^2$.
& (\ref{eqt:B_sigmar_Delta})\\

\midrule
\multicolumn{3}{@{}l}{\textbf{Proposed long-run variance function estimators}}\\
$\hat{v}_{(m)}(t)$
& Order-$m$ difference-based estimator of $v(t)$ using $K$ and $H$.
& (\ref{eqt:vHat_proposal})\\
$\hat{v}_{\CK,(m)}(t)$
& Doubly converging kernel estimator using $K_\ell$ and $H_b$.
& Section \ref{sec:CK} \\
$a_n$
& Rescaling factor: $a_n=1+\ell^{-q}+b^r/r!$.
& Section \ref{eg:CI_v(t)}\\
$(\ell^\star,b^\star)$
& Asymptotically MISE-optimal bandwidths for $\hat{v}_{(m)}(t)$.
& Corollary \ref{coro:optimal_bw}\\
$(\ell^\star_{\CK},b^\star_{\CK})$
& Asymptotically MISE-optimal bandwidths for $\hat{v}_{\CK,(m)}(t)$.
& Corollary \ref{coro:optimal_bw_CK}\\
$L_n^\star(m)$, $L_n(m)$
& Anchored risk contrast (ARC) and its estimator.
& Section \ref{sec:m_order}\\
$\hat{m}$, $m_{\max}$
& Selected order $\hat{m}\in\argmin_{1\leq m\leq m_{\max}}L_n(m)$
and maximum candidate order $m_{\max}$.
& Section \ref{sec:m_order}\\

\midrule
\multicolumn{3}{@{}l}{\textbf{Inference and test statistics}}\\
$\mathcal{T}$, $\mathcal{T}'$, $T_n$
& Inference grids for $\hat{v}(t)$ and $\hat{v}_{\CK}(t)$, each containing $T_n$ points.
& Section \ref{eg:CI_v(t)}\\
$\hat{I}^{\scb}_{1-\alpha}(t)$
& $(1-\alpha)$ simultaneous confidence bands for $\E_\mu\{\hat{v}(t)\}$ on $\mathcal{T}$.
& (\ref{eqt:SCB})\\
$\hat{I}^{\scb}_{\CK,1-\alpha}(t)$
& $(1-\alpha)$ simultaneous confidence bands for $v(t)$ on $\mathcal{T}'$.
& (\ref{eqt:scb_CK})\\
$\vartheta(t)$
& Local mean variability $\vartheta(t)=\{\mu(t)-\int_0^1\mu(s)\,\dd s\}^2$.
& Section \ref{sec:model}\\
$\hat{\vartheta}_{(m)}(t)$
& Difference-based measure $\hat{\vartheta}_{(m)}(t)=\{\hat{v}_{(0)}(t)-\hat{v}_{(m)}(t)\}/(\ell\kappa)$.
& Section \ref{sec:local_diff_effect}\\
$\hat{\Gamma}_{\CK,(m)}^{\LRH}$
& Maximum-type statistic for testing whether $v(t)$ is constant.
& (\ref{eqt:testStat_LRH})\\
$\hat{\Gamma}_{(m)}^{\MC}$
& Maximum-type statistic for testing whether $\mu(t)$ is constant.
& Section \ref{eg:testConstantMean}\\
\end{xltabular}
\endgroup
}
}

\subsection{Higher-order estimation}\label{sec:high_order}
In this section, we discuss the asymptotic properties of $\hat{v}_{p}^{(g)}(t)$.
\begin{corollary}\label{coro:v_p_theory}
Let $m,p,g\in\mathbb{N}_0$, $K\in\mathcal{K}_q$, and $\bar{H}\in\mathcal{H}_r$ for some
$q,r\in\mathbb{N}$.
Also let $K_p(t)=|t|^pK(t)$ and suppose that $\bar{H}^{(g)}$ satisfies
the conditions in Section \ref{sec:optimal_bw_selection}.
Let $\bar{\sigma}_r=\int_{\mathbb{R}}u^r \bar{H}(u)\,\dd u$.
Let Assumptions \ref{ass:statApprox}, \ref{ass:stability}, and
\ref{ass:smoothness_gamme} hold with $q$ replaced by $p+q$ and
$r$ replaced by $g+r$.
If
$1/\ell+b+\ell^{1+2p}/(nb^{1+2g})+\ell^3b/n\to0$ as $n\rightarrow\infty$,
then the following results hold:
\begin{enumerate}
\item
Suppose $\mu(t)\equiv 0$.
Then, for each $t \in \mathcal{I}$,
\begin{align*}
\Bias_0\{ \hat{v}_{p}^{(g)}(t) \}
&=
\frac{B v_{p+q}^{(g)}(t)}{\ell^{q}}
+
\frac{b^r \bar{\sigma}_r v_p^{(g+r)}(t)}{r!}
+
r_{p,g,\bias}, \\
\Var_0\{ \hat{v}_{p}^{(g)}(t) \}
&=
\frac{2 \ell^{1+2p} v^2(t)
\lambda_{K_p}\lambda_{\bar{H}^{(g)}}\Delta_m}
{nb^{1+2g}}
+
r_{p,g,\se}^2,
\end{align*}
where
\begin{align*}
r_{p,g,\bias}
&=
o(1/\ell^q+b^r)
+
O\left(
\frac{\ell^{1+p}}{nb^{1+g}}
+\frac{\ell^{2+p}}{nb^g}
\right)
, \\
r_{p,g,\se}^2
&=
o\left(\frac{\ell^{1+2p}}{nb^{1+2g}}\right).
\end{align*}

\item
Suppose $\mu(t)\equiv 0$ and $\bar{H}^{(g)}$ is differentiable and Lipschitz continuous. Then
$$
\left\lVert
\sup_{t\in\mathcal{I}}
|\hat{v}_{p}^{(g)}(t)-v_p^{(g)}(t)|
\right\rVert
=
O\left(
\frac{\ell^{1/2+p}}{n^{1/2}b^{1+g}}
+
\frac{1}{\ell^q}
+
b^r
\right).
$$

\item
Suppose $\mu$ is given by \eqref{eqt:mu}.
Let
$R_{p,g,\bias}=O(R_{\bias}\ell^p/b^g)$ and
$R_{p,g,\se}=O(R_{\se}\ell^p/b^g)$.
Let $\kappa_p=\int_{-1}^1 |u|^p K(u)\,\dd u$ and
$\vartheta_b^{(g)}(t)=\sum_{i=1}^n \bar{H}^{(g)}\{(t-i/n)/b\}\{\mu(i/n)-\bar{\mu}\}^2/(nb^{1+g})$.
Assume $\mathcal{G}\gtrsim nb+\ell$. Then
\begin{align*}
&\sup_{t\in\mathcal{I}}
\left|
\Bias_\mu\{\hat{v}_{p}^{(g)}(t)\}
-
\Bias_0\{\hat{v}_{p}^{(g)}(t)\}
-
\kappa_p\ell^{1+p}\vartheta_b^{(g)}(t)\I_{(m=0)}
\right|\\
&\qquad=
O\left\{ (\mathcal{C}+\mathcal{S}\mathcal{J})^2\frac{\ell^p}{b^{g}}\left( 1 + \frac{\ell^2}{nb} \right) \right\}\I_{(m=0)}
+
R_{p,g,\bias}
\end{align*}
and
\begin{align*}
&\sup_{t\in\mathcal{I}}
\left|
\Var_\mu^{1/2}\{\hat{v}_{p}^{(g)}(t)\}
-
\Var_0^{1/2}\{\hat{v}_{p}^{(g)}(t)\}
\right|\\
&\qquad= O\left\{
\frac{\ell^{1+p}(\mathcal{C}+\mathcal{S}\mathcal{J})}{\sqrt{nb^{1+2g}}}
\right\}\I_{(m=0)}
+
R_{p,g,\se}.
\end{align*}
\end{enumerate}
\end{corollary}

In view of Corollary~\ref{coro:v_p_theory},
for $m\geq 1$ and $\mu\in \mathcal{M}_{q,r}^{(p,g)}$, where
\begin{align*}
    \mathcal{M}_{q,r}^{(p,g)}
    &:=
    \big\{
    \mu(\cdot):
    \mathcal{C}^2 \ll n^{\frac{3qr-r+3pr+2q+3gq}{2qr+r(1+2p)+q(1+2g)}},\\
    &\qquad
    \mathcal{S}^2 \ll n^{\frac{rq-r+pr+gq}{2qr+r(1+2p)+q(1+2g)}},
    \quad
    \mathcal{G} \gtrsim n^{\frac{2qr+r(1+2p)+2gq}{2qr+r(1+2p)+q(1+2g)}}
    \big\},
\end{align*}
we obtain the following convergence rate
$$\lVert \hat{v}_{p}^{(g)}(t) - v_{p}^{(g)}(t) \rVert = O\left[n^{-qr/\{2qr+r(1+2p)+q(1+2g)\}}\right]$$
by setting
$\ell \asymp n^{r/\{2qr+r(1+2p)+q(1+2g)\}}$ and
$b \asymp n^{-q/\{2qr+r(1+2p)+q(1+2g)\}}$.

\subsection{Asymptotic behavior of \texorpdfstring{$\vartheta_{b}(t)$}{ϑ\_b(t)}}\label{sec:vartheta_limit}

The asymptotic behavior of $\vartheta_b(t)$ is given in the following proposition.

\begin{proposition}\label{thm:vartheta_behavior}
Suppose $\mathcal{G}\gtrsim nb+\ell$ and $c$ defined in (\ref{eqt:mu})
is differentiable with Lipschitz continuous derivative $c^{(1)}$. Let $\mathcal{C}_1 = \sup_{0\leq t<t'\leq 1}|c^{(1)}(t)-c^{(1)}(t')|/|t-t'|$ and $t \in \mathcal{I}$.
(i) Let $r_{\vartheta} = O[b^2\{\mathcal{C}^2+\mathcal{C}_1(\mathcal{C} +\mathcal{S}\mathcal{J})\}]+O\{(\mathcal{C}+\mathcal{S}\mathcal{J})^2/(nb)\}$.
If there is no change-point in $[t-b/2,t+b/2]$, then
\[
    \vartheta_b(t)
    =
    \{\mu(t)-\bar{\mu}\}^2+r_{\vartheta}.
\]
(ii) Let $r_{\vartheta}'=O\{\mathcal{C}(\mathcal{C}+\mathcal{S}\mathcal{J})b\}+r_{\vartheta}$.
If there is exactly one change-point $t_0\in[t-b/2,t+b/2]$, then
    \begin{align*}
    \vartheta_b(t)
    &=
    \{\mu(t_0^-)-\bar{\mu}\}^2
    \int_{-1/2}^{(t_0-t)/b} H(y)\,\dd y
    +
    \{\mu(t_0^+)-\bar{\mu}\}^2
    \int_{(t_0-t)/b}^{1/2} H(y)\,\dd y
    +
    r_{\vartheta}',
\end{align*}
where $\mu(t_0^-)=\lim_{t\uparrow t_0}\mu(t)$ and
$\mu(t_0^+)=\lim_{t\downarrow t_0}\mu(t)$.
\end{proposition}

Suppose $\mu$ is fixed, $b\to0$ and $nb\to\infty$.
For each continuity point $t\in(0,1)$ of $\mu$, Proposition
\ref{thm:vartheta_behavior}(i) gives
$\vartheta_b(t)\to\{\mu(t)-\bar{\mu}\}^2$.
Now let $t_0$ be a change-point and let $t_n\in\mathcal{I}$ satisfy
$t_n\to t_0$ and $(t_n-t_0)/b\to\alpha$ for some
$\alpha\in[-\infty,+\infty]$. By Proposition
\ref{thm:vartheta_behavior}(i)--(ii), we have
\[
    \vartheta_b(t_n)\to
    \{\mu(t_0^-)-\bar{\mu}\}^2 p^-_{\alpha}
    +\{\mu(t_0^+)-\bar{\mu}\}^2 p^+_{\alpha},
\]
where $p^-_{\alpha}=\int_{-\infty}^{-\alpha}H(y)\dd y$ and
$p^+_{\alpha}=\int_{-\alpha}^{\infty}H(y)\dd y=1-p^-_{\alpha}$.
Under the conditions of Theorem \ref{thm:clt_theta}(i),
$\hat{\vartheta}_{(m)}(t)$ and $\hat{\vartheta}_{(m)}(t_n)$
converge in probability to the respective limits.

\subsection{Global measure of mean variability}\label{sec:global_mean}

While $\hat{\vartheta}_{(m)}(t)$ is a local measure of mean variability,
the statistic $\int_0^1 \hat{\vartheta}_{(m)}(t) \dd t$ measures overall mean variability.
If $b\to0$, $nb\to\infty$ and
$b(\mathcal{C}+\mathcal{S}\mathcal{J})^2\to0$, we have
\begin{align}\label{eqt:vartheta_representation}
    \int_0^1 \hat{\vartheta}_{(m)}(t) \dd t
    = \frac{\hat{v}_{(0)} - \hat{v}_{(m)}}{\ell\kappa} + o_p(1)
    = \hat{\vartheta}_{(m)} + o_p(1),
\end{align}
where $\hat{\vartheta}_{(m)}=\{\hat{v}_{(0)}-\hat{v}_{(m)}\}/(\ell\kappa)$ and
\[
    \hat{v}_{(m)}=\sum_{|k|<\ell}K(k/\ell)\hat{\gamma}_k,
    \qquad
    \hat{\gamma}_k=\frac{1}{n}\sum_{i=mh+|k|+1}^n D_{i,n}D_{i-|k|,n}.
\]
In what follows, we show that $\hat{\vartheta}_{(m)}$ estimates
$\vartheta \equiv \int_0^1 \vartheta(t) \,\dd t = \int_0^1 \{ \mu(t) - \bar{\mu} \}^2 \,\dd t$.
Under the stronger assumption of stationarity,
\citet{to2024mean} studied this measure for testing the constancy of $\mu(t)$.
Theorem \ref{thm:clt_theta_aggregated} establishes the asymptotic properties of
$\hat{\vartheta}_{(m)}$ under the weaker assumption of local stationarity.

\begin{theorem}\label{thm:clt_theta_aggregated}
Suppose that Assumptions \ref{ass:statApprox}--\ref{ass:smoothness_gamme} hold.
Let $K\in\mathcal{K}_q$ for some $q\in\mathbb{N}$.
Let $m\in\mathbb{N}$ and assume that $\mathcal{G}\gtrsim \ell+mh$ and
$1/\ell+b+\ell/(nb)\to 0$.
Then the following results hold.
(i) If $\mu(t)$ has the form given in (\ref{eqt:mu}), then
\begin{align*}
    \E_{\mu}\{ \hat{\vartheta}_{(m)} \}-\vartheta
    &= O\left\{(\mathcal{C}+\mathcal{S}\mathcal{J})^2
       \left(\frac{1}{\ell}+\frac{\ell}{n}\right)\right\}
       +o(\ell^{-q-1})+O(\ell/n), \\
    \Var_{\mu}\left\{ \hat{\vartheta}_{(m)}\right\}
    &= O\left\{ \frac{(\mathcal{C}+\mathcal{S}\mathcal{J})^2}{n}
       + \frac{1}{n\ell} \right\}.
\end{align*}
(ii) If $\mu(t)\equiv\mu_0\in\mathbb{R}$, $q>1$
and $n^{1/(2q+1)} \lesssim \ell \ll n^{1/3}$, then
\[
    (n\ell\kappa^2)^{1/2}\{ \hat{\vartheta}_{(m)} - 0 \}
    \Rightarrow \Normal\left\{ 0, 2\lambda_K(\Delta_m-\Delta_0)
    \int_0^1 v^2(t) \,\dd t \right\}.
\]
\end{theorem}
If $\mu(\cdot)$ satisfies $\mathcal{G}\gtrsim\ell+mh$ and
$(\mathcal{C}+\mathcal{S}\mathcal{J})^2(1/\ell+\ell/n)\to0$,
Theorem \ref{thm:clt_theta_aggregated}(i) establishes that
$\hat{\vartheta}_{(m)}$ is $\mathcal{L}^2$-consistent for $\vartheta$.
Like $\hat{\vartheta}_{(m)}(t)$, the estimator
$\hat{\vartheta}_{(m)}$ achieves super-efficiency under a constant mean.
In particular, choosing the smallest bandwidth order
$\ell \asymp n^{1/(2q+1)}$ yields an $\mathcal{L}^2$-convergence rate of
$n^{(q+1)/(2q+1)}$, which is faster than the $\sqrt{n}$ rate.
One important implication of Theorem~\ref{thm:clt_theta_aggregated}(ii) is
that methods based on the stationarity assumption can be anti-conservative
for locally stationary time series. See Section \ref{sec:anticonser}.

Consider testing
$H_0^{\MC}: \mu(t) \equiv \mu_0$ for some $\mu_0\in\mathbb{R}$
against
$H_1^{\MC}: \mu(t)\neq\mu(t')$ for some $0\leq t < t' \leq 1$.
Note that $H_0^{\MC}$ is true if and only if $\vartheta \equiv 0$.
In view of Theorem \ref{thm:clt_theta_aggregated}, we propose
the integral-type difference-based test statistic
\begin{align*}
    \hat{\Pi}^{\MC}_{(m)}
    = \frac{n\ell\kappa^2\hat{\vartheta}_{(m)}^2}
           {2\lambda_K(\Delta_m-\Delta_0)\hat{V}_{000}},
\end{align*}
where $m\geq 1$ and $\hat{V}_{000}$ is any weakly consistent estimator
of $V_{000}=\int_0^1 v^2(t) \dd t$.
The maximum-type test statistic $\hat{\Gamma}^{\MC}_{(m)}$ is
better suited to detecting change-points in $\mu(t)$,
while the integral-type test statistic $\hat{\Pi}^{\MC}_{(m)}$ is
better suited to identifying oscillating structures in $\mu(t)$.
Corollary \ref{coro:mst_max_integrated} establishes the asymptotic validity
and consistency of the integral-type test.

\begin{corollary}\label{coro:mst_max_integrated}
Suppose the conditions of Theorem \ref{thm:clt_theta_aggregated}(ii)
hold, except that $\mu$ need not be constant.
Then
(i) under $H_0^{\MC}$,
we have $\hat{\Pi}^{\MC}_{(m)} \Rightarrow \chi_1^2$, and
(ii) under any fixed alternative in $H_1^{\MC}$
with $\vartheta>0$, we have $\hat{\Pi}^{\MC}_{(m)} \inP +\infty$.
\end{corollary}

The integral-type test rejects $H_0^{\MC}$ at level $\alpha$
if $\hat{\Pi}^{\MC}_{(m)} > \chi^2_{1,1-\alpha}$,
where $\chi^2_{1,1-\alpha}$ is the $(1-\alpha)$-quantile
of the chi-squared distribution with one degree of freedom.
We implement $\hat{\Pi}^{\MC}_{(m)}$ with
$\ell=\lfloor n^{1/(2q+1)}\rfloor$, as suggested by \cite{to2024mean}.
We estimate $V_{000}$ by
$\hat{V}_{000}=\int_0^1 \hat{v}_{\CK,(m)}^2(t)\dd t$.
By the continuous mapping theorem, $\hat{V}_{000}$ is weakly consistent
for $V_{000}$. Thus, $\hat{\Pi}^{\MC}_{(m)}$ requires no user-specified
bandwidths.
Both tests show promising power and high size accuracy in the simulation
experiments in Section \ref{sec:size_power_got}.

\subsection{Anti-conservativeness of stationary methods}\label{sec:anticonser}
From Theorem~\ref{thm:clt_theta_aggregated}(ii),
we show that,
under local stationarity,
$\Var\{\hat{\vartheta}_{(m)}\} \propto \int_0^1 v^2(t) \, \dd t$
asymptotically.
However, under stationarity,
Theorem 4.1 of \cite{to2024mean} shows that
$\Var\{\hat{\vartheta}_{(m)}\}\propto v^2$ asymptotically,
where
$v$ is the long-run variance constant for stationary time series.

Together with a stationary long-run variance estimator, e.g., $\hat{v}_{(m)}$,
the constant $v^2$ can be estimated by $\hat{v}_{(m)}^2$,
which is consistent for $v^2$ under stationarity,
but becomes consistent for $\{\int_0^1 v(t) \dd t \}^2$
under local stationarity.
By the Cauchy--Schwarz inequality,
we have $\int_0^1 v^2(t) \, \dd t \geq \{\int_0^1 v(t) \dd t\}^2$.
For a locally stationary time series, equality holds if and only if
the long-run variance function $v(t)$ is constant.
Thus, when $v(t)$ varies over time, using $\hat{v}_{(m)}^2$ to estimate
$\int_0^1 v^2(t)\,\dd t$ underestimates the asymptotic variance and
inflates the type-I error rate of the integral-type test.
See Section \ref{sec:size_power_got} for simulation evidence.

This issue also arises in other statistics
that admit quadratic forms, such as the parametric trend test proposed by \cite{ZhangWu2011testing} and
the spectral density estimators for locally stationary time series \citep{zhou2014inference}.
Although the stationary long-run variance estimator can achieve a faster rate of convergence than $\hat{v}(t)$ under the stationarity assumption,
the anti-conservativeness suggests that $\hat{v}(t)$ is a more robust choice in real data applications.
See also \cite{casini2023theory} and \cite{casini2024prewhitened} for further justification.

\subsection{Connection to existing work}\label{sec:DW}
{
We illustrate the connection between our estimator and the block
differencing used by \citet{DetteWu2019detecting,DetteWu2022prediction}
and \citet{BaiWu2024difference}.
Take $m=1$, the Bartlett kernel $K(t)=(1-|t|)^+$
and $h=\ell$ in place of $h=2\ell$ in our proposed $\hat{v}(t)$.
The resulting first-order
difference-based estimator is
\[
    \hat{v}_{(1)}'(t)
    =\sum_{|k|<h}\left(1-\frac{|k|}{h}\right)
    \sum_{i=h+|k|+1}^{n}w(t,i-h/2)D_{i,n}D_{i-|k|,n},
\]
where $D_{i,n}=(X_{i,n}-X_{i-h,n})/\sqrt{2}$.
The choice $h=\ell$ corresponds to the so-called tight
differencing \citep{wangchan2026tight},
which is compatible only with specific kernels
when the required kernel order is greater than one.

Suppose Assumptions \ref{ass:statApprox}--\ref{ass:stability}
hold, $\mu$ is Lipschitz continuous, $h=\ell\asymp n^{2/7}$ and
$b\asymp n^{-1/7}$. For each fixed $t\in(0,1)$ and all sufficiently
large $n$, the estimator of \citet{DetteWu2019detecting} can be written as
\begin{align*}
    \hat{v}_{\textsc{dw}}(t)
    &=\sum_{j=h}^{n-h}\frac{w(t,j)}{h}
    \left(\sum_{s=1}^{h}D_{j+s,n}\right)^2 \\
    &=\sum_{|k|<h}\sum_{i=h+|k|+1}^{n}
    \left\{\frac{1}{h}\sum_{s=|k|+1}^{h}w(t,i-s)\right\}
    D_{i,n}D_{i-|k|,n} \\
    &=\sum_{|k|<h}\sum_{i=h+|k|+1}^{n}
    \left[\left(1-\frac{|k|}{h}\right)w(t,i-h/2)
    +O\left\{\frac{h}{(nb)^2}\right\}\right]
    D_{i,n}D_{i-|k|,n} \\
    &=\hat{v}_{(1)}'(t)+r_n(t),
\end{align*}
where the third equality follows from the Lipschitz continuity of $H$.
By a straightforward calculation, we can show that $\|r_n(t)\|=O\{\ell/(nb)\}$.
Hence, $\hat{v}_{(1)}'(t)$ and $\hat{v}_{\textsc{dw}}(t)$ are asymptotically equivalent in the $\mathcal{L}^2$ sense.

}

\section{Proofs of main results}
\setcounter{equation}{0}

The following lemma, proved by \cite{ZhangWu2021convergence}, will be used repeatedly in the proof. We include it here for completeness.
\begin{lemma}\label{lemma:moment_quadratic}
Suppose Assumptions \ref{ass:statApprox}--\ref{ass:stability} hold.
If $\mu(t)\equiv 0$, then for $\zeta\geq 2$,
\begin{align*}
    \left\| \sum_{i=1}^n\sum_{j=1}^n a_{i,j} \left\{ \tilde{X}_i(i/n)\tilde{X}_j(j/n) - \E  \tilde{X}_i(i/n)\tilde{X}_j(j/n)\right\} \right\|_\zeta \lesssim \sqrt{n}\mathcal{A}\left|\Theta_{0,2\zeta}^{\tilde{Z}}\right|^2,
\end{align*}
where $\mathcal{A} = \max\{ \max_{i=1,\dots,n} ( \sum_{j=1}^n a_{i,j}^2 )^{1/2},\max_{j=1,\dots,n} ( \sum_{i=1}^n a_{i,j}^2 )^{1/2} \}$.
\end{lemma}

For simplicity, consider the following modification of $\hat{v}(t)$:
\begin{align*}
\hat{v}^\sharp(t) = \sum_{|k|<\ell} K\left( \frac{k}{\ell} \right) \hat{\gamma}_k^\sharp(t), \quad \text{where} \quad
\hat{\gamma}_k^\sharp(t) = \frac{1}{nb}\sum_{i=mh+|k|+1}^n H\left( \frac{t-i/n}{b} \right)D_{i,n}D_{i-|k|,n}.
\end{align*}
Under the conditions of Theorem \ref{thm:robustness},
a straightforward calculation shows that
\[
    \sup_{t\in\mathcal{I}}\|\hat{v}(t)-\hat{v}^{\sharp}(t)\|
    =O\left(\frac{\ell}{nb}\right)
    +O\left[\frac{\ell}{nb}\left\{
        (\mathcal{C}+\mathcal{J}\mathcal{S})^2\I_{(m=0)}
        +\frac{\mathcal{S}^2\ell mh}{nb}
        +\frac{\mathcal{C}^2m^2h^2\ell}{n^2}
    \right\}\right].
\]
Similarly, under the conditions of Theorem \ref{thm:maximum_deviation}, Markov's inequality and the union bound give
\[
    \max_{t\in\mathcal{T}}
    |\hat{v}(t)-\hat{v}^{\sharp}(t)|
    =o_p\left(\sqrt{\frac{\ell}{nb\log T_n}}\right).
\]
We derive the theoretical results for $\hat{v}^{\sharp}(t)$
and, with a slight abuse of notation, write $\hat{v}^{\sharp}(t)$
as $\hat{v}(t)$ throughout the proofs.
We adopt the same convention for the other locally smoothed
estimators considered in this paper.

\subsection{Proof of Proposition \ref{prop:statApprox}}
Define the stationary approximation of $\hat{v}(t)$ as
\begin{align*}
    \breve{v}(t) &= \sum_{|k|<\ell} K\left( \frac{k}{\ell} \right) \breve{\gamma}_k(t), \\ \breve{\gamma}_k(t) &= \frac{1}{nb} \sum_{i=mh+|k|+1}^n H\left(\frac{t-i/n}{b}\right) \tilde{D}_i\left( \frac{i}{n} \right) \tilde{D}_{i-|k|}\left( \frac{i-|k|}{n} \right).
\end{align*}
Assume $m\geq1$. The proof for $m=0$ is similar and is omitted.
By Proposition \ref{lemma:stat_aaprox_for_D}, we have $\lVert \hat{v}(t) - \breve{v}(t) \rVert = O(m^2h\ell/n)$. Therefore, it suffices to prove the result for (\ref{eqt:stat_appro_v}) with $\hat{v}(t)$ replaced by $\breve{v}(t)$.
After performing some straightforward algebra,
we rewrite $\breve{v}(t)$ in a quadratic form:
\begin{align*}
    \breve{v}(t) &= \sum_{i=1}^n \sum_{i'=1}^n \underbrace{\left[ \frac{1}{nb} K\left( \frac{i-i'}{\ell} \right) H\left\{\frac{\max(i,i')/n-t}{b}\right\} \I\{\min(i,i')\geq mh+1\} \right]}_{a_n(i,i',t)} \\
    &\quad\times \tilde{D}_i\left( \frac{i}{n} \right)  \tilde{D}_{i'}\left( \frac{i'}{n} \right).
\end{align*}
Let $Y_{j-1}(t) = 2\sum_{i=1}^{j-1} a_n(i,j,t) \tilde{D}_i(i/n)$, $\tilde{Y}_{j-1}(t) = 2\sum_{i=1}^{j-1}a_n(i,j,t)\tilde{D}_i(t)$, and
\begin{align*}
     \breve{v}^\star(t)=\sum_{i=1}^n a_n(i,i,t)\tilde{D}_i(i/n)\tilde{D}_i(t)
     +\sum_{j=2}^n\tilde{D}_j(j/n)\tilde{Y}_{j-1}(t).
\end{align*}
Let $\mathcal{P}_k \cdot = \E(\cdot\mid \mathcal{F}_k) - \E(\cdot\mid \mathcal{F}_{k-1})$ be the projection operator.
Then,
\begin{align}\label{eqt:prop_projection}
    \left[ \breve{v}(t) - \E\{\breve{v}(t)\} \right] -  \left[ \breve{v}^\star(t) - \E\{\breve{v}^\star(t)\} \right]
  = \sum_{k=0}^\infty \mathcal{P}_{n-k} \{ \breve{v}(t) -  \breve{v}^\star(t)\}.
\end{align}
By Theorem 1 of \cite{wu2005nonlinear}, $\lVert \mathcal{P}_k W_{n} \rVert \leq \lVert W_{n} - W_{n,\{k\}} \rVert$ for any $W_n \in \mathcal{F}_n$.
Then by $ab-AB = a(b-B)+B(a-A)$ and Minkowski’s inequality, we have the following decomposition:
\begin{align}\label{eqt:prop_decom_1}
    &\lVert \mathcal{P}_k \{ \breve{v}(t) -  \breve{v}^\star(t)\} \rVert \nonumber \\
    &\leq \Bigg\lVert \sum_{i=1}^n a_n(i,i,t) \Bigg[ \tilde{D}_i(i/n) \left\{ \tilde{D}_i(i/n) - \tilde{D}_i(t) \right\}- \tilde{D}_{i,\{k\}}(i/n)  \nonumber \\
    &\quad \times \left\{ \tilde{D}_{i,\{k\}}(i/n) - \tilde{D}_{i,\{k\}}(t) \right\} \Bigg] \Bigg\rVert \nonumber \\
    &\quad+ \left\lVert \sum_{j=2}^n \left[ \tilde{D}_j(j/n) \left\{ Y_{j-1}(t) - \tilde{Y}_{j-1}(t) \right\} - \tilde{D}_{j,\{k\}} (j/n) \left\{ Y_{j-1,\{k\}}(t) - \tilde{Y}_{j-1,\{k\}}(t) \right\} \right] \right\rVert.
\end{align}
By H\"{o}lder's inequality, the first term in (\ref{eqt:prop_decom_1}) can be further decomposed as
\begin{align*}
    &\left\lVert \sum_{i=1}^n a_n(i,i,t) \left[ \tilde{D}_i(i/n) \left\{ \tilde{D}_i(i/n) - \tilde{D}_i(t) \right\} - \tilde{D}_{i,\{k\}} (i/n) \left\{ \tilde{D}_{i,\{k\}}(i/n) - \tilde{D}_{i,\{k\}}(t) \right\} \right] \right\rVert \\
    &\qquad \leq \left\lVert \sum_{i=1}^n a_n(i,i,t) \tilde{D}_{i,\{k\}}(i/n) \left[ \left\{ \tilde{D}_i(i/n) - \tilde{D}_i(t) \right\} - \left\{ \tilde{D}_{i,\{k\}}(i/n) - \tilde{D}_{i,\{k\}}(t) \right\} \right] \right\rVert \\
    &\qquad\qquad + \sum_{i=1}^n |a_n(i,i,t)| \left\lVert \tilde{D}_i(i/n) - \tilde{D}_{i,\{k\}}(i/n) \right\rVert_4 \cdot \lVert \tilde{D}_i(i/n) - \tilde{D}_i(t) \rVert_4 \\
    &\qquad =: I_{k,1}(t) + I_{k,2}(t).
\end{align*}
Similarly, the second term in (\ref{eqt:prop_decom_1}) can also be decomposed as
\begin{align*}
    &\left\lVert \sum_{j=2}^n \left[ \tilde{D}_j(j/n) \left\{ Y_{j-1}(t) - \tilde{Y}_{j-1}(t) \right\} - \tilde{D}_{j,\{k\}} (j/n) \left\{ Y_{j-1,\{k\}}(t) - \tilde{Y}_{j-1,\{k\}}(t) \right\} \right] \right\rVert \\
    &\qquad \leq \left\lVert \sum_{j=2}^n \tilde{D}_{j,\{k\}}(j/n) \left[ \left\{ Y_{j-1}(t) - \tilde{Y}_{j-1}(t) \right\} - \left\{ Y_{j-1,\{k\}}(t) - \tilde{Y}_{j-1,\{k\}}(t) \right\} \right] \right\rVert \\
    &\qquad\qquad+ \sum_{j=2}^n \left\lVert \tilde{D}_j(j/n) - \tilde{D}_{j,\{k\}}(j/n) \right\rVert_4 \cdot \left\lVert Y_{j-1}(t) - \tilde{Y}_{j-1}(t) \right\rVert_4 \\
    &\qquad =: I_{k,3}(t) + I_{k,4}(t).
\end{align*}
Now, we compute $I_{k,1}(t)$ to $I_{k,4}(t)$ one by one.
Recall that $\theta_{i,q}^{\tilde{D}} = \sup_{t\in[0,1]} \lVert \tilde{D}_{i}(t) - \tilde{D}_{i,\{0\}}(t) \rVert_q$ and notice that $\lVert \tilde{D}_i(t) - \tilde{D}_{i,\{k\}}(t) \rVert_q \leq \theta_{i-k,q}^{\tilde{D}}$. By Proposition \ref{lemma:stat_aaprox_for_D}, we have
$\Theta_{0,4}^{\tilde{D}} = \sum_{i=0}^\infty \theta_{i,4}^{\tilde{D}} < \infty$ and $\lVert \tilde{D}_i(i/n) - \tilde{D}_i(t) \rVert_4 = O(|i/n-t|)$.
Define the index set
$\mathcal{I}_n(t)=\{i\in\mathbb{Z}\cap[1,n]:|i/n-t|\leq b/2+\ell/n\}$.
For $i\in\mathcal{I}_n(t)$, we have $|i/n-t|=O(b)$ and
$|\mathcal{I}_n(t)|=O(nb)$. Then, we have

\begin{align*}
    I_{k,2}(t) &= \sum_{i=1}^n |a_n(i,i,t)| \left\lVert \tilde{D}_i(i/n) - \tilde{D}_{i,\{k\}}(i/n) \right\rVert_4 \cdot \lVert \tilde{D}_i(i/n) - \tilde{D}_i(t) \rVert_4 \\
    &\leq \frac{1}{nb} \sum_{i=1}^n |K(0)| \left| H\left( \frac{i/n-t}{b} \right) \right|\I(i\geq mh+1) \theta_{i-k,4}^{\tilde{D}} O(|i/n-t|) \\
    &\leq \frac{|H|_{\infty}}{nb} \sum_{i \in \mathcal{I}_n(t)} \theta_{i-k,4}^{\tilde{D}} O(b) = \sum_{i \in \mathcal{I}_n(t)} \theta_{i-k,4}^{\tilde{D}} O(n^{-1}).
\end{align*}
Therefore, we have
\begin{align}\label{eqt:prop-II-bound}
    \sum_{k = -\infty}^n I_{k,2}^2(t)
    &\leq \sum_{k = -\infty}^n \left\{ \sum_{i \in \mathcal{I}_n(t)} \theta_{i-k,4}^{\tilde{D}}  \right\}^2 O(n^{-2}) \nonumber \\
     &\leq \Theta_{0,4}^{\tilde{D}} \sum_{i \in \mathcal{I}_n(t)} \sum_{k = -\infty}^n\theta_{i-k,4}^{\tilde{D}}O(n^{-2}) \nonumber \\
    & \leq |\Theta_{0,4}^{\tilde{D}}|^2 O(nb)O(n^{-2}) = O(b/n).
\end{align}
Note that $\lVert \tilde{D}_i(t) - \tilde{D}_i(i/n) \rVert_4 = \lVert \tilde{D}_{i, \{k\} }(t) - \tilde{D}_{i, \{k\} }(i/n) \rVert_4 \leq C(|i/n-t|)$
for a large enough constant $C>0$
and
$\lVert \tilde{D}_i(t) - \tilde{D}_{i, \{k\} }(t) \rVert_4 \leq \theta_{i-k,4}^{\tilde{D}}$.
Define
$\Upsilon_q = \sum_{i=0}^\infty \min( \theta_{i,q}^{\tilde{D}}, Cb )$.
Then we have for $i \in \mathcal{I}_n(t)$ that
\begin{align}\label{proof:prop_stat_approx_upsilon}
    \lVert \{ \tilde{D}_i(t) - \tilde{D}_i(i/n) \} - \{ \tilde{D}_{i, \{k\} }(t) - \tilde{D}_{i, \{k\} }(i/n) \} \rVert_4
    & \leq
    2\min\{ \theta_{i-k,4}^{\tilde{D}},C|i/n-t|\}  \nonumber\\
    & \leq 2\min( \theta_{i-k,4}^{\tilde{D}}, Cb ).
\end{align}
Moreover, we have $\lVert \tilde{D}_{i, \{k\}}(t) \rVert_4 = \lVert \tilde{D}_i(t) \rVert_4 = O(1)$;
see (\ref{eqt:D_moment_bound}) for a proof.
Using  H\"{o}lder's inequality and (\ref{proof:prop_stat_approx_upsilon}), we have
\begin{align*}
    &I_{k,1}(t) \\
    &\quad= \left\lVert \sum_{i=1}^n a_n(i,i,t) \tilde{D}_{i,\{k\}}(i/n) \left[ \left\{ \tilde{D}_i(i/n) - \tilde{D}_i(t) \right\} - \left\{ \tilde{D}_{i,\{k\}}(i/n) - \tilde{D}_{i,\{k\}}(t) \right\} \right] \right\rVert \\
    &\quad\leq \frac{2|H|_\infty}{nb} \sum_{i \in \mathcal{I}_n(t)} \lVert \tilde{D}_{i, \{k\}}(i/n) \rVert_4 \cdot \lVert \{ \tilde{D}_i(i/n) - \tilde{D}_i(t) \} - \{ \tilde{D}_{i, \{k\} }(i/n) - \tilde{D}_{i, \{k\} }(t) \} \rVert_4  \\
    &\quad\leq \sum_{i \in \mathcal{I}_n(t)} O\left( \frac{1}{nb} \right) \min( \theta_{i-k,4}^{\tilde{D}},Cb).
\end{align*}
Therefore,
we have
\begin{align}\label{eqt:prop-I-bound}
    \sum_{k = -\infty}^n I_{k,1}^2(t)
    &\leq
    \sum_{k = -\infty}^n  O\left( \frac{1}{n^2b^2} \right) \left\{ \sum_{i \in \mathcal{I}_n(t)} \min( \theta_{i-k,4}^{\tilde{D}},Cb) \right\}^2  \nonumber \\
    &\leq
    O\left( \frac{\Upsilon_4}{n^2b^2} \right)  \sum_{i \in \mathcal{I}_n(t)} \left\{ \sum_{k = -\infty}^n  \min( \theta_{i-k,4}^{\tilde{D}},Cb) \right\}  \nonumber\\
    &\leq O\left( \frac{\Upsilon_4^2}{n^2b^2} \right)  O(nb) = O\left( \frac{\Upsilon_4^2}{nb} \right).
\end{align}
The weight $a_n(i,j,t)$ consists of the product of the kernels $K$ and $H$. Since $\ell = o(nb)$,
there are at most $O(\ell)$ non-zero elements in the summation of
$$ A(t) := \max_{i=1,\dots,n} \sum_{j=1}^n \{ a_n^2(i,j,t) + a_n^2(j,i,t) \}.$$
By Lemma A1 of \cite{ZhangWu2011testing}, we have
\begin{align*}
    \left\lVert Y_{j-1}(t) - \tilde{Y}_{j-1}(t) \right\rVert_4
    & = \left\lVert 2\sum_{i=1}^{j-1} a_n(i,j,t)\{ \tilde{D}_i(i/n) - \tilde{D}_i(t) \} \right\rVert_4 \\
    &\lesssim A^{1/2}(t) \sum_{i=0}^{\infty} \min( \theta_{i,4}^{\tilde{D}},Cb) = O\left( \frac{\sqrt{\ell} \Upsilon_4}{nb} \right)
\end{align*}
for $j \in \mathcal{I}_n(t)$.

Otherwise, $\left\lVert Y_{j-1}(t) - \tilde{Y}_{j-1}(t) \right\rVert_4 = 0$ since $H(t) = 0$ for $t \notin (-1/2,1/2)$ implies that there are at most $O(nb)$ non-zero elements in the outer summation of $\sum_{i,j=1}^n a_n(i,j,t)$.
Therefore, the preceding displayed equation implies
\begin{align*}
    I_{k,4}(t) &= \sum_{j=2}^n \left\lVert \tilde{D}_j(j/n) - \tilde{D}_{j,\{k\}}(j/n) \right\rVert_4 \cdot \left\lVert Y_{j-1}(t) - \tilde{Y}_{j-1}(t) \right\rVert_4 \\
    &\leq \sum_{j \in \mathcal{I}_n(t)} \theta_{j-k,4}^{\tilde{D}} O\left( \frac{\sqrt{\ell} \Upsilon_4}{nb} \right)
\end{align*}
and hence
\begin{align}\label{eqt:prop-IIII-bound}
    \sum_{k=-\infty}^n I_{k,4}^2(t)  &\leq \sum_{k=-\infty}^n O\left( \frac{\ell \Upsilon_4^2 }{n^2b^2} \right) \left\{ \sum_{j \in \mathcal{I}_n(t)} \theta_{j-k,4}^{\tilde{D}} \right\}^2 \leq O\left( \frac{\ell \Upsilon_4^2 }{n^2b^2} \right)O(nb) = O\left( \frac{\ell \Upsilon_4^2}{nb} \right).
\end{align}
To handle $I_{k,3}(t)$, we first swap the order of summations:
\begin{align*}
    &I_{k,3}(t) \\
    &\quad= \left\lVert \sum_{j=2}^n \tilde{D}_{j,\{k\}} (j/n) \left[ \left\{ Y_{j-1}(t) - \tilde{Y}_{j-1}(t) \right\} - \left\{ Y_{j-1,\{k\}}(t) - \tilde{Y}_{j-1,\{k\}}(t) \right\} \right] \right\rVert \\
    &\quad= \left\lVert 2 \sum_{i=1}^{n-1} \left\{ \tilde{D}_i(i/n) - \tilde{D}_i(t) - \tilde{D}_{i,\{k\}}(i/n) + \tilde{D}_{i,\{k\}}(t) \right\} \sum_{j=i+1}^n a_n(i,j,t)\tilde{D}_{j,\{k\}}(j/n) \right\rVert.
\end{align*}
Recall that $\ell = o(nb)$.
There are at most $O(\ell)$ non-zero elements in the summation of
$A(t) := \max_{i=1,\dots,n} \sum_{j=1}^n \{ a_n^2(i,j,t) + a_n^2(j,i,t) \}$ and there are at most $O(nb)$ non-zero elements in the outer summation of $\sum_{i=1}^n \sum_{j=1}^n a_n(i,j,t)$.
Using H\"{o}lder's inequality and Lemma A1 of \cite{ZhangWu2011testing}, we have
\begin{align*}
    &I_{k,3}(t) \\
    &\quad\leq 2\sum_{i=1}^{n-1} \left\lVert \Tilde{D}_i(i/n) - \tilde{D}_i(t) - \tilde{D}_{i,\{k\}}(i/n) + \tilde{D}_{i,\{k\}}(t)  \right\rVert_4 \cdot \left\lVert \sum_{j=i+1}^n a_n(i,j,t)\tilde{D}_{j,\{k\}}(j/n) \right\rVert_4 \\
    &\quad\leq \sum_{i \in \mathcal{I}_n(t)} \min(\theta_{i-k,4}^{\tilde{D}},Cb) O\{ A^{1/2}(t) \}  \\
    &\quad\leq O\left( \frac{\ell^{1/2}}{nb} \right) \sum_{i \in \mathcal{I}_n(t)} \min(\theta_{i-k,4}^{\tilde{D}},Cb).
\end{align*}
Therefore, we have
\begin{align}\label{eqt:prop-III-bound}
    \sum_{k = -\infty}^n I_{k,3}^2(t)
    &\leq
    \sum_{k = -\infty}^n O\left( \frac{\ell}{n^2b^2} \right)  \left\{ \sum_{i \in \mathcal{I}_n(t)} \min(\theta_{i-k,4}^{\tilde{D}},Cb) \right\}^2  \nonumber \\
    &\leq O\left( \frac{\Upsilon_4\ell}{n^2b^2} \right)   \sum_{i \in \mathcal{I}_n(t)} \left\{ \sum_{k = -\infty}^n \min(\theta_{i-k,4}^{\tilde{D}},Cb) \right\} =
    O\left( \frac{\Upsilon_4^2\ell}{nb} \right).
\end{align}

It remains to show that $\Upsilon_4 = o(1)$.
Let $M=\lfloor 1/b^{\alpha}\rfloor$ for some $\alpha\in(0,1)$.
As in the proof of Proposition \ref{lemma:stat_aaprox_for_D}(ii),
$\theta_{i,4}^{\tilde{D}}\leq\sum_{j=0}^{m}|d_j|\theta_{i-jh,4}^{\tilde{Z}}$,
where $\theta_{l,4}^{\tilde{Z}}=0$ for $l<0$. Hence, by $|d_j|\leq1$,
\begin{align*}
    \Upsilon_4
    &\leq\sum_{j=0}^{m}\sum_{i=jh}^{\infty}
    \min(\theta_{i-jh,4}^{\tilde{Z}},Cb)
    =(m+1)\sum_{i=0}^{\infty}\min(\theta_{i,4}^{\tilde{Z}},Cb)\\
    &\leq(m+1)\left(\sum_{i=0}^{M-1}Cb
    +\sum_{i=M}^{\infty}\theta_{i,4}^{\tilde{Z}}\right)\\
    &\leq(m+1)\left(Cb^{1-\alpha}
    +\sum_{i=M}^{\infty}\theta_{i,4}^{\tilde{Z}}\right)\to0,
\end{align*}
where the last step follows from $M\to\infty$ and
$\Theta_{0,4}^{\tilde{Z}}<\infty$ by Assumption \ref{ass:stability}.

Putting (\ref{eqt:prop-II-bound}),
(\ref{eqt:prop-I-bound}),
(\ref{eqt:prop-IIII-bound}) and
(\ref{eqt:prop-III-bound})
into \eqref{eqt:prop_decom_1} and using \eqref{eqt:prop_projection}
and the Cauchy--Schwarz inequality,
we have
\begin{align*}
    &\lVert \left[ \breve{v}(t) - \E\{\breve{v}(t)\} \right] -  \left[ \breve{v}^\star(t) - \E\{\breve{v}^\star(t)\} \right]  \rVert^2 \\
    &\quad\leq
    \sum_{k=-\infty}^n\left\{\sum_{j=1}^4 I_{k,j}(t)\right\}^2
    \leq 4\sum_{j=1}^4\sum_{k=-\infty}^n I_{k,j}^2(t) \\
    &\quad= o\left( \frac{1}{nb} \right) + O\left( \frac{b}{n} \right) + o\left(  \frac{\ell }{nb} \right) + o\left( \frac{\ell}{nb} \right)
    = o\left( \frac{\ell}{nb} \right).
\end{align*}
Similarly, uniformly for $t\in\mathcal{I}$, we have
\begin{align*}
    \lVert [\tilde{v}(t) -\E\{\tilde{v}(t)\} ] - [\breve{v}^\star(t) - \E\{\breve{v}^\star(t)\}]  \rVert^2 = o\left( \frac{\ell}{nb} \right).
\end{align*}

\subsection{Proof of Theorem \ref{thm:bias_var}}
Since $\mu(t)\equiv 0$, we have $X_{i,n} = Z_{i,n}$.
Define the differencing kernel \citep{chan2022optimal} as
\begin{align*}
    K_{\diff}(t)
    =
    \sum_{s = \lceil -(1+t) / \lambda \rceil}^{\lfloor (1 - t) / \lambda \rfloor} \delta_{|s|} K(t + \lambda s),
    \quad
    t \in \mathbb{R},
\end{align*}
where $\lambda=h/\ell=2$ and $\delta_s=0$ for $|s|>m$.
The differencing kernel representation of $\hat{v}(t)$ is defined as
\begin{align}\label{eqt:diff_repre}
    \hat{v}_{\diff}^{(ZZ)}(t) = \sum_{|k| \leq mh+\ell} K_{\diff}(k/\ell) \left\{ \frac{1}{nb} \sum_{i=|k|+1}^{n} H\left(\frac{t-i/n}{b}\right) Z_{i,n} Z_{i-|k|,n} \right\}.
\end{align}
By Proposition \ref{lemma:diff_kernel_approx} {and \eqref{eqt:diff-kernel-centering}},
we have
\begin{align}\label{eqt:T1_1}
    \left| \E \left\{ \hat{v}(t) \right\} -\E \left\{ \hat{v}_{\diff}^{(ZZ)}(t) \right\} \right|
    \leq
    \left\lVert \hat{v}(t)-\hat{v}_{\diff}^{(ZZ)}(t) \right\rVert
    =
    O\left( \frac{\ell}{nb} \right)
\end{align}
for $t \in \mathcal{I}$.
By H\"older inequality and Assumption~\ref{ass:statApprox},
we obtain
\begin{align}\label{proof:v_diff_mean}
    \E\left\{ \hat{v}_{\diff}^{(ZZ)}(t) \right\}
    &= \sum_{|k| \leq mh+\ell} K_{\diff}\left( \frac{k}{\ell} \right) \left\{ \frac{1}{nb}  \sum_{i=|k|+1}^{n} H\left(\frac{t-i/n}{b}\right) \E(Z_{i,n}Z_{i-|k|,n}) \right\} \nonumber \\
    &= \sum_{|k| \leq mh+\ell} K_{\diff}\left( \frac{k}{\ell} \right) \Bigg( \frac{1}{nb} \sum_{i=|k|+1}^{n} H\left(\frac{t-i/n}{b}\right) \nonumber \\
    &\quad\times\left[ \E\left\{ \tilde{Z}_{i}\left( i/n \right)\tilde{Z}_{i-|k|}\left( i/n \right) \right\} + O\{(1+|k|)/n\} \right] \Bigg)  \nonumber \\
    &= \sum_{|k| \leq mh+\ell} K_{\diff}\left( \frac{k}{\ell} \right) \left\{ \frac{1}{nb} \sum_{i=|k|+1}^{n} H\left(\frac{i/n-t}{b}\right) \gamma_{k}(i/n) \right\}+ O \left( \frac{\ell^2}{n} \right).
\end{align}
{By Assumption \ref{ass:smoothness_gamme},
$\sup_{k\in\mathbb{Z}}|k|\sup_{t\in[0,1]}|\gamma_k(t)|<\infty$.
Hence, by the Riemann sum approximation, uniformly for $t\in\mathcal{I}$,
\begin{align*}
    \frac{1}{nb}\sum_{i=|k|+1}^n H\left(\frac{t-i/n}{b}\right)\gamma_k(i/n)
    &=\frac{1}{nb}\sum_{i=1}^n H\left(\frac{t-i/n}{b}\right)\gamma_k(i/n)
    +O\left(\frac{1}{nb}\right)\\
    &=\int_{-1/2}^{1/2}H(y)\gamma_k(t+yb)\dd y+O\left(\frac{1}{nb}\right).
\end{align*}}
{
Now, we apply Taylor expansion on $\gamma_{k}(t+yb)$ at $t$ to obtain
\begin{align}\label{eqt:gamma_talyor_expansion}
    {\frac{1}{nb}\sum_{i=|k|+1}^n H\left(\frac{t-i/n}{b}\right)} \gamma_{k}(i/n)
    &=
    \int_{-1/2}^{1/2} H(y) \left\{ \sum_{j=0}^r \frac{(by)^j}{j!}\gamma_{k}^{(j)}(t) + o(b^r) \right\} \mbox{d}y + O \left( \frac{1}{nb} \right) \nonumber \\
    &=
    \gamma_{k}(t) + \frac{b^r\gamma_{k}^{(r)}(t)}{r!} \int_{-1/2}^{1/2} y^r H(y) \mbox{d}y + o(b^r)  + O \left( \frac{1}{nb} \right),
\end{align}
where the last equality follows because $\sigma_j=\int_{-1/2}^{1/2}y^jH(y)\,\dd y=0$ for $j=1,\ldots,r-1$ when $H\in\mathcal{H}_r$.
}
Therefore,
the bias of $\hat{v}_{\diff}^{(ZZ)}(t)$ is given by
\begin{align}\label{thm:v_diff_bias}
    \E\left\{ \hat{v}_{\diff}^{(ZZ)}(t) \right\} - v(t)
    &=
    \left\{ \sum_{|k| \leq mh+\ell} K_{\diff}\left( \frac{k}{\ell} \right) \gamma_{k}(t) - \sum_{k \in \mathbb{Z}} \gamma_{k}(t) \right\}  + O \left( \frac{\ell}{nb}+\frac{\ell^2}{n} \right) \nonumber \\
    &\quad+
    \frac{b^r}{r!} \int_{-1/2}^{1/2} y^r H(y) \mbox{d}y \left\{  \sum_{|k| \leq mh+\ell} K_{\diff}\left( \frac{k}{\ell} \right) \gamma_{k}^{(r)}(t) \right\} + R,
\end{align}
{where, by Taylor expansion and Assumption \ref{ass:smoothness_gamme},
the remainder $R$ satisfies $\sup_{t\in\mathcal{I}}|R|=o(b^r)$.}
By Theorem 5.1 of \cite{chan2022optimal}, we have
\begin{align*}
     \sum_{|k| \leq mh+\ell} K_{\diff}\left( \frac{k}{\ell} \right) \gamma_{k}(t) - \sum_{k \in \mathbb{Z}} \gamma_{k}(t)
     =
     \frac{B v_{q}(t)}{\ell^{q}} + o(1/\ell^{q}).
\end{align*}
Similarly,
if $u^{(r)}_q(t)= \sum_{k \in \mathbb{Z}} |k|^q |\gamma^{(r)}_k(t)| < \infty$,
then
\begin{align*}
    \sum_{|k| \leq mh+\ell} K_{\diff}\left( \frac{k}{\ell} \right) \gamma_{k}^{(r)}(t)
    &=
    \sum_{k \in \mathbb{Z}} \gamma_{k}^{(r)}(t) + \sum_{|k| \leq mh+\ell} K_{\diff}\left( \frac{k}{\ell} \right) \gamma_{k}^{(r)}(t) - \sum_{k \in \mathbb{Z}} \gamma_{k}^{(r)}(t) \\
    &=
    \sum_{k \in \mathbb{Z}} \gamma_{k}^{(r)}(t) + \frac{B v^{(r)}_{q}(t)}{\ell^{q}} + o(1/\ell^{q}) \\
    &= \sum_{k \in \mathbb{Z}} \gamma_{k}^{(r)}(t) + O(1/\ell^q).
\end{align*}
Therefore,
(\ref{thm:v_diff_bias}) can be simplified to
\begin{align}\label{thm:v_diff_bias_2}
    &\E\left\{ \hat{v}_{\diff}^{(ZZ)}(t) \right\} - v(t) \nonumber \\
    &\quad=
    \frac{B v_{q}(t)}{\ell^{q}} + \frac{b^r v^{(r)}(t)}{r!} \int_{-1/2}^{1/2} y^r H(y) \mbox{d}y + o(1/\ell^{q}) + o(b^r) + O\left( \frac{\ell}{nb}+\frac{\ell^2}{n} \right).
\end{align}
In view of (\ref{eqt:T1_1}) and (\ref{thm:v_diff_bias_2}),
the bias of $\hat{v}(t)$ is given by
\begin{align}\label{eqt:bias_v}
    \Bias\{\hat{v}(t)\}
    & =
    \E\left\{ \hat{v}_{\diff}^{(ZZ)}(t) \right\} - v(t) + \left[ \E\left\{\hat{v}(t) \right\} -  \E\{\hat{v}_{\diff}^{(ZZ)}(t)\} \right] \nonumber \\
    & =
   \frac{B v_{q}(t)}{\ell^{q}} + \frac{b^r v^{(r)}(t)}{r!} \int_{-1/2}^{1/2} y^r H(y) \mbox{d}y + o(b^r) + o\left( \frac{1}{\ell^q} \right) + O\left( \frac{\ell}{nb}+\frac{\ell^2}{n} \right).
\end{align}

{Upon checking the remainder terms in \eqref{thm:v_diff_bias_2}
and using Assumption \ref{ass:smoothness_gamme} with $j=0,r$,
we find that \eqref{eqt:bias_v} holds uniformly for $t\in\mathcal{I}$.}

Next we compute the variance.
By Lemma \ref{lemma:var_stat_appro},
we have
\begin{align*}
    \lVert \tilde{v}(t) - \E\left\{ \tilde{v}(t) \right\} \rVert^2
    &=
    \Var{\{\tilde{v}(t)\}}
    =
    \frac{2\ell v^2(t)\lambda_K\lambda_H\Delta_m}{nb} + o\left( \frac{\ell}{nb} \right)
\end{align*}
{uniformly for $t\in\mathcal{I}$.
By the reverse triangle inequality and Proposition \ref{prop:statApprox},
uniformly for $t\in\mathcal{I}$, we have
\begin{align}\label{proof:stat_approx_se}
    &\left|\left\|\hat{v}(t)-\E\{\hat{v}(t)\}\right\|
    -\left\|\tilde{v}(t)-\E\{\tilde{v}(t)\}\right\|\right|\nonumber\\
    &\quad\leq\left\|[\hat{v}(t)-\E\{\hat{v}(t)\}]
    -[\tilde{v}(t)-\E\{\tilde{v}(t)\}]\right\|\nonumber\\
    &\quad=O\left(\frac{\ell^2}{n}\right)+o\left(\sqrt{\frac{\ell}{nb}}\right).
\end{align}
Since $\ell^3b/n\to0$, we have
$\ell^2/n=\sqrt{\ell/(nb)}\sqrt{\ell^3b/n}=o\{\sqrt{\ell/(nb)}\}$.
Hence, by \eqref{proof:stat_approx_se} and Lemma \ref{lemma:var_stat_appro},
uniformly for $t\in\mathcal{I}$, we obtain
\begin{align*}
    \Var\{\hat{v}(t)\}
    &=\left\|\hat{v}(t)-\E\{\hat{v}(t)\}\right\|^2\\
    &=\left[\left\|\tilde{v}(t)-\E\{\tilde{v}(t)\}\right\|
    +o\left(\sqrt{\frac{\ell}{nb}}\right)\right]^2\\
    &=\Var\{\tilde{v}(t)\}+o\left(\frac{\ell}{nb}\right)
    =\frac{2\ell\lambda_K\lambda_H\Delta_m v^2(t)}{nb}
    +o\left(\frac{\ell}{nb}\right).
\end{align*}}

It remains to show the uniform rate of convergence.
By Minkowski’s inequality, we have
\begin{align*}
    \left\lVert \sup_{t\in\mathcal{I}} | \hat{v}(t) - v(t)| \right\rVert \leq \left\lVert \sup_{t \in \mathcal{I}} \left| \hat{v}(t) - \E\{ \hat{v}(t) \} \right| \right\rVert + \sup_{t\in\mathcal{I}} \left| \E\{ \hat{v}(t) \} - v(t)  \right|.
\end{align*}
By Lemma \ref{lemma:uniform}, we have
\begin{align*}
    \left\lVert \sup_{t \in \mathcal{I}} \left| \hat{v}(t) - \E\{ \hat{v}(t) \} \right| \right\rVert = O\left( \frac{\ell}{nb^2} \right)^{1/2}.
\end{align*}
{By \eqref{eqt:bias_v} and $\ell^3 b/n\to0$, uniformly for
$t\in\mathcal{I}$, we have
\[
    |\E\{\hat{v}(t)\}-v(t)|
    =O\left(\ell^{-q}+b^r+\frac{\ell}{nb}+\frac{\ell^2}{n}\right)
    =O\left(\ell^{-q}+b^r+\sqrt{\frac{\ell}{nb^2}}\right).
\]
Hence, the result follows.}

\subsection{Proof of Theorem \ref{thm:robustness}}
In this proof, we do not assume $\mu(t) \equiv 0$.
Let $\bar{\mu}_n = \sum_{i=1}^n \mu_i/n$.
Recall $D_{i,n}=D_{i,n}^{(\mu)}+D_{i,n}^{(Z)}$, where
\[
 D_{i,n}^{(\mu)}=\sum_{j=0}^m d_j(\mu_{i-jh}-\bar{\mu}_n),
 \quad \text{and} \quad
 D_{i,n}^{(Z)}=\sum_{j=0}^m d_j(Z_{i-jh,n}-\bar{Z}_n).
\]
Now, we expand $D_{i,n} D_{j,n}$ as
\begin{align*}
    D_{i,n} D_{j,n}
    =
    D_{i,n}^{(\mu)} D_{j,n}^{(\mu)} +  D_{i,n}^{(\mu)} D_{j,n}^{(Z)} + D_{i,n}^{(Z)} D_{j,n}^{(\mu)} + D_{i,n}^{(Z)} D_{j,n}^{(Z)}.
\end{align*}
Therefore, we can rewrite $\hat{v}(t)=\hat{v}^{(\mu \mu)}(t)+\hat{v}^{(\mu Z)}(t)+\hat{v}^{(Z \mu)}(t)+ \hat{v}^{(Z Z)}(t)$,
where
\begin{align}\label{proof:thm_robust_1}
    \hat{v}^{(\alpha_1\alpha_2)}(t) =  \frac{1}{nb} \sum_{|k|<\ell} K\left(\frac{k}{\ell}\right) \sum_{i=mh+|k|+1}^n H\left(\frac{i/n-t}{b}\right) D_{i,n}^{(\alpha_1)}D_{i-|k|,n}^{(\alpha_2)}, \qquad \alpha_1,\alpha_2 \in \{Z,\mu\}.
\end{align}

We first compute the bias.
Note that $\E\{\hat{v}^{(\mu Z)}(t)\} = \E\{\hat{v}^{(Z \mu)}(t)\} =0$ since $\E(Z_{i,n}) = 0$, and $\E\{\hat{v}^{(\mu \mu)}(t)\} = \hat{v}^{(\mu \mu)}(t)$ since it is non-stochastic.
Recall that $\Bias_{\mu}\{\hat{v}(t)\} = \E\{\hat{v}(t)\} - v(t) $ and $\Bias_{0}\{\hat{v}(t)\} = \E\{\hat{v}^{(ZZ)}(t)\} - v(t)$.
By Lemma \ref{lemma:order_of_mean},
the bias is given by
\begin{align*}
    \Bias_\mu\{\hat{v}(t)\}
    &=
    \left[ \E\{\hat{v}^{(ZZ)}(t)\} - v(t) \right] + \E\{\hat{v}^{(\mu Z)}(t)\} + \E\{\hat{v}^{(Z \mu)}(t)\} + \hat{v}^{(\mu\mu)}(t) \\
    &=
    \Bias_0\{\hat{v}(t)\} +    \left[\kappa\ell\vartheta_b(t)
    +
    O\left\{
    (\mathcal{C}+\mathcal{S}\mathcal{J})^2
    \left(
    1+\frac{\ell^2}{nb}
    \right)
    \right\}\right]\I{(m=0)} \\
    &\quad+ O\left( \frac{\mathcal{S}^2\ell mh}{nb} \right) + O\left( \frac{\mathcal{C}^2\ell m^2 h^2}{n^2} \right).
\end{align*}

For the variance,
recall that $\Var_0\{\hat{v}(t)\} = \Var\{\hat{v}^{(ZZ)}(t)\}$ and $\hat{v}^{(\mu\mu)}(t) - \E\{\hat{v}^{(\mu\mu)}(t)\}=0$.
Then,
by Lemma \ref{lemma:order_of_var} and Minkowski’s inequality,
we have
\begin{align*}
    \Var_\mu^{1/2} \{\hat{v}(t)\}
    &=
    \lVert \hat{v}(t) - \E_\mu\{\hat{v}(t)\} \rVert \\
    &\leq
    \lVert \hat{v}^{(ZZ)}(t) - \E\{\hat{v}^{(ZZ)}(t)\} \rVert + \lVert \hat{v}^{(\mu Z)}(t) - \E\{\hat{v}^{(\mu Z)}(t)\} \rVert \\
    &\quad+  \lVert\hat{v}^{(Z\mu)}(t) - \E\{\hat{v}^{(Z\mu)}(t)\} \rVert \\
    &=
    \Var_0^{1/2} \{\hat{v}(t)\} +
    O\left\{ \frac{\ell}{\sqrt{(nb)}} (\mathcal{C} + \mathcal{J}\mathcal{S}) \right\}\I{(m=0)} \\
    &\quad+ O\left[ \frac{\ell}{\sqrt{(nb)}} \left\{ \frac{\mathcal{C}mh}{n} + \mathcal{S}\left(\frac{mh}{nb}\right)^{1/2} \right\} \right].
\end{align*}
The lower bound can be similarly obtained by the reverse triangle inequality.
After carefully analyzing the remainder terms, we conclude that the above results hold uniformly over $t \in \mathcal{I}$.

\subsection{Proof of Corollary \ref{coro:optimal_bw}}\label{sec:coro_optimal_bw}
To derive the optimal $\ell$ and $b$,
we balance the squared bias and variance.
This gives $\ell \asymp n^{r/(2qr+r+q)}$ and $b \asymp n^{-q/(2qr+r+q)}$.
Let $\ell\sim\phi_1 n^{r/(2qr+r+q)}$ and $b\sim\phi_2 n^{-q/(2qr+r+q)}$.
Substituting these bandwidths into the mean integrated squared error gives
\begin{align*}
    \frac{n^{2rq/(2rq+r+q)} \MISE_{\mathcal{I}}(\hat{v})}{\int_0^1 v^2(t) \dd t}
    &\to
    \frac{B^2S_{2qr}}{\phi_1^{2q}} + \frac{2B\phi_2^r S_{1qr}\sigma_r}{r!\,\phi_1^q} + \frac{\phi_2^{2r} S_{0qr}\sigma_r^2}{(r!)^2} + \frac{2\lambda_K\lambda_H\Delta_m\phi_1}{\phi_2} \\
    &\equiv g_{q,r}(\phi_1,\phi_2).
\end{align*}
Since $R_{2qr}>0$ and $B\sigma_r\neq0$,
minimizing $g_{q,r}(\phi_1,\phi_2)$ with respect to $\phi_1$ and $\phi_2$ yields that
$\phi_1 = R_{qr}^{1/q} \phi_2^{-r/q}$,
where
\begin{align*}
    \phi_2
    =
    \left( \frac{
    2qB^2R_{qr}^{-2}S_{2qr}
    +
    2qBR_{qr}^{-1}
    S_{1qr}\sigma_{r}/r!
    }{
    2R_{qr}^{1/q}\lambda_K\lambda_H\Delta_m
    }\right)^{-q/(2qr+r+q)}.
\end{align*}
Substituting the optimal $\phi_1$ and $\phi_2$ into $g_{q,r}$ and simplifying yields
the optimal mean integrated squared error.

{
\subsection{Proof of Theorem \ref{thm:bias_var_CK}}

Recall that
\[
    \hat{v}(t)
    =\hat{v}(t;\mathbb{X}_n,K,H,\ell,b,\mathbb{d}_m) \quad \text{and} \quad \hat{v}_{p}^{(g)}(t)
= \hat{v}_{p}^{(g)}(t;\mathbb{X}_n,K,\bar{H}^{(g)},\ell,b,\mathbb{d}_m).
\]
Let $\ell^{\circ}=\ell^{1/2}$ and $b^{\circ}=b^{1/2}$. For notational simplicity, we write
\begin{align*}
    \bar{v}_q(t)
    &=\hat{v}_q^{(0)}(t;\mathbb{X}_n,K,H,\ell^{\circ},b,\mathbb{d}_m),\\
    \bar{v}^{(r)}(t)
    &=\hat{v}_0^{(r)}(t;\mathbb{X}_n,K,\bar{H}^{(r)},\ell,b^{\circ},\mathbb{d}_m),\\
    \bar{v}_q^{(r)}(t)
    &=\hat{v}_q^{(r)}(t;\mathbb{X}_n,K,\bar{H}^{(r)},\ell^{\circ},b^{\circ},\mathbb{d}_m),
\end{align*}
where with a slight abuse of notation, all three estimators use the same difference statistic $D_{i,n}$ with lag $h=2\ell$.
Hence, expanding the kernels in \eqref{eqt:convK} and \eqref{eqt:convH} gives
\begin{align}\label{proof:CK_expansion}
    \hat{v}_{\CK}(t)
    =a_n\hat{v}(t)
     -\frac{B}{\ell^q}\bar{v}_q(t)
     -\frac{b^r\sigma_r}{r!}\bar{v}^{(r)}(t)
     +R_n(t),
\end{align}
where $a_n=1+\ell^{-q}+b^r/r!$ and
\[
    R_n(t)=\frac{b^r}{r!\ell^q}
    \{\hat{v}(t)-B\bar{v}_q(t)-\sigma_r\bar{v}^{(r)}(t)
                  +B\sigma_r\bar{v}_q^{(r)}(t)\}.
\]

Suppose $\mu(t)\equiv 0$. We shall derive the bias and variance of each of the three estimators $\bar{v}_q(t)$, $\bar{v}^{(r)}(t)$, and $\bar{v}_q^{(r)}(t)$ one by one by modifying the proof of Corollary \ref{coro:v_p_theory}.
We first compute the $\E_0\{\bar{v}_q(t)\}$.
As in the proof of Corollary \ref{coro:v_p_theory}, take $(p,g)=(q,0)$
and use the bandwidths $(\ell^{\circ},b)$ with $h=2\ell$. By a straightforward modification of \eqref{proof:v_diff_mean} and
\eqref{eqt:gamma_talyor_expansion}, we obtain
\begin{align*}
    \frac{\E_0\{\bar{v}_q(t)\}}{\ell^q}
    &=
    \frac{1}{\ell^q}\sum_{k\in\mathbb{Z}}
    |k|^q K(k/\ell^{\circ})
    \sum_{s=-m}^{m}\delta_s\gamma_{k-sh}(t)
    +o(\ell^{-q})
    +O\left(\frac{\ell}{nb}+\frac{\ell^2}{n}\right) \\
    &=
    \frac{1}{\ell^q}\sum_{k\in\mathbb{Z}}\sum_{s=-m}^{m}
    \delta_s |k+sh|^q K\left(\frac{k+sh}{\ell^{\circ}}\right)
    \gamma_k(t)
    +o(\ell^{-q})
    +O\left(\frac{\ell}{nb}+\frac{\ell^2}{n}\right).
\end{align*}
For $s\neq0$ and $|k+sh|<\ell^{\circ}$, we have
$|k|\geq 2\ell-\ell^{\circ}\geq\ell$. Hence,
\begin{align*}
    &\frac{1}{\ell^q}\left|
    \sum_{k\in\mathbb{Z}}\sum_{s=-m}^{m}\delta_s
    \bigl(|k+sh|^q-|k|^q\bigr)
    K\left(\frac{k+sh}{\ell^{\circ}}\right)\gamma_k(t)
    \right| \\
    &\quad\leq
    \frac{O(1)}{\ell^q}\sum_{|k|\geq\ell}|k|^q|\gamma_k(t)|
    =o(\ell^{-q}),
\end{align*}
where the last equality follows since
$\sum_{k\in\mathbb{Z}}|k|^q\sup_{t\in(0,1)}|\gamma_k(t)|<\infty$
by Assumption \ref{ass:smoothness_gamme} with $j=0$. Thus, by the definition
of $K_{\diff}$ with $\lambda=h/\ell^{\circ}$, we have
\begin{align}\label{proof:CK_vq_consistency_0}
    \frac{\E_0\{\bar{v}_q(t)\}}{\ell^q}
    &=
    \frac{1}{\ell^q}\sum_{k\in\mathbb{Z}}\sum_{s=-m}^{m}
    \delta_s\bigl\{|k|^q+\bigl(|k+sh|^q-|k|^q\bigr)\bigr\}
    K\left(\frac{k+sh}{\ell^{\circ}}\right)\gamma_k(t) \nonumber \\
    &\quad
    +o(\ell^{-q})
    +O\left(\frac{\ell}{nb}+\frac{\ell^2}{n}\right)
    \nonumber\\
    &=
    \frac{1}{\ell^q}\sum_{k\in\mathbb{Z}}
    |k|^q K_{\diff}(k/\ell^{\circ})\gamma_k(t)
    +o(\ell^{-q})
    +O\left(\frac{\ell}{nb}+\frac{\ell^2}{n}\right)
    \nonumber\\
    &=
    \frac{v_q(t)}{\ell^q}
    +\frac{1}{\ell^q}\sum_{k\in\mathbb{Z}}
    |k|^q\{K_{\diff}(k/\ell^{\circ})-1\}\gamma_k(t)
    +o(\ell^{-q})
    +O\left(\frac{\ell}{nb}+\frac{\ell^2}{n}\right).
\end{align}
For each fixed $k\in\mathbb{Z}$, since $\ell^{\circ}\to\infty$,
$h/\ell^{\circ}\to\infty$, and $K$ is supported on $[-1,1]$, we have
\[
    K_{\diff}(k/\ell^{\circ})
    =\sum_{s=-m}^{m}\delta_s
      K\left(\frac{k+sh}{\ell^{\circ}}\right)
    \to \delta_0 K(0)=1.
\]
Moreover,
\begin{align*}
    |k|^q\left|K_{\diff}(k/\ell^{\circ})-1\right||\gamma_k(t)|
    &\leq
    \left(1+\sum_{s=-m}^{m}|\delta_s|\sup_{x\in\mathbb{R}}|K(x)|\right)
    |k|^q|\gamma_k(t)|.
\end{align*}
Since $\sum_{k\in\mathbb{Z}}|k|^q|\gamma_k(t)|<\infty$ by
Assumption \ref{ass:smoothness_gamme} with $j=0$, the
dominated convergence theorem gives
\begin{align}\label{proof:CK_vq_consistency_1}
    \left| \sum_{k\in\mathbb{Z}}
    |k|^q\{K_{\diff}(k/\ell^{\circ})-1\}\gamma_k(t) \right| \leq
    \sum_{k\in\mathbb{Z}}
    |k|^q\left|K_{\diff}(k/\ell^{\circ})-1\right||\gamma_k(t)|
    \to 0.
\end{align}
Combining \eqref{proof:CK_vq_consistency_0} and
\eqref{proof:CK_vq_consistency_1}, we obtain
\begin{align}\label{proof:CK_vq_consistency}
    \frac{\E_0\{\bar{v}_q(t)\}}{\ell^q}
    =\frac{v_q(t)}{\ell^q}
    +o(\ell^{-q})
    +O\left(\frac{\ell}{nb}+\frac{\ell^2}{n}\right).
\end{align}

We next compute $\E_0\{\bar{v}^{(r)}(t)\}$.
Similarly, we take $(p,g)=(0,r)$ and use the bandwidths $(\ell,b^{\circ})$
with $h=2\ell$. As in \eqref{proof:v_diff_mean} and the proof of
Corollary \ref{coro:v_p_theory}, we obtain
\begin{align}\label{proof:CK_vr_consistency_0}
    b^r\E_0\{\bar{v}^{(r)}(t)\}
    &=
    \left(\frac{b}{b^{\circ}}\right)^r
    \sum_{|k|\leq mh+\ell} K_{\diff}(k/\ell)
    \int_{-1/2}^{1/2}
    \bar{H}^{(r)}(u)\gamma_k(t-b^{\circ}u) \dd u \nonumber\\
    &\quad+
    O\left\{\frac{b^r\ell}{n(b^{\circ})^{r+1}}\right\}
    +O\left\{\left(\frac{b}{b^{\circ}}\right)^r
    \frac{\ell^2}{n}\right\} \nonumber\\
    &=
    \left(\frac{b}{b^{\circ}}\right)^r
    \sum_{|k|\leq mh+\ell} K_{\diff}(k/\ell)
    \int_{-1/2}^{1/2}
    \bar{H}^{(r)}(u)\gamma_k(t-b^{\circ}u) \dd u
    +O\left(\frac{\ell}{nb}+\frac{\ell^2}{n}\right),
\end{align}
where the last equality follows from $b^{\circ}=b^{1/2}$.
By assumption,
$\bar{H}^{(j)}(\pm1/2)=0$ for $0\leq j<r$ and $\int_{-1/2}^{1/2}\bar{H}(u)\,\dd u=1$.
Integrating by parts $r$ times gives
\[
    \int_{-1/2}^{1/2}u^j \bar{H}^{(r)}(u) \dd u
    =
    \begin{cases}
        0, & 0\leq j<r,\\
        (-1)^r r!, & j=r.
    \end{cases}
\]
Then, for each fixed $k$, a Taylor expansion of $\gamma_k(t-b^{\circ}u)$
at $t$, together with the preceding identity, gives
\begin{align}
    &\frac{1}{(b^{\circ})^r}\int_{-1/2}^{1/2}
    \bar{H}^{(r)}(u)\gamma_k(t-b^{\circ}u) \dd u \\
    &\quad=
    \sum_{j=0}^{r}
    \frac{(-1)^j(b^{\circ})^{j-r}}{j!}\gamma_k^{(j)}(t)
    \int_{-1/2}^{1/2}u^j \bar{H}^{(r)}(u) \dd u+o(1)
    =\gamma_k^{(r)}(t)+o(1).
\end{align}
Moreover, integrating by parts $r$ times gives
\begin{align*}
    &\left|
    \frac{K_{\diff}(k/\ell)}{(b^{\circ})^r}
    \int_{-1/2}^{1/2}\bar{H}^{(r)}(u)\gamma_k(t-b^{\circ}u) \dd u
    \right| \\
    &\quad=
    \left|K_{\diff}(k/\ell)
    \int_{-1/2}^{1/2}\bar{H}(u)\gamma_k^{(r)}(t-b^{\circ}u) \dd u
    \right| \\
    &\quad\leq
    \sup_{x\in\mathbb{R}}|K_{\diff}(x)|
    \int_{-1/2}^{1/2}|\bar{H}(u)| \dd u
    \sup_{x\in(0,1)}|\gamma_k^{(r)}(x)|.
\end{align*}
Since $K_{\diff}(k/\ell)\to1$ for each fixed $k$ and
$\sum_{k\in\mathbb{Z}}\sup_{x\in(0,1)}|\gamma_k^{(r)}(x)|<\infty$
by Assumption \ref{ass:smoothness_gamme} with $j=r$, the
dominated convergence theorem gives
\begin{align}\label{proof:CK_vr_consistency_1}
    \sum_{|k|\leq mh+\ell}
    \frac{K_{\diff}(k/\ell)}{(b^{\circ})^r}
    \int_{-1/2}^{1/2}\bar{H}^{(r)}(u)\gamma_k(t-b^{\circ}u) \dd u
    \to
    \sum_{k\in\mathbb{Z}}\gamma_k^{(r)}(t)=v^{(r)}(t).
\end{align}
Hence, using \eqref{proof:CK_vr_consistency_0} and
\eqref{proof:CK_vr_consistency_1}, we have
\begin{align}\label{proof:CK_vr_consistency}
    b^r\E_0\{\bar{v}^{(r)}(t)\}
    =b^r v^{(r)}(t)+o(b^r)
    +O\left(\frac{\ell}{nb}+\frac{\ell^2}{n}\right).
\end{align}

For $\E_0\{\bar{v}_q^{(r)}(t)\}$, the same calculations as in
\eqref{proof:CK_vq_consistency} and \eqref{proof:CK_vr_consistency},
with $(p,g)=(q,r)$, give
\begin{align}\label{proof:CK_vqr_consistency}
    \frac{b^r}{\ell^q}\E_0\{\bar{v}_q^{(r)}(t)\}
    =O(b^r/\ell^q)+O\left(\frac{\ell}{nb}+\frac{\ell^2}{n}\right).
\end{align}

By the definition of $R_n(t)$,
\begin{align*}
    \E_0\{R_n(t)\}
    &=
    \frac{b^r}{r!\ell^q}\E_0\{\hat{v}(t)\}
    -\frac{Bb^r}{r!\ell^q}\E_0\{\bar{v}_q(t)\} \\
    &\quad-
    \frac{\sigma_r b^r}{r!\ell^q}\E_0\{\bar{v}^{(r)}(t)\}
    +\frac{B\sigma_r b^r}{r!\ell^q}\E_0\{\bar{v}_q^{(r)}(t)\}.
\end{align*}
By Theorem \ref{thm:bias_var}, \eqref{proof:CK_vq_consistency},
and \eqref{proof:CK_vr_consistency}, respectively, we have
\begin{align}
    \frac{b^r}{\ell^q}\E_0\{\hat{v}(t)\}
    &=
    \frac{b^r}{\ell^q}v(t)+o(b^r/\ell^q)
    +\frac{b^r}{\ell^q}O\left(\frac{\ell}{nb}+\frac{\ell^2}{n}\right),
    \label{proof:CK_R_v} \\
    \frac{b^r}{\ell^q}\E_0\{\bar{v}_q(t)\}
    &=
    \frac{b^r}{\ell^q}v_q(t)+o(b^r/\ell^q)
    +b^r O\left(\frac{\ell}{nb}+\frac{\ell^2}{n}\right),
    \label{proof:CK_R_vq} \\
    \frac{b^r}{\ell^q}\E_0\{\bar{v}^{(r)}(t)\}
    &=
    \frac{b^r}{\ell^q}v^{(r)}(t)+o(b^r/\ell^q)
    +\ell^{-q}O\left(\frac{\ell}{nb}+\frac{\ell^2}{n}\right).
    \label{proof:CK_R_vr}
\end{align}
Combining \eqref{proof:CK_vqr_consistency}--\eqref{proof:CK_R_vr}, we obtain
\begin{align}\label{proof:CK_R_bias}
    \E_0\{R_n(t)\}
    =O(b^r/\ell^q)+O\left(\frac{\ell}{nb}+\frac{\ell^2}{n}\right).
\end{align}

Taking expectations on both sides of \eqref{proof:CK_expansion} and using
\eqref{proof:CK_vq_consistency}, \eqref{proof:CK_vr_consistency},
\eqref{proof:CK_R_bias}, and Theorem \ref{thm:bias_var}, we obtain
\begin{align*}
    \E_0\{\hat{v}_{\CK}(t)\}
    &=a_n\E_0\{\hat{v}(t)\}
      -\frac{Bv_q(t)}{\ell^q}
      -\frac{b^r\sigma_r v^{(r)}(t)}{r!} \\
    &\quad+o(\ell^{-q}+b^r)
      +O\{b^r/\ell^q+\ell/(nb)+\ell^2/n\} \\
    &=a_n v(t)
      +(a_n-1)\left\{
          \frac{Bv_q(t)}{\ell^q}
          +\frac{b^r\sigma_r v^{(r)}(t)}{r!}
      \right\} \\
    &\quad+o(\ell^{-q}+b^r)
      +O\{b^r/\ell^q+\ell/(nb)+\ell^2/n\} \\
    &=\left(1+\frac{1}{\ell^q}+\frac{b^r}{r!}\right)v(t)
      +r_{\CK,\bias},
\end{align*}
where recall $a_n-1=\ell^{-q}+b^r/r!=o(1)$.
Hence,
\begin{equation}\label{proof:CK_bias_zero}
    \Bias_0\{\hat{v}_{\CK}(t)\}
    =\E_0\{\hat{v}_{\CK}(t)\}-v(t)
    =\left(\frac{1}{\ell^q}+\frac{b^r}{r!}\right)v(t)
     +r_{\CK,\bias}.
\end{equation}

We next compute the variance. Applying Lemma
\ref{lemma:moment_quadratic} as in the derivation of
\eqref{proof:breve_var_bound}, we obtain
\begin{align}
    \left\|\hat{v}(t)-\E_0\{\hat{v}(t)\}\right\|
    &=O\left(\sqrt{\frac{\ell}{nb}}\right),
    \label{proof:CK_centered_v} \\
    \frac{1}{\ell^q}
    \left\|\bar{v}_q(t)-\E_0\{\bar{v}_q(t)\}\right\|
    &=
    O\left\{
        \left(\frac{\ell^{\circ}}{\ell}\right)^{q+1/2}
        \sqrt{\frac{\ell}{nb}}
    \right\}
    =o\left(\sqrt{\frac{\ell}{nb}}\right),
    \label{proof:CK_centered_vq} \\
    b^r
    \left\|\bar{v}^{(r)}(t)-\E_0\{\bar{v}^{(r)}(t)\}\right\|
    &=
    O\left\{
        \left(\frac{b}{b^{\circ}}\right)^{r+1/2}
        \sqrt{\frac{\ell}{nb}}
    \right\}
    =o\left(\sqrt{\frac{\ell}{nb}}\right),
    \label{proof:CK_centered_vr} \\
    \frac{b^r}{\ell^q}
    \left\|\bar{v}_q^{(r)}(t)-\E_0\{\bar{v}_q^{(r)}(t)\}\right\|
    &=
    O\left\{
        \left(\frac{\ell^{\circ}}{\ell}\right)^{q+1/2}
        \left(\frac{b}{b^{\circ}}\right)^{r+1/2}
        \sqrt{\frac{\ell}{nb}}
    \right\}
    =o\left(\sqrt{\frac{\ell}{nb}}\right),
    \label{proof:CK_centered_vqr}
\end{align}
where the last equality in each of
\eqref{proof:CK_centered_vq}--\eqref{proof:CK_centered_vqr} follows from
$\ell^{\circ}/\ell\to0$ and $b/b^{\circ}\to0$.
By the definition of $R_n(t)$ and
\eqref{proof:CK_centered_v}--\eqref{proof:CK_centered_vqr}, we have
\begin{align}\label{proof:CK_centered_R}
    &\left\|R_n(t)-\E_0\{R_n(t)\}\right\| \nonumber\\
    &\quad\leq
    \frac{b^r}{r!\ell^q}
    \left\|\hat{v}(t)-\E_0\{\hat{v}(t)\}\right\|
    +\frac{|B|b^r}{r!\ell^q}
    \left\|\bar{v}_q(t)-\E_0\{\bar{v}_q(t)\}\right\| \nonumber\\
    &\qquad+
    \frac{|\sigma_r|b^r}{r!\ell^q}
    \left\|\bar{v}^{(r)}(t)-\E_0\{\bar{v}^{(r)}(t)\}\right\|
    +\frac{|B\sigma_r|b^r}{r!\ell^q}
    \left\|\bar{v}_q^{(r)}(t)-\E_0\{\bar{v}_q^{(r)}(t)\}\right\| \nonumber\\
    &\quad=o\left(\sqrt{\frac{\ell}{nb}}\right).
\end{align}

Using Minkowski's inequality, \eqref{proof:CK_expansion},
\eqref{proof:CK_centered_v}--\eqref{proof:CK_centered_vr},
\eqref{proof:CK_centered_R} and $a_n-1=o(1)$, we obtain
\begin{align}\label{proof:CK_centered_difference}
    &\left\|
        [\hat{v}_{\CK}(t)-\E_0\{\hat{v}_{\CK}(t)\}]
        -[\hat{v}(t)-\E_0\{\hat{v}(t)\}]
    \right\| \nonumber\\
    &\quad\leq
    |a_n-1|
    \left\|\hat{v}(t)-\E_0\{\hat{v}(t)\}\right\|
    +\frac{|B|}{\ell^q}
    \left\|\bar{v}_q(t)-\E_0\{\bar{v}_q(t)\}\right\| \nonumber\\
    &\qquad+
    \frac{b^r|\sigma_r|}{r!}
    \left\|\bar{v}^{(r)}(t)-\E_0\{\bar{v}^{(r)}(t)\}\right\|
    +\left\|R_n(t)-\E_0\{R_n(t)\}\right\| \nonumber\\
    &\quad=
    |a_n-1|O\left(\sqrt{\frac{\ell}{nb}}\right)
    +o\left(\sqrt{\frac{\ell}{nb}}\right)
    =o\left(\sqrt{\frac{\ell}{nb}}\right).
\end{align}
Applying Minkowski's inequality again, we have
\begin{align}\label{proof:CK_var_upper}
    \Var_0\{\hat{v}_{\CK}(t)\}
    &=\left\|\hat{v}_{\CK}(t)-\E_0\{\hat{v}_{\CK}(t)\}\right\|^2 \nonumber\\
    &\leq\Big[
        \left\|\hat{v}(t)-\E_0\{\hat{v}(t)\}\right\|
        + \left\|
            [\hat{v}_{\CK}(t)-\E_0\{\hat{v}_{\CK}(t)\}]
            -[\hat{v}(t)-\E_0\{\hat{v}(t)\}]
        \right\|
    \Big]^2 \nonumber\\
    &=\left[
        \left\|\hat{v}(t)-\E_0\{\hat{v}(t)\}\right\|
        +o\left(\sqrt{\frac{\ell}{nb}}\right)
    \right]^2 \nonumber\\
    &=\Var_0\{\hat{v}(t)\}+o\{\ell/(nb)\}.
\end{align}
Thus, $\Var_0\{\hat{v}_{\CK}(t)\}=O\{\ell/(nb)\}$.
Similarly, we also have
{
\begin{equation}\label{proof:CK_var_reverse}
    \Var_0\{\hat{v}(t)\}
    \leq \Var_0\{\hat{v}_{\CK}(t)\}+o\{\ell/(nb)\}.
\end{equation}
Combining \eqref{proof:CK_var_upper} and \eqref{proof:CK_var_reverse}
and applying Theorem
\ref{thm:bias_var}(i), we obtain, uniformly for $t\in\mathcal{I}'$,
\begin{align}\label{proof:CK_var_zero}
    \Var_0\{\hat{v}_{\CK}(t)\}
    &=\Var_0\{\hat{v}(t)\}+o\{\ell/(nb)\} \nonumber\\
    &=\frac{2\ell\lambda_K\lambda_H\Delta_m v^2(t)}{nb}
      +o\left(\frac{\ell}{nb}\right).
\end{align}}

Finally, suppose $\mu\in\mathcal{M}_{q,r}$ with $q>1$ and $m\geq1$.
Since $\ell\asymp n^{r/(2qr+r+q)}$ and $b\asymp n^{-q/(2qr+r+q)}$,
we have
\[
    \ell^{-q}\asymp b^r\asymp\sqrt{\frac{\ell}{nb}}
    \quad\text{and}\quad
    \frac{\ell^3b}{n}\asymp n^{-2\{r(q-1)+q\}/(2qr+r+q)}\to0.
\]
Hence, by \eqref{proof:CK_bias_zero}, \eqref{proof:CK_var_zero} and
$\inf_{t\in[0,1]}v(t)>0$, uniformly for $t\in\mathcal{I}'$, we have
\[
    \Bias_0\{\hat{v}_{\CK}(t)\}=O\left(\sqrt{\frac{\ell}{nb}}\right)
    \quad\text{and}\quad
    \Var_0\{\hat{v}_{\CK}(t)\}\asymp\frac{\ell}{nb}.
\]

As in the proof of Theorem \ref{thm:robustness},
$\hat{v}_{\CK}^{(\mu\mu)}(t)$ is non-stochastic and
$\E_{\mu}\{\hat{v}_{\CK}^{(\mu Z)}(t)\}
=\E_{\mu}\{\hat{v}_{\CK}^{(Z\mu)}(t)\}=0$.
Thus, by Lemma \ref{lemma:CK_robustness}, uniformly for $t\in\mathcal{I}'$,
\begin{align}
    \Bias_{\mu}\{\hat{v}_{\CK}(t)\}
    &=\Bias_0\{\hat{v}_{\CK}(t)\}+\hat{v}_{\CK}^{(\mu\mu)}(t) \nonumber\\
    &=\Bias_0\{\hat{v}_{\CK}(t)\}+o\left(\sqrt{\frac{\ell}{nb}}\right).
    \label{proof:CK_bias_mu}
\end{align}
For the variance, note that
\begin{align*}
    \hat{v}_{\CK}(t)-\E_{\mu}\{\hat{v}_{\CK}(t)\}
    &=\hat{v}_{\CK}^{(ZZ)}(t)-\E_{\mu}\{\hat{v}_{\CK}^{(ZZ)}(t)\} \\
    &\quad+\hat{v}_{\CK}^{(\mu Z)}(t)+\hat{v}_{\CK}^{(Z\mu)}(t).
\end{align*}
Since $\Var_0\{\hat{v}_{\CK}(t)\}=\Var_{\mu}\{\hat{v}_{\CK}^{(ZZ)}(t)\}$,
by the reverse triangle inequality and Lemma \ref{lemma:CK_robustness},
we have
\begin{align*}
    &\left|\Var_{\mu}^{1/2}\{\hat{v}_{\CK}(t)\}
       -\Var_0^{1/2}\{\hat{v}_{\CK}(t)\}\right| \\
    &\quad=\left|
        \left\|\hat{v}_{\CK}(t)-\E_{\mu}\{\hat{v}_{\CK}(t)\}\right\|
        -\left\|\hat{v}_{\CK}^{(ZZ)}(t)-\E_{\mu}\{\hat{v}_{\CK}^{(ZZ)}(t)\}\right\|
    \right| \\
    &\quad\leq\left\|
        \left[\hat{v}_{\CK}(t)-\E_{\mu}\{\hat{v}_{\CK}(t)\}\right]
        -\left[\hat{v}_{\CK}^{(ZZ)}(t)-\E_{\mu}\{\hat{v}_{\CK}^{(ZZ)}(t)\}\right]
    \right\| \\
    &\quad=\left\|\hat{v}_{\CK}^{(\mu Z)}(t)+\hat{v}_{\CK}^{(Z\mu)}(t)\right\|
    =o\left(\sqrt{\frac{\ell}{nb}}\right).
\end{align*}
Hence, uniformly for $t\in\mathcal{I}'$,
\begin{align}
    \Var_{\mu}\{\hat{v}_{\CK}(t)\}
    &=\left[\Var_0^{1/2}\{\hat{v}_{\CK}(t)\}
        +o\left(\sqrt{\frac{\ell}{nb}}\right)\right]^2 \nonumber\\
    &=\Var_0\{\hat{v}_{\CK}(t)\}+o\left(\frac{\ell}{nb}\right).
    \label{proof:CK_var_mu}
\end{align}
Since $\MSE_0\{\hat{v}_{\CK}(t)\}\asymp\ell/(nb)$ uniformly for
$t\in\mathcal{I}'$, combining \eqref{proof:CK_bias_mu} and
\eqref{proof:CK_var_mu}, we obtain
\begin{align*}
    \MSE_{\mu}\{\hat{v}_{\CK}(t)\}
    &=\Bias_{\mu}^2\{\hat{v}_{\CK}(t)\}+\Var_{\mu}\{\hat{v}_{\CK}(t)\} \\
    &=\MSE_0\{\hat{v}_{\CK}(t)\}
      +2\Bias_0\{\hat{v}_{\CK}(t)\}\hat{v}_{\CK}^{(\mu\mu)}(t) \\
    &\quad+\left\{\hat{v}_{\CK}^{(\mu\mu)}(t)\right\}^2
      +o\left(\frac{\ell}{nb}\right) \\
    &=\MSE_0\{\hat{v}_{\CK}(t)\}+o\left(\frac{\ell}{nb}\right)
    \sim\MSE_0\{\hat{v}_{\CK}(t)\}.
\end{align*}

}

{
\subsection{Proof of Proposition \ref{prop:diff_order}}
Fix $1\leq m\leq m_{\max}$. Recall that
$\mathcal{I}_{\max}=[e_{\max,n},1-e_{\max,n}]$, where
$e_{\max,n}=m_{\max}h/(2n)+b/2$. Write
$C_n(t)=\hat{v}_{(m)}(t)-\hat{v}_{(1)}(t)$ and decompose the
objective function as
\begin{align*}
    L_n(m)
    &=\frac{nb}{\ell}\int_{\mathcal{I}_{\max}}C_n^2(t)\,\dd t
      -4\lambda_K\lambda_H(\Delta_1-\Delta_m)
       \int_{\mathcal{I}_{\max}}\hat{v}_{(1)}^2(t)\,\dd t \\
    &=: L_{n,1}(m)-L_{n,2}(m).
\end{align*}
By Fubini's theorem,
\begin{align*}
    \E_{\mu}\{L_{n,1}(m)\}
    &=
    \frac{nb}{\ell}\E_{\mu}\left[
        \int_{\mathcal{I}_{\max}}
        \{\hat{v}_{(m)}(t)-\hat{v}_{(1)}(t)\}^2 \dd t
    \right] \\
    &=
    \frac{nb}{\ell}\int_{\mathcal{I}_{\max}}
    \E_{\mu}\left[\{\hat{v}_{(m)}(t)-\hat{v}_{(1)}(t)\}^2\right]
    \dd t \\
    &=
    \frac{nb}{\ell}
    \MISE_{\mathcal{I}_{\max}}\{\hat{v}_{(m)}-\hat{v}_{(1)};0\}.
\end{align*}
Hence, by Lemma \ref{lemma:L_n_concentration},
\begin{equation}\label{proof:order_first_term}
    L_{n,1}(m)
    =\frac{nb}{\ell}\MISE_{\mathcal{I}_{\max}}\{\hat{v}_{(m)}-\hat{v}_{(1)};0\}+o_p(1).
\end{equation}

Now, we shall show that
\[
    L_{n,2}(m)
    =
    \frac{2nb}{\ell}\int_{\mathcal{I}_{\max}}
    \Cov_{\mu}\{\hat{v}_{(1)}(t),-C_n(t)\} \dd t
    +o_p(1).
\]
Since $\hat{v}_{(m)}(t)=\hat{v}_{(1)}(t)+C_n(t)$, we have
\begin{align*}
    \Var_{\mu}\{\hat{v}_{(m)}(t)\}
    &=
    \Var_{\mu}\{\hat{v}_{(1)}(t)+C_n(t)\} \\
    &=
    \Var_{\mu}\{\hat{v}_{(1)}(t)\}
    +2\Cov_{\mu}\{\hat{v}_{(1)}(t),C_n(t)\}
    +\Var_{\mu}\{C_n(t)\}.
\end{align*}
Rearranging the terms in the preceding displayed equation, we obtain
\begin{align}\label{proof:m_selector_cov}
    2\Cov_{\mu}\{\hat{v}_{(1)}(t),-C_n(t)\}
    &=-2\Cov_{\mu}\{\hat{v}_{(1)}(t),C_n(t)\} \nonumber \\
    &=\Var_{\mu}\{\hat{v}_{(1)}(t)\}
      -\Var_{\mu}\{\hat{v}_{(m)}(t)\}
      +\Var_{\mu}\{C_n(t)\}.
\end{align}
We compute the terms in \eqref{proof:m_selector_cov} one by one.
We first consider the case $\mu\equiv0$. Since $\ell^3b/n\to0$
at the stated bandwidth orders, Theorem \ref{thm:bias_var}
gives, for each fixed $m\in\mathbb{N}$ and $t\in\mathcal{I}_{\max}$,
\begin{align}\label{proof:m_selector_cov_1}
    \Var_0\{\hat{v}_{(m)}(t)\}
    =\frac{2\ell\lambda_K\lambda_H\Delta_m v^2(t)}{nb}
     +o\left(\frac{\ell}{nb}\right).
\end{align}
By a straightforward modification of
the proof of Lemma \ref{lemma:var_stat_appro} with
$K_{\diff}$ replaced by the difference of the two differencing kernels
in \eqref{proof:lemma_var_coeff_I}--\eqref{proof:lemma_var_coeff_III},
we have, for $t\in\mathcal{I}_{\max}$,
\begin{align}\label{proof:m_selector_cov_2}
    \Var_0\{C_n(t)\}
    &=
    \frac{2\ell\lambda_K\lambda_H v^2(t)}{nb}
    \left(\Delta_m+\Delta_1
    -2\sum_{k=-1}^{1}\delta_k^{(m)}\delta_k^{(1)}\right)
    +o\left(\frac{\ell}{nb}\right) \nonumber \\
    &=
    \frac{2\ell\lambda_K\lambda_H v^2(t)}{nb}
    (\Delta_1-\Delta_m)+o\left(\frac{\ell}{nb}\right),
\end{align}
where the last equality follows from
\[
    \sum_{k=-1}^{1}\delta_k^{(m)}\delta_k^{(1)}
    =1+2\left(-\frac{1}{2m}\right)\left(-\frac{1}{2}\right)
    =\Delta_m
\]
for the optimal difference sequences. Substituting
\eqref{proof:m_selector_cov_1} for orders $1$ and $m$,
together with \eqref{proof:m_selector_cov_2}, into
\eqref{proof:m_selector_cov} with $\mu\equiv0$, we obtain
\begin{align}\label{proof:order_noise_covariance}
    2\Cov_0\{\hat{v}_{(1)}(t),-C_n(t)\}
    &=
    \frac{2\ell\lambda_K\lambda_H v^2(t)}{nb}
    \{\Delta_1-\Delta_m+(\Delta_1-\Delta_m)\}
    +o\left(\frac{\ell}{nb}\right) \nonumber \\
    &=
    \frac{4\ell\lambda_K\lambda_H v^2(t)}{nb}
    (\Delta_1-\Delta_m)+o\left(\frac{\ell}{nb}\right).
\end{align}

We next consider the case of a nonconstant mean. As in the proof of
Theorem \ref{thm:robustness}, for $j\in\{1,m\}$, write
\[
    \hat{v}_{(j)}(t)
    =\hat{v}_{(j)}^{(ZZ)}(t)+\hat{v}_{(j)}^{(\mu\mu)}(t)
     +\hat{v}_{(j)}^{(\mu Z)}(t)+\hat{v}_{(j)}^{(Z\mu)}(t).
\]
For fixed $m\geq1$ and $h=2\ell$, Lemmas \ref{lemma:order_of_mean}
and \ref{lemma:order_of_var}, together with
\eqref{eqt:comparableMean}, give, uniformly for
$t\in\mathcal{I}_{\max}$,
\begin{align}
    \left|\hat{v}_{(j)}^{(\mu\mu)}(t)\right|
    &=O\left(\sqrt{\frac{\ell}{nb}}\right),
    \label{proof:order_mean_bounds1}\\
    \left\|\hat{v}_{(j)}^{(\mu Z)}(t)\right\|^2
    +\left\|\hat{v}_{(j)}^{(Z\mu)}(t)\right\|^2
    &=O\left\{\frac{\ell}{nb}\left(
        \frac{\mathcal{S}^2\ell^2}{nb}
        +\frac{\mathcal{C}^2\ell^3}{n^2}\right)\right\}
      =o\left(\frac{\ell}{nb}\right).
    \label{proof:order_mean_bounds2}
\end{align}
Since $\hat{v}_{(j)}^{(\mu\mu)}(t)$ is deterministic, expanding the
covariance gives, for $j,j'\in\{1,m\}$,
\begin{align}
    &\Cov_{\mu}\{\hat{v}_{(j)}(t),\hat{v}_{(j')}(t)\}
     -\Cov_0\{\hat{v}_{(j)}(t),\hat{v}_{(j')}(t)\} \nonumber\\
    &\quad=
    \Cov_{\mu}\{\hat{v}_{(j)}^{(ZZ)}(t),
        \hat{v}_{(j')}^{(\mu Z)}(t)+\hat{v}_{(j')}^{(Z\mu)}(t)\}
    \nonumber\\
    &\qquad+
    \Cov_{\mu}\{\hat{v}_{(j)}^{(\mu Z)}(t)+\hat{v}_{(j)}^{(Z\mu)}(t),
        \hat{v}_{(j')}^{(ZZ)}(t)\} \nonumber\\
    &\qquad+
    \Cov_{\mu}\{\hat{v}_{(j)}^{(\mu Z)}(t)+\hat{v}_{(j)}^{(Z\mu)}(t),
        \hat{v}_{(j')}^{(\mu Z)}(t)+\hat{v}_{(j')}^{(Z\mu)}(t)\}.
    \label{proof:m_selector_cov_bound_1}
\end{align}
By the Cauchy--Schwarz inequality, \eqref{proof:m_selector_cov_1}
and \eqref{proof:order_mean_bounds2}, the first term of \eqref{proof:m_selector_cov_bound_1} satisfies
\begin{align}
    &\left|\Cov_{\mu}\{\hat{v}_{(j)}^{(ZZ)}(t),
        \hat{v}_{(j')}^{(\mu Z)}(t)+\hat{v}_{(j')}^{(Z\mu)}(t)\}\right| \nonumber\\
    &\quad\leq
    \left\|\hat{v}_{(j)}^{(ZZ)}(t)
        -\E_{\mu}\{\hat{v}_{(j)}^{(ZZ)}(t)\}\right\|
    \left\|\hat{v}_{(j')}^{(\mu Z)}(t)+\hat{v}_{(j')}^{(Z\mu)}(t)\right\| \nonumber\\
    &\quad=
    O\left(\sqrt{\frac{\ell}{nb}}\right)
    o\left(\sqrt{\frac{\ell}{nb}}\right)
    =o\left(\frac{\ell}{nb}\right).
    \label{proof:m_selector_cov_first}
\end{align}
Similarly, the second term of \eqref{proof:m_selector_cov_bound_1} satisfies
\begin{equation}\label{proof:m_selector_cov_second}
    \left|\Cov_{\mu}\{
        \hat{v}_{(j)}^{(\mu Z)}(t)+\hat{v}_{(j)}^{(Z\mu)}(t),
        \hat{v}_{(j')}^{(ZZ)}(t)\}\right|
    =o\left(\frac{\ell}{nb}\right).
\end{equation}
For the third term of
\eqref{proof:m_selector_cov_bound_1}, the Cauchy--Schwarz inequality
and \eqref{proof:order_mean_bounds2} give
\begin{align}
    &\left|\Cov_{\mu}\{
        \hat{v}_{(j)}^{(\mu Z)}(t)+\hat{v}_{(j)}^{(Z\mu)}(t),
        \hat{v}_{(j')}^{(\mu Z)}(t)+\hat{v}_{(j')}^{(Z\mu)}(t)\}\right| \nonumber\\
    &\quad\leq
    \left\|\hat{v}_{(j)}^{(\mu Z)}(t)+\hat{v}_{(j)}^{(Z\mu)}(t)\right\|
    \left\|\hat{v}_{(j')}^{(\mu Z)}(t)+\hat{v}_{(j')}^{(Z\mu)}(t)\right\|
    =o\left(\frac{\ell}{nb}\right).
    \label{proof:m_selector_cov_third}
\end{align}
Combining \eqref{proof:m_selector_cov_first}, \eqref{proof:m_selector_cov_second}
and \eqref{proof:m_selector_cov_third}, we obtain, for $j,j'\in\{1,m\}$,
\begin{equation}\label{proof:m_selector_cov_bound_2}
    \sup_{t\in\mathcal{I}_{\max}}
    \left|
        \Cov_{\mu}\{\hat{v}_{(j)}(t),\hat{v}_{(j')}(t)\}
        -\Cov_0\{\hat{v}_{(j)}(t),\hat{v}_{(j')}(t)\}
    \right|
    =o\left(\frac{\ell}{nb}\right).
\end{equation}
Since $-C_n(t)=\hat{v}_{(1)}(t)-\hat{v}_{(m)}(t)$, taking
$(j,j')=(1,1)$ and $(1,m)$ in \eqref{proof:m_selector_cov_bound_2}
gives, uniformly for $t\in\mathcal{I}_{\max}$,
\begin{align*}
    \Cov_{\mu}\{\hat{v}_{(1)}(t),-C_n(t)\}
    &=\Var_{\mu}\{\hat{v}_{(1)}(t)\}
      -\Cov_{\mu}\{\hat{v}_{(1)}(t),\hat{v}_{(m)}(t)\} \\
    &=\Var_0\{\hat{v}_{(1)}(t)\}
      -\Cov_0\{\hat{v}_{(1)}(t),\hat{v}_{(m)}(t)\}
      +o\left(\frac{\ell}{nb}\right) \\
    &=\Cov_0\{\hat{v}_{(1)}(t),-C_n(t)\}
      +o\left(\frac{\ell}{nb}\right).
\end{align*}
Hence, by \eqref{proof:order_noise_covariance},
\begin{equation}\label{proof:order_covariance}
    \frac{nb}{\ell}\Cov_{\mu}\{\hat{v}_{(1)}(t),-C_n(t)\}
    =2\lambda_K\lambda_H(\Delta_1-\Delta_m)v^2(t)+o(1).
\end{equation}

It remains to show that
\[
    \int_{\mathcal{I}_{\max}}\hat{v}_{(1)}^2(t)\dd t
    =\int_{\mathcal{I}_{\max}}v^2(t)\dd t+o_p(1).
\]
Since $\ell\asymp n^{r/(2qr+r+q)}$ and
$b\asymp n^{-q/(2qr+r+q)}$, we have
$\ell^{-q}+b^r=O\{\sqrt{\ell/(nb)}\}$.
Hence, by Theorem \ref{thm:bias_var} and
\eqref{proof:order_mean_bounds1}--\eqref{proof:order_mean_bounds2}
with $j=1$, we have
\[
    \sup_{t\in\mathcal{I}_{\max}}
    \E_{\mu}\bigl[\{\hat{v}_{(1)}(t)-v(t)\}^2\bigr]
    =O\left(\frac{\ell}{nb}\right).
\]
By Fubini's theorem,
\begin{align*}
    \E_{\mu}\left[\int_{\mathcal{I}_{\max}}
        \{\hat{v}_{(1)}(t)-v(t)\}^2\dd t\right]
    &=
    \int_{\mathcal{I}_{\max}}
        \E_{\mu}\bigl[\{\hat{v}_{(1)}(t)-v(t)\}^2\bigr]\dd t \\
    &=O\left(\frac{\ell}{nb}\right)=o(1).
\end{align*}
Thus, for each $\varepsilon>0$, Markov's inequality gives
\begin{align*}
    \pr\left[
        \int_{\mathcal{I}_{\max}}\{\hat{v}_{(1)}(t)-v(t)\}^2\dd t
        >\varepsilon
    \right]
    &\leq
    \frac{1}{\varepsilon}
    \E_{\mu}\left[
        \int_{\mathcal{I}_{\max}}\{\hat{v}_{(1)}(t)-v(t)\}^2\dd t
    \right] \\
    &=O\left(\frac{\ell}{\varepsilon nb}\right)\to0.
\end{align*}
In other words,
$\int_{\mathcal{I}_{\max}}\{\hat{v}_{(1)}(t)-v(t)\}^2\dd t=o_p(1)$.
Since $\int_{\mathcal{I}_{\max}}v^2(t)\dd t=O(1)$, using the identity
$a^2-b^2=(a-b)^2+2b(a-b)$ and applying the triangle inequality and
Cauchy--Schwarz inequality, we obtain
\begin{align*}
    &\left|\int_{\mathcal{I}_{\max}}
        \{\hat{v}_{(1)}^2(t)-v^2(t)\}\dd t\right| \\
    &\quad=
    \left|\int_{\mathcal{I}_{\max}}
        \{\hat{v}_{(1)}(t)-v(t)\}^2\dd t
        +2\int_{\mathcal{I}_{\max}}
        v(t)\{\hat{v}_{(1)}(t)-v(t)\}\dd t\right| \\
    &\quad\leq
    \int_{\mathcal{I}_{\max}}\{\hat{v}_{(1)}(t)-v(t)\}^2\dd t +
    2\left\{\int_{\mathcal{I}_{\max}}v^2(t)\dd t\right\}^{1/2}
     \left[\int_{\mathcal{I}_{\max}}
        \{\hat{v}_{(1)}(t)-v(t)\}^2\dd t\right]^{1/2}\\
    &\quad=o_p(1).
\end{align*}
Hence,
\[
    \int_{\mathcal{I}_{\max}}\hat{v}_{(1)}^2(t)\dd t
    =\int_{\mathcal{I}_{\max}}v^2(t)\dd t+o_p(1).
\]
Therefore, by the definition of $L_{n,2}(m)$ and
\eqref{proof:order_covariance}, we have
\begin{align}
    L_{n,2}(m)
    &=4\lambda_K\lambda_H(\Delta_1-\Delta_m)
      \int_{\mathcal{I}_{\max}}\hat{v}_{(1)}^2(t)\dd t \nonumber\\
    &=4\lambda_K\lambda_H(\Delta_1-\Delta_m)
      \int_{\mathcal{I}_{\max}}v^2(t)\dd t+o_p(1) \nonumber\\
    &=\frac{2nb}{\ell}\int_{\mathcal{I}_{\max}}
      \Cov_{\mu}\{\hat{v}_{(1)}(t),-C_n(t)\}\dd t+o_p(1).
    \label{proof:order_second_term}
\end{align}

Subtracting \eqref{proof:order_second_term} from
\eqref{proof:order_first_term}, we obtain, for each $1\leq m\leq m_{\max}$,
\begin{align}\label{proof:m_selector_convergence}
    L_n(m)
    &=L_{n,1}(m)-L_{n,2}(m) \nonumber \\
    &=\frac{nb}{\ell}\MISE_{\mathcal{I}_{\max}}
      \{\hat{v}_{(m)}-\hat{v}_{(1)};0\} \nonumber \\
    &\quad -\frac{2nb}{\ell}\int_{\mathcal{I}_{\max}}
      \Cov_{\mu}\{\hat{v}_{(1)}(t),
      \hat{v}_{(1)}(t)-\hat{v}_{(m)}(t)\}\dd t+o_p(1) \nonumber \\
    &=L_n^\star(m)+o_p(1).
\end{align}
Since $m_{\max}$ is fixed, it follows that
\[
    \max_{1\leq m\leq m_{\max}}
    |L_n(m)-L_n^\star(m)|\inP 0.
\]

\emph{Case 1.}
Suppose $\mu\in\mathcal{M}_{q,r}$. By Theorems \ref{thm:bias_var}
and \ref{thm:robustness}, for $j\in\{1,m\}$, we have, uniformly
for $t\in\mathcal{I}_{\max}$,
\begin{align*}
    \E_{\mu}\{\hat{v}_{(j)}(t)\}
    &=\E_0\{\hat{v}_{(j)}(t)\}+\hat{v}_{(j)}^{(\mu\mu)}(t) \\
    &=v(t)+\frac{Bv_q(t)}{\ell^q}
      +\frac{b^r\sigma_r v^{(r)}(t)}{r!}
      +o\left(\sqrt{\frac{\ell}{nb}}\right).
\end{align*}
Since the same $\ell$ and $b$ are used for $\hat{v}_{(1)}(t)$ and $\hat{v}_{(m)}(t)$, we have
\begin{align*}
    \sup_{t\in\mathcal{I}_{\max}}|\E_{\mu}\{C_n(t)\}|
    &=\sup_{t\in\mathcal{I}_{\max}}
      \left|\E_{\mu}\{\hat{v}_{(m)}(t)\}
            -\E_{\mu}\{\hat{v}_{(1)}(t)\}\right| \\
    &=o\left(\sqrt{\frac{\ell}{nb}}\right).
\end{align*}
Hence,
\begin{align}\label{proof:m_selector_mean_bound_final}
    \frac{nb}{\ell}\int_{\mathcal{I}_{\max}}
    [\E_{\mu}\{C_n(t)\}]^2\dd t
    \leq\frac{nb}{\ell}\sup_{t\in\mathcal{I}_{\max}}
    [\E_{\mu}\{C_n(t)\}]^2=o(1).
\end{align}
Applying \eqref{proof:m_selector_cov_bound_2} with
$(j,j')=(m,m)$, $(1,1)$ and $(1,m)$ gives, uniformly for
$t\in\mathcal{I}_{\max}$,
\begin{align}\label{proof:m_selector_var_bound_final}
    \Var_{\mu}\{C_n(t)\}
    =\Var_0\{C_n(t)\}+o\left(\frac{\ell}{nb}\right).
\end{align}
Since $\E_{\mu}\{C_n^2(t)\}
=\Var_{\mu}\{C_n(t)\}+[\E_{\mu}\{C_n(t)\}]^2$, using \eqref{proof:m_selector_cov_2},
\eqref{proof:order_covariance},
\eqref{proof:m_selector_convergence},
\eqref{proof:m_selector_mean_bound_final} and \eqref{proof:m_selector_var_bound_final}, we obtain
\begin{align*}
    L_n^\star(m)
    &=\frac{nb}{\ell}\int_{\mathcal{I}_{\max}}
      \E_{\mu}\{C_n^2(t)\}\dd t
      -\frac{2nb}{\ell}\int_{\mathcal{I}_{\max}}
      \Cov_{\mu}\{\hat{v}_{(1)}(t),-C_n(t)\}\dd t \\
    &=\frac{nb}{\ell}\int_{\mathcal{I}_{\max}}
      \Var_{\mu}\{C_n(t)\}\dd t
      +\frac{nb}{\ell}\int_{\mathcal{I}_{\max}}
      [\E_{\mu}\{C_n(t)\}]^2\dd t \\
    &\quad-4\lambda_K\lambda_H(\Delta_1-\Delta_m)
      \int_{\mathcal{I}_{\max}}v^2(t)\dd t+o(1) \\
    &=\frac{nb}{\ell}\int_{\mathcal{I}_{\max}}
      \Var_0\{C_n(t)\}\dd t
      -4\lambda_K\lambda_H(\Delta_1-\Delta_m)
      \int_{\mathcal{I}_{\max}}v^2(t)\dd t+o(1) \\
    &=2\lambda_K\lambda_H(\Delta_1-\Delta_m)
      \int_{\mathcal{I}_{\max}}v^2(t)\dd t
      -4\lambda_K\lambda_H(\Delta_1-\Delta_m)
      \int_{\mathcal{I}_{\max}}v^2(t)\dd t+o(1) \\
    &=2\lambda_K\lambda_H(\Delta_m-\Delta_1)
      \int_{\mathcal{I}_{\max}}v^2(t)\dd t+o(1).
\end{align*}
Since $e_{\max,n}\to0$ and $L_n(m)-L_n^\star(m)=o_p(1)$, we have
\[
    L_n(m)\inP L^\star(m)
    =2\lambda_K\lambda_H(\Delta_m-\Delta_1)\int_0^1v^2(t)\dd t.
\]
As $\Delta_m=1+1/(2m)$ is strictly decreasing in $m$ and
$\int_0^1v^2(t)\dd t>0$, $L^\star(m)$ is uniquely minimized at
$m_{\max}$. Since the candidate set is finite, it follows that
$m^\star=m_{\max}$ and $\pr(\hat{m}=m_{\max})\to1$.
}

\emph{Case 2.}
By the definition of $m^\star$ and the finiteness of the candidate set,
there exists $\eta>0$ such that
$L_n^\star(m)-L_n^\star(m^\star)>2\eta$ for every $m\ne m^\star$
and all sufficiently large $n$. On the event
\[
    \max_{1\leq m\leq m_{\max}}|L_n(m)-L_n^\star(m)|<\eta,
\]
we have, for every $m\ne m^\star$,
\[
    L_n(m)>L_n^\star(m)-\eta
    >L_n^\star(m^\star)+\eta
    >L_n(m^\star).
\]
Hence, by \eqref{proof:m_selector_convergence},
\[
    \pr(\hat{m}=m^\star)
    \geq
    \pr\left\{
        \max_{1\leq m\leq m_{\max}}|L_n(m)-L_n^\star(m)|<\eta
    \right\}
    \to1.
\]

\subsection{Proof of Theorem \ref{thm:clt_v}}
Recall from the proof of Theorem \ref{thm:robustness} that
\[
    \hat{v}(t)
    =\hat{v}^{(\mu\mu)}(t)+\hat{v}^{(\mu Z)}(t)
     +\hat{v}^{(Z\mu)}(t)+\hat{v}^{(ZZ)}(t).
\]
Since $\hat{v}^{(\mu\mu)}(t)$ is non-stochastic and
$\E\{\hat{v}^{(\mu Z)}(t)\}=\E\{\hat{v}^{(Z\mu)}(t)\}=0$, we have
\[
    \E\{\hat{v}(t)\}
    =\hat{v}^{(\mu\mu)}(t)+\E\{\hat{v}^{(ZZ)}(t)\}.
\]
Hence, we have
\begin{align*}
    \hat{v}(t)-\E\{\hat{v}(t)\}
    &=
    \hat{v}^{(ZZ)}(t)-\E\{\hat{v}^{(ZZ)}(t)\}
    +\hat{v}^{(\mu Z)}(t)+\hat{v}^{(Z\mu)}(t).
\end{align*}
If $\mu\equiv\mu_0$, then
$\hat{v}^{(\mu Z)}(t)=\hat{v}^{(Z\mu)}(t)=0$.
For a nonconstant $\mu$, by the same argument as in the proof of
Lemma \ref{lemma:order_of_var}, we have
\begin{align*}
    &\sqrt{\frac{nb}{\ell}}
    \left\|\hat{v}^{(\mu Z)}(t)+\hat{v}^{(Z\mu)}(t)\right\| \\
    &\quad\leq
    \sqrt{\frac{nb}{\ell}}
    \left\{\left\|\hat{v}^{(\mu Z)}(t)\right\|
    +\left\|\hat{v}^{(Z\mu)}(t)\right\|\right\} \\
    &\quad=
    O\left[\sqrt{\ell}\left\{
        \frac{\mathcal{C}mh}{n}
        +\mathcal{S}\left(\frac{mh}{nb}\right)^{1/2}
    \right\}\right]
    =o(1),
\end{align*}
where the last equality follows from Assumption
\ref{ass:clt_mean_cond}.
Hence, by Slutsky's theorem, it suffices to consider $\mu\equiv0$.

By Proposition \ref{prop:statApprox} and $\ell^3b/n\to0$, we have
\begin{align*}
    &\left\|\hat{v}(t)-\E\{\hat{v}(t)\}
    -\left[\tilde{v}(t)-\E\{\tilde{v}(t)\}\right]\right\|\\
    &\quad=O\left(\frac{\ell^2}{n}\right)
    +o\left(\sqrt{\frac{\ell}{nb}}\right)
    =o\left(\sqrt{\frac{\ell}{nb}}\right).
\end{align*}
Define
\begin{align*}
    \tilde{v}_{\diff}^{(ZZ)}(t)
    =\sum_{|k|\leq mh+\ell} K_{\diff}(k/\ell)
    \left\{\frac{1}{nb}\sum_{i=|k|+1}^n
    H\left(\frac{t-i/n}{b}\right)\tilde{Z}_i(t)\tilde{Z}_{i-|k|}(t)\right\}.
\end{align*}
By Proposition \ref{lemma:diff_kernel_approx} and
\eqref{eqt:diff-kernel-centering} with $X_{i,n}=\tilde{Z}_i(t)$, we have
\[
    \left\|\tilde{v}(t)-\tilde{v}_{\diff}^{(ZZ)}(t)\right\|
    =O\left(\frac{\ell}{nb}\right)=o\left(\sqrt{\frac{\ell}{nb}}\right).
\]
Since $\|X-\E(X)\|\leq\|X\|$, it suffices to prove Theorem
\ref{thm:clt_v} with $\hat{v}(t)$ replaced by $\tilde{v}_{\diff}^{(ZZ)}(t)$.
We write $\tilde{v}_{\diff}^{(ZZ)}(t)$ as a quadratic form
\begin{align}\label{proof:thm_clt_weight}
     \tilde{v}_{\diff}^{(ZZ)}(t)
     &=\sum_{i,j=1}^nb_n(i,j,t)\tilde{Z}_i(t)\tilde{Z}_j(t),\nonumber\\
     b_n(i,j,t)&=\frac{1}{nb}K_{\diff}\left(\frac{i-j}{\ell}\right)
     H\left\{\frac{t-\max(i,j)/n}{b}\right\}\I(|i-j|\le mh+\ell).
\end{align}
Define the $\chi$-dependent approximation
of $\tilde{Z}_i(t)$ as $\tilde{Z}_i^{[\chi]}(t) = \E\{\tilde{Z}_i(t)\mid \mathcal{F}_{i-\chi,i}\} = \E\{\tilde{Z}_i(t)\mid \varepsilon_{i-\chi},\dots,\varepsilon_i\}$, where $ \mathcal{F}_{i-\chi,i}$
is the $\sigma$-algebra generated by $(\varepsilon_{i-\chi},\dots,\varepsilon_i)$.
Let
\begin{align*}
    \tilde{T}_n(t) &= \sum_{1\leq i <j \leq n} b_n(i,j,t) \tilde{Z}_i(t) \tilde{Z}_j(t), \\
    \tilde{T}_n^{[\chi]}(t) &= \sum_{1\leq i <j \leq n} b_n(i,j,t) \tilde{Z}_i^{[\chi]}(t) \tilde{Z}_j^{[\chi]}(t).
\end{align*}
Let $B_1(t) = \max_{1\leq i \leq n} \sum_{j=1}^n \left\{ b_n^2(i,j,t) + b_n^2(j,i,t) \right\}$.
By \eqref{proof:thm_clt_weight}, $b_n(i,j,t)=0$ unless
$|i-j|\leq mh+\ell$ and $|\max(i,j)-nt|\leq nb/2$.
Thus, for each $i$, the sum over $j$ contains at most $O(\ell)$
non-zero terms and $B_1(t)=O\{\ell/(nb)^2\}$.
Recall
\begin{align*}
     \Psi_{\chi,4}^{\tilde{Z}} =\left\{\sum_{j=\chi}^\infty
     (\theta_{j,4}^{\tilde{Z}})^2\right\}^{1/2} \quad \text{and} \quad
     \Upsilon_{\chi,4}^{\tilde{Z}} =\sum_{j=0}^\infty
     \min(\theta_{j,4}^{\tilde{Z}},\Psi_{\chi+1,4}^{\tilde{Z}}),
\end{align*}
where $\Upsilon_{\chi,4}^{\tilde{Z}} \to 0$ as $\chi \to \infty$.
Since $\ell=o(nb)$, all non-zero weights in
\eqref{proof:thm_clt_weight} have both indices in
$[nt-nb/2-mh-\ell,nt+nb/2]\cap[1,n]$, which contains $O(nb)$ integers.
By the same argument as in the proof of Lemma F.2 of
\cite{leung2025principles}, we obtain
\begin{align}\label{proof:v_clt_1}
    &\left\|\tilde{T}_n(t)-\E\{\tilde{T}_n(t)\}
    -\left[\tilde{T}_n^{[\chi]}(t)-\E\{\tilde{T}_n^{[\chi]}(t)\}\right]\right\|
    \nonumber\\
    &\quad=O\left\{\sqrt{nb}\,B_1^{1/2}(t)\Upsilon_{\chi,4}^{\tilde{Z}}\right\}
    =O\left(\sqrt{\frac{\ell}{nb}}\,\Upsilon_{\chi,4}^{\tilde{Z}}\right).
\end{align}
Define the martingale approximation $\tilde{\mathcal{D}}_i^{[\chi]}(t) = \sum_{l=0}^\infty \mathcal{P}_i \tilde{Z}_{i+l}^{[\chi]}(t)$ and let
\begin{align*}
    \tilde{M}_n^{[\chi]}(t) = \sum_{1\leq i <j \leq n} b_n(i,j,t) \tilde{\mathcal{D}}_i^{[\chi]}(t) \tilde{\mathcal{D}}_j^{[\chi]}(t).
\end{align*}
Define the quantity
\begin{align*}
    B_2(t) &= \max_{1\leq i, j\leq n}|b_n(i,j,t)| \\
    &\quad+ \max_{1\leq i \leq n} \left[ \sum_{j=2}^n \left\{ |b_n(j,i,t)-b_n(j-1,i,t)|^2+ |b_n(i,j,t)-b_n(i,j-1,t)|^2 \right\} \right]^{1/2}.
\end{align*}
By \eqref{proof:thm_clt_weight}, $\max_{1\leq i,j\leq n}|b_n(i,j,t)|=O\{1/(nb)\}$.
By direct calculation and the bounded variation of $H$ and $K_{\diff}$,
we obtain, uniformly for $1\leq i\leq n$,
\begin{align}\label{proof:thm_clt_boundvariation_1}
    &\sum_{j=2}^n |b_n(j,i,t)-b_n(j-1,i,t)|^2 \nonumber\\
    &\quad\leq\frac{2|H|_{\infty}^2}{(nb)^2}\sum_{j=2}^n
    \left|K_{\diff}\left(\frac{j-i}{\ell}\right)
    -K_{\diff}\left(\frac{j-1-i}{\ell}\right)\right|^2\nonumber\\
    &\qquad+\frac{2|K_{\diff}|_{\infty}^2}{(nb)^2}\sum_{j=i+1}^n
    \left|H\left(\frac{t-j/n}{b}\right)
    -H\left\{\frac{t-(j-1)/n}{b}\right\}\right|^2
    =O\left(\frac{1}{n^2b^2}\right).
\end{align}
Hence, by symmetry, $B_2(t)=O\{1/(nb)\}$.
Similarly, by the argument in the proof of Lemma F.3 of \cite{leung2025principles}, we have
\begin{align}\label{proof:v_clt_2}
    \left\lVert \tilde{T}_n^{[\chi]}(t) - \E\{\tilde{T}_n^{[\chi]}(t)\} - \left[ \tilde{M}_n^{[\chi]}(t) - \E \{\tilde{M}_n^{[\chi]}(t)\} \right] \right \rVert &= O\left\{ \chi^{5/2} n^{1/2} b^{1/2} B_2(t) \right\} \nonumber \\
    &= O\left( \chi^{5/2} n^{-1/2} b^{-1/2}\right).
\end{align}
By \eqref{proof:v_clt_1} and \eqref{proof:v_clt_2}, we have
\begin{align}\label{proof:clt_double_limit}
    \lim_{\chi\to\infty}\limsup_{n\to\infty} \sqrt{nb/\ell}\left\lVert  \tilde{T}_n(t) - \E\{\tilde{T}_n(t)\} - \left[\tilde{M}_n^{[\chi]}(t) - \E \{\tilde{M}_n^{[\chi]}(t)\} \right]\right\rVert = 0.
\end{align}
Therefore, it suffices to prove that, for each fixed $\chi$,
\begin{align}\label{proof:thm_v_clt_m}
    \left(\frac{nb}{\ell}\right)^{1/2} \left[ \tilde{M}_n^{[\chi]}(t) - \E\{\tilde{M}_n^{[\chi]}(t)\} \right] \Rightarrow \Normal\left\{ 0, \int_0^1 K^2(y) \dd y \lambda_H \Delta_m |\tilde{v}^{[\chi]}(t)|^2  \right\},
\end{align}
where
\begin{equation}\label{proof:clt_v_chi}
    \tilde{v}^{[\chi]}(t)
    =\sum_{k\in\mathbb{Z}}
    \Cov\{\tilde{\mathcal{D}}_0^{[\chi]}(t),\tilde{\mathcal{D}}_k^{[\chi]}(t)\}.
\end{equation}
Note that $\E\{\tilde{\mathcal{D}}_i^{[\chi]}(t) \tilde{\mathcal{D}}_j^{[\chi]}(t)\} = 0$ for $i<j$ since $\{\tilde{\mathcal{D}}_i^{[\chi]}(t)\}$ is a sequence of martingale differences.
We next compute $\sum_{1\leq i<j\leq n}b_n^2(i,j,t)$.
Putting $k=j-i$ in \eqref{proof:thm_clt_weight}, we have
\begin{align}
\sum_{1\leq i<j\leq n}
b_n^2(i,j,t)
&=
\frac{1}{(nb)^2}
\sum_{j=2}^n
H^2\left(\frac{t-j/n}{b}\right)
\sum_{k=1}^{\min(j-1,mh+\ell)}
K_{\diff}^2\left(\frac{k}{\ell}\right).
\label{proof:lemma_var_coeff_I}
\end{align}
Since $h=2\ell$ and $K$ is supported on $[-1,1]$, we have
$K(x+2s)K(x+2s')=0$ for $s\neq s'$. Hence, by the Riemann sum
approximation and the symmetry of $K_{\diff}$,
\begin{align}
    \sum_{k=1}^{mh+\ell}K_{\diff}^2(k/\ell)
    &=\frac{\ell}{2}\int_{\mathbb{R}}K_{\diff}^2(x)\dd x+O(1)\nonumber\\
    &=\frac{\ell}{2}\sum_{s=-m}^m\delta_s^2
    \int_{\mathbb{R}}K^2(x+2s)\dd x+O(1)
    =\frac{\ell\lambda_K\Delta_m}{2}+O(1).
    \label{proof:lemma_var_lag_sum}
\end{align}
Moreover,
\begin{equation}\label{proof:lemma_var_endpoint_sum}
    \frac{1}{(nb)^2}\sum_{j=2}^{mh+\ell}
    H^2\left(\frac{t-j/n}{b}\right)\sum_{k=j}^{mh+\ell}K_{\diff}^2(k/\ell)
    =O\left(\frac{\ell^2}{n^2b^2}\right).
\end{equation}
Substituting \eqref{proof:lemma_var_lag_sum} and
\eqref{proof:lemma_var_endpoint_sum} into \eqref{proof:lemma_var_coeff_I},
we obtain
\begin{align}
\sum_{1\leq i<j\leq n}
b_n^2(i,j,t)
&=
\frac{\ell\lambda_K\Delta_m}{2(nb)^2}
\sum_{j=2}^n
H^2\left(\frac{t-j/n}{b}\right)
+
O\left(
\frac{1}{nb}
+
\frac{\ell^2}{n^2b^2}
\right).
\label{proof:lemma_var_coeff_II}
\end{align}
Applying the Riemann sum approximation again, we obtain
\[
\sum_{j=2}^n
H^2\left(\frac{t-j/n}{b}\right)
=
nb\lambda_H+O(1)
\]
uniformly for $t\in\mathcal{I}$. Since $\ell\to\infty$ and
$\ell/(nb)\to0$, \eqref{proof:lemma_var_coeff_II} gives, uniformly for $t\in\mathcal{I}$,
\begin{align}
\sum_{1\leq i<j\leq n}
b_n^2(i,j,t)
&=
\frac{\ell}{2nb}
\lambda_K\lambda_H\Delta_m
+
o\left(\frac{\ell}{nb}\right).
\label{proof:lemma_var_coeff_III}
\end{align}

Let $b_{n,2}(i,j,t)=\sqrt{nb/\ell}\,b_n(i,j,t)$ and recall that
$\mathcal{I}_n(t)=\{i\in\mathbb{Z}\cap[1,n]:|i-nt|\leq nb/2+\ell\}$.
We have
\begin{align*}
    \sqrt{\frac{nb}{\ell}}\tilde{M}_n^{[\chi]}(t)
    &=\underbrace{\sum_{\substack{i,j\in\mathcal{I}_n(t)\\i<j}}
    b_{n,2}(i,j,t)\tilde{\mathcal{D}}_i^{[\chi]}(t)
    \tilde{\mathcal{D}}_j^{[\chi]}(t)}_{\tilde{M}_1^{[\chi]}}
    +\underbrace{\sum_{\substack{1\leq i<j\leq n\\i\notin\mathcal{I}_n(t)}}
    b_{n,2}(i,j,t)\tilde{\mathcal{D}}_i^{[\chi]}(t)
    \tilde{\mathcal{D}}_j^{[\chi]}(t)}_{R^{[\chi]}}.
\end{align*}
For $i<j$ and $i\notin\mathcal{I}_n(t)$, $b_n(i,j,t)\neq0$ implies
$nt-nb/2\leq j<nt-nb/2+mh$ and $j-i\leq mh+\ell$.
Hence, by \eqref{proof:thm_clt_weight},
\begin{align}\label{proof:clt_omitted_weights}
    \sum_{\substack{1\leq i<j\leq n\\i\notin\mathcal{I}_n(t)}} b_{n,2}^2(i,j,t)
    &=O(\ell^2)O\left(\frac{1}{nb\ell}\right)
    =O\left(\frac{\ell}{nb}\right).
\end{align}
For fixed $\chi$, a straightforward calculation gives
$\|R^{[\chi]}\|^2=O\{\ell/(nb)\}=o(1)$.
Therefore, it suffices to prove \eqref{proof:thm_v_clt_m} with
$\tilde{M}_n^{[\chi]}(t)$ replaced by $\tilde{M}_1^{[\chi]}$.

We now verify the conditions of Theorem 1 of \cite{wu2007a} for
$\tilde{M}_1^{[\chi]}$. For $i,j\in\mathcal{I}_n(t)$, let
\[
    A_{j,n}=\sum_{\substack{i\in\mathcal{I}_n(t)\\i<j}}b_{n,2}^2(i,j,t),
    \quad B_{i,n}=\sum_{\substack{j\in\mathcal{I}_n(t)\\j>i}}b_{n,2}^2(i,j,t)
    \quad\text{and}\quad
    \sigma_n^2=\sum_{j\in\mathcal{I}_n(t)}A_{j,n}.
\]
By \eqref{proof:lemma_var_coeff_III} and \eqref{proof:clt_omitted_weights},
\begin{align*}
    \sigma_n^2
    &=\frac{nb}{\ell}\sum_{1\leq i<j\leq n}b_n^2(i,j,t)
    -\sum_{\substack{1\leq i<j\leq n\\i\notin\mathcal{I}_n(t)}}b_{n,2}^2(i,j,t)\\
    &=\frac{\lambda_K\lambda_H\Delta_m}{2}+o(1).
\end{align*}
Note that $|\mathcal{I}_n(t)|\asymp nb$ and $b_{n,2}(i,j,t)=0$ for
$|i-j|>mh+\ell$. Hence, by \eqref{proof:thm_clt_weight}, we have,
for each fixed $J\in\mathbb{N}$,
\begin{align*}
    \max_{j\in\mathcal{I}_n(t)} A_{j,n}
    +\max_{i\in\mathcal{I}_n(t)} B_{i,n}
    &=O(\ell)O\left(\frac{1}{nb\ell}\right)
    =O\left(\frac{1}{nb}\right)=o(\sigma_n^2),\\
    \sum_{j,j+J\in\mathcal{I}_n(t)} b_{n,2}^2(j,j+J,t)
    &=O(nb)O\left(\frac{1}{nb\ell}\right)
    =O\left(\frac{1}{\ell}\right)=o(\sigma_n^2),\\
    |\mathcal{I}_n(t)|\sum_{i\in\mathcal{I}_n(t)} B_{i,n}^2
    &=O\{(nb)^2\}O\left(\frac{1}{n^2b^2}\right)=O(\sigma_n^4).
\end{align*}
For $i<k<j$, $b_{n,2}(k,j,t)b_{n,2}(i,j,t)=0$ if $k-i>mh+\ell$.
Hence, by the Cauchy--Schwarz inequality,
\begin{align*}
    &\sum_{\substack{i,k\in\mathcal{I}_n(t)\\i<k}}
    \left\{\sum_{\substack{j\in\mathcal{I}_n(t)\\j>k}}
    b_{n,2}(k,j,t)b_{n,2}(i,j,t)\right\}^2\\
    &\quad\leq\sum_{\substack{i,k\in\mathcal{I}_n(t)\\0<k-i\leq mh+\ell}}
    B_{k,n}B_{i,n}
    =O(nb\ell)O\left(\frac{1}{n^2b^2}\right)
    =O\left(\frac{\ell}{nb}\right)=o(\sigma_n^4).
\end{align*}
Since $\|\tilde{\mathcal{D}}_0^{[\chi]}(t)\|^2=\tilde{v}^{[\chi]}(t)$
and $\E\{\tilde{M}_n^{[\chi]}(t)\}=0$, Theorem 1 of \cite{wu2007a}
and Slutsky's theorem give \eqref{proof:thm_v_clt_m} for each fixed $\chi$.
By Lemma \ref{lemma:uniform_lrv_chi}, $\tilde{v}^{[\chi]}(t)\to v(t)$
as $\chi\to\infty$. Hence, combining \eqref{proof:clt_double_limit} and
\eqref{proof:thm_v_clt_m}, we obtain
\begin{align*}
    \sqrt{\frac{nb}{\ell}}\left[\tilde{T}_n(t)-\E\{\tilde{T}_n(t)\}\right]
    \Rightarrow\Normal\left\{0,\frac{\lambda_K\lambda_H\Delta_m v^2(t)}{2}\right\}.
\end{align*}
Since $H$ is supported on $[-1/2,1/2]$, $b_n(i,i,t)=0$ for
$|i-nt|>nb/2$. Since $K_{\diff}(0)=1$ and $b_n(i,j,t)=b_n(j,i,t)$,
by \eqref{proof:thm_clt_weight} and Lemma \ref{lemma:moment_quadratic}
with $\zeta=2$ and $a_{i,j}=b_n(i,i,t)\I(i=j)$, we have, uniformly
for $t\in\mathcal{I}$,
\begin{align}
    &\left\|\tilde{v}_{\diff}^{(ZZ)}(t)-\E\{\tilde{v}_{\diff}^{(ZZ)}(t)\}
    -2\left[\tilde{T}_n(t)-\E\{\tilde{T}_n(t)\}\right]\right\|\nonumber\\
    &\quad=\left\|\frac{1}{nb}\sum_{i=1}^n H\left(\frac{t-i/n}{b}\right)
    \left[\tilde{Z}_i^2(t)-\E\{\tilde{Z}_i^2(t)\}\right]\right\|\nonumber\\
    &\quad\lesssim\sqrt{nb}\,\frac{|H|_{\infty}}{nb}
    (\Theta_{0,4}^{\tilde{Z}})^2
    =O\left(\frac{1}{\sqrt{nb}}\right)
    =o\left(\sqrt{\frac{\ell}{nb}}\right).
    \label{proof:lemma_var_diagonal}
\end{align}
Hence, by Slutsky's theorem,
\begin{align*}
    \left(\frac{nb}{\ell}\right)^{1/2} \left[ \hat{v}(t)  - \E \{\hat{v}(t)\} \right] &\Rightarrow \Normal\left\{ 0, 4\int_0^1 K^2(y) \dd y \lambda_H \Delta_m v^2(t)  \right\} \\ &=\Normal\left\{ 0, 2\lambda_K\lambda_H \Delta_m v^2(t)  \right\}.
\end{align*}

\subsection{Proof of Theorem \ref{thm:maximum_deviation}}\label{proof:max_dev}
The proof involves a series of approximations. We follow the
Gaussian approximation and Bonferroni arguments of
\cite{liu2010asymptotics,yang2022spectral}, with additional care
for local stationarity, trend robustness, and the differencing-kernel
representation. Let $C>0$ be a generic constant that may vary from
line to line.

\noindent\textit{Step 1. Trend robustness.}
As in the proof of Theorem \ref{thm:clt_v}, we have
\begin{align*}
    \hat{v}(t)-\E\{\hat{v}(t)\}
    &=
    \hat{v}^{(ZZ)}(t)-\E\{\hat{v}^{(ZZ)}(t)\}
    +\hat{v}^{(\mu Z)}(t)+\hat{v}^{(Z\mu)}(t).
\end{align*}
If $\mu\equiv\mu_0$, then
$\hat{v}^{(\mu Z)}(t)=\hat{v}^{(Z\mu)}(t)=0$.
For a nonconstant $\mu$, by the same argument as in the proof of
Lemma \ref{lemma:order_of_var}, we have
\begin{align*}
    \sqrt{\frac{nb}{\ell}}
    \sup_{t\in\mathcal{I}}
    \left\|\hat{v}^{(\mu Z)}(t)+\hat{v}^{(Z\mu)}(t)\right\| =
    O\left[\sqrt{\ell}\left\{
        \frac{\mathcal{C}mh}{n}
        +\mathcal{S}\left(\frac{mh}{nb}\right)^{1/2}
    \right\}\right].
\end{align*}
Hence, by the union bound and Markov's inequality, for each
$\epsilon>0$, we have
\begin{align}
    &\pr\left\{
        \sqrt{\frac{nb}{\ell}}
        \max_{t\in\mathcal{T}}
        \left|\hat{v}^{(\mu Z)}(t)+\hat{v}^{(Z\mu)}(t)\right|
        >\frac{\epsilon}{\sqrt{\log T_n}}
    \right\} \nonumber\\
    &\quad\leq
    \sum_{t\in\mathcal{T}}
    \pr\left\{
        \sqrt{\frac{nb}{\ell}}
        \left|\hat{v}^{(\mu Z)}(t)+\hat{v}^{(Z\mu)}(t)\right|
        >\frac{\epsilon}{\sqrt{\log T_n}}
    \right\} \nonumber\\
    &\quad\leq
    \frac{nb T_n\log T_n}{\ell\epsilon^2}
    \sup_{t\in\mathcal{I}}
    \left\|\hat{v}^{(\mu Z)}(t)+\hat{v}^{(Z\mu)}(t)\right\|^2
    \nonumber\\
    &\quad=
    O\left[
        \frac{T_n\ell\log T_n}{\epsilon^2}
        \left\{
            \frac{\mathcal{C}mh}{n}
            +\mathcal{S}\left(\frac{mh}{nb}\right)^{1/2}
        \right\}^2
    \right]
    =o(1),
    \label{proof:scb_mean}
\end{align}
where the last equality follows from Assumption
\ref{ass:mu_cond}.
Therefore, it suffices to prove the result under $\mu\equiv0$.

\noindent\textit{Step 2. Differencing-kernel representation
and $\chi$-dependent approximations.}
Recall that $\hat{v}_{\diff}^{(ZZ)}(t)$ is defined in
\eqref{eqt:diff_repre}. By Proposition
\ref{lemma:diff_kernel_approx} and
\eqref{eqt:diff-kernel-centering}, we have
\begin{align*}
    \sup_{t\in\mathcal{I}}
    \left\|\hat{v}(t)-\hat{v}_{\diff}^{(ZZ)}(t)\right\|
    &\leq
    \sup_{t\in\mathcal{I}}
    \left\|\hat{v}(t)-\hat{v}_{\diff}(t)\right\|+
    \sup_{t\in\mathcal{I}}
    \left\|\hat{v}_{\diff}(t)
    -\hat{v}_{\diff}^{(ZZ)}(t)\right\| \\
    &=O\left(\frac{\ell}{nb}\right)
    +o\left(\frac{\ell}{nb}\right)
    =O\left(\frac{\ell}{nb}\right).
\end{align*}
Thus, using the inequality $\|X-\E(X)\|\leq\|X\|$, we have
\begin{align*}
    \sup_{t\in\mathcal{I}}
    \left\|
    \hat{v}(t)-\E\{\hat{v}(t)\}
    -\hat{v}_{\diff}^{(ZZ)}(t)
    +\E\{\hat{v}_{\diff}^{(ZZ)}(t)\}
    \right\|
    &\leq
    \sup_{t\in\mathcal{I}}
    \left\|\hat{v}(t)-\hat{v}_{\diff}^{(ZZ)}(t)\right\|\\
    &=O\left(\frac{\ell}{nb}\right).
\end{align*}
Hence, by Markov's inequality and the union bound, for every
$\epsilon>0$, we have
\begin{align}\label{proof:max_diff_kernel}
    &\pr\left[
    \sqrt{\frac{nb}{\ell}}
    \max_{t\in\mathcal{T}}
    \left|
    \hat{v}(t)-\E\{\hat{v}(t)\}
    -\hat{v}_{\diff}^{(ZZ)}(t)
    +\E\{\hat{v}_{\diff}^{(ZZ)}(t)\}
    \right|
    >\frac{\epsilon}{\sqrt{\log T_n}}
    \right] \nonumber\\
    &\quad\leq
    \frac{nb\log T_n}{\epsilon^2\ell}
    \sum_{t\in\mathcal{T}}
    \left\|
    \hat{v}(t)-\E\{\hat{v}(t)\}
    -\hat{v}_{\diff}^{(ZZ)}(t)
    +\E\{\hat{v}_{\diff}^{(ZZ)}(t)\}
    \right\|^2 \nonumber\\
    &\quad=
    \frac{nbT_n\log T_n}{\epsilon^2\ell}
    O\left(\frac{\ell^2}{n^2b^2}\right)
    =O\left(\frac{T_n\ell\log T_n}{nb}\right)
    =o(1),
\end{align}
where the last equality follows from Assumption
\ref{ass:grid_con}.

Recall that $\tilde{Z}_i^{[\chi]}(t)$ is the $\chi$-dependent
approximation of $\tilde{Z}_i(t)$. Let
$\hat{v}_{\diff}^{[\chi]}(t)$ be
$\hat{v}_{\diff}^{(ZZ)}(t)$ with $Z_{i,n}$ replaced by
$\tilde{Z}_i^{[\chi]}(i/n)$. By Lemma
\ref{lemma:chi_approximation} and Assumption
\ref{ass:dependence_con}, we have
\begin{align}\label{proof:max_finite_memory}
    &\sqrt{\frac{nb}{\ell}}
    \max_{t\in\mathcal{T}}
    \left|
    \hat{v}_{\diff}^{(ZZ)}(t)
    -\E\{\hat{v}_{\diff}^{(ZZ)}(t)\}
    -\hat{v}_{\diff}^{[\chi]}(t)
    +\E\{\hat{v}_{\diff}^{[\chi]}(t)\}
    \right|
    =o_p\left(\frac{1}{\sqrt{\log T_n}}\right).
\end{align}
Combining \eqref{proof:max_diff_kernel} and
\eqref{proof:max_finite_memory}, we obtain
\begin{align*}
    &\sqrt{\frac{nb}{\ell}}
    \max_{t\in\mathcal{T}}
    \left|
    \hat{v}(t)-\E\{\hat{v}(t)\}
    -\hat{v}_{\diff}^{[\chi]}(t)
    +\E\{\hat{v}_{\diff}^{[\chi]}(t)\}
    \right|
    =o_p\left(\frac{1}{\sqrt{\log T_n}}\right).
\end{align*}
Hence, it suffices to prove the result with $\hat{v}(t)$
replaced by $\hat{v}_{\diff}^{[\chi]}(t)$.

\noindent\textit{Step 3. Truncation.}
For notational simplicity, we write
$\tilde{Z}_i^{[\chi]}=\tilde{Z}_i^{[\chi]}(i/n)$.
Define
\[
c_{n,i,j}(t)
=
K_{\diff}\left(\frac{i-j}{\ell}\right)
H\left\{\frac{t-\max(i,j)/n}{b}\right\}
\I(|i-j|\leq mh+\ell).
\]
Since $K_{\diff}$ is even and $K_{\diff}(0)=1$, we have
\begin{align}
\hat{v}_{\diff}^{[\chi]}(t)
-
\E\{\hat{v}_{\diff}^{[\chi]}(t)\}
&=
\frac{1}{nb}
\left\{
g_n^{[\chi]}(t)+d_n^{[\chi]}(t)
\right\},
\label{proof:max_off_diag}
\end{align}
where
\begin{align}
g_n^{[\chi]}(t)
&=
2\sum_{i=2}^n
\tilde{Z}_i^{[\chi]}
\sum_{j=1}^{i-1}
c_{n,i,j}(t)\tilde{Z}_j^{[\chi]}
-
2\E\left\{
\sum_{i=2}^n
\tilde{Z}_i^{[\chi]}
\sum_{j=1}^{i-1}
c_{n,i,j}(t)\tilde{Z}_j^{[\chi]}
\right\},
\label{proof:max_g}
\\
d_n^{[\chi]}(t)
&=
\sum_{i=1}^n
H\left(\frac{t-i/n}{b}\right)
\left[
|\tilde{Z}_i^{[\chi]}|^2
-
\E\{|\tilde{Z}_i^{[\chi]}|^2\}
\right].
\label{proof:max_diag}
\end{align}
By Lemma \ref{lemma:diag_approximation} and Assumption
\ref{ass:grid_con}, we have
\begin{align}\label{proof:max_diag_negligible}
\max_{t\in\mathcal{T}}
\frac{|d_n^{[\chi]}(t)|}{(nb\ell)^{1/2}}
=
o_p\left(\frac{1}{\sqrt{\log T_n}}\right).
\end{align}
Let $\alpha<1/4$ be sufficiently close to $1/4$ and let
$\chi$ be as in Assumption \ref{ass:dependence_con}. Define
\begin{align*}
    \hat{Z}_i^{[\chi]}
    =
    \tilde{Z}_i^{[\chi]}
    \I\left\{
    |\tilde{Z}_i^{[\chi]}|
    \leq
    (nb\ell)^\alpha
    \right\}
    \quad \text{and} \quad
    \bar{Z}_i^{[\chi]}
    =
    \hat{Z}_i^{[\chi]}-\E\{\hat{Z}_i^{[\chi]}\}.
\end{align*}
Define
\begin{align}
\bar{g}_n^{[\chi]}(t)
&=
2\sum_{i=2}^n
\bar{Z}_i^{[\chi]}
\sum_{j=1}^{i-1}
c_{n,i,j}(t)\bar{Z}_j^{[\chi]}
-
2\E\left\{
\sum_{i=2}^n
\bar{Z}_i^{[\chi]}
\sum_{j=1}^{i-1}
c_{n,i,j}(t)\bar{Z}_j^{[\chi]}
\right\}.
\label{proof:max_g_truncated}
\end{align}
By Lemma \ref{lemma:diff_m_dependent_truncation} and Assumptions
\ref{ass:grid_con} and \ref{ass:bw_cond}, we have
\begin{align}\label{proof:max_truncation}
\max_{t\in\mathcal{T}}
\frac{
|g_n^{[\chi]}(t)-\bar{g}_n^{[\chi]}(t)|
}{(nb\ell)^{1/2}}
=
o_p\left(\frac{1}{\sqrt{\log T_n}}\right).
\end{align}
Combining \eqref{proof:max_off_diag}, \eqref{proof:max_diag_negligible}
and \eqref{proof:max_truncation}, we obtain
\begin{align*}
    &\sqrt{\frac{nb}{\ell}}
    \max_{t\in\mathcal{T}}
    \left|\hat{v}_{\diff}^{[\chi]}(t)
    -\E\{\hat{v}_{\diff}^{[\chi]}(t)\}
    -\frac{\bar{g}_n^{[\chi]}(t)}{nb}\right| \\
    &\quad\leq
    \max_{t\in\mathcal{T}}\frac{|d_n^{[\chi]}(t)|}{\sqrt{nb\ell}}
    +\max_{t\in\mathcal{T}}
    \frac{|g_n^{[\chi]}(t)-\bar{g}_n^{[\chi]}(t)|}{\sqrt{nb\ell}}
    =o_p\left(\frac{1}{\sqrt{\log T_n}}\right).
\end{align*}

\noindent\textit{Step 4. Big-block and small-block approximation.}
Let $p_n = \lfloor \ell^{1+\beta} \rfloor$, $q_n = mh+\ell+\chi+1$, and $k_n = \lfloor n/(p_n+q_n) \rfloor$,
where $\beta>0$ is sufficiently close to zero.
Partition $\mathbb{Z}\cap[1,n]$ into alternating big blocks $B_j$
and small blocks $S_j$, where, for $1\leq j\leq k_n$,
\begin{align*}
    B_j &= \{(j-1)(p_n+q_n)+1,\dots,jp_n+(j-1)q_n\},\\
    S_j &= \{jp_n+(j-1)q_n+1,\dots,j(p_n+q_n)\},
\end{align*}
and let $S_{k_n+1}=\{i\in\mathbb{Z}:k_n(p_n+q_n)<i\leq n\}$.
Let $\bar{Y}_{i,t}=  2\bar{Z}_{i}^{[\chi]}\sum_{j=1}^{i-1} c_{n,i,j}(t) \bar{Z}_{j}^{[\chi]}$.
For $1 \leq j \leq k_n$, let
\begin{align}\label{eqt:def_U_V}
     U_j(t) = \sum_{i \in B_j} \{\bar{Y}_{i,t} - \E (\bar{Y}_{i,t})\}, \qquad
     V_j(t) = \sum_{i \in S_j} \{\bar{Y}_{i,t} - \E (\bar{Y}_{i,t})\}.
\end{align}
Also, set $V_{k_n+1}(t) = \sum_{i\in S_{k_n+1}}\{\bar{Y}_{i,t} - \E(\bar{Y}_{i,t})\}$.
Thus, by \eqref{proof:max_g_truncated},
\[
    \bar{g}_n^{[\chi]}(t)
    =\sum_{j=1}^{k_n}U_j(t)+\sum_{j=1}^{k_n+1}V_j(t).
\]
By construction, the random vectors
$\{U_j(t)\}_{t\in\mathcal{T}}$, $j=1,\dots,k_n$,
are independent.
Define the truncated version of $U_j(t)$ as
\begin{align}\label{eqt:def_UHat}
    \hat{U}_j(t) = U_j(t) \I\left\{ | U_j(t)| \leq \frac{(nb\ell)^{1/2}}{(\log \ell)^4} \right\} - \E \left[ U_j(t) \I\left\{ | U_j(t)| \leq \frac{(nb\ell)^{1/2}}{(\log \ell)^4} \right\} \right].
\end{align}
By the triangle inequality and Lemma \ref{lemma:big_small_blocks}, we have
\begin{align}\label{proof:thm_scb_f2}
    &\max_{t\in\mathcal{T}}
    \frac{\left|\bar{g}_n^{[\chi]}(t)-\sum_{j=1}^{k_n}\hat{U}_j(t)\right|}
         {\sqrt{nb\ell}} \nonumber\\
    &\quad\leq
    \max_{t\in\mathcal{T}}
    \frac{\left|\sum_{j=1}^{k_n}\{U_j(t)-\hat{U}_j(t)\}\right|}{\sqrt{nb\ell}}
    +\max_{t\in\mathcal{T}}
    \frac{\left|\sum_{j=1}^{k_n+1}V_j(t)\right|}{\sqrt{nb\ell}}
    =o_p\left(\frac{1}{\sqrt{\log T_n}}\right).
\end{align}

\noindent\textit{Step 5. Maximum deviation.}
For notational simplicity, write
\begin{align*}
    \hat{S}_n(t)
    &=\sqrt{\frac{nb}{\ell}}
    \frac{\hat{v}(t)-\E\{\hat{v}(t)\}}
         {\sqrt{2v^2(t)\lambda_K\lambda_H\Delta_m}}, \\
    S_n(t)
    &=\frac{\sum_{j=1}^{k_n}\hat{U}_j(t)}
         {\sqrt{2nb\ell v^2(t)\lambda_K\lambda_H\Delta_m}}.
\end{align*}
Since $\inf_{t\in[0,1]}v(t)>0$ by Assumption
\ref{ass:smoothness_gamme}, combining \eqref{proof:scb_mean},
\eqref{proof:max_diff_kernel}, \eqref{proof:max_finite_memory},
\eqref{proof:max_off_diag}, \eqref{proof:max_diag_negligible},
\eqref{proof:max_truncation} and \eqref{proof:thm_scb_f2}, we obtain
\[
    \max_{t\in\mathcal{T}}|\hat{S}_n(t)-S_n(t)|
    =o_p\left(\frac{1}{\sqrt{\log T_n}}\right).
\]
By Lemma \ref{lemma:big_block_scb}, for all $x\in\mathbb{R}$,
\[
    \pr\left\{\max_{t\in\mathcal{T}}S_n^2(t)-A_n\leq x\right\}
    \to\exp(-e^{-x/2}).
\]
Since $A_n=2\log T_n-\log(\pi\log T_n)$, we have
\[
    \max_{t\in\mathcal{T}}S_n^2(t)=A_n+O_p(1)
    \quad\text{and}\quad
    \max_{t\in\mathcal{T}}|S_n(t)|=O_p\left(\sqrt{\log T_n}\right).
\]
Hence, using the equality $a^2-b^2=(a-b)^2+2b(a-b)$, we obtain
\begin{align*}
    &\left|\max_{t\in\mathcal{T}}\hat{S}_n^2(t)
    -\max_{t\in\mathcal{T}}S_n^2(t)\right| \\
    &\quad\leq\max_{t\in\mathcal{T}}
    \left|\hat{S}_n^2(t)-S_n^2(t)\right| \\
    &\quad\leq\max_{t\in\mathcal{T}}|\hat{S}_n(t)-S_n(t)|^2
    +2\max_{t\in\mathcal{T}}|S_n(t)|
    \max_{t\in\mathcal{T}}|\hat{S}_n(t)-S_n(t)| \\
    &\quad=o_p\left(\frac{1}{\log T_n}\right)
    +O_p\left(\sqrt{\log T_n}\right)
    o_p\left(\frac{1}{\sqrt{\log T_n}}\right)
    =o_p(1).
\end{align*}
Therefore, by Slutsky's theorem, for all $x\in\mathbb{R}$,
\[
    \pr\left[
    \max_{t\in\mathcal{T}}\frac{nb}{\ell}
    \frac{|\hat{v}(t)-\E\{\hat{v}(t)\}|^2}
         {2v^2(t)\lambda_K\lambda_H\Delta_m}
    -A_n\leq x\right]\to\exp(-e^{-x/2}).
\]

{
\subsection{Proof of Corollary \ref{thm:CLT_CK}}
Fix $t\in\mathcal{I}'$. Since $\ell\asymp n^{r/(2qr+r+q)}$ and
$b\asymp n^{-q/(2qr+r+q)}$, we have
\[
    \ell^{-q}\asymp b^r\asymp\sqrt{\frac{\ell}{nb}}
    \quad\text{and}\quad
    \frac{\ell^3b}{n}\asymp n^{-2\{r(q-1)+q\}/(2qr+r+q)}\to0.
\]
If $\mu\equiv\mu_0$, then $\hat{v}_{\CK}(t)=\hat{v}_{\CK}^{(ZZ)}(t)$
by \eqref{eqt:diffStat}.
For a nonconstant $\mu$, by Lemma \ref{lemma:CK_robustness}, we have
\[
    \sqrt{\frac{nb}{\ell}}
    \left\|\hat{v}_{\CK}(t)-\hat{v}_{\CK}^{(ZZ)}(t)\right\|=o(1).
\]
Hence, by Slutsky's theorem, it suffices to consider $\mu\equiv0$.

We first compute $\E_0\{\hat{v}_{\CK}(t)\}-a_nv(t)$.
Since $a_n=1+\ell^{-q}+b^r/r!$, by \eqref{proof:CK_bias_zero}
and Theorem \ref{thm:bias_var_CK}, we have
\begin{align}\label{proof:CK_clt_bias}
    &\sqrt{\frac{nb}{\ell}}\left[\E_0\{\hat{v}_{\CK}(t)\}-a_nv(t)\right]
    =\sqrt{\frac{nb}{\ell}}\left[\Bias_0\{\hat{v}_{\CK}(t)\}-(a_n-1)v(t)\right]
    \nonumber\\*
    &\quad=\sqrt{\frac{nb}{\ell}}r_{\CK,\bias}
    =\sqrt{\frac{nb}{\ell}}\left\{
        o(b^r+\ell^{-q})+O\left(\frac{b^r}{\ell^q}
        +\frac{\ell}{nb}+\frac{\ell^2}{n}\right)\right\}\nonumber\\*
    &\quad=o(1)+O\left(\sqrt{\frac{\ell}{nb}}
        +\sqrt{\frac{\ell^3b}{n}}\right)=o(1).
\end{align}
Since $\mathcal{I}'\subseteq\mathcal{I}$, by
\eqref{proof:CK_centered_difference}, \eqref{proof:CK_clt_bias},
Theorem \ref{thm:clt_v} and Slutsky's theorem, we obtain
\begin{align*}
    &\sqrt{\frac{nb}{\ell}}\{\hat{v}_{\CK}(t)-a_nv(t)\}\\
    &\quad=\sqrt{\frac{nb}{\ell}}[\hat{v}_{\CK}(t)-\E_0\{\hat{v}_{\CK}(t)\}]
       +\sqrt{\frac{nb}{\ell}}[\E_0\{\hat{v}_{\CK}(t)\}-a_nv(t)]\\
    &\quad=\sqrt{\frac{nb}{\ell}}[\hat{v}(t)-\E_0\{\hat{v}(t)\}]+o_p(1)
    \Rightarrow\Normal\{0,2v^2(t)\lambda_K\lambda_H\Delta_m\}.
\end{align*}
}

{
\subsection{Proof of Corollary \ref{thm:maximum_deviation_CK}}
If $\mu\equiv\mu_0$, then $\hat{v}_{\CK}(t)=\hat{v}_{\CK}^{(ZZ)}(t)$
by \eqref{eqt:diffStat}.
For a nonconstant $\mu$, by Lemma \ref{lemma:CK_robustness} and
Assumption \ref{ass:mu_cond_CK}, we have
\begin{align*}
    \sqrt{\frac{nb\log T_n}{\ell}}\max_{t\in\mathcal{T}'}
    \left|\hat{v}_{\CK}^{(\mu\mu)}(t)\right| &=O\left[\sqrt{nb\ell\log T_n}\left\{
        \left(\frac{\mathcal{C}mh}{n}\right)^2
        +\frac{\mathcal{S}^2mh}{nb}
    \right\}\right]=o(1).
\end{align*}
As in \eqref{proof:scb_mean}, by the union bound, Markov's inequality
and Lemma \ref{lemma:CK_robustness}, for each $\epsilon>0$, we have
\begin{align*}
    &\pr\left\{\sqrt{\frac{nb\log T_n}{\ell}}
        \max_{t\in\mathcal{T}'}
        \left|\hat{v}_{\CK}^{(\mu Z)}(t)+\hat{v}_{\CK}^{(Z\mu)}(t)\right|
        >\epsilon\right\} \\*
    &\quad\leq\frac{nbT_n\log T_n}{\ell\epsilon^2}
        \sup_{t\in\mathcal{I}'}
        \left\|\hat{v}_{\CK}^{(\mu Z)}(t)+\hat{v}_{\CK}^{(Z\mu)}(t)\right\|^2 \\*
    &\quad=O\left[\frac{T_n\ell\log T_n}{\epsilon^2}\left\{
        \frac{\mathcal{C}mh}{n}+\mathcal{S}\sqrt{\frac{mh}{nb}}
    \right\}^2\right]=o(1),
\end{align*}
where the last equality follows from Assumption \ref{ass:mu_cond}.
Hence, the triangle inequality gives
\[
    \sqrt{\frac{nb\log T_n}{\ell}}
    \max_{t\in\mathcal{T}'}
    \left|\hat{v}_{\CK}(t)-\hat{v}_{\CK}^{(ZZ)}(t)\right|\inP 0.
\]
Thus, by Slutsky's theorem, it suffices to consider $\mu\equiv0$.

Recall that $\ell^{\circ}=\sqrt{\ell}$ and $b^{\circ}=\sqrt{b}$.
As in Section \ref{lemma:equiv_pc_nw_ll}, we use $nb$ as the
denominator of the kernel weights for both $\hat{v}(t)$ and
$\hat{v}_{\CK}(t)$. By \eqref{proof:CK_expansion} and the same
calculation as in the derivation of \eqref{proof:CK_centered_difference},
we obtain
\begin{align*}
    &\sqrt{\frac{nb}{\ell}}\sup_{t\in\mathcal{I}'}
    \left\|\hat{v}_{\CK}(t)-\hat{v}(t)
    -\E_0\{\hat{v}_{\CK}(t)-\hat{v}(t)\}\right\|\\
    &\quad=O\left\{
        |a_n-1|+\left(\frac{\ell^{\circ}}{\ell}\right)^{q+1/2}
        +\left(\frac{b}{b^{\circ}}\right)^{r+1/2}
    \right\}
    =O\left\{\ell^{-(2q+1)/4}+b^{(2r+1)/4}\right\},
\end{align*}
where the last equality follows from $a_n-1=\ell^{-q}+b^r/r!$
and $q,r\geq1$.
Since $\ell\asymp n^{r/(2qr+r+q)}$ and $b\asymp n^{-q/(2qr+r+q)}$,
we have $b^{-1}\asymp\ell^{q/r}$ and $\log T_n=O(\log n)$
by Assumption \ref{ass:grid_con}. Hence,
\begin{align*}
    &T_n\log T_n\{\ell^{-(q+1/2)}+b^{r+1/2}\} \\
    &\quad=\frac{T_nb}{\sqrt{\log T_n}}(\log T_n)^{3/2}
    O\{\ell^{-(q+1/2-q/r)}+b^{r-1/2}\}=o(1),
\end{align*}
since $T_nb=o(\sqrt{\log T_n})$ and $q+1/2-q/r\geq1/2$.
Thus, as in \eqref{proof:scb_mean}, by the union bound and Markov's
inequality, for each $\epsilon>0$, we have
\begin{align}\label{proof:CK_max_random}
    &\pr\left[\sqrt{\frac{nb\log T_n}{\ell}}\max_{t\in\mathcal{T}'}
    \left|\hat{v}_{\CK}(t)-\hat{v}(t)
    -\E_0\{\hat{v}_{\CK}(t)-\hat{v}(t)\}\right|>\epsilon\right]\nonumber\\
    &\quad\leq\frac{nb\log T_n}{\ell\epsilon^2}
    \sum_{t\in\mathcal{T}'}\left\|\hat{v}_{\CK}(t)-\hat{v}(t)
    -\E_0\{\hat{v}_{\CK}(t)-\hat{v}(t)\}\right\|^2\nonumber\\
    &\quad=O\left[\frac{T_n\log T_n}{\epsilon^2}
        \{\ell^{-(q+1/2)}+b^{r+1/2}\}\right]=o(1).
\end{align}

Finally, since $\mathcal{T}'\subseteq\mathcal{I}'$ and
$\inf_{t\in[0,1]}v(t)>0$, by the triangle inequality, we have
\begin{align*}
    &\sqrt{\frac{nb}{\ell}}\max_{t\in\mathcal{T}'}
    \frac{\left|\hat{v}_{\CK}(t)-a_nv(t)
        -[\hat{v}(t)-\E_0\{\hat{v}(t)\}]\right|}
         {\sqrt{2v^2(t)\lambda_K\lambda_H\Delta_m}} \\
    &\quad\lesssim
    \sqrt{\frac{nb}{\ell}}\max_{t\in\mathcal{T}'}
    \left|\hat{v}_{\CK}(t)-\hat{v}(t)
        -\E_0\{\hat{v}_{\CK}(t)-\hat{v}(t)\}\right| \\
    &\qquad+
    \sqrt{\frac{nb}{\ell}}\sup_{t\in\mathcal{I}'}
    \left|\E_0\{\hat{v}_{\CK}(t)\}-a_nv(t)\right| \\
    &\quad=o_p\left(\frac{1}{\sqrt{\log T_n}}\right)
    +o\left(\frac{1}{\sqrt{\log T_n}}\right)
    =o_p\left(\frac{1}{\sqrt{\log T_n}}\right),
\end{align*}
where the bounds for the first and second terms follow from
\eqref{proof:CK_max_random} and Lemma \ref{lemma:CK_max_bias}, respectively.
Since $e_n'\to0$, \eqref{proof:lemma_max_dev_grid} holds with
$e_n'$ in place of $e_n$. Hence, by \eqref{eqt:maximum_deviation}
on $\mathcal{T}'$ and the same calculation as in Step 5 of the proof
of Theorem \ref{thm:maximum_deviation}, we obtain
\begin{align*}
    &\max_{t\in\mathcal{T}'}\frac{nb}{\ell}
    \frac{|\hat{v}_{\CK}(t)-a_nv(t)|^2}{2v^2(t)\lambda_K\lambda_H\Delta_m}-A_n\\
    &\quad=\max_{t\in\mathcal{T}'}\frac{nb}{\ell}
    \frac{|\hat{v}(t)-\E_0\{\hat{v}(t)\}|^2}{2v^2(t)\lambda_K\lambda_H\Delta_m}
    -A_n+o_p(1).
\end{align*}
The result follows from \eqref{eqt:maximum_deviation} and Slutsky's theorem.
}

{
\subsection{Proof of Corollary \ref{coro:lrvh_max}}
(i) Under $H_0^{\LRH}$, $v(t)=\bar{v}=v_0>0$. Since $a_n\to1$,
by Lemma \ref{lemma:LRH_global_rate}, we have
\begin{align}\label{proof:LRH_global_null}
    \left|\frac{a_n}{1+\ell^{-q}}\hat{v}_{\CK,(m)}-a_nv_0\right|
    &=\frac{a_n}{1+\ell^{-q}}
    \left|\hat{v}_{\CK,(m)}-(1+\ell^{-q})v_0\right|\nonumber\\
    &=o_p\left(\sqrt{\frac{\ell}{nb\log T_n}}\right).
\end{align}
By Corollary \ref{thm:maximum_deviation_CK},
\[
    \frac{nb}{\ell}\max_{t\in\mathcal{T}'}
    \frac{|\hat{v}_{\CK,(m)}(t)-a_nv_0|^2}{2v_0^2\lambda_K\lambda_H\Delta_m}
    =A_n+O_p(1)=O_p(\log T_n).
\]
Hence,
\begin{equation}\label{proof:LRH_local_null}
    \max_{t\in\mathcal{T}'}|\hat{v}_{\CK,(m)}(t)-a_nv_0|
    =O_p\left(\sqrt{\frac{\ell\log T_n}{nb}}\right).
\end{equation}
Since $a_n-1=\ell^{-q}+b^r/r!=O\{\sqrt{\ell/(nb)}\}$,
by \eqref{proof:LRH_local_null}, we have
\begin{align*}
    \log T_n\max_{t\in\mathcal{T}'}|\hat{v}_{\CK,(m)}(t)-v_0|
    &\leq\log T_n\left\{\max_{t\in\mathcal{T}'}
    |\hat{v}_{\CK,(m)}(t)-a_nv_0|+|a_n-1|v_0\right\}\\
    &=O_p\left\{\sqrt{\frac{\ell}{nb}}(\log T_n)^{3/2}\right\}=o_p(1).
\end{align*}
Thus, since $v_0>0$, we obtain
\[
    \max_{t\in\mathcal{T}'}
    \left|\frac{1}{\hat{v}_{\CK,(m)}(t)}-\frac{1}{v_0}\right|
    =\max_{t\in\mathcal{T}'}
    \frac{|\hat{v}_{\CK,(m)}(t)-v_0|}{v_0|\hat{v}_{\CK,(m)}(t)|}
    =o_p\left(\frac{1}{\log T_n}\right).
\]
Adding and subtracting $a_nv_0$ and using \eqref{proof:LRH_global_null}
and \eqref{proof:LRH_local_null}, we obtain
\begin{align*}
    &\sqrt{\frac{nb}{\ell}}\max_{t\in\mathcal{T}'}
    \left|\frac{\hat{v}_{\CK,(m)}(t)-\{a_n/(1+\ell^{-q})\}\hat{v}_{\CK,(m)}}
    {\hat{v}_{\CK,(m)}(t)}
    -\frac{\hat{v}_{\CK,(m)}(t)-a_nv_0}{v_0}\right|\\*
    &\quad\leq\sqrt{\frac{nb}{\ell}}
    \left|\frac{a_n}{1+\ell^{-q}}\hat{v}_{\CK,(m)}-a_nv_0\right|
    \max_{t\in\mathcal{T}'}\frac{1}{|\hat{v}_{\CK,(m)}(t)|}\\*
    &\qquad+\sqrt{\frac{nb}{\ell}}
    \max_{t\in\mathcal{T}'}|\hat{v}_{\CK,(m)}(t)-a_nv_0|
    \max_{t\in\mathcal{T}'}
    \left|\frac{1}{\hat{v}_{\CK,(m)}(t)}-\frac{1}{v_0}\right|\\*
    &\quad=o_p\left(\frac{1}{\sqrt{\log T_n}}\right)O_p(1)
    +O_p\left(\sqrt{\log T_n}\right)o_p\left(\frac{1}{\log T_n}\right)
    =o_p\left(\frac{1}{\sqrt{\log T_n}}\right).
\end{align*}
Hence, by \eqref{eqt:testStat_LRH} and the same calculation as in
Step 5 of the proof of Theorem \ref{thm:maximum_deviation}, we have
\[
    \hat{\Gamma}_{\CK,(m)}^{\LRH}-A_n
    =\frac{nb}{\ell}\max_{t\in\mathcal{T}'}
    \frac{|\hat{v}_{\CK,(m)}(t)-a_nv_0|^2}{2v_0^2\lambda_K\lambda_H\Delta_m}
    -A_n+o_p(1).
\]
Therefore, by Corollary \ref{thm:maximum_deviation_CK} and
Slutsky's theorem, for all $x\in\mathbb{R}$,
\[
    \pr\{\hat{\Gamma}_{\CK,(m)}^{\LRH}-A_n\leq x\}
    \to\exp(-e^{-x/2}).
\]

(ii) Under $H_1^{\LRH}$, take $t_0\in(0,1)$ such that
$v(t_0)\neq\bar{v}$. Since $e_n'\to0$ and $T_n\to\infty$, by
Assumption \ref{ass:grid_con}, we may choose $t_n\in\mathcal{T}'$
such that $t_n\to t_0$. By Corollary \ref{thm:maximum_deviation_CK}
and the continuity of $v$, we have
\begin{align*}
    |\hat{v}_{\CK,(m)}(t_n)-v(t_0)|
    &\leq\max_{t\in\mathcal{T}'}|\hat{v}_{\CK,(m)}(t)-a_nv(t)|
    +|a_nv(t_n)-v(t_0)|\\
    &=O_p\left(\sqrt{\frac{\ell\log T_n}{nb}}\right)+o(1)=o_p(1).
\end{align*}
Moreover, by Lemma \ref{lemma:LRH_global_rate},
$\{a_n/(1+\ell^{-q})\}\hat{v}_{\CK,(m)}\inP\bar{v}$.
Hence, since $v(t_0)>0$, by \eqref{eqt:testStat_LRH}, we obtain
\begin{align*}
    \frac{\ell}{nb}\hat{\Gamma}_{\CK,(m)}^{\LRH}
    &\geq
    \frac{[\hat{v}_{\CK,(m)}(t_n)-\{a_n/(1+\ell^{-q})\}\hat{v}_{\CK,(m)}]^2}
         {2\hat{v}_{\CK,(m)}^2(t_n)\lambda_K\lambda_H\Delta_m}\\
    &\inP\frac{\{v(t_0)-\bar{v}\}^2}{2v^2(t_0)\lambda_K\lambda_H\Delta_m}>0.
\end{align*}
Since $A_n=O(\log T_n)=o(nb/\ell)$ by Assumption \ref{ass:grid_con},
it follows that $\hat{\Gamma}_{\CK,(m)}^{\LRH}-A_n\inP+\infty$.}

\subsection{Proof of Theorem \ref{thm:clt_theta}}
For notational simplicity, write $\hat{\vartheta}(t)=\hat{\vartheta}_{(m)}(t)$.
Recall that
\[
    \ell\kappa\hat{\vartheta}(t)=\hat{v}_{(0)}(t)-\hat{v}_{(m)}(t).
\]

(i) We first compute $\E_\mu\{\hat{\vartheta}(t)\}$.
By Theorem \ref{thm:robustness}, we have, uniformly for $t\in\mathcal{I}$,
\begin{align*}
    \E_\mu\{\hat{v}_{(0)}(t)\}-\E_0\{\hat{v}_{(0)}(t)\}
    &=\ell\kappa\vartheta_b(t)
    +O\left\{(\mathcal{C}+\mathcal{S}\mathcal{J})^2
        \left(1+\frac{\ell^2}{nb}\right)\right\},\\
    \E_\mu\{\hat{v}_{(m)}(t)\}-\E_0\{\hat{v}_{(m)}(t)\}
    &=O\left(\frac{\mathcal{S}^2\ell^2}{nb}
        +\frac{\mathcal{C}^2\ell^3}{n^2}\right),
\end{align*}
where we have used $h=2\ell$ and the fact that $m$ is fixed.
Adding and subtracting $\E_0\{\hat{v}_{(0)}(t)\}$ and
$\E_0\{\hat{v}_{(m)}(t)\}$, we obtain
\begin{align}\label{proof:bias_var_theta_1}
    &\E_\mu\{\hat{\vartheta}(t)\}-\vartheta_b(t)
    =\frac{\E_\mu\{\hat{v}_{(0)}(t)\}
                 -\E_\mu\{\hat{v}_{(m)}(t)\}}{\ell\kappa}
            -\vartheta_b(t)\nonumber\\
    &\quad=\frac{\E_0\{\hat{v}_{(0)}(t)\}
                 -\E_0\{\hat{v}_{(m)}(t)\}}{\ell\kappa}\nonumber\\
    &\qquad+\frac{\E_\mu\{\hat{v}_{(0)}(t)\}
                 -\E_0\{\hat{v}_{(0)}(t)\}
                 -\ell\kappa\vartheta_b(t)}{\ell\kappa}
    -\frac{\E_\mu\{\hat{v}_{(m)}(t)\}
                 -\E_0\{\hat{v}_{(m)}(t)\}}{\ell\kappa}\nonumber\\
    &\quad=\frac{\Bias_0\{\hat{v}_{(0)}(t)\}
                 -\Bias_0\{\hat{v}_{(m)}(t)\}}{\ell\kappa}
    +O\left\{(\mathcal{C}+\mathcal{S}\mathcal{J})^2
        \left(\frac{1}{\ell}+\frac{\ell}{nb}\right)
        +\frac{\mathcal{S}^2\ell}{nb}
        +\frac{\mathcal{C}^2\ell^2}{n^2}\right\}.
\end{align}
The same $\ell$ and $b$ are used for both differencing orders.
By Theorem \ref{thm:bias_var}, for $j\in\{0,m\}$, we have
\begin{align*}
    \Bias_0\{\hat{v}_{(j)}(t)\}
    &=\frac{Bv_q(t)}{\ell^q}+\frac{b^r\sigma_r v^{(r)}(t)}{r!}
    +o(\ell^{-q}+b^r)+O\left(\frac{\ell}{nb}+\frac{\ell^2}{n}\right).
\end{align*}
Hence, the difference in biases in \eqref{proof:bias_var_theta_1}
satisfies
\begin{align*}
    \frac{\Bias_0\{\hat{v}_{(0)}(t)\}-\Bias_0\{\hat{v}_{(m)}(t)\}}{\ell\kappa}
    &=o\left(\frac{1}{\ell^{q+1}}+\frac{b^r}{\ell}\right)
      +O\left(\frac{1}{nb}+\frac{\ell}{n}\right)
    =r_{\vartheta,\bias}.
\end{align*}

We next compute $\Var_\mu\{\hat{\vartheta}(t)\}$.
By Theorems \ref{thm:bias_var}(i) and \ref{thm:robustness},
uniformly for $t\in\mathcal{I}$, we have
\begin{align*}
    \left\|\hat{v}_{(0)}(t)-\E_\mu\{\hat{v}_{(0)}(t)\}\right\|
    &=O\left(\sqrt{\frac{\ell}{nb}}\right)
      +O\left\{\frac{\ell(\mathcal{C}+\mathcal{S}\mathcal{J})}{\sqrt{nb}}\right\},\\
    \left\|\hat{v}_{(m)}(t)-\E_\mu\{\hat{v}_{(m)}(t)\}\right\|
    &=O\left(\sqrt{\frac{\ell}{nb}}\right)
      +O\left\{\frac{\ell}{\sqrt{nb}}\left(
          \frac{\mathcal{C}\ell}{n}+\mathcal{S}\sqrt{\frac{\ell}{nb}}
      \right)\right\}.
\end{align*}
Hence, by Minkowski's inequality,
\begin{align}\label{proof:bias_var_theta_var_bound}
    \Var_\mu\{\hat{\vartheta}(t)\}
    &=\frac{1}{\ell^2\kappa^2}\left\|
        [\hat{v}_{(0)}(t)-\E_\mu\{\hat{v}_{(0)}(t)\}]
        -[\hat{v}_{(m)}(t)-\E_\mu\{\hat{v}_{(m)}(t)\}]
    \right\|^2\nonumber\\
    &\leq\frac{1}{\ell^2\kappa^2}
    \left[\sum_{j\in\{0,m\}}\left\|\hat{v}_{(j)}(t)
        -\E_\mu\{\hat{v}_{(j)}(t)\}\right\|\right]^2\nonumber\\
    &=O\left\{\frac{(\mathcal{C}+\mathcal{S}\mathcal{J})^2}{nb}
        +\frac{1}{nb\ell}\right\}
    + O\left\{\frac{1}{nb}\left(
        \frac{\mathcal{C}\ell}{n}+\mathcal{S}\sqrt{\frac{\ell}{nb}}
        \right)^2\right\}.
\end{align}

(ii) If $\mu\equiv\mu_0$, then $D_{i,n}=D_{i,n}^{(Z)}$ for both
differencing orders by \eqref{eqt:diffStat}. Thus, it suffices to consider
$\mu\equiv0$ in (ii) and (iii).
Since $\max\{(nb)^{1/(2q+1)},nb^{2r+1}\}\lesssim\ell\ll(n/b)^{1/3}$,
by (i), we have
\[
    \sqrt{nb\ell}\,\E_0\{\hat{\vartheta}(t)\}
    =o\left\{\sqrt{\frac{nb}{\ell}}(\ell^{-q}+b^r)\right\}
    +O\left(\sqrt{\frac{\ell}{nb}}+\sqrt{\frac{\ell^3b}{n}}\right)=o(1).
\]
By a straightforward modification of the proof of Theorem
\ref{thm:clt_v} with $K-K_{\diff}$ in place of $K_{\diff}$
in \eqref{proof:thm_clt_weight}, we obtain, for each fixed $t\in\mathcal{I}$,
\[
    \sqrt{nb\ell\kappa^2}
    [\hat{\vartheta}(t)-\E_0\{\hat{\vartheta}(t)\}]
    \Rightarrow\Normal\{0,2\lambda_K\lambda_H(\Delta_m-\Delta_0)v^2(t)\}.
\]
Hence, (ii) follows by Slutsky's theorem.

(iii) Since $K(k/\ell)=K_{\diff}(k/\ell)$ for $|k|\leq\ell$, by
\eqref{eqt:T1_1}, \eqref{proof:v_diff_mean} and Assumption
\ref{ass:smoothness_gamme} with $q+1$ and $j=0$, we have
\begin{align*}
    &\sqrt{nb\ell\log T_n}\sup_{t\in\mathcal{I}}
        \left|\E_0\{\hat{\vartheta}(t)\}\right|\\
    &\quad\lesssim\sqrt{\frac{nb\log T_n}{\ell}}\left\{
        \sum_{|k|>\ell}\sup_{t\in[0,1]}|\gamma_k(t)|
        +\frac{\ell}{nb}+\frac{\ell^2}{n}\right\}\\
    &\quad=O\left\{\sqrt{\log T_n}\left(
        \frac{1}{\ell}+\sqrt{\frac{\ell}{nb}}+\sqrt{\frac{\ell^3b}{n}}
    \right)\right\}=o(1),
\end{align*}
where we have used $\ell\asymp n^{r/(2qr+r+q)}$, $b\asymp n^{-q/(2qr+r+q)}$
and $\log T_n=O(\log n)$ by Assumption \ref{ass:grid_con}.
By a straightforward modification of the proof of Theorem
\ref{thm:maximum_deviation} with $K-K_{\diff}$ in place of
$K_{\diff}$ as in (ii), we obtain, for all $x\in\mathbb{R}$,
\[
    \pr\left[\max_{t\in\mathcal{T}}
    \frac{nb\ell\kappa^2|\hat{\vartheta}(t)-\E_0\{\hat{\vartheta}(t)\}|^2}
         {2v^2(t)\lambda_K\lambda_H(\Delta_m-\Delta_0)}
    -A_n\leq x\right]\to\exp(-e^{-x/2}).
\]
Hence, \eqref{eqt:maximum_deviation_theta} follows by the same
calculation as in Step 5 of the proof of Theorem \ref{thm:maximum_deviation}.

\subsection{Proof of Corollary \ref{coro:mst_max}}
(i) This follows by the same argument as in the proof of Corollary
\ref{coro:lrvh_max}(i) and Slutsky's theorem.

(ii) Since $\int_0^1\vartheta(t)\,\dd t>0$, there is a continuity point
$t_0\in(0,1)$ of $\mu$ such that $\vartheta(t_0)>0$.
By Assumption \ref{ass:grid_con}, take $t_n\in\mathcal{T}$ such that
$t_n\to t_0$. By continuity at $t_0$, $\vartheta_b(t_n)\to\vartheta(t_0)$.
Hence, by Theorem \ref{thm:clt_theta}(i),
$\hat{\vartheta}_{(m)}(t_n)\inP\vartheta(t_0)$.
By Theorems \ref{thm:bias_var}(i) and \ref{thm:robustness},
$\hat{v}_{(m)}(t_n)\inP v(t_0)$. Thus,
\[
    \frac{\hat{\Gamma}^{\MC}_{(m)}}{nb\ell}
    \geq \frac{\kappa^2\hat{\vartheta}_{(m)}^2(t_n)}
              {2\hat{v}_{(m)}^2(t_n)\lambda_K\lambda_H(\Delta_m-\Delta_0)}
    \inP \frac{\kappa^2\vartheta^2(t_0)}
              {2v^2(t_0)\lambda_K\lambda_H(\Delta_m-\Delta_0)}>0.
\]
Since $A_n=O(\log T_n)=o(nb\ell)$ by Assumption \ref{ass:grid_con},
it follows that $\hat{\Gamma}^{\MC}_{(m)}-A_n\inP+\infty$.

\subsection{Proof of Corollary \ref{coro:v_p_theory}}
For notational simplicity, we write
\[
    \hat{v}(t;K,H)=\hat{v}(t;\mathbb{X}_n,K,H,\ell,b,\mathbb{d}_m).
\]
As at the beginning of Appendix B, we omit the shift $mh/(2n)$
in both estimators and use $nb$ as the denominator in \eqref{eqt:gammaHat}.
Recall that
\begin{align*}
    \hat{v}(t;K,H)=\sum_{|k|<\ell}K(k/\ell)\hat{\gamma}_k(t),
    \quad
    \hat{\gamma}_k(t)=\frac{1}{nb}\sum_{i=mh+|k|+1}^n
    H\left(\frac{t-i/n}{b}\right)D_{i,n}D_{i-|k|,n}.
\end{align*}
Since $K_p(t)=|t|^pK(t)$, we have
\begin{align*}
    \frac{b^g}{\ell^p}\hat{v}_p^{(g)}(t)
    =\hat{v}(t;K_p,\bar{H}^{(g)}).
\end{align*}
Therefore, the statistical properties of $\hat{v}_p^{(g)}(t)$ can be
derived by the same arguments as for $\hat{v}(t)$.

Suppose $\mu(t)\equiv0$.
Let the differencing kernel representation and stationary approximation of $\hat{v}_{p}^{(g)}(t)$ be respectively
\begin{align*}
    \hat{v}_{p,\diff}^{(g)}(t)
    =
    \ell^p\sum_{|k|<mh+\ell}K_{p,\diff}\left(\frac{k}{\ell}\right)\hat{\gamma}_{k}^{(g)}(t)
    \quad \mbox{and} \quad
    \tilde{v}_p^{(g)}(t)
    =
    \hat{v}_p^{(g)}(t;\tilde{\mathbb{X}}_n(t)),
\end{align*}
where $K_{p,\diff}$ is the differencing kernel associated with $K_p$
and $\hat{\gamma}_{k}^{(g)}(t)$ in $\hat{v}_{p,\diff}^{(g)}(t)$ is computed with $m=0$.
Modifying Proposition \ref{lemma:diff_kernel_approx} and Proposition \ref{prop:statApprox},
we have
\begin{align*}
    \lVert \hat{v}_{p}^{(g)}(t) - \hat{v}_{p,\diff}^{(g)}(t)  \rVert
    &=
    O\left( \frac{\ell^{1+p}}{nb^{1+g}} \right), \\
    \lVert  \hat{v}_{p}^{(g)}(t) - \E \{\hat{v}_{p}^{(g)}(t)\}  -[ \tilde{v}_{p}^{(g)}(t) - \E\{ \tilde{v}_{p}^{(g)}(t)\} ] \rVert
    &= O\left(\frac{\ell^{2+p}}{nb^g}\right)
    +o\left(\sqrt{\frac{\ell^{1+2p}}{nb^{1+2g}}}\right).
\end{align*}
The bias of $\hat{v}_{p}^{(g)}(t)$ can be computed similarly as shown in Theorem \ref{thm:bias_var}.
The step that requires special attention is shown below. Since $\bar{H}^{(j)}(\pm1/2)=0$ for $0\leq j<g$,
integrating by parts $g$ times and using the symmetry of $\bar{H}$, we obtain
\begin{align*}
    &\frac{1}{nb^{g+1}} \sum_{i=|k|+1}^{n} \bar{H}^{(g)} \left( \frac{t-i/n}{b} \right) \gamma_{k}(i/n) \\
    &\quad=
    \frac{1}{b^g} \int_{-1/2}^{1/2} \bar{H}^{(g)}(y) \gamma_k(t-yb) \dd y+ O \left( \frac{1}{nb^{g+1}} \right) \\
    &\quad=
    \int_{-1/2}^{1/2} \bar{H}(y) \gamma_k^{(g)}(t+yb) \dd y + O \left( \frac{1}{nb^{g+1}} \right) \\
    &\quad=
    \int_{-1/2}^{1/2} \bar{H}(y)
    \left\{
    \sum_{j=0}^r \frac{(by)^j}{j!}
    \gamma_k^{(g+j)}(t) + o(b^r) \right\} \dd y + O\left(\frac{1}{nb^{g+1}}\right) \\
    &\quad=\gamma_k^{(g)}(t)+\frac{b^r\bar{\sigma}_r}{r!}\gamma_k^{(g+r)}(t)
    +o(b^r)+O\left(\frac{1}{nb^{g+1}}\right).
\end{align*}
By the same arguments as in \eqref{proof:v_diff_mean}--\eqref{eqt:bias_v},
the bias of $\hat{v}_{p}^{(g)}(t)$ is given by
\begin{align*}
    \Bias{_0\{ \hat{v}_{p}^{(g)}(t) \}}
    &=
    \frac{B v_{p+q}^{(g)}(t)}{\ell^{q}} + \frac{b^r\bar{\sigma}_r v^{(g+r)}_{p}(t)}{r!}
    + o(1/\ell^{q}) + o(b^r) \\
    &\quad + O\left(\frac{\ell^{1+p}}{nb^{1+g}}+\frac{\ell^{2+p}}{nb^g}\right).
\end{align*}
Similarly, by a straightforward modification of the proof of Lemma \ref{lemma:var_stat_appro} with $K$ and $H$ replaced by $K_p$ and $\bar{H}^{(g)}$, respectively, we have
\begin{align*}
    \Var{_0\{\tilde{v}(t;K_p,\bar{H}^{(g)})\}}
    &=
    \frac{2\ell v^2(t)\lambda_{K_p}\lambda_{\bar{H}^{(g)}}\Delta_m}{nb}
    + o\left(\frac{\ell}{nb}\right).
\end{align*}
Since $\ell^3b/n\to0$, multiplying both sides by $\ell^{2p}/b^{2g}$
and arguing as in \eqref{proof:stat_approx_se}, we obtain
\begin{align*}
    \Var_0\{\hat{v}_{p}^{(g)}(t)\}
    &=\Var_0\{\tilde{v}_{p}^{(g)}(t)\}
    +o\left(\frac{\ell^{1+2p}}{nb^{1+2g}}\right)\\
    &=\frac{2\ell^{1+2p}v^2(t)\lambda_{K_p}\lambda_{\bar{H}^{(g)}}\Delta_m}{nb^{1+2g}}
    +o\left(\frac{\ell^{1+2p}}{nb^{1+2g}}\right).
\end{align*}

Given the representation $\hat{v}_{p}^{(g)}(t)b^{g}/\ell^p=\hat{v}(t;K_p,\bar{H}^{(g)})$, the robustness and uniform rate of convergence of $\hat{v}_{p}^{(g)}(t)$ can be obtained by modifying the proofs of Theorem \ref{thm:robustness} and Lemma \ref{lemma:uniform}, respectively.

\subsection{Proof of Proposition \ref{thm:vartheta_behavior}}
(i) Suppose there is no change-point in $[t-b/2,t+b/2]$.
Then $s(\cdot)$ is constant over this interval, and hence
$s(t+yb)=s(t)$ for all $y\in[-1/2,1/2]$.
By the Riemann sum approximation, we have uniformly over
$t\in\mathcal{I}$ that
\begin{align*}
    \vartheta_b(t)
    &=
    \frac{1}{nb}
    \sum_{i=1}^n
    H\left(\frac{i/n-t}{b}\right)
    \{\mu(i/n)-\bar{\mu}\}^2\\
    &=
    \int_{-1/2}^{1/2}
    H(y)
    \{\mu(t+yb)-\bar{\mu}\}^2
    \dd y
    +
    O\left\{
    \frac{(\mathcal{C}+\mathcal{S}\mathcal{J})^2}{nb}
    \right\}.
\end{align*}
Since $s(t+yb)=s(t)$,
\[
    \mu(t+yb)-\mu(t)
    =
    c(t+yb)-c(t).
\]
Since $c^{(1)}$ is Lipschitz continuous, by Taylor expansion,
uniformly over $y\in[-1/2,1/2]$,
\begin{align*}
    c(t+yb)-c(t)
    =
    yb\,c^{(1)}(t)
    +
    O(\mathcal{C}_1b^2).
\end{align*}
Therefore,
\begin{align*}
\{\mu(t+yb)-\bar{\mu}\}^2
&=
\{\mu(t)-\bar{\mu}\}^2
+
2yb\{\mu(t)-\bar{\mu}\}c^{(1)}(t)+
O\left[
b^2\left\{
\mathcal{C}^2
+
\mathcal{C}_1(\mathcal{C}+\mathcal{S}\mathcal{J})
\right\}
\right],
\end{align*}
where we use
$|\mu(t)-\bar{\mu}|=O(\mathcal{C}+\mathcal{S}\mathcal{J})$
and $|c^{(1)}(t)|\leq\mathcal{C}$.
It follows that
\begin{align*}
\vartheta_b(t)
&=
\int_{-1/2}^{1/2}
H(y)
\Big[
\{\mu(t)-\bar{\mu}\}^2
+
2yb\{\mu(t)-\bar{\mu}\}c^{(1)}(t)
\Big]
\dd y\\
&\quad+
O\left[
b^2\left\{
\mathcal{C}^2
+
\mathcal{C}_1(\mathcal{C}+\mathcal{S}\mathcal{J})
\right\}
\right]
+
O\left\{
\frac{(\mathcal{C}+\mathcal{S}\mathcal{J})^2}{nb}
\right\}\\
&=
\{\mu(t)-\bar{\mu}\}^2
+
O\left[
b^2\left\{
\mathcal{C}^2
+
\mathcal{C}_1(\mathcal{C}+\mathcal{S}\mathcal{J})
\right\}
\right]
+
O\left\{
\frac{(\mathcal{C}+\mathcal{S}\mathcal{J})^2}{nb}
\right\},
\end{align*}
where the last line follows since
$\int_{\mathbb{R}}H(y)\dd y=1$ and
$\int_{\mathbb{R}}yH(y)\dd y=0$.

(ii) Suppose there is exactly one change-point
$t_0\in[t-b/2,t+b/2]$.
By the Riemann sum approximation,
\begin{align}\label{proof:prop_var_behavour_1}
\vartheta_b(t)
&=
\int_{-1/2}^{1/2}
H(y)
\{\mu(t+yb)-\bar{\mu}\}^2
\dd y
+
O\left\{
\frac{(\mathcal{C}+\mathcal{S}\mathcal{J})^2}{nb}
\right\}\nonumber\\
&=
\int_{-1/2}^{(t_0-t)/b}
H(y)
\{c(t+yb)+s(t_0^-)-\bar{\mu}\}^2
\dd y\nonumber\\
&\quad+
\int_{(t_0-t)/b}^{1/2}
H(y)
\{c(t+yb)+s(t_0^+)-\bar{\mu}\}^2
\dd y+
O\left\{
\frac{(\mathcal{C}+\mathcal{S}\mathcal{J})^2}{nb}
\right\}.
\end{align}
We compute the two integrals in
\eqref{proof:prop_var_behavour_1} one by one.
Note that $|t-t_0|=O(b)$.
Since $c^{(1)}$ is Lipschitz continuous, by Taylor expansion,
uniformly over $y\in[-1/2,1/2]$,
\begin{align*}
c(t+yb)
=
c(t_0)
+
c^{(1)}(t_0)(t+yb-t_0)
+
O\{\mathcal{C}_1(t+yb-t_0)^2\}.
\end{align*}
Hence,
\begin{align}\label{proof:prop_var_behavour_2}
&\int_{-1/2}^{(t_0-t)/b}
H(y)
\{c(t+yb)+s(t_0^-)-\bar{\mu}\}^2
\dd y\nonumber\\
&\quad=
\int_{-1/2}^{(t_0-t)/b}
H(y)
\left[
\{\mu(t_0^-)-\bar{\mu}\}^2
+
2\{\mu(t_0^-)-\bar{\mu}\}
c^{(1)}(t_0)(t+yb-t_0)
\right]
\dd y\nonumber\\
&\qquad+
O\left[
b^2\left\{
\mathcal{C}^2
+
\mathcal{C}_1(\mathcal{C}+\mathcal{S}\mathcal{J})
\right\}
\right]\nonumber\\
&\quad=
\{\mu(t_0^-)-\bar{\mu}\}^2
\int_{-1/2}^{(t_0-t)/b}H(y)\dd y\nonumber\\
&\qquad+
2\{\mu(t_0^-)-\bar{\mu}\}c^{(1)}(t_0)
\left\{
(t-t_0)
\int_{-1/2}^{(t_0-t)/b}H(y)\dd y
+
b\int_{-1/2}^{(t_0-t)/b}yH(y)\dd y
\right\}\nonumber\\
&\qquad+
O\left[
b^2\left\{
\mathcal{C}^2
+
\mathcal{C}_1(\mathcal{C}+\mathcal{S}\mathcal{J})
\right\}
\right]\nonumber\\
&\quad=
\{\mu(t_0^-)-\bar{\mu}\}^2
\int_{-1/2}^{(t_0-t)/b}H(y)\dd y
+
O\left\{
\mathcal{C}(\mathcal{C}+\mathcal{S}\mathcal{J})b
\right\}+
O\left[
b^2\left\{
\mathcal{C}^2
+
\mathcal{C}_1(\mathcal{C}+\mathcal{S}\mathcal{J})
\right\}
\right].
\end{align}
Similarly,
\begin{align}\label{proof:prop_var_behavour_3}
&\int_{(t_0-t)/b}^{1/2}
H(y)
\{c(t+yb)+s(t_0^+)-\bar{\mu}\}^2
\dd y\nonumber\\
&\quad=
\{\mu(t_0^+)-\bar{\mu}\}^2
\int_{(t_0-t)/b}^{1/2}H(y)\dd y
+
O\left\{
\mathcal{C}(\mathcal{C}+\mathcal{S}\mathcal{J})b
\right\}+
O\left[
b^2\left\{
\mathcal{C}^2
+
\mathcal{C}_1(\mathcal{C}+\mathcal{S}\mathcal{J})
\right\}
\right].
\end{align}
Substituting \eqref{proof:prop_var_behavour_2} and
\eqref{proof:prop_var_behavour_3} into \eqref{proof:prop_var_behavour_1}
completes the proof.

\subsection{Proof of Theorem \ref{thm:clt_theta_aggregated}}

(i) For notational simplicity, write $\hat{\vartheta}=\hat{\vartheta}_{(m)}$.
We first show \eqref{eqt:vartheta_representation}. As at the beginning of
Appendix B, we use the denominator $nb$ and omit the shift $jh/(2n)$
for differencing order $j\in\{0,m\}$. Let
\[
    w_i=\frac{1}{b}\int_0^1 H\left(\frac{i/n-t}{b}\right)\dd t
    =\int_{(i-n)/(nb)}^{i/(nb)}H(y)\dd y.
\]
Interchanging summation and integration, we obtain
\begin{align}\label{proof:thm_vartheta_representation}
    \int_0^1\hat{v}_{(j)}(t)\dd t-\hat{v}_{(j)}
    &=\frac{1}{n}\sum_{|k|<\ell}K(k/\ell)
    \sum_{i=jh+|k|+1}^n(w_i-1)D_{i,n}D_{i-|k|,n}.
\end{align}
Since $H(y)=0$ for $|y|\geq1/2$ and $\int_{-1/2}^{1/2}H(y)\dd y=1$,
\begin{align*}
    1-w_i
    &=\frac{1}{b}\left(\int_{-b/2}^0+\int_1^{1+b/2}\right)
       H\left(\frac{i/n-t}{b}\right)\dd t\\
    &=\begin{cases}
        \displaystyle\int_{i/(nb)}^{1/2}H(y)\dd y, & i<nb/2,\\
        0, & nb/2\leq i\leq n-nb/2,\\
        \displaystyle\int_{-1/2}^{(i-n)/(nb)}H(y)\dd y, & i>n-nb/2.
    \end{cases}
\end{align*}
Hence, $\sum_{i=1}^n|1-w_i|=O(nb)$. By \eqref{eqt:diffStat}
and Assumption \ref{ass:statApprox},
$\max_{jh<i\leq n}\|D_{i,n}\|_4=O(1+\mathcal{C}+\mathcal{S}\mathcal{J})$.
By \eqref{proof:thm_vartheta_representation}, Minkowski's inequality
and H\"older's inequality,
\begin{align*}
    &\frac{1}{\ell}\left\|\int_0^1\hat{v}_{(j)}(t)\dd t-\hat{v}_{(j)}\right\|\\
    &\quad\leq\frac{1}{n\ell}\sum_{|k|<\ell}|K(k/\ell)|
    \sum_{i=jh+|k|+1}^n |1-w_i|\|D_{i,n}\|_4\|D_{i-|k|,n}\|_4\\
    &\quad=O\left\{b(1+\mathcal{C}+\mathcal{S}\mathcal{J})^2\right\}.
\end{align*}
Subtracting \eqref{proof:thm_vartheta_representation} for differencing
order $j=m$ from that for $j=0$ and dividing by $\ell\kappa$, we obtain
\begin{align}\label{proof:vartheta_integrated_representation}
    \int_0^1\hat{\vartheta}_{(m)}(t)\dd t
    &=\frac{1}{\ell\kappa}\left\{
        \int_0^1\hat{v}_{(0)}(t)\dd t
        -\int_0^1\hat{v}_{(m)}(t)\dd t
    \right\}\nonumber\\
    &=\frac{\hat{v}_{(0)}-\hat{v}_{(m)}}{\ell\kappa}
    +O_p\left\{b(1+\mathcal{C}+\mathcal{S}\mathcal{J})^2\right\}\nonumber\\
    &=\hat{\vartheta}+o_p(1),
\end{align}
where the last equality follows from $b\to0$ and
$b(\mathcal{C}+\mathcal{S}\mathcal{J})^2\to0$.

We next compute the bias under $\mu\equiv0$. For differencing order
$m\geq0$, write $\hat{v}=\hat{v}_{(m)}$ and let
\begin{align*}
    \hat{v}_{\diff}
    &=\sum_{|k|\leq mh+\ell}K_{\diff}(k/\ell)\hat{\gamma}_k^X,
    &\hat{\gamma}_k^X
    &=\frac{1}{n}\sum_{i=|k|+1}^n
    (X_{i,n}-\bar{X}_n)(X_{i-|k|,n}-\bar{X}_n),\\
    \hat{v}_{\diff}^{(ZZ)}
    &=\sum_{|k|\leq mh+\ell}K_{\diff}(k/\ell)\hat{\gamma}_k^Z,
    &\hat{\gamma}_k^Z
    &=\frac{1}{n}\sum_{i=|k|+1}^n Z_{i,n}Z_{i-|k|,n}.
\end{align*}
For $m=0$, $\hat{v}=\hat{v}_{\diff}$. For $m\geq1$,
by a straightforward modification of \eqref{eqt:Kdiff-representation}
and \eqref{eqt:endpoint-bound} in the proof of Proposition
\ref{lemma:diff_kernel_approx} with $b^{-1}H\{(i/n-t)/b\}$ replaced by $1$, we have
\begin{align}\label{proof:thm_vartheta_diff}
    \|\hat{v}-\hat{v}_{\diff}\|=O(\ell/n).
\end{align}
By Lemma A1 of \cite{ZhangWu2011testing} and Assumptions
\ref{ass:statApprox}--\ref{ass:stability},
$\|\bar{Z}_n\|_4=O(n^{-1/2})$ and, uniformly for $|k|\leq mh+\ell$,
\begin{align*}
    \|\hat{\gamma}_k^X-\hat{\gamma}_k^Z\|
    &\leq\|\bar{Z}_n\|_4
    \left\|\frac{1}{n}\sum_{i=|k|+1}^n(Z_{i,n}+Z_{i-|k|,n})\right\|_4
    +\|\bar{Z}_n\|_4^2=O(1/n).
\end{align*}
Hence, by \eqref{proof:thm_vartheta_diff},
\begin{align}\label{proof:thm_v_overall_1}
    \|\hat{v}-\hat{v}_{\diff}^{(ZZ)}\|
    &\leq\|\hat{v}-\hat{v}_{\diff}\|
    +\sum_{|k|\leq mh+\ell}|K_{\diff}(k/\ell)|
    \|\hat{\gamma}_k^X-\hat{\gamma}_k^Z\|
    =O(\ell/n).
\end{align}
Let $\bar{\gamma}_k=\int_0^1\gamma_k(t)\dd t$. By Assumption
\ref{ass:smoothness_gamme}, $\bar{v}=\int_0^1v(t)\dd t
=\sum_{k\in\mathbb{Z}}\bar{\gamma}_k$.
As in \eqref{proof:v_diff_mean}, we have
\begin{align}\label{proof:thm_v_overall_2}
    \E_0\{\hat{v}_{\diff}^{(ZZ)}\}-\bar{v}
    &=\sum_{|k|\leq mh+\ell}K_{\diff}(k/\ell)
    \frac{1}{n}\sum_{i=|k|+1}^n
    \left\{\gamma_k(i/n)+O\left(\frac{1+|k|}{n}\right)\right\}
    -\bar{v}\nonumber\\
    &=\sum_{|k|\leq mh+\ell}K_{\diff}(k/\ell)
    \frac{1}{n}\sum_{i=|k|+1}^n\gamma_k(i/n)
    -\bar{v}+O(\ell^2/n).
\end{align}
By the Riemann sum approximation,
\begin{align*}
    \left|\frac{1}{n}\sum_{i=|k|+1}^n\gamma_k(i/n)-\bar{\gamma}_k\right|
    &\leq\frac{1}{n}\sup_{t\in[0,1]}|\gamma_k^{(1)}(t)|
    +\frac{|k|}{n}\sup_{t\in[0,1]}|\gamma_k(t)|.
\end{align*}
For $h=2\ell$, $K_{\diff}(k/\ell)=K(k/\ell)$ for $|k|<\ell$.
Thus, by \eqref{proof:thm_v_overall_2} and Assumption
\ref{ass:smoothness_gamme} with $j=0,1$,
\begin{align}\label{proof:thm_v_overall_3}
    \E_0\{\hat{v}_{\diff}^{(ZZ)}\}-\bar{v}
    &=\sum_{|k|<\ell}\{K(k/\ell)-1\}\bar{\gamma}_k
      +\sum_{|k|\geq\ell}\{K_{\diff}(k/\ell)-1\}\bar{\gamma}_k
      +O(\ell^2/n).
\end{align}
By Assumption \ref{ass:smoothness_gamme} with $j=0$,
\[
    \left|\sum_{|k|\geq\ell}\{K_{\diff}(k/\ell)-1\}\bar{\gamma}_k\right|
    \leq\frac{O(1)}{\ell^q}\sum_{|k|\geq\ell}|k|^q|\bar{\gamma}_k|
    =o(\ell^{-q}).
\]
Hence, by \eqref{proof:thm_v_overall_1} and \eqref{proof:thm_v_overall_3},
as in the derivation of \eqref{eqt:bias_v}, we obtain
\begin{align}\label{proof:thm_v_bias_1}
    \Bias_0\{\hat{v}_{(m)};\bar{v}\}
    &=\frac{B}{\ell^q}\int_0^1v_q(t)\dd t+o(\ell^{-q})+O(\ell^2/n).
\end{align}
Subtracting \eqref{proof:thm_v_bias_1} for differencing order $m$
from that for differencing order $0$ gives
\begin{align}\label{proof:thm_v_bias_diff}
    \E_0(\hat{\vartheta})
    &=\frac{\E_0\{\hat{v}_{(0)}\}-\E_0\{\hat{v}_{(m)}\}}{\ell\kappa}
    =o(\ell^{-q-1})+O(\ell/n).
\end{align}

We now consider a nonconstant mean. As in \eqref{proof:thm_robust_1}
with $b^{-1}H\{(i/n-t)/b\}$ replaced by $1$,
for $j\in\{0,m\}$, we have
\[
    \E_\mu\{\hat{v}_{(j)}\}-\E_0\{\hat{v}_{(j)}\}
    =\frac{1}{n}\sum_{|k|<\ell}K(k/\ell)
       \sum_{i=jh+|k|+1}^n D_{i,n}^{(\mu)}D_{i-|k|,n}^{(\mu)}.
\]
For $m\geq1$, each change-point affects at most $mh$ difference statistics.
The spacing condition $\mathcal{G}\gtrsim\ell+mh$ ensures that
$|D_{i,n}^{(s)}|=O(\mathcal{S})$.
As in \eqref{eqt:D_s_bound} and \eqref{eqt:D_c_bound}, we have
\[
    \sum_{i=mh+1}^n|D_{i,n}^{(\mu)}|^2
    \leq 2\sum_{i=mh+1}^n\{|D_{i,n}^{(s)}|^2+|D_{i,n}^{(c)}|^2\}
    =O\left(\mathcal{S}^2mh\mathcal{J}
       +\frac{\mathcal{C}^2m^2h^2}{n}\right).
\]
By the Cauchy--Schwarz inequality,
\begin{align}\label{proof:thm_v_bias_2}
    \left|\E_\mu\{\hat{v}_{(m)}\}-\E_0\{\hat{v}_{(m)}\}\right|
    &\leq\frac{O(\ell)}{n}\sum_{i=mh+1}^n|D_{i,n}^{(\mu)}|^2
    =O\left(\frac{\mathcal{S}^2\ell mh\mathcal{J}}{n}
       +\frac{\mathcal{C}^2\ell m^2h^2}{n^2}\right).
\end{align}
For differencing order $0$, let $\bar{\mu}_n=\sum_{i=1}^n\mu_i/n$.
By \eqref{eqt:mu}, for $|k|<\ell$,
\[
    \sum_{i=|k|+1}^n|\mu_i-\mu_{i-|k|}|
    \leq |k|\sum_{i=2}^n|\mu_i-\mu_{i-1}|
    \leq |k|(\mathcal{C}+\mathcal{S}\mathcal{J}).
\]
Since $\max_i|\mu_i-\bar{\mu}_n|=O(\mathcal{C}+\mathcal{S}\mathcal{J})$,
we have
\begin{align*}
    &\frac{1}{n}\sum_{i=|k|+1}^n(\mu_i-\bar{\mu}_n)(\mu_{i-|k|}-\bar{\mu}_n)\\
    &\quad=\frac{1}{n}\sum_{i=1}^n(\mu_i-\bar{\mu}_n)^2
    -\frac{1}{n}\sum_{i=1}^{|k|}(\mu_i-\bar{\mu}_n)^2
    +\frac{1}{n}\sum_{i=|k|+1}^n(\mu_i-\bar{\mu}_n)(\mu_{i-|k|}-\mu_i)\\
    &\quad=\vartheta+O\left\{\frac{1+|k|}{n}
       (\mathcal{C}+\mathcal{S}\mathcal{J})^2\right\},
\end{align*}
where the last equality follows by the Riemann sum approximation.
Using $\sum_{|k|<\ell}K(k/\ell)=\ell\kappa+O(1)$, we obtain
\begin{align}\label{proof:global_theta_mean_zero_order}
    \frac{\E_\mu\{\hat{v}_{(0)}\}-\E_0\{\hat{v}_{(0)}\}}{\ell\kappa}
    &=\frac{\vartheta}{\ell\kappa}\sum_{|k|<\ell}K(k/\ell)
      +O\left\{\frac{\ell}{n}(\mathcal{C}+\mathcal{S}\mathcal{J})^2\right\}
      \nonumber\\
    &=\vartheta+O\left\{(\mathcal{C}+\mathcal{S}\mathcal{J})^2
        \left(\frac{1}{\ell}+\frac{\ell}{n}\right)\right\}.
\end{align}
Combining \eqref{proof:thm_v_bias_diff}, \eqref{proof:thm_v_bias_2}
and \eqref{proof:global_theta_mean_zero_order} and using $h=2\ell$, we obtain
\begin{align}\label{proof:thm_v_bias_3}
    \E_\mu(\hat{\vartheta})-\vartheta
    &=\vartheta\left\{\frac{1}{\ell\kappa}\sum_{|k|<\ell}K(k/\ell)-1\right\}
      +O\left\{\frac{\ell}{n}(\mathcal{C}+\mathcal{S}\mathcal{J})^2\right\}
      \nonumber\\
    &\quad+o(\ell^{-q-1})+O(\ell/n)\nonumber\\
    &=O\left\{(\mathcal{C}+\mathcal{S}\mathcal{J})^2
       \left(\frac{1}{\ell}+\frac{\ell}{n}\right)\right\}
       +o(\ell^{-q-1})+O(\ell/n).
\end{align}

Next, we compute the variance under $\mu\equiv0$.
Let $\breve{v}_{(m)}$ be $\hat{v}_{\diff}^{(ZZ)}$ with $Z_{i,n}$
replaced by $\tilde{Z}_i(i/n)$. By Assumption \ref{ass:statApprox}
and \eqref{proof:thm_v_overall_1},
\begin{align*}
    \|\hat{v}_{(m)}-\breve{v}_{(m)}\|
    &\leq\|\hat{v}_{(m)}-\hat{v}_{\diff}^{(ZZ)}\|
    +\|\hat{v}_{\diff}^{(ZZ)}-\breve{v}_{(m)}\|=O(\ell/n).
\end{align*}
By the symmetry of $K_{\diff}$, we can write
\[
    \breve{v}_{(m)}=\frac{1}{n}\sum_{i,j=1}^n c_{i,j}
       \tilde{Z}_i(i/n)\tilde{Z}_j(j/n),
    \qquad c_{i,j}=K_{\diff}\{(i-j)/\ell\}.
\]
Here $c_{i,j}=0$ for $|i-j|>mh+\ell$ and $\max_{i,j}|c_{i,j}|=O(1)$. Thus,
\[
    \max_{1\leq i\leq n}\sum_{j=1}^n c_{i,j}^2
    =\max_{1\leq j\leq n}\sum_{i=1}^n c_{i,j}^2=O(\ell).
\]
By Lemma \ref{lemma:moment_quadratic} with $\zeta=2$ and $a_{i,j}=c_{i,j}/n$,
\begin{align}\label{proof:breve_var_bound}
    \left\|\breve{v}_{(m)}-\E_0\{\breve{v}_{(m)}\}\right\|
    &=O\left(\sqrt{n}\frac{\sqrt{\ell}}{n}\right)
    =O\left(\sqrt{\frac{\ell}{n}}\right).
\end{align}
Hence, by Minkowski's inequality,
\begin{align}\label{proof:thm_v_var_1}
    \left\|\hat{v}_{(m)}-\E_0\{\hat{v}_{(m)}\}\right\|
    &\leq\left\|\breve{v}_{(m)}-\E_0\{\breve{v}_{(m)}\}\right\|
    +\|\hat{v}_{(m)}-\breve{v}_{(m)}\|
    =O\left(\sqrt{\frac{\ell}{n}}\right).
\end{align}

For a nonconstant mean, by \eqref{proof:thm_robust_1} with
$b^{-1}H\{(i/n-t)/b\}$ replaced by $1$, we have, for $j\in\{0,m\}$,
\begin{align*}
    \hat{v}_{(j)}^{(\mu Z)}
    &=\sum_{i=jh+1}^n\alpha_iD_{i,n}^{(Z)},\qquad
    \alpha_i=\frac{1}{n}\sum_{\substack{|k|<\ell\\i+|k|\leq n}}
    K(k/\ell)D_{i+|k|,n}^{(\mu)}.
\end{align*}
By the Cauchy--Schwarz inequality,
\[
    \sum_{i=jh+1}^n\alpha_i^2
    \leq\frac{O(\ell)}{n^2}\sum_{|k|<\ell}
      \sum_{i=jh+1}^{n-|k|}|D_{i+|k|,n}^{(\mu)}|^2
    \leq\frac{O(\ell^2)}{n^2}\sum_{i=jh+1}^n|D_{i,n}^{(\mu)}|^2.
\]
By the same calculation as in \eqref{eqt:lemma_order_var_2} and
\eqref{eqt:lemma_order_var_3} in the proof of Lemma \ref{lemma:order_of_var},
\begin{align*}
    \|\hat{v}_{(j)}^{(\mu Z)}\|
    &=O\left\{\left(\sum_{i=jh+1}^n\alpha_i^2\right)^{1/2}\right\}
    =O\left\{\frac{\ell}{\sqrt{n}}(\mathcal{C}+\mathcal{S}\mathcal{J})\right\}.
\end{align*}
Similarly, $\|\hat{v}_{(j)}^{(Z\mu)}\|
=O\{\ell(\mathcal{C}+\mathcal{S}\mathcal{J})/\sqrt{n}\}$.
The term $\hat{v}_{(j)}^{(\mu\mu)}$ is non-stochastic, so the reverse
triangle inequality gives
\begin{align}\label{proof:thm_v_var_2}
    \left|\Var_\mu^{1/2}\{\hat{v}_{(j)}\}-\Var_0^{1/2}\{\hat{v}_{(j)}\}\right|
    &\leq\|\hat{v}_{(j)}^{(\mu Z)}\|+\|\hat{v}_{(j)}^{(Z\mu)}\|
    =O\left\{\frac{\ell}{\sqrt{n}}(\mathcal{C}+\mathcal{S}\mathcal{J})\right\}.
\end{align}
Hence, by \eqref{proof:thm_v_var_1} and \eqref{proof:thm_v_var_2},
\begin{align}\label{proof:thm_v_var_3}
    \Var_\mu(\hat{\vartheta})
    &\leq\frac{2}{\ell^2\kappa^2}
       \left[\Var_\mu\{\hat{v}_{(0)}\}+\Var_\mu\{\hat{v}_{(m)}\}\right]
    =O\left\{\frac{(\mathcal{C}+\mathcal{S}\mathcal{J})^2}{n}
           +\frac{1}{n\ell}\right\}.
\end{align}

(ii) Under a constant mean, \eqref{eqt:diffStat} gives
$D_{i,n}=D_{i,n}^{(Z)}$. Thus, it suffices to consider $\mu\equiv0$. Let
\[
    \hat{\vartheta}_{\diff}=\frac{1}{\ell\kappa}
    \sum_{|k|\leq mh+\ell}\{K(k/\ell)-K_{\diff}(k/\ell)\}\hat{\gamma}_k^X.
\]
Combining $\hat{v}_{(0)}=\sum_{|k|<\ell}K(k/\ell)\hat{\gamma}_k^X$
with \eqref{proof:thm_vartheta_diff} gives
\begin{align*}
    \sqrt{n\ell}\,\|\hat{\vartheta}-\hat{\vartheta}_{\diff}\|
    &=\frac{1}{|\kappa|}\sqrt{\frac{n}{\ell}}\,
      \|\hat{v}_{(m)}-\hat{v}_{\diff}\|
      =O\left(\sqrt{\frac{\ell}{n}}\right)=o(1).
\end{align*}
Under $n^{1/(2q+1)}\lesssim\ell\ll n^{1/3}$, \eqref{proof:thm_v_bias_diff} yields
\[
    \sqrt{n\ell}\,|\E_0(\hat{\vartheta})|
    =o\left(\sqrt{\frac{n}{\ell^{2q+1}}}\right)
     +O\left(\sqrt{\frac{\ell^3}{n}}\right)=o(1).
\]
Since $K(0)=K_{\diff}(0)=1$ and both kernels are even,
we apply Lemma \ref{lemma:quandratic_normal} to
$\kappa\hat{\vartheta}_{\diff}/2$ with $X_{i,n}=Z_{i,n}$.
Hence, by Slutsky's theorem, we have
\[
    \sqrt{n\ell\kappa^2}\,\hat{\vartheta}
    \Rightarrow\Normal\left\{0,2\lambda_K(\Delta_m-\Delta_0)
        \int_0^1v^2(t)\dd t\right\},
\]
where we have used $\lambda_K=2\int_0^1K^2(t)\dd t$.

\subsection{Proof of Corollary \ref{coro:mst_max_integrated}}
Part (i) follows from Theorem \ref{thm:clt_theta_aggregated}(ii)
and Slutsky's theorem.
For (ii), by Theorem \ref{thm:clt_theta_aggregated}(i), we have
\[
    \frac{\hat{\Pi}^{\MC}_{(m)}}{n\ell}
    \inP
    \frac{\kappa^2\vartheta^2}{2\lambda_K(\Delta_m-\Delta_0)V_{000}}>0,
\]
which completes the proof.

\subsection{Proof of Corollary \ref{thm:rcp}}

This proof extends Corollary~6.1 of \cite{chan2022optimal}
from stationarity to local stationarity.
We highlight only the terms arising from the rough centering
procedure.
Recall that
\[
X_{i,n}=\mu_i+Z_{i,n},
\quad
X_{i,n}^{\dagger}
=
\mu_i^{\dagger}+Z_{i,n},
\quad  \text{and} \quad
\mu_i^{\dagger}
=
\mu_i-c_i^{\dagger}-s_i^{\dagger}.
\]
Since $m\geq1$, by \eqref{eqt:diffStat}, we have
\[
    D_{i,n}^{(Z)}=\sum_{j=0}^m d_j Z_{i-jh,n}
    \quad\text{and}\quad
    D_{i,n}^{(\alpha)}=\sum_{j=0}^m d_j\alpha_{i-jh}
\]
for $\alpha\in\{\mu,c,s,\mu^\dagger,c^\dagger,s^\dagger\}$.
As in the proof of Corollary \ref{coro:v_p_theory}, we omit the shift $mh/(2n)$.
Similar to (\ref{proof:thm_robust_1}), for
$\alpha_1,\alpha_2\in
\{Z,\mu,c,s,\mu^\dagger,c^\dagger,s^\dagger\}$,
define
\begin{align*}
\hat{v}_p^{(g)}(t;\alpha_1,\alpha_2)
&=
\frac{1}{nb^{1+g}}
\sum_{|k|<\ell}
|k|^p
K\left(\frac{k}{\ell}\right)
\sum_{i=mh+|k|+1}^n
\bar{H}^{(g)}
\left(\frac{t-i/n}{b}\right)
D_{i,n}^{(\alpha_1)}
D_{i-|k|,n}^{(\alpha_2)}.
\end{align*}
Let
$
u_n
=
n^{-qr/\{2qr+r(1+2p)+q(1+2g)\}}.
$
Using the notation in Section \ref{sec:rcp}, we have
\begin{align}\label{proof:coroD_1}
\hat{v}_p^{(g)}(t;\mathbb{X}_n^{\dagger})
-
\hat{v}_p^{(g)}(t;Z,Z)
&=
\hat{v}_p^{(g)}(t;Z,\mu^\dagger)
+
\hat{v}_p^{(g)}(t;\mu^\dagger,Z)
+
\hat{v}_p^{(g)}(t;\mu^\dagger,\mu^\dagger).
\end{align}
By Minkowski's inequality,
\begin{align*}
\left\|
\hat{v}_p^{(g)}(t;Z,\mu^\dagger)
\right\|
&\leq
\left\|
\hat{v}_p^{(g)}(t;Z,\mu)
\right\|
+
\left\|
\hat{v}_p^{(g)}(t;Z,c^\dagger)
\right\|
+
\left\|
\hat{v}_p^{(g)}(t;Z,s^\dagger)
\right\|.
\end{align*}
By a straightforward modification of
Lemma \ref{lemma:order_of_var},
\begin{align*}
\left\|
\hat{v}_p^{(g)}(t;Z,\mu)
\right\|
&=
O\left[
\frac{\ell^{1+p}}
{\sqrt{nb^{1+2g}}}
\left\{
\frac{\mathcal{C}mh}{n}
+
\mathcal{S}
\left(\frac{mh}{nb}\right)^{1/2}
\right\}
\right]
=
o(u_n).
\end{align*}
By the construction of the rough centering procedure and the same arguments as in the proof of Corollary 6.1 of
\cite{chan2022optimal}, together with Assumptions
\ref{ass:statApprox}--\ref{ass:stability}, we obtain
\begin{align*}
\left\|
\hat{v}_p^{(g)}(t;Z,s^\dagger)
\right\|
&=
O\left\{
\frac{
\ell^{2+p}(1+\mathcal{S}+\mathcal{C}/n)
}{
nb^{1+g}
}
\right\}
=
o(u_n),\\
\left\|
\hat{v}_p^{(g)}(t;Z,c^\dagger)
\right\|
&=
o(u_n),
\end{align*}
for $\mu\in \mathcal{M}_{q,r}^{(p,g)}$.
A symmetric argument applies to
$\hat{v}_p^{(g)}(t;\mu^\dagger,Z)$.
Consequently,
\begin{align}\label{proof:rcp_cross}
\left\|
\hat{v}_p^{(g)}(t;Z,\mu^\dagger)
\right\|
+
\left\|
\hat{v}_p^{(g)}(t;\mu^\dagger,Z)
\right\|
=
o(u_n).
\end{align}
It remains to control
$\hat{v}_p^{(g)}(t;\mu^\dagger,\mu^\dagger)$.
Since
\[
D_{i,n}^{(\mu^\dagger)}
=
D_{i,n}^{(c)}
+
D_{i,n}^{(s)}
-
D_{i,n}^{(c^\dagger)}
-
D_{i,n}^{(s^\dagger)},
\]
by the Cauchy--Schwarz inequality, we have
\begin{align*}
&|D_{i,n}^{(\mu^\dagger)}|^2\\
&\quad\leq
\{1^2+1^2+(-1)^2+(-1)^2\}
\left\{
|D_{i,n}^{(c)}|^2
+|D_{i,n}^{(s)}|^2
+|D_{i,n}^{(c^\dagger)}|^2
+|D_{i,n}^{(s^\dagger)}|^2
\right\}\\
&\quad=
4\left\{
|D_{i,n}^{(c)}|^2
+
|D_{i,n}^{(s)}|^2
+
|D_{i,n}^{(c^\dagger)}|^2
+
|D_{i,n}^{(s^\dagger)}|^2
\right\}.
\end{align*}
Using the same arguments as in
(\ref{eqt:D_s_bound}) and
(\ref{eqt:D_c_bound}), we obtain
\begin{align*}
\left|
\hat{v}_p^{(g)}(t;c,c)
\right|
&=
O\left(
\frac{
\ell^{3+p}\mathcal{C}^2
}{
n^2b^g
}
\right)
=
o(u_n),\\
\left|
\hat{v}_p^{(g)}(t;s,s)
\right|
&=
O\left(
\frac{
\ell^{2+p}\mathcal{S}^2
}{
nb^{1+g}
}
\right)
=
o(u_n).
\end{align*}
Moreover, by the same arguments used above,
\begin{align*}
\left\|
\hat{v}_p^{(g)}(t;c^\dagger,c^\dagger)
\right\|
&=
o(u_n),\\
\left\|
\hat{v}_p^{(g)}(t;s^\dagger,s^\dagger)
\right\|
&=
O\left\{
\frac{
\ell^{2+p}
(1+\mathcal{S}^2+\mathcal{C}^2/n)
}{
nb^{1+g}
}
\right\}
=
o(u_n)
\end{align*}
for $\mu \in\mathcal{M}_{q,r}^{(p,g)}$.
Hence,
\begin{align}\label{proof:rcp_mean}
\left\|
\hat{v}_p^{(g)}
(t;\mu^\dagger,\mu^\dagger)
\right\|
=
o(u_n).
\end{align}
Combining
(\ref{proof:coroD_1}),
(\ref{proof:rcp_cross}), and
(\ref{proof:rcp_mean}), we obtain
\begin{align}\label{proof:rcp_noise_equiv}
\left\|
\hat{v}_p^{(g)}(t;\mathbb{X}_n^{\dagger})
-
\hat{v}_p^{(g)}(t;Z,Z)
\right\|
=
o(u_n).
\end{align}
By the robustness result for the original estimator,
\begin{align}\label{proof:rcp_original_equiv}
\left\|
\hat{v}_p^{(g)}(t;\mathbb{X}_n)
-
\hat{v}_p^{(g)}(t;Z,Z)
\right\|
=
o(u_n).
\end{align}
Therefore,
\begin{align}\label{proof:rcp_difference}
\left\|
\hat{v}_p^{(g)}(t;\mathbb{X}_n^{\dagger})
-
\hat{v}_p^{(g)}(t;\mathbb{X}_n)
\right\|
=
o(u_n).
\end{align}
Finally, let
\[
A_n
=
\hat{v}_p^{(g)}(t;\mathbb{X}_n)
-
v_p^{(g)}(t)
\quad \text{and} \quad
B_n
=
\hat{v}_p^{(g)}(t;\mathbb{X}_n^{\dagger})
-
\hat{v}_p^{(g)}(t;\mathbb{X}_n).
\]
By Corollary \ref{coro:v_p_theory},
$\lVert A_n\rVert=O(u_n)$ and $\lVert B_n\rVert=o(u_n)$.
Hence, by (\ref{proof:rcp_noise_equiv})--(\ref{proof:rcp_difference})
and the Cauchy--Schwarz inequality,
\begin{align*}
&
\left|
\MSE
\{
\hat{v}_p^{(g)}(t;\mathbb{X}_n^{\dagger});
v_p^{(g)}(t)
\}
-
\MSE
\{
\hat{v}_p^{(g)}(t;\mathbb{X}_n);
v_p^{(g)}(t)
\}
\right|\\
&\quad
=
\left|
2\E(A_nB_n)+\E(B_n^2)
\right|\\
&\quad
\leq
2\lVert A_n\rVert\lVert B_n\rVert
+
\lVert B_n\rVert^2
=
o(u_n^2).
\end{align*}
Since $\MSE\{\hat{v}_p^{(g)}(t;\mathbb{X}_n);v_p^{(g)}(t)\}\asymp u_n^2$,
the desired result follows.

\section{Auxiliary results}

\subsection{Proposition \ref{lemma:stat_aaprox_for_D}}

\begin{proposition}\label{lemma:stat_aaprox_for_D}
Let $X_{i,n} = \mu_0 + Z_{i,n}$ for $i=1,\dots,n$, where $\mu_0\in\mathbb{R}$ and $\{Z_{i,n}\}$ is a zero-mean locally stationary time series satisfying Assumptions \ref{ass:statApprox} and \ref{ass:stability}.
Let $\tilde{X}_i(t) = \mu_0 + \tilde{Z}_i(t)$.
Define $\tilde{D}_i(t)=\sum_{j=0}^m d_j \tilde{X}_{i-hj}(t)$ for $m>0$ and $\tilde{D}_i(t)=\tilde{X}_{i}(t)-\sum_{j=1}^n \tilde{X}_j(j/n)/n$ for $m=0$. The following results hold.
\begin{enumerate}
    \item For $m\in\mathbb{N}_0$ and $1\leq q\leq\zeta$, we have, uniformly for
    $i=mh+1,\ldots,n$ and $t_1,t_2\in[0,1]$,
    \begin{align*}
        \lVert \tilde{D}_i(t_1) - \tilde{D}_i(t_2)  \rVert_q = O(|t_1 - t_2|) \quad \text{and} \quad
        \lVert D_{i,n} - \tilde{D}_i(i/n) \rVert_q = O\left\{ \frac{\ell \I(m\neq0)+1}{n} \right\}.
    \end{align*}
    \item Let $\tilde{D}_{i,\{0\}}(t) = \sum_{j=0}^m d_j \tilde{X}_{i-jh,\{0\}}(t)$, where $\tilde{X}_{i,\{0\}}(t) = \mu_0+\tilde{Z}_{i,\{0\}}(t)$.  For $m>0$, we have
    \begin{align*}
        \Theta_{0,4}^{\tilde{D}} \equiv \sum_{i=0}^\infty \theta_{i,4}^{\tilde{D}} \equiv \sum_{i=0}^{\infty}  \sup_{t \in [0,1]}  \lVert \tilde{D}_{i}(t) - \tilde{D}_{i,\{0\}}(t) \rVert_4 <\infty.
    \end{align*}
    \item As at the beginning of Appendix B, we write $\hat{v}^{\sharp}(t)$ as $\hat{v}(t)$.
    Recall that the intermediate stationary approximation for $\hat{v}(t)$ is defined as
    \begin{align*}
        \breve{v}(t) &= \sum_{|k|<\ell} K\left( \frac{k}{\ell} \right) \breve{\gamma}_k(t), \\
        \breve{\gamma}_k(t) &= \frac{1}{nb} \sum_{i=mh+|k|+1}^n H\left( \frac{t-i/n}{b} \right) \tilde{D}_i\left( \frac{i}{n} \right) \tilde{D}_{i-|k|}\left( \frac{i-|k|}{n} \right).
    \end{align*}
    If $1/\ell+b+\ell(nb)^{-1}\to 0$ and $m\in\mathbb{N}_0$, then, uniformly for $t\in[0,1]$,
    \begin{align*}
        \lVert \hat{v}(t) - \breve{v}(t) \rVert = O(\ell^2/n).
    \end{align*}
\end{enumerate}

\end{proposition}

\noindent\emph{Proof of Proposition \ref{lemma:stat_aaprox_for_D}.}
\begin{enumerate}[wide=0cm]
    \item
    We first prove the case for $m>0$. Since $\sum_{j=0}^m d_j = 0$, we have $\tilde{D}_i(t) = \sum_{j=0}^m d_j \mu_0 + \sum_{j=0}^m d_j \tilde{Z}_{i-jh}(t) = \sum_{j=0}^m d_j \tilde{Z}_{i-jh}(t)$. Then by Minkowski’s inequality and Assumption \ref{ass:statApprox}, we have
    \begin{align*}
         \lVert \tilde{D}_i(t_1) - \tilde{D}_i(t_2)  \rVert_q &\leq
        \sum_{j=0}^m |d_j| \lVert \tilde{Z}_{i-jh}(t_1) -  \tilde{Z}_{i-jh}(t_2)  \rVert_q \\
        &= \sum_{j=0}^m |d_j|O(|t_1-t_2|) \\
        &= O(m|t_1-t_2|) = O(|t_1-t_2|).
    \end{align*}
    Similarly, we have
    \begin{align*}
         &\lVert D_{i,n}-\tilde{D}_i(i/n) \rVert_q \\
         &\quad\leq  \sum_{j=0}^m |d_j| \lVert Z_{i-jh,n} - \tilde{Z}_{i-jh}(i/n) \rVert_q \\
         &\quad\leq \sum_{j=0}^m |d_j| \left\{
         \left\lVert Z_{i-jh,n}-\tilde{Z}_{i-jh}\left(\frac{i-jh}{n}\right)\right\rVert_q
         +\left\lVert \tilde{Z}_{i-jh}\left(\frac{i-jh}{n}\right)-\tilde{Z}_{i-jh}(i/n)\right\rVert_q
         \right\} \\
         &\quad=  \sum_{j=0}^m |d_j| \left\{ O(n^{-1}) + O\left( \frac{jh}{n} \right) \right\} \leq O\left( \frac{m}{n} \right) + O\left( \frac{m^2h}{n} \right) = O\left( \frac{\ell}{n} \right).
    \end{align*}

    For $m=0$, by Minkowski’s inequality and Assumption \ref{ass:statApprox}, we have uniformly for $i=1,\ldots,n$,
    \begin{align}\label{eqt:statApprox_v_I}
        \left\lVert D_{i,n} - \tilde{D}_i(i/n) \right\rVert_q &=
        \left\lVert Z_{i,n} - \frac{1}{n}\sum_{j=1}^n Z_{j,n} - \tilde{Z}_i(i/n) + \frac{1}{n} \sum_{j=1}^n \tilde{Z}_j(j/n)   \right\rVert_q \nonumber \\
        &\leq \left\lVert Z_{i,n} - \tilde{Z}_i(i/n) \right\rVert_q + \frac{1}{n} \sum_{j=1}^n \left\lVert Z_{j,n} - \tilde{Z}_{j}(j/n) \right\rVert_q \nonumber \\
        &= O(n^{-1}) + \frac{1}{n} \sum_{j=1}^n O(n^{-1}) = O(n^{-1})
    \end{align}
    and for any $t_1,t_2 \in [0,1]$,
    \begin{align}\label{eqt:statApprox_v_II}
        \left\lVert \tilde{D}_i(t_1) - \tilde{D}_i(t_2) \right\rVert_q  &= \left\lVert \tilde{Z}_i(t_1) - \frac{1}{n} \sum_{j=1}^n \tilde{Z}_j(j/n) - \tilde{Z}_i(t_2) + \frac{1}{n} \sum_{j=1}^n \tilde{Z}_j(j/n) \right\rVert_q \nonumber \\
        &= \left\lVert  \tilde{Z}_i(t_1) -  \tilde{Z}_i(t_2) \right\rVert_q = O(|t_1-t_2|).
    \end{align}
    \item
    For $m>0$, by Minkowski's inequality and Assumption \ref{ass:stability}, we have
    \begin{align*}
        \Theta_{0,4}^{\tilde{D}}
        &=\sum_{i=0}^{\infty}\sup_{t\in[0,1]}
        \lVert\tilde{D}_i(t)-\tilde{D}_{i,\{0\}}(t)\rVert_4\\
        &\leq\sum_{j=0}^m |d_j|\sum_{i=jh}^{\infty}\sup_{t\in[0,1]}
        \lVert\tilde{Z}_{i-jh}(t)-\tilde{Z}_{i-jh,\{0\}}(t)\rVert_4\\
        &=\sum_{j=0}^m |d_j|\Theta_{0,4}^{\tilde{Z}}<\infty,
    \end{align*}
    where $\tilde{Z}_{i-jh}(t)=\tilde{Z}_{i-jh,\{0\}}(t)$ for $i<jh$.

    \item
    By part 1 with $q=4$,
    \begin{align*}
        \sup_{i=mh+1,\dots,n} \| D_{i,n} - \tilde{D}_i(i/n) \|_4 = O\left\{ \frac{\ell\I(m\neq 0)+1}{n} \right\}.
    \end{align*}
    Moreover, by Assumption \ref{ass:statApprox} and Minkowski's inequality,
    \begin{align}\label{eqt:D_moment_bound}
        \sup_{i=mh+1,\dots,n} \left\{
    \|D_{i,n}\|_4
    +
    \|\tilde{D}_i(i/n)\|_4
    \right\}
    =
    O(1).
    \end{align}
    Hence, using the inequality $|ab-AB|\leq |a||b-B|+|B||a-A|$, Minkowski's inequality and H\"{o}lder's inequality, we obtain
    \begin{align*}
        &\left\|
        D_{i,n}D_{i-|k|,n}
        -
        \tilde{D}_i\left(\frac{i}{n}\right)
        \tilde{D}_{i-|k|}
        \left(\frac{i-|k|}{n}\right)
        \right\| \\
        &\quad\leq
        \|D_{i,n}\|_4
        \left\|
        D_{i-|k|,n}
        -
        \tilde{D}_{i-|k|}
        \left(\frac{i-|k|}{n}\right)
        \right\|_4 \\
        &\qquad+
        \left\|
        \tilde{D}_{i-|k|}
        \left(\frac{i-|k|}{n}\right)
        \right\|_4
        \left\|
        D_{i,n}
        -
        \tilde{D}_i\left(\frac{i}{n}\right)
        \right\|_4 \\
        &\quad=
         O\left\{ \frac{\ell\I(m\neq 0)+1}{n} \right\}.
    \end{align*}
    Since $H$ is supported on $[-1/2,1/2]$, we have
    \[
        \sup_{t\in[0,1]}\frac{1}{nb}\sum_{i=1}^n
        \left|H\left(\frac{t-i/n}{b}\right)\right|
        \leq\frac{nb+1}{nb}\sup_{x\in\mathbb{R}}|H(x)|=O(1).
    \]
    Therefore, by Minkowski's inequality,
    \begin{align*}
    \|\hat{v}(t)-\breve{v}(t)\|
    &\leq
    \sum_{|k|<\ell}
    \left|
    K\left(\frac{k}{\ell}\right)
    \right|
    \frac{1}{nb}
    \sum_{i=mh+|k|+1}^n
    \left|
    H\left(\frac{t-i/n}{b}\right)
    \right|
    O\left\{ \frac{\ell\I(m\neq 0)+1}{n} \right\}\\
    &=
    O\left\{
    \frac{\ell^2\I(m\neq0)+\ell}{n}
    \right\}
    =
    O\left(\frac{\ell^2}{n}\right).
    \end{align*}
    Upon careful examination of the remainder terms, we conclude that
    the result holds uniformly for $t\in[0,1]$.
    \end{enumerate}

\subsection{Proposition \ref{lemma:diff_kernel_approx}}
\begin{proposition}\label{lemma:diff_kernel_approx}
Let $X_{i,n} = \mu_0 + Z_{i,n}$ for $i=1,\dots,n$, where $\mu_0\in\mathbb{R}$ and $\{Z_{i,n}\}$ is a zero-mean locally stationary time series satisfying Assumptions \ref{ass:statApprox} and \ref{ass:stability}.
Let $K\in\mathcal{K}_q$ and $H\in\mathcal{H}_r$ for some $q,r\in\mathbb{N}$, and let $h=2\ell$.
Define the differencing kernel representation of $\hat{v}(t)$ by
\begin{align}\label{eqt:differencing_lrv}
    \hat{v}_{\diff}(t)
    &=
    \sum_{|k| < \ell + mh} K_{\diff} \left( \frac{k}{\ell} \right) \hat{\gamma}_{k}^{X}(t), \\
    \hat{\gamma}_{k}^{X}(t)
    &=
    \frac{1}{nb}\sum_{i=|k|+1}^{n}
    H\left(\frac{t-i/n}{b}\right)
    (X_{i,n}-\bar{X}_n)(X_{i-|k|,n}-\bar{X}_n).
\end{align}
If $1/\ell+b+\ell(nb)^{-1}\to0$ and $m\in\mathbb{N}_0$,
then, uniformly for $t\in[0,1]$,
\begin{align*}
    \lVert \hat{v}(t) - \hat{v}_{\diff}(t) \rVert
    =
    O\left( \frac{\ell}{nb} \right).
\end{align*}
\end{proposition}

\noindent\emph{Proof of Proposition \ref{lemma:diff_kernel_approx}.}
For $m=0$, we have $D_{i,n}=X_{i,n}-\bar{X}_n$ and
$K_{\diff}(\cdot)\equiv K(\cdot)$. Hence,
$\hat{v}(t)=\hat{v}_{\diff}(t)$, and the result follows immediately.
We shall therefore consider $m\geq1$.
Since $\sum_{j=0}^m d_j=0$ and
$X_{i,n}=\mu_0+Z_{i,n}$, we have $D_{i,n}=\sum_{j=0}^m d_j Z_{i-jh,n}$.
Define
\begin{align*}
    \hat{v}_{\diff}^{Z}(t)
    &=
    \sum_{|k|<\ell+mh}
    K_{\diff}\left(\frac{k}{\ell}\right)\left\{      \frac{1}{nb}
    \sum_{i=|k|+1}^n
    H\left(\frac{t-i/n}{b}\right)
    Z_{i,n}Z_{i-|k|,n}\right\}.
\end{align*}

By Lemma D.5(iii) of \cite{ZhangWu2021convergence},
we have $\|\bar{Z}_n\|_4=O(n^{-1/2})$ and, uniformly for
$|k|<\ell+mh$ and $t\in[0,1]$,
\[
    \left\|\frac{1}{nb}\sum_{i=|k|+1}^n
    H\left(\frac{t-i/n}{b}\right)(Z_{i,n}+Z_{i-|k|,n})\right\|_4
    =O\left(\frac{1}{\sqrt{nb}}\right)+O\left(\frac{1}{n}\right).
\]
Since $(Z_{i,n}-\bar{Z}_n)(Z_{i-|k|,n}-\bar{Z}_n)=
Z_{i,n}Z_{i-|k|,n}
-\bar{Z}_n(Z_{i,n}+Z_{i-|k|,n})
+\bar{Z}_n^2$, by Minkowski's and H\"older's inequalities, we have
\begin{align}
    &\left\|\hat{v}_{\diff}(t)-\hat{v}_{\diff}^{Z}(t)\right\|\nonumber\\*
    &\quad=\left\|\frac{\bar{Z}_n}{nb}
    \sum_{|k|<\ell+mh}K_{\diff}(k/\ell)\sum_{i=|k|+1}^n
    H\left(\frac{t-i/n}{b}\right)
    (\bar{Z}_n-Z_{i,n}-Z_{i-|k|,n})\right\|\nonumber\\*
    &\quad\leq O(\ell)\left\{
    \|\bar{Z}_n\|_4 O\left(\frac{1}{\sqrt{nb}}\right)
    +\|\bar{Z}_n\|_4^2\right\}\nonumber\\*
    &\quad=O\left(\frac{\ell}{n\sqrt{b}}+\frac{\ell}{n}\right)
    =o\left(\frac{\ell}{nb}\right).
\label{eqt:diff-kernel-centering}
\end{align}
Thus, it suffices to compare $\hat{v}(t)$ and
$\hat{v}_{\diff}^{Z}(t)$.

We first rewrite $\hat{v}(t)$ by separating the positive and
negative lags. We have
\begin{align}\label{eqt:lemma-v-pc-decomposition}
    \hat{v}(t)
    &=
    \sum_{k=0}^{\ell-1}
    K\left(\frac{k}{\ell}\right)
    \left\{
    \frac{1}{nb}
    \sum_{i=mh+k+1}^n
    H\left(\frac{t-i/n}{b}\right)
    D_{i,n}D_{i-k,n}
    \right\}
    \nonumber\\
    &\quad+
    \sum_{k=-\ell+1}^{-1}
    K\left(\frac{k}{\ell}\right)
    \left[
    \frac{1}{nb}
    \sum_{i=mh+1}^{n+k}
    H\left\{\frac{t-(i-k)/n}{b}\right\}
    D_{i,n}D_{i-k,n}
    \right]
    \nonumber\\
    &=
    \hat{v}^\diamond(t)+R_0(t),
\end{align}
where
\begin{align}
\hat{v}^\diamond(t)
&=
\sum_{|k|<\ell}
K\left(\frac{k}{\ell}\right)
\left\{
\frac{1}{nb}
\sum_{i=mh+\max(0,k)+1}^{n+\min(0,k)}
H\left(\frac{t-i/n}{b}\right)
D_{i,n}D_{i-k,n}
\right\},
\label{eqt:v-diamond}
\end{align}
and
\begin{align}
R_0(t)
&=
    \sum_{k=-\ell+1}^{-1}
K\left(\frac{k}{\ell}\right)
\frac{1}{nb}
\sum_{i=mh+1}^{n+k}
\left[
H\left\{\frac{t-(i-k)/n}{b}\right\}
-
H\left(\frac{t-i/n}{b}\right)
\right]
D_{i,n}D_{i-k,n}.
\label{eqt:R0}
\end{align}
Now, we expand the difference statistics in
(\ref{eqt:v-diamond}). It follows that
\begin{align}\label{eqt:v-diamond-expand}
    \hat{v}^\diamond(t)
    &=
    \frac{1}{nb}
    \sum_{k=-\ell+1}^{\ell-1}
    K\left(\frac{k}{\ell}\right)
    \sum_{j,j'=0}^m d_jd_{j'}
    \sum_{i=mh+\max(0,k)+1}^{n+\min(0,k)}
    H\left(\frac{t-i/n}{b}\right)
    \nonumber\\*
    &\qquad\qquad\times
    Z_{i-jh,n}Z_{i-k-j'h,n} \nonumber \\*
    &= \frac{1}{nb}
    \sum_{k=-\ell+1}^{\ell-1}
    K\left(\frac{k}{\ell}\right)
    \sum_{j,j'=0}^m d_jd_{j'}
    \sum_{i=mh-jh+\max(0,k)+1}^{n-jh+\min(0,k)}
    \nonumber\\*
    &\qquad\times
    H\left\{\frac{t-(i+jh)/n}{b}\right\}
    Z_{i,n}Z_{i-k-h(j'-j),n}.
\end{align}
Define
\begin{align}
\hat{v}^\circ(t)
&=
\frac{1}{nb}
\sum_{k=-\ell+1}^{\ell-1}
K\left(\frac{k}{\ell}\right)
\sum_{j,j'=0}^m d_jd_{j'}
\sum_{i=mh-jh+\max(0,k)+1}^{n-jh+\min(0,k)}
\nonumber\\
&\qquad\times
H\left(\frac{t-i/n}{b}\right)
Z_{i,n}Z_{i-k-h(j'-j),n}.
\label{eqt:v-circle}
\end{align}
Then $\hat{v}^\diamond(t)=\hat{v}^\circ(t)+R_1(t)$,
where $R_1(t)$ is obtained by replacing the kernel weight in
(\ref{eqt:v-diamond-expand}) by
\[
H\left\{\frac{t-(i+jh)/n}{b}\right\}
-
H\left(\frac{t-i/n}{b}\right).
\]
For each $-\ell<k<\ell$, there are
$\ell-|k|$ pairs $(u,u')\in\{1,\ldots,\ell\}^2$ such that
$u-u'=k$. Hence, (\ref{eqt:v-circle}) can be rewritten as
\begin{align}
\hat{v}^\circ(t)
&=
\frac{1}{nb}
\sum_{u,u'=1}^\ell
\frac{K\{(u-u')/\ell\}}{\ell-|u-u'|}
\sum_{j,j'=0}^m d_jd_{j'}
\sum_{i=mh-jh+\max(0,u-u')+1}
     ^{n-jh+\min(0,u-u')}
H\left(\frac{t-i/n}{b}\right)
\nonumber\\
&\qquad\qquad\times
Z_{i,n}
Z_{i-(u-u')-h(j'-j),n}.
\label{eqt:v-circle-pair}
\end{align}
Let $k=u-u'$, $r=k+h(j'-j)$. Then $Z_{i,n}Z_{i-(u-u')-h(j'-j),n}=Z_{i,n}Z_{i-r,n}$ and $k=r+h(j-j')$.
Therefore, by the definition of the differencing kernel,
\begin{align}\label{eqt:Kdiff-representation}
\sum_{j,j'=0}^m
d_jd_{j'}
K\left\{
\frac{r+h(j-j')}{\ell}
\right\}
&=
\sum_{s=-m}^m
\delta_{|s|}
K\left(
\frac{r}{\ell}+\frac{h}{\ell}s
\right)=K_{\diff}(r/\ell),
\end{align}
where $|r|\leq|k|+mh<\ell+mh$.

To write $\hat{v}_{\diff}^{Z}(t)$ in the same form, define
\begin{align}
\hat{v}_{\diff}^{Z,\diamond}(t)
&=
\frac{1}{nb}
\sum_{u,u'=1}^\ell
\frac{K\{(u-u')/\ell\}}{\ell-|u-u'|}
\sum_{j,j'=0}^m d_jd_{j'}
\nonumber\\
&\quad\times
\sum_{i=1+\max(0,r)}^{n+\min(0,r)}
H\left(\frac{t-i/n}{b}\right)
Z_{i,n}Z_{i-r,n}.
\label{eqt:vdiff-diamond}
\end{align}
By (\ref{eqt:Kdiff-representation}),
$\hat{v}_{\diff}^{Z,\diamond}(t)$ is obtained from
$\hat{v}_{\diff}^{Z}(t)$ by replacing, for negative $r$,
\[
H\left\{\frac{t-(i-r)/n}{b}\right\}
\quad\text{with}\quad
H\left(\frac{t-i/n}{b}\right).
\]
Hence, $\hat{v}_{\diff}^{Z}(t)=\hat{v}_{\diff}^{Z,\diamond}(t)+R_2(t)$,
where, as in \eqref{eqt:R0},
\[
    R_2(t)=\frac{1}{nb}\sum_{r=1-\ell-mh}^{-1}K_{\diff}(r/\ell)
    \sum_{i=1}^{n+r}
    \left[H\left\{\frac{t-(i-r)/n}{b}\right\}
    -H\left(\frac{t-i/n}{b}\right)\right]Z_{i,n}Z_{i-r,n}.
\]

We first bound $R_0(t)$, $R_1(t)$ and $R_2(t)$. Since $m$ is
fixed, $h=2\ell$, $|k|<\ell$ and $|r|<\ell+mh$, every shift in the
kernel weights is of order $O(\ell/n)$. Since $H$ is Lipschitz,
\begin{align}
\left|
H\left\{\frac{t-(i+k)/n}{b}\right\}
-
H\left(\frac{t-i/n}{b}\right)
\right|
=
O\left(\frac{\ell}{nb}\right)
\label{eqt:H-weight-shift}
\end{align}
uniformly for $|k|=O(\ell)$ and $t\in[0,1]$.
Note that each $R_q(t)$, $q=0,1,2$, can be
written as a quadratic form
\[
    R_q(t)
    =
    \sum_{i,i'=1}^n
    a_{i,i'}^{(q)}(t)Z_{i,n}Z_{i',n},
\]
where, in either order of summation, the outer summation contains
at most $O(nb)$ non-zero terms since $H$ is supported on $[-1/2,1/2]$
and $mh+\ell=o(nb)$. The inner summation contains at most $O(\ell)$
non-zero terms since $|i-i'|<mh+\ell$ whenever $a_{i,i'}^{(q)}(t)\neq0$.
By \eqref{eqt:H-weight-shift},
$\max_{i,i'}|a_{i,i'}^{(q)}(t)|=O\{\ell/(n^2b^2)\}$.

Let $\tilde{R}_q(t)$ be $R_q(t)$ with $Z_{i,n}$ replaced by $\tilde{Z}_i(i/n)$.
By Assumption \ref{ass:statApprox}(i)--(ii) and H\"older's inequality,
\begin{align*}
    \left\|R_q(t)-\tilde{R}_q(t)\right\|
    &\leq\sum_{i,i'=1}^n |a_{i,i'}^{(q)}(t)|
    \left\|Z_{i,n}Z_{i',n}-\tilde{Z}_i(i/n)\tilde{Z}_{i'}(i'/n)\right\|\\
    &=O(nb\ell)O\left(\frac{\ell}{n^2b^2}\right)O\left(\frac{1}{n}\right)
    =O\left(\frac{\ell^2}{n^2b}\right)
    =o\left(\frac{\ell}{nb}\right).
\end{align*}
By Lemma \ref{lemma:moment_quadratic} with $\zeta=2$ and weights
$a_{i,i'}^{(q)}(t)$, we have
\begin{align*}
    \left\|\tilde{R}_q(t)-\E\{\tilde{R}_q(t)\}\right\|
    &=O\left(\sqrt{nb}\sqrt{\ell}\frac{\ell}{n^2b^2}\right)
    =O\left\{\left(\frac{\ell}{nb}\right)^{3/2}\right\}
    =o\left(\frac{\ell}{nb}\right).
\end{align*}
Moreover, by Lemma D.5(ii) of \cite{ZhangWu2021convergence},
\begin{align*}
    \max_{1\leq i\leq n}\sum_{i'=1}^n
    \left|\E\{\tilde{Z}_i(i/n)\tilde{Z}_{i'}(i'/n)\}\right|
    &\leq 2\sum_{k=0}^{\infty}\sum_{j=0}^{\infty}
    \theta_{j,4}^{\tilde{Z}}\theta_{j+k,4}^{\tilde{Z}}
    \leq 2(\Theta_{0,4}^{\tilde{Z}})^2<\infty.
\end{align*}
Hence,
\begin{align*}
    \left|\E\{\tilde{R}_q(t)\}\right|
    &\leq\sum_{i=1}^n\max_{1\leq i'\leq n}|a_{i,i'}^{(q)}(t)|
    \sum_{i'=1}^n\left|\E\{\tilde{Z}_i(i/n)\tilde{Z}_{i'}(i'/n)\}\right|\\
    &=O(nb)O\left(\frac{\ell}{n^2b^2}\right)
    =O\left(\frac{\ell}{nb}\right).
\end{align*}
Therefore, by Minkowski's inequality,
\begin{align}\label{eqt:weight-shift-bound}
    \|R_q(t)\|
    &\leq
    \left\|R_q(t)-\tilde{R}_q(t)\right\|
    +\left\|\tilde{R}_q(t)-\E\{\tilde{R}_q(t)\}\right\|
    +\left|\E\{\tilde{R}_q(t)\}\right|\nonumber\\*
    &=
    O\left(\frac{\ell}{nb}\right),
    \quad q=0,1,2.
\end{align}

Recall that $k=u-u'$ and $r=k+h(j'-j)$. Let
\begin{align*}
    \mathcal{B}_n
    &=\{1,\ldots,mh+\ell\}\cup\{n-mh-\ell+1,\ldots,n\},\\
    \mathcal{B}_{j,j',u,u'}
    &=\{i\in\mathbb{Z}:\max(0,r)<i\leq mh-jh+\max(0,k)\}\\
    &\quad\cup\{i\in\mathbb{Z}:n-jh+\min(0,k)<i\leq n+\min(0,r)\}.
\end{align*}
Note that for $0\leq j,j'\leq m$ and $1\leq u,u'\leq\ell$, we have
$\mathcal{B}_{j,j',u,u'}\subseteq\mathcal{B}_n$ and $|\mathcal{B}_n|=O(\ell)$.
Moreover, if $i\in\mathcal{B}_{j,j',u,u'}$, then
$i-r\in\mathcal{B}_{j',j,u',u}\subseteq\mathcal{B}_n$.
Subtracting \eqref{eqt:vdiff-diamond} from \eqref{eqt:v-circle-pair}, we obtain
\begin{align}\label{eqt:R3}
    R_3(t)
    &=\hat{v}^\circ(t)-\hat{v}_{\diff}^{Z,\diamond}(t)\nonumber\\*
    &=-\frac{1}{nb}\sum_{u,u'=1}^{\ell}\sum_{j,j'=0}^m
    \frac{K\{(u-u')/\ell\}}{\ell-|u-u'|}d_jd_{j'}
    \sum_{i\in\mathcal{B}_{j,j',u,u'}}
    H\left(\frac{t-i/n}{b}\right)Z_{i,n}Z_{i-r,n}\nonumber\\*
    &=\frac{1}{nb}\sum_{i,i'\in\mathcal{B}_n}
    b_{i,i'}(t)Z_{i,n}Z_{i',n},
\end{align}
where
\begin{align*}
    b_{i,i'}(t)
    &=H\left(\frac{t-i/n}{b}\right)
    \sum_{j,j'=0}^m d_jd_{j'}
    K\left\{\frac{i-i'+h(j-j')}{\ell}\right\}\\
    &\quad\times\{\I(mh<i+jh\leq n)\I(mh<i'+j'h\leq n)-1\}.
\end{align*}
Thus, $\max_{i,i'}|b_{i,i'}(t)|=O(1)$.
Let $\tilde{R}_3(t)$ be $R_3(t)$ with $Z_{i,n}$ replaced by $\tilde{Z}_i(i/n)$. Then
\begin{align*}
    \left\|
    R_3(t)-\tilde{R}_3(t)
    \right\|
    =
    O\left(\frac{\ell^2}{n^2b}\right)
    =
    o\left(\frac{\ell}{nb}\right).
\end{align*}
By a similar calculation to that in the derivation of
\eqref{eqt:weight-shift-bound}, using Lemma \ref{lemma:moment_quadratic}
with $\zeta=2$ and weights $b_{i,i'}(t)/(nb)$ for $i,i'\in\mathcal{B}_n$,
and Lemma D.5(ii) of \cite{ZhangWu2021convergence}, we have
\begin{align*}
    \left\|\tilde{R}_3(t)-\E\{\tilde{R}_3(t)\}\right\|
    &=O\left(\frac{\sqrt{\ell}\sqrt{\ell}}{nb}\right)
    =O\left(\frac{\ell}{nb}\right),\\
    \left|\E\{\tilde{R}_3(t)\}\right|
    &\leq\frac{O(1)}{nb}\sum_{i\in\mathcal{B}_n}
    \sum_{i'=1}^n\left|\E\{\tilde{Z}_i(i/n)\tilde{Z}_{i'}(i'/n)\}\right|
    =O\left(\frac{\ell}{nb}\right).
\end{align*}
Hence, by Minkowski's inequality,
\begin{align}\label{eqt:endpoint-bound}
    \|R_3(t)\|
    &\leq
    \left\|R_3(t)-\tilde{R}_3(t)\right\|
    +\left\|\tilde{R}_3(t)-\E\{\tilde{R}_3(t)\}\right\|
    +\left|\E\{\tilde{R}_3(t)\}\right|\nonumber\\*
    &=
    O\left(\frac{\ell}{nb}\right).
\end{align}

By \eqref{eqt:lemma-v-pc-decomposition}, \eqref{eqt:v-circle},
\eqref{eqt:vdiff-diamond} and \eqref{eqt:R3},
\[
    \hat{v}(t)-\hat{v}_{\diff}(t)
    =R_0(t)+R_1(t)-R_2(t)+R_3(t)
    +\{\hat{v}_{\diff}^{Z}(t)-\hat{v}_{\diff}(t)\}.
\]
Combining
(\ref{eqt:diff-kernel-centering}),
(\ref{eqt:weight-shift-bound}), and
(\ref{eqt:endpoint-bound}), and applying Minkowski's inequality,
we obtain
\[
    \sup_{t\in[0,1]}
    \left\|
    \hat{v}(t)-\hat{v}_{\diff}(t)
    \right\|
    =
    O\left(\frac{\ell}{nb}\right),
\]
which completes the proof.

\subsection{Proposition \ref{lemma:lag0_lagk_decomposition}}
\begin{proposition}\label{lemma:lag0_lagk_decomposition}
For $\{x_i \in \mathbb{R}\}_{i=1}^n$ and any integer $\ell\in\{1,\dots,n\}$, define $\bar{x}_n = \sum_{i=1}^n x_i /n$ and
\begin{align*}
    \hat{\gamma}_k^x(t) = \frac{1}{nb} \sum_{i=1+|k|}^n H\left( \frac{t-i/n}{b} \right) (x_i-\bar{x}_n)(x_{i-|k|}-\bar{x}_n),
\end{align*}
where $k \in \{0,\pm1,\dots,\pm\ell\}$. Then, for $0\leq k\leq\ell$,
we have $\hat{\gamma}_{-k}^x(t)=\hat{\gamma}_k^x(t)$ and
\begin{align*}
    \hat{\gamma}_k^{x}(t)
    &=
    \hat{\gamma}_0^{x}(t) - \frac{1}{2nb} \sum_{j=1+k}^n H\left( \frac{t-j/n}{b} \right) (x_j - x_{j-k})^2 \\
    &\quad-
    \frac{1}{2nb} \left\{ \sum_{j=1}^k H\left( \frac{t-j/n}{b} \right)  (x_j-\bar{x}_n)^2 + \sum_{j=n-k+1}^n H\left( \frac{t-j/n}{b} \right) (x_j-\bar{x}_n)^2 \right\} \\
    &\qquad+\frac{1}{2nb}\sum_{j=1}^{n-k}\left[H\left\{ \frac{t-(j+k)/n}{b} \right\} - H\left( \frac{t-j/n}{b} \right) \right](x_j-\bar{x}_n)^2.
\end{align*}
\end{proposition}

\noindent\emph{Proof of Proposition \ref{lemma:lag0_lagk_decomposition}.}
Put $z_j = x_j - \bar{x}_n$ and $h_j = H\{(t-j/n)/b\}/b$. By $2z_jz_{j-k} = z_j^2+z_{j-k}^2-(z_j-z_{j-k})^2$, we have
\begin{align*}
     2n\hat{\gamma}_k^x(t)
     &=\sum_{j=k+1}^nh_jz_j^2
       +\sum_{j=k+1}^nh_jz_{j-k}^2
       -\sum_{j=k+1}^nh_j(z_j-z_{j-k})^2\\
     &=\sum_{j=k+1}^nh_jz_j^2
       +\sum_{j=1}^{n-k}h_jz_j^2
       +\sum_{j=1}^{n-k}(h_{j+k}-h_j)z_j^2
       -\sum_{j=k+1}^nh_j(z_j-z_{j-k})^2.
\end{align*}
The first two sums equal $2\sum_{j=1}^nh_jz_j^2$ minus the
two endpoint sums in the proposition. Division by $2n$ proves
the identity. The equality $\hat{\gamma}_{-k}^x(t)=\hat{\gamma}_k^x(t)$
follows directly from the definition.

\subsection{Proposition \ref{prop:KS_dist} }
\begin{proposition}\label{prop:KS_dist}
Let $X_{i,n} = \mu_0 + Z_{i,n}$ for $i=1,\dots,n$, where $\mu_0\in\mathbb{R}$ and $\{Z_{i,n}\}$ is a zero-mean locally stationary time series satisfying Assumptions \ref{ass:statApprox} and \ref{ass:stability}. Then, as $n\to\infty$,
\begin{align*}
    T_{\kst} \Rightarrow \sup_{u\in[0,1]} \left| \int_0^u \sqrt{v(t)} \dd \mathbb{B}_t - u \int_0^1  \sqrt{v(t)} \dd \mathbb{B}_t  \right|,
\end{align*}
where $\{\mathbb{B}_t\}_{t\in[0,1]}$ is a standard Brownian motion.
\end{proposition}

\noindent\emph{Proof of Proposition \ref{prop:KS_dist}.}
By Theorem 2.9 of \cite{DahlhausRichterWu2019toward}, we have the invariance principle:
\begin{align}\label{eqt:invariance}
    \left\{ \frac{1}{\sqrt{n}} \sum_{i=1}^{\lfloor nu \rfloor} \{X_{i,n} - \E(X_{i,n})\}, 0 \leq u \leq 1 \right\}
    \Rightarrow
    \left\{ \int_{0}^{u} \sqrt{v(t)} \mbox{d}\mathbb{B}_{t}, 0 \leq u \leq 1 \right\},
\end{align}
as $n\to\infty$.
Let $T_{\kst}(k) = \sum_{i=1}^{k} (X_{i,n} - \bar{X}_n)/\sqrt{n}$
for $k=0,\ldots,n$. For $k=\lfloor nu\rfloor$, we have
\begin{align*}
    T_{\kst}(k)
    &=
    \frac{1}{\sqrt{n}} \sum_{i=1}^{\lfloor nu \rfloor} (X_{i,n} - \bar{X}_n) \\
    &=
    \frac{1}{\sqrt{n}}\sum_{i=1}^{\lfloor nu\rfloor}
    \{X_{i,n}-\mu_0-(\bar{X}_n-\mu_0)\} \\
    &=
    \frac{1}{\sqrt{n}}\sum_{i=1}^{\lfloor nu\rfloor}(X_{i,n}-\mu_0)
    -\frac{\lfloor nu\rfloor}{n}
    \frac{1}{\sqrt{n}}\sum_{i=1}^n(X_{i,n}-\mu_0).
\end{align*}
By \eqref{eqt:invariance} and the continuous mapping theorem, we have
\begin{align*}
    \left\{ T_{\kst}(\lfloor nu \rfloor), 0\leq u \leq 1 \right\}
    &\Rightarrow
     \left\{ \int_{0}^{u} \sqrt{v(t)} \mbox{d}\mathbb{B}_{t} - u  \int_{0}^{1} \sqrt{v(t)} \mbox{d}\mathbb{B}_{t}, 0\leq u \leq 1 \right\}.
\end{align*}
Applying the continuous mapping theorem again, we have
\begin{align*}
    T_{\kst}
    &=\max_{1\leq k\leq n}|T_{\kst}(k)|
    =\sup_{u\in[0,1]}|T_{\kst}(\lfloor nu\rfloor)|\\
    &\Rightarrow \sup_{u\in[0,1]}\left|
    \int_0^u\sqrt{v(t)}\dd\mathbb{B}_t
    -u\int_0^1\sqrt{v(t)}\dd\mathbb{B}_t\right|.
\end{align*}

\subsection{Lemma \ref{lemma:var_stat_appro}}
\begin{lemma}\label{lemma:var_stat_appro}
Let $m\in\mathbb{N}_0$, $h=2\ell$, $K\in\mathcal{K}_q$ and
$H\in\mathcal{H}_r$ for some $q,r\in\mathbb{N}$.
Suppose Assumptions \ref{ass:statApprox} and \ref{ass:stability}
hold with $\mu\equiv0$. If $1/\ell+b+\ell/(nb)\to0$, then, uniformly
for $t\in\mathcal{I}$,
\begin{align*}
    \Var\{\tilde{v}(t)\}
    =
    \frac{2\ell v^2(t)\lambda_K\lambda_H\Delta_m}{nb} + o\left( \frac{\ell}{nb} \right).
\end{align*}
\end{lemma}

\noindent\emph{Proof of Lemma \ref{lemma:var_stat_appro}.}

Let $\chi\to\infty$ such that $\chi^5=o(\ell)$.
Recall from the proof of Theorem \ref{thm:clt_v} that
\begin{align*}
    \tilde{Z}_i^{[\chi]}(t)
    &=\E\{\tilde{Z}_i(t)\mid\mathcal{F}_{i-\chi,i}\},\qquad
    \tilde{\mathcal{D}}_i^{[\chi]}(t)
    =\sum_{l=0}^{\chi}\mathcal{P}_i\tilde{Z}_{i+l}^{[\chi]}(t),\\
    \tilde{M}_n^{[\chi]}(t)
    &=\sum_{1\leq i<j\leq n}b_n(i,j,t)
    \tilde{\mathcal{D}}_i^{[\chi]}(t)\tilde{\mathcal{D}}_j^{[\chi]}(t),
\end{align*}
where $b_n(i,j,t)$ is defined in \eqref{proof:thm_clt_weight} and
$\mathcal{P}_i\tilde{Z}_{i+l}^{[\chi]}(t)=0$ for $l>\chi$.
We first show that
\begin{equation}\label{proof:lemma_var_approx}
    \sup_{t\in\mathcal{I}}
    \left\|\tilde{v}(t)-\E\{\tilde{v}(t)\}-2\tilde{M}_n^{[\chi]}(t)\right\|
    =o\left(\sqrt{\frac{\ell}{nb}}\right).
\end{equation}
Applying Proposition
\ref{lemma:diff_kernel_approx} and \eqref{eqt:diff-kernel-centering}
with $X_{i,n}=\tilde{Z}_i(t)$, we obtain
\[
    \left\|\tilde{v}(t)-\tilde{v}_{\diff}^{(ZZ)}(t)\right\|
    =O\left(\frac{\ell}{nb}\right)
    +O\left(\frac{\ell}{n\sqrt{b}}+\frac{\ell}{n}\right)
    =O\left(\frac{\ell}{nb}\right).
\]
Recall from the proof of Theorem \ref{thm:clt_v} that
\begin{align*}
    \tilde{T}_n(t)&=\sum_{1\leq i<j\leq n}b_n(i,j,t)\tilde{Z}_i(t)\tilde{Z}_j(t),\\
    \tilde{T}_n^{[\chi]}(t)&=\sum_{1\leq i<j\leq n}b_n(i,j,t)
        \tilde{Z}_i^{[\chi]}(t)\tilde{Z}_j^{[\chi]}(t).
\end{align*}
Since $\{\tilde{\mathcal{D}}_i^{[\chi]}(t)\}$ is a martingale
difference sequence, $\E\{\tilde{M}_n^{[\chi]}(t)\}=0$.
By \eqref{proof:v_clt_1} and \eqref{proof:v_clt_2} with
$B_1(t)=O\{\ell/(nb)^2\}$ and $B_2(t)=O\{1/(nb)\}$, respectively,
we have, uniformly for $t\in\mathcal{I}$,
\begin{align*}
    &\left\|\tilde{T}_n(t)-\E\{\tilde{T}_n(t)\}
    -\left[\tilde{T}_n^{[\chi]}(t)-\E\{\tilde{T}_n^{[\chi]}(t)\}\right]\right\|
    =O\left(\sqrt{\frac{\ell}{nb}}\,\Upsilon_{\chi,4}^{\tilde{Z}}\right),\\
    &\left\|\tilde{T}_n^{[\chi]}(t)-\E\{\tilde{T}_n^{[\chi]}(t)\}
    -\tilde{M}_n^{[\chi]}(t)\right\|
    =O\left(\frac{\chi^{5/2}}{\sqrt{nb}}\right).
\end{align*}
Note that $\Upsilon_{\chi,4}^{\tilde{Z}}\to0$ as $\chi\to\infty$
by Assumption \ref{ass:stability}.
Hence, by \eqref{proof:lemma_var_diagonal}, Minkowski's inequality
and $\|X-\E(X)\|\leq\|X\|$, we obtain,
uniformly for $t\in\mathcal{I}$,
\begin{align*}
    &\left\|\tilde{v}(t)-\E\{\tilde{v}(t)\}-2\tilde{M}_n^{[\chi]}(t)\right\|\\
    &\quad\leq\left\|\tilde{v}(t)-\tilde{v}_{\diff}^{(ZZ)}(t)\right\|
        +O\left(\frac{1}{\sqrt{nb}}\right)
        +2\left\|\tilde{T}_n(t)-\E\{\tilde{T}_n(t)\}-\tilde{M}_n^{[\chi]}(t)\right\|\\
    &\quad=O\left(\frac{\ell}{nb}+\frac{1}{\sqrt{nb}}\right)
        +O\left(\sqrt{\frac{\ell}{nb}}\,\Upsilon_{\chi,4}^{\tilde{Z}}
        +\frac{\chi^{5/2}}{\sqrt{nb}}\right)
        =o\left(\sqrt{\frac{\ell}{nb}}\right),
\end{align*}
where the last equality follows from $\ell\to\infty$, $\ell/(nb)\to0$
and $\chi^5=o(\ell)$.
Hence, we have proved \eqref{proof:lemma_var_approx}.

We next compute $\Var\{\tilde{M}_n^{[\chi]}(t)\}$.
Note that, by Assumption \ref{ass:stability},
$\|\tilde{\mathcal{D}}_i^{[\chi]}(t)\|_4<\infty$.
Since $\{\tilde{\mathcal{D}}_i^{[\chi]}(t)\}$ is a stationary sequence of
martingale differences, we have
\[
    \E\{\tilde{\mathcal{D}}_i^{[\chi]}(t)\tilde{\mathcal{D}}_j^{[\chi]}(t)\}
    =0 \quad\text{for }i<j
    \quad\text{and}\quad
    \|\tilde{\mathcal{D}}_i^{[\chi]}(t)\|^2=\tilde{v}^{[\chi]}(t),
\]
where $\tilde{v}^{[\chi]}(t)$ is defined in \eqref{proof:clt_v_chi}.

Since $\E\{\tilde{\mathcal{D}}_j^{[\chi]}(t)\mid\mathcal{F}_{j-1}\}=0$,
a straightforward calculation shows that
\begin{align}
    \Var\{\tilde{M}_n^{[\chi]}(t)\}
    &=\sum_{j=2}^n\E\left[
        \{\tilde{\mathcal{D}}_j^{[\chi]}(t)\}^2
        \left\{\sum_{i=1}^{j-1}b_n(i,j,t)\tilde{\mathcal{D}}_i^{[\chi]}(t)\right\}^2
    \right]\nonumber\\*
    &=\sum_{j=2}^n\E\left[
        \left\{\tilde{v}^{[\chi]}(t)+|\tilde{\mathcal{D}}_j^{[\chi]}(t)|^2
        -\tilde{v}^{[\chi]}(t)\right\}
        \left\{\sum_{i=1}^{j-1}b_n(i,j,t)\tilde{\mathcal{D}}_i^{[\chi]}(t)\right\}^2
    \right]\nonumber\\*
    &=\tilde{v}^{[\chi]}(t)\sum_{j=2}^n
        \left\|\sum_{i=1}^{j-1}b_n(i,j,t)\tilde{\mathcal{D}}_i^{[\chi]}(t)\right\|^2
        \nonumber\\*
    &\quad+\sum_{j=2}^n\E\left[
        \left\{|\tilde{\mathcal{D}}_j^{[\chi]}(t)|^2-\tilde{v}^{[\chi]}(t)\right\}
        \left\{\sum_{i=1}^{j-1}b_n(i,j,t)\tilde{\mathcal{D}}_i^{[\chi]}(t)\right\}^2
    \right].
    \label{proof:lemma_var_mart_decomp}
\end{align}
For the first term of \eqref{proof:lemma_var_mart_decomp},
since $\E\{\tilde{\mathcal{D}}_i^{[\chi]}(t)\tilde{\mathcal{D}}_k^{[\chi]}(t)\}=0$
for $i\neq k$, we have
\begin{align}
    \tilde{v}^{[\chi]}(t)\sum_{j=2}^n
    \left\|\sum_{i=1}^{j-1}b_n(i,j,t)\tilde{\mathcal{D}}_i^{[\chi]}(t)\right\|^2
    &\quad=\tilde{v}^{[\chi]}(t)\sum_{j=2}^n\sum_{i=1}^{j-1}
    b_n^2(i,j,t)\left\|\tilde{\mathcal{D}}_i^{[\chi]}(t)\right\|^2
    \nonumber\\*
    &\quad=\{\tilde{v}^{[\chi]}(t)\}^2\sum_{1\leq i<j\leq n}b_n^2(i,j,t).
    \label{proof:lemma_var_mart_first}
\end{align}
For the second term of \eqref{proof:lemma_var_mart_decomp},
note that $\tilde{\mathcal{D}}_i^{[\chi]}(t)$ is
$\mathcal{F}_{i-\chi,i}$-measurable. Let $1\leq i\leq k<j$.
If $j-k>\chi$, then $k<j-\chi$. Hence, by independence,
\begin{align}
    &\E\left[\tilde{\mathcal{D}}_i^{[\chi]}(t)\tilde{\mathcal{D}}_k^{[\chi]}(t)
    \left\{|\tilde{\mathcal{D}}_j^{[\chi]}(t)|^2-\tilde{v}^{[\chi]}(t)\right\}\right]\nonumber\\*
    &\quad=\E\{\tilde{\mathcal{D}}_i^{[\chi]}(t)\tilde{\mathcal{D}}_k^{[\chi]}(t)\}
    \left\{\left\|\tilde{\mathcal{D}}_j^{[\chi]}(t)\right\|^2-\tilde{v}^{[\chi]}(t)\right\}=0.
    \label{proof:lemma_var_gap_jk}
\end{align}
Similarly, if $k-i>\chi$, then $i<k-\chi<j-\chi$. Thus,
\begin{align}
    &\E\left[\tilde{\mathcal{D}}_i^{[\chi]}(t)\tilde{\mathcal{D}}_k^{[\chi]}(t)
    \left\{|\tilde{\mathcal{D}}_j^{[\chi]}(t)|^2-\tilde{v}^{[\chi]}(t)\right\}\right]\nonumber\\*
    &\quad=\E\{\tilde{\mathcal{D}}_i^{[\chi]}(t)\}
    \E\left[\tilde{\mathcal{D}}_k^{[\chi]}(t)
    \left\{|\tilde{\mathcal{D}}_j^{[\chi]}(t)|^2-\tilde{v}^{[\chi]}(t)\right\}\right]=0.
    \label{proof:lemma_var_gap_ki}
\end{align}
Combining \eqref{proof:lemma_var_gap_jk} and \eqref{proof:lemma_var_gap_ki}
and using $j-i=(j-k)+(k-i)$, we obtain, for $j-i>2\chi$,
\[
    \E\left[\tilde{\mathcal{D}}_i^{[\chi]}(t)\tilde{\mathcal{D}}_k^{[\chi]}(t)
    \left\{|\tilde{\mathcal{D}}_j^{[\chi]}(t)|^2-\tilde{v}^{[\chi]}(t)\right\}\right]
    =0.
\]
By symmetry, it suffices to consider $1\leq i,k<j$ with
$j-i\leq2\chi$ and $j-k\leq2\chi$.
Since $\E\{\tilde{\mathcal{D}}_i^{[\chi]}(t)\mid\mathcal{F}_{i-1}\}=0$,
Burkholder's and Minkowski's inequalities give, for fixed $j$ and $t$,
\begin{align}
    \left\|\sum_{\substack{1\leq i<j\\j-i\leq2\chi}}
    b_n(i,j,t)\tilde{\mathcal{D}}_i^{[\chi]}(t)\right\|_4^2
    &\lesssim\left\|\sum_{\substack{1\leq i<j\\j-i\leq2\chi}}
    b_n^2(i,j,t)\left|\tilde{\mathcal{D}}_i^{[\chi]}(t)\right|^2\right\|\nonumber\\*
    &\leq\sum_{\substack{1\leq i<j\\j-i\leq2\chi}}
    b_n^2(i,j,t)\left\|\tilde{\mathcal{D}}_i^{[\chi]}(t)\right\|_4^2\nonumber\\*
    &=O(\chi)O\left(\frac{1}{n^2b^2}\right)O(1)
    =O\left(\frac{\chi}{n^2b^2}\right),
    \label{proof:lemma_var_mart_fourth}
\end{align}
where we have used the facts that $|b_n(i,j,t)|=O\{1/(nb)\}$ by \eqref{proof:thm_clt_weight} and
$\|\tilde{\mathcal{D}}_i^{[\chi]}(t)\|_4<\infty$.
Since $b_n(i,j,t)=0$ for $i<j$ and $|j/n-t|>b/2$, by the
Cauchy--Schwarz inequality and \eqref{proof:lemma_var_mart_fourth}, we have
\begin{align}
    &\left|\sum_{j=2}^n\E\left[
    \left\{|\tilde{\mathcal{D}}_j^{[\chi]}(t)|^2-\tilde{v}^{[\chi]}(t)\right\}
    \left\{\sum_{i=1}^{j-1}b_n(i,j,t)\tilde{\mathcal{D}}_i^{[\chi]}(t)\right\}^2
    \right]\right|\nonumber\\*
    &\quad=\left|\sum_{j=2}^n\E\left[
    \left\{|\tilde{\mathcal{D}}_j^{[\chi]}(t)|^2-\tilde{v}^{[\chi]}(t)\right\}
    \left\{\sum_{\substack{1\leq i<j\\j-i\leq2\chi}}
    b_n(i,j,t)\tilde{\mathcal{D}}_i^{[\chi]}(t)\right\}^2
    \right]\right|\nonumber\\*
    &\quad\leq\sum_{\substack{2\leq j\leq n\\|j/n-t|\leq b/2}}
    \left\||\tilde{\mathcal{D}}_j^{[\chi]}(t)|^2-\tilde{v}^{[\chi]}(t)\right\|
    \left\|\sum_{\substack{1\leq i<j\\j-i\leq2\chi}}
    b_n(i,j,t)\tilde{\mathcal{D}}_i^{[\chi]}(t)\right\|_4^2\nonumber\\*
    &\quad=O(nb)O\left(\frac{\chi}{n^2b^2}\right)
    =O\left(\frac{\chi}{nb}\right).
    \label{proof:lemma_var_mart_second}
\end{align}
Substituting \eqref{proof:lemma_var_mart_first} and
\eqref{proof:lemma_var_mart_second} into \eqref{proof:lemma_var_mart_decomp},
we obtain
\begin{align}
    \Var\{\tilde{M}_n^{[\chi]}(t)\}
    &=\{\tilde{v}^{[\chi]}(t)\}^2\sum_{1\leq i<j\leq n}b_n^2(i,j,t)
        +O\left(\frac{\chi}{nb}\right).
    \label{proof:lemma_var_mart}
\end{align}

Since $\chi=o(\ell)$, combining
\eqref{proof:lemma_var_mart} and \eqref{proof:lemma_var_coeff_III} gives
\begin{align}\label{proof:lemma_var_M}
    \Var\{\tilde{M}_n^{[\chi]}(t)\}
    &=\frac{\ell\lambda_K\lambda_H\Delta_m}{2nb}
    \{\tilde{v}^{[\chi]}(t)\}^2+o\left(\frac{\ell}{nb}\right).
\end{align}

By the reverse triangle inequality and \eqref{proof:lemma_var_approx},
we have, uniformly for $t\in\mathcal{I}$,
\begin{align}\label{proof:lemma_var_T_M}
    &\left|\left\|\tilde{v}(t)-\E\{\tilde{v}(t)\}\right\|
        -2\left\|\tilde{M}_n^{[\chi]}(t)\right\|\right|\nonumber\\
    &\quad\leq\left\|\tilde{v}(t)-\E\{\tilde{v}(t)\}
        -2\tilde{M}_n^{[\chi]}(t)\right\|
        =o\left(\sqrt{\frac{\ell}{nb}}\right).
\end{align}
By \eqref{proof:lemma_var_M}, $\|\tilde{M}_n^{[\chi]}(t)\|=O\{\sqrt{\ell/(nb)}\}$.
Hence, by \eqref{proof:lemma_var_T_M}, we obtain
\begin{align}\label{proof:lemma_var_transfer}
    \Var\{\tilde{v}(t)\}
    &=\left[2\left\|\tilde{M}_n^{[\chi]}(t)\right\|
        +o\left(\sqrt{\frac{\ell}{nb}}\right)\right]^2\nonumber\\
    &=4\Var\{\tilde{M}_n^{[\chi]}(t)\}+o\left(\frac{\ell}{nb}\right)
        \nonumber\\
    &=\frac{2\ell\lambda_K\lambda_H\Delta_m}{nb}
        \{\tilde{v}^{[\chi]}(t)\}^2+o\left(\frac{\ell}{nb}\right).
\end{align}
By \eqref{proof:lemma_var_transfer} and Lemma \ref{lemma:uniform_lrv_chi},
we obtain, uniformly for $t\in\mathcal{I}$,
\begin{align*}
    \Var\{\tilde{v}(t)\}
    &=\frac{2\ell v^2(t)\lambda_K\lambda_H\Delta_m}{nb}
        +O\left(\frac{\ell}{nb}\Upsilon_{\chi,4}^{\tilde{Z}}\right)
        +o\left(\frac{\ell}{nb}\right)\\
    &=\frac{2\ell v^2(t)\lambda_K\lambda_H\Delta_m}{nb}
        +o\left(\frac{\ell}{nb}\right),
\end{align*}
which completes the proof.

\subsection{Lemma \ref{lemma:uniform_lrv_chi}}
\begin{lemma}\label{lemma:uniform_lrv_chi}
Suppose Assumptions \ref{ass:statApprox} and
\ref{ass:stability} hold. Let $\tilde{v}^{[\chi]}(t)$ be as defined
in \eqref{proof:clt_v_chi}. Then, as $\chi\to\infty$,
\[
    \sup_{t\in[0,1]}|\tilde{v}^{[\chi]}(t)-v(t)|
    =O\left(\Upsilon_{\chi,4}^{\tilde{Z}}\right)=o(1).
\]
\end{lemma}

\noindent\emph{Proof of Lemma \ref{lemma:uniform_lrv_chi}.}
For $l>\chi$, by Theorem 1(iii) of \cite{wu2005nonlinear} and Jensen's inequality, we have
\begin{align*}
    \left\|\tilde{Z}_i^{[l]}(t)-\tilde{Z}_i^{[l-1]}(t)\right\|
    &=\left\|\E\{\tilde{Z}_i(t)-\tilde{Z}_{i,\{i-l\}}(t)
        \mid\mathcal{F}_{i-l,i}\}\right\|\\
    &\leq\left\|\tilde{Z}_i(t)-\tilde{Z}_{i,\{i-l\}}(t)\right\|_4
    \leq\theta_{l,4}^{\tilde{Z}}.
\end{align*}
Fix $L\in\mathbb{N}$. For $1\leq i<j\leq L$, by independence, we have
\begin{align*}
    \E\{\tilde{Z}_i^{[l]}(t)\mid\mathcal{F}_{i-l+1,j}\}
    &=\E\{\tilde{Z}_i^{[l]}(t)\mid\mathcal{F}_{i-l+1,i}\}\\
    &=\E\{\tilde{Z}_i(t)\mid\mathcal{F}_{i-l+1,i}\}
    =\tilde{Z}_i^{[l-1]}(t).
\end{align*}
Since $j-l\geq i-l+1$, we have
\begin{align*}
    &\E\left[\{\tilde{Z}_i^{[l]}(t)-\tilde{Z}_i^{[l-1]}(t)\}
        \{\tilde{Z}_j^{[l]}(t)-\tilde{Z}_j^{[l-1]}(t)\}\right]\\
    &\quad=\E\left[\{\tilde{Z}_j^{[l]}(t)-\tilde{Z}_j^{[l-1]}(t)\}
        \E\{\tilde{Z}_i^{[l]}(t)-\tilde{Z}_i^{[l-1]}(t)
        \mid\mathcal{F}_{i-l+1,j}\}\right]=0.
\end{align*}
Hence, we obtain
\begin{align*}
    \left\|\sum_{i=1}^{L}
        \{\tilde{Z}_i^{[l]}(t)-\tilde{Z}_i^{[l-1]}(t)\}\right\|^2
    &=\sum_{i=1}^{L}
        \left\|\tilde{Z}_i^{[l]}(t)-\tilde{Z}_i^{[l-1]}(t)\right\|^2
        \leq L(\theta_{l,4}^{\tilde{Z}})^2.
\end{align*}
Note that $\|\tilde{Z}_i^{[l]}(t)-\tilde{Z}_i(t)\|\to0$
as $l\to\infty$.
Thus, by the reverse triangle inequality, a telescoping sum and
Minkowski's inequality, we have
\begin{align}\label{proof:lrv_partial_sum_bound}
    &\frac{1}{\sqrt{L}}\left|
    \left\|\sum_{i=1}^L\tilde{Z}_i(t)\right\|
    -\left\|\sum_{i=1}^L\tilde{Z}_i^{[\chi]}(t)\right\|\right|
    \leq\frac{1}{\sqrt{L}}\left\|\sum_{i=1}^L
    \{\tilde{Z}_i(t)-\tilde{Z}_i^{[\chi]}(t)\}\right\|\nonumber\\
    &\quad=\lim_{N\to\infty}\frac{1}{\sqrt{L}}\left\|
    \sum_{l=\chi+1}^{N}\sum_{i=1}^{L}
    \{\tilde{Z}_i^{[l]}(t)-\tilde{Z}_i^{[l-1]}(t)\}\right\|\nonumber\\
    &\quad\leq\frac{1}{\sqrt{L}}\sum_{l>\chi}
    \left\|\sum_{i=1}^L\{\tilde{Z}_i^{[l]}(t)-\tilde{Z}_i^{[l-1]}(t)\}\right\|
    \leq\sum_{l>\chi}\theta_{l,4}^{\tilde{Z}}.
\end{align}
Note that $\mathcal{P}_0\tilde{Z}_l^{[\chi]}(t)=0$ for $l>\chi$.
By \eqref{eqt:lrv}, Theorem 3(i) of \cite{wu2005nonlinear}
and \eqref{proof:clt_v_chi}, for each fixed $t\in[0,1]$ and $\chi$, we have
\begin{align}
    \lim_{L\to\infty}\frac{1}{L}\left\|\sum_{i=1}^{L}\tilde{Z}_i(t)\right\|^2
    &=\sum_{k\in\mathbb{Z}}\Cov\{\tilde{Z}_0(t),\tilde{Z}_k(t)\}\nonumber\\
    &=\left\|\sum_{l=0}^{\infty}\mathcal{P}_0\tilde{Z}_l(t)\right\|^2
    =v(t),\label{proof:lrv_projection}\\
    \lim_{L\to\infty}\frac{1}{L}\left\|\sum_{i=1}^{L}\tilde{Z}_i^{[\chi]}(t)\right\|^2
    &=\sum_{k\in\mathbb{Z}}\Cov\{\tilde{Z}_0^{[\chi]}(t),\tilde{Z}_k^{[\chi]}(t)\}\nonumber\\
    &=\left\|\sum_{l=0}^{\chi}\mathcal{P}_0\tilde{Z}_l^{[\chi]}(t)\right\|^2
    =\tilde{v}^{[\chi]}(t).\label{proof:lrv_projection_chi}
\end{align}
Letting $L\to\infty$ in \eqref{proof:lrv_partial_sum_bound} and using
\eqref{proof:lrv_projection} and \eqref{proof:lrv_projection_chi}, we obtain
\begin{align}\label{proof:lrv_sqrt_bound}
    \sup_{t\in[0,1]}\left|\sqrt{\tilde{v}^{[\chi]}(t)}-\sqrt{v(t)}\right|
    &=\sup_{t\in[0,1]}\lim_{L\to\infty}\frac{1}{\sqrt{L}}\left|
    \left\|\sum_{i=1}^{L}\tilde{Z}_i^{[\chi]}(t)\right\|
    -\left\|\sum_{i=1}^{L}\tilde{Z}_i(t)\right\|\right|\nonumber\\
    &\leq\sum_{l>\chi}\theta_{l,4}^{\tilde{Z}}.
\end{align}
By Theorem 1(i)--(ii) of \cite{wu2005nonlinear},
$\|\mathcal{P}_0\tilde{Z}_l(t)\|\leq\theta_{l,4}^{\tilde{Z}}$ for $l\geq0$.
For $0\leq l\leq\chi$, by Jensen's inequality, we have
\begin{align*}
    \left\|\mathcal{P}_0\tilde{Z}_l^{[\chi]}(t)\right\|
    &=\left\|\E\{\mathcal{P}_0\tilde{Z}_l(t)\mid\mathcal{F}_{l-\chi,0}\}\right\|
    \leq\left\|\mathcal{P}_0\tilde{Z}_l(t)\right\|
    \leq\theta_{l,4}^{\tilde{Z}}.
\end{align*}
Hence, by \eqref{proof:lrv_projection}, \eqref{proof:lrv_projection_chi}
and Minkowski's inequality, we have
\begin{align*}
    \sqrt{v(t)}
    &\leq\sum_{l=0}^{\infty}\left\|\mathcal{P}_0\tilde{Z}_l(t)\right\|
    \leq\sum_{l=0}^{\infty}\theta_{l,4}^{\tilde{Z}}=\Theta_{0,4}^{\tilde{Z}},\\
    \sqrt{\tilde{v}^{[\chi]}(t)}
    &\leq\sum_{l=0}^{\chi}\left\|\mathcal{P}_0\tilde{Z}_l^{[\chi]}(t)\right\|
    \leq\sum_{l=0}^{\chi}\theta_{l,4}^{\tilde{Z}}\leq\Theta_{0,4}^{\tilde{Z}}.
\end{align*}
Combining the preceding displayed equations with \eqref{proof:lrv_sqrt_bound}
and using the identity $|a^2-b^2|=|a-b|(a+b)$ for $a,b\geq0$, we obtain
\begin{align}\label{proof:uniform_lrv_chi}
    \sup_{t\in[0,1]}|\tilde{v}^{[\chi]}(t)-v(t)|
    &=\sup_{t\in[0,1]}\left|\sqrt{\tilde{v}^{[\chi]}(t)}-\sqrt{v(t)}\right|
    \left\{\sqrt{\tilde{v}^{[\chi]}(t)}+\sqrt{v(t)}\right\}\nonumber\\
    &\leq 2\Theta_{0,4}^{\tilde{Z}}\sum_{l>\chi}\theta_{l,4}^{\tilde{Z}}
    \leq 2\Theta_{0,4}^{\tilde{Z}}\Upsilon_{\chi,4}^{\tilde{Z}}=o(1),
\end{align}
where the second inequality follows from
$\theta_{l,4}^{\tilde{Z}}\leq\Psi_{\chi+1,4}^{\tilde{Z}}$ for $l>\chi$
and the last equality follows from Assumption \ref{ass:stability}.

\subsection{Lemma \ref{lemma:uniform}}
\begin{lemma}\label{lemma:uniform}
Let $\{ X_{i,n} \}$ be a zero-mean locally stationary time series satisfying Assumptions \ref{ass:statApprox} and \ref{ass:stability}.
Let $m\in\mathbb{N}_0$, $h=2\ell$, $K\in\mathcal{K}_q$ and
$H\in\mathcal{H}_r$ for some $q,r\in\mathbb{N}$.
If $1/\ell+b+\ell/(nb) \to 0$, then
\begin{align*}
    \left\lVert \sup_{t \in \mathcal{I}} \left| \hat{v}(t) - \E\{\hat{v}(t)\} \right| \right\rVert
    = O\left(\sqrt{\frac{\ell}{nb^2}}\right).
\end{align*}
\end{lemma}

\noindent\emph{Proof of Lemma \ref{lemma:uniform}.}
Assume $m\geq1$.
The proof for $m=0$ is similar and is omitted.
Let $\tau_i=e_n+ib$ for $i=0,1,\dots,\tilde{b}$ and
$\tau_{\tilde{b}+1}=1-e_n$, where
$\tilde{b}=\lfloor(1-2e_n)/b\rfloor$.
By the triangle inequality, we have
\begin{align}\label{proof:lemma_uniform_grid}
    \sup_{t\in\mathcal{I}}
    \left|
    \hat{v}(t)-\E\{\hat{v}(t)\}
    \right|
    &\leq
    \max_{0\leq i\leq\tilde{b}+1}
    \left|
    \hat{v}(\tau_i)-\E\{\hat{v}(\tau_i)\}
    \right|
    +
    \max_{1\leq i\leq\tilde{b}+1}E_i,
\end{align}
where
\[
    E_i
    =
    \sup_{\tau_{i-1}\leq t\leq\tau_i}
    \left|
    \hat{v}(t)-\E\{\hat{v}(t)\}
    -
    \left[
    \hat{v}(\tau_i)-\E\{\hat{v}(\tau_i)\}
    \right]
    \right|.
\]

To bound the two terms on the right-hand side of
\eqref{proof:lemma_uniform_grid}, we consider $\hat{v}(t)$ and $\hat{v}^{(1)}(t)$.
Note that the Lipschitz continuity of $H$ implies that $H$ is absolutely
continuous and that $H^{(1)}$ exists and is bounded almost everywhere.
By the symmetry of $K$ and \eqref{eqt:diffStat}, we have
\begin{align*}
    b^g\hat{v}^{(g)}(t)
    &=\sum_{j,j'=0}^{m}d_jd_{j'}\sum_{i,i'=mh+1}^{n}
    a_{i,i'}^{(g)}(t)Z_{i-jh,n}Z_{i'-j'h,n},\\
    a_{i,i'}^{(g)}(t)
    &=\frac{1}{nb}K\left(\frac{i-i'}{\ell}\right)
    H^{(g)}\left\{\frac{t-\max(i,i')/n}{b}\right\},
\end{align*}
for all $t\in\mathcal{I}$ when $g=0$ and almost every $t\in\mathcal{I}$ when $g=1$,
where $\hat{v}^{(0)}(t)=\hat{v}(t)$.
Since $K$ and $H$ are supported on $[-1,1]$ and $[-1/2,1/2]$,
respectively, we have
\[
    |a_{i,i'}^{(g)}(t)|\leq O\left(\frac{1}{nb}\right)
    \I\{|i-i'|<\ell\}\I\{|\max(i,i')-nt|\leq nb/2\}.
\]
Since $\ell=o(nb)$, the outer summation over $i$ and the inner
summation over $i'$ contain at most $O(nb)$ and $O(\ell)$ non-zero
terms, respectively.
Hence, by a straightforward modification of the derivation of
\eqref{eqt:weight-shift-bound}, applying Lemma \ref{lemma:moment_quadratic}
with $\zeta=2$ and weights $a_{i,i'}^{(g)}(t)$, we obtain
\begin{align}\label{proof:lemma_uniform_d}
    b^g\left\|\hat{v}^{(g)}(t)-\E\{\hat{v}^{(g)}(t)\}\right\|
    &=O\left(\frac{\ell}{n}\right)
    +O\left(\frac{\sqrt{nb}\sqrt{\ell}}{nb}\right)\nonumber\\
    &=O\left(\sqrt{\frac{\ell}{nb}}\right).
\end{align}
for $g=0,1$.
By the absolute continuity of $H$, for $\tau_{i-1}\leq t\leq\tau_i$, we have
\begin{align*}
    &\hat{v}(t)-\E\{\hat{v}(t)\}
    -[\hat{v}(\tau_i)-\E\{\hat{v}(\tau_i)\}]\\
    &\quad=-\int_t^{\tau_i}
    [\hat{v}^{(1)}(u)-\E\{\hat{v}^{(1)}(u)\}]\dd u.
\end{align*}
Hence, by Minkowski's inequality and \eqref{proof:lemma_uniform_d}
with $g=1$, for $i=1,\ldots,\tilde{b}+1$, we obtain
\begin{align*}
    \|E_i\|
    &\leq\left\|\int_{\tau_{i-1}}^{\tau_i}
    \left|\hat{v}^{(1)}(t)-\E\{\hat{v}^{(1)}(t)\}\right|\dd t\right\|\\
    &\leq\int_{\tau_{i-1}}^{\tau_i}
    \left\|\hat{v}^{(1)}(t)-\E\{\hat{v}^{(1)}(t)\}\right\|\dd t
    =O\left(b\sqrt{\frac{\ell}{nb^3}}\right)
    =O\left(\sqrt{\frac{\ell}{nb}}\right).
\end{align*}
Since $\max_{1\leq i\leq\tilde{b}+1}E_i^2\leq\sum_{i=1}^{\tilde{b}+1}E_i^2$
and $\tilde{b}+1=O(b^{-1})$, we have
\begin{align}\label{proof:lemma_uniform_increment}
    \left\|\max_{1\leq i\leq\tilde{b}+1}E_i\right\|
    &\leq\left(\sum_{i=1}^{\tilde{b}+1}\|E_i\|^2\right)^{1/2}
    =O\left(\sqrt{\frac{1}{b}\frac{\ell}{nb}}\right)
    =O\left(\sqrt{\frac{\ell}{nb^2}}\right).
\end{align}
Similarly, by \eqref{proof:lemma_uniform_d} with $g=0$, we have
\begin{align}\label{proof:lemma_uniform_grid_max}
    \left\|\max_{0\leq i\leq\tilde{b}+1}
    \left|\hat{v}(\tau_i)-\E\{\hat{v}(\tau_i)\}\right|\right\|
    &\leq\left[\sum_{i=0}^{\tilde{b}+1}
    \left\|\hat{v}(\tau_i)-\E\{\hat{v}(\tau_i)\}\right\|^2\right]^{1/2}
    \nonumber\\
    &=O\left(\sqrt{\frac{1}{b}\frac{\ell}{nb}}\right)
    =O\left(\sqrt{\frac{\ell}{nb^2}}\right).
\end{align}
Combining \eqref{proof:lemma_uniform_grid},
\eqref{proof:lemma_uniform_increment} and \eqref{proof:lemma_uniform_grid_max}
with Minkowski's inequality, we obtain
\[
    \left\|\sup_{t\in\mathcal{I}}
    \left|\hat{v}(t)-\E\{\hat{v}(t)\}\right|\right\|
    =O\left(\sqrt{\frac{\ell}{nb^2}}\right).
\]

\subsection{Lemma \ref{lemma:order_of_mean}}
\begin{lemma}\label{lemma:order_of_mean}
Let $m\in\mathbb{N}_0$, $h=2\ell$, $K\in\mathcal{K}_q$ and $H\in\mathcal{H}_r$
for some $q,r\in\mathbb{N}$. Suppose Assumptions
\ref{ass:statApprox}--\ref{ass:smoothness_gamme} hold and
$\mu$ has the form \eqref{eqt:mu}. Let $\kappa$ and $\vartheta_b(t)$
be as in Theorem \ref{thm:robustness}.
If $1/\ell+b+\ell/(nb)\to0$ and $\mathcal{G}\gtrsim nb+\ell$,
then uniformly for $t\in\mathcal{I}$, we have
\begin{align*}
    \hat{v}^{(\mu\mu)}(t)
    &=
    \left[\kappa\ell\vartheta_b(t)
    +
    O\left\{
    (\mathcal{C}+\mathcal{S}\mathcal{J})^2
    \left(
    1+\frac{\ell^2}{nb}
    \right)
    \right\}\right]\I{(m=0)} \\
    &\quad+ O\left( \frac{\mathcal{S}^2\ell mh}{nb} \right) + O\left( \frac{\mathcal{C}^2m^2h^2\ell}{n^2} \right).
\end{align*}
\end{lemma}

\noindent\emph{Proof of Lemma \ref{lemma:order_of_mean}.}
For $m>0$,
recall that $\mu_i = c_i + s_i$,
where $c_i = c(i/n)$ and $s_i = s(i/n) = \sum_{j=0}^{\mathcal{J}} \xi_j \mathbb{1}(T_j \leq i < T_{j+1})$.
Then,
we expand $D_{i,n}^{(\mu)} = D_{i,n}^{(c)} + D_{i,n}^{(s)}$,
where
\begin{align*}
    D_{i,n}^{(c)}
    :=
    \sum_{j=0}^m d_j c_{i-jh}
    \quad \mbox{and} \quad
    D_{i,n}^{(s)}
    :=
    \sum_{j=0}^m d_j s_{i-jh}.
\end{align*}
Since $2|xy|\leq |x|^2+|y|^2$, we have
\begin{align*}
    |D_{i,n}^{(\mu)}D_{i-|k|,n}^{(\mu)}|
    &\leq \frac{1}{2}\left\{|D_{i,n}^{(\mu)}|^2+|D_{i-|k|,n}^{(\mu)}|^2\right\} \\
    &\leq |D_{i,n}^{(c)}|^2+|D_{i,n}^{(s)}|^2
        +|D_{i-|k|,n}^{(c)}|^2+|D_{i-|k|,n}^{(s)}|^2.
\end{align*}
Recall that $\mathcal{I}_n(t)=\{i\in\mathbb{Z}\cap[1,n]:|i/n-t|\leq b/2+\ell/n\}$.
If $|i/n-t|\leq b/2$ and $|k|<\ell$, then both $i$ and $i-|k|$
in \eqref{proof:thm_robust_1} belong to $\mathcal{I}_n(t)$. Hence,
\begin{align}\label{eqt:v_mu_docomposition}
    |\hat{v}^{(\mu\mu)}(t)| &\leq\frac{1}{nb}\sum_{|k|<\ell}|K(k/\ell)|
    \sum_{i=mh+|k|+1}^{n}\left|H\left\{\frac{i/n-t}{b}\right\}\right|
    |D_{i,n}^{(\mu)}D_{i-|k|,n}^{(\mu)}| \nonumber\\
    &\leq\frac{2|H|_{\infty}}{nb}\sum_{|k|<\ell}|K(k/\ell)|
    \sum_{\substack{i\in\mathcal{I}_n(t)\\i>mh}}
    \left\{|D_{i,n}^{(c)}|^2+|D_{i,n}^{(s)}|^2\right\}.
\end{align}
If there is no change-point in $\{i-mh+1,\ldots,i\}$, then $D_{i,n}^{(s)}=0$.
Since $\mathcal{G}\gtrsim nb+\ell$ and $h=2\ell$, there are at most
$O(mh)$ non-zero elements in $\{D_{i,n}^{(s)}\}_{i\in\mathcal{I}_n(t),\,i>mh}$
uniformly for $t\in\mathcal{I}$. Moreover, since $\sum_{j=0}^{m}d_j=0$,
$
    |D_{i,n}^{(s)}|
    \leq\sum_{j=0}^{m}|d_j|\,|s_{i-jh}-s_i|
    =O(\mathcal{S}).
$
Therefore, we have
\begin{align}\label{eqt:D_s_bound}
    \sup_{t\in\mathcal{I}}
    \frac{2|H|_{\infty}}{nb}\sum_{|k|<\ell}|K(k/\ell)|
    \sum_{\substack{i\in\mathcal{I}_n(t)\\i>mh}}|D_{i,n}^{(s)}|^2
    =O\left(\frac{\mathcal{S}^2\ell mh}{nb}\right).
\end{align}
Similarly, since $\sup_{t\in\mathcal{I}}|\mathcal{I}_n(t)|\leq nb+2\ell+1=O(nb)$
and $|D_{i,n}^{(c)}|=O(\mathcal{C}mh/n)$, we have
\begin{align}\label{eqt:D_c_bound}
    \sup_{t\in\mathcal{I}}
    \frac{2|H|_{\infty}}{nb}\sum_{|k|<\ell}|K(k/\ell)|
    \sum_{\substack{i\in\mathcal{I}_n(t)\\i>mh}}|D_{i,n}^{(c)}|^2
    =O\left(\frac{\mathcal{C}^2m^2h^2\ell}{n^2}\right).
\end{align}
Substituting (\ref{eqt:D_s_bound}) and (\ref{eqt:D_c_bound}) into (\ref{eqt:v_mu_docomposition}),
we obtain
\begin{align*}
    \left| \hat{v}^{(\mu\mu)}(t) \right|
    \leq
    O\left( \frac{\mathcal{S}^2\ell mh }{nb} \right) +O\left( \frac{\mathcal{C}^2 m^2 h^2 \ell}{n^2} \right).
\end{align*}
For $m=0$, note that $D_{i,n}^{(\mu)} = \mu_i - \bar{\mu} + O\{(\mathcal{C}+\mathcal{S}\mathcal{J})/n\}$ and $K_{\diff}(\cdot) \equiv K(\cdot)$ by Proposition 2.2 of \cite{chan2022optimal}.
Hence, we have
\begin{align*}
    \hat{v}^{(\mu\mu)}(t)
    &=
    \sum_{|k|<\ell} K\left( \frac{k}{\ell} \right)\frac{1}{nb} \sum_{i=1+|k|}^n H\left( \frac{i/n-t}{b} \right) (\mu_i-\bar{\mu})(\mu_{i-|k|}-\bar{\mu}) \\
    &\quad + O\left\{ \frac{\ell(\mathcal{C}+\mathcal{S}\mathcal{J})^2}{n} \right\}.
\end{align*}
By Proposition \ref{lemma:lag0_lagk_decomposition}, for $1\leq k<\ell$,
$\hat{\gamma}_{-k}^{\mu}(t)=\hat{\gamma}_k^{\mu}(t)
=\hat{\gamma}_0^{\mu}(t)-A_k(t)-B_k(t)+C_k(t)$,
where
\begin{align*}
    A_k(t)
    &=
    \frac{1}{2nb}
    \sum_{j=k+1}^n
    H\left(\frac{j/n-t}{b}\right)
    (\mu_j-\mu_{j-k})^2,\\
    B_k(t)
    &=
    \frac{1}{2nb}
    \left\{
    \sum_{j=1}^k
    H\left(\frac{j/n-t}{b}\right)
    (\mu_j-\bar{\mu}_n)^2
    +
    \sum_{j=n-k+1}^n
    H\left(\frac{j/n-t}{b}\right)
    (\mu_j-\bar{\mu}_n)^2
    \right\},\\
    C_k(t)
    &=
    \frac{1}{2nb}
    \sum_{j=1}^{n-k}
    \left[
    H\left\{\frac{(j+k)/n-t}{b}\right\}
    -
    H\left(\frac{j/n-t}{b}\right)
    \right]
    (\mu_j-\bar{\mu}_n)^2,
\end{align*}
We bound these three terms one by one, uniformly for $t\in\mathcal{I}$ and $1\leq k<\ell$. Since $\mu_i=c_i+s_i$, we have $(\mu_j-\mu_{j-k})^2
\leq
2(c_j-c_{j-k})^2
+
2(s_j-s_{j-k})^2$.
Therefore,
\begin{align*}
    |A_k(t)|
    =
    O\left(
    \frac{\mathcal{S}^2 \ell}{nb}
    +
    \frac{\mathcal{C}^2 \ell^2}{n^2}
    \right).
\end{align*}
Since $\max_{1\leq j\leq n}
|\mu_j-\bar{\mu}_n|
=
O(\mathcal{C}+\mathcal{S}\mathcal{J})$, we have
\begin{align*}
    |B_k(t)|
    =
    O\left\{
    \frac{(\mathcal{C}+\mathcal{S}\mathcal{J})^2 \ell}{nb}
    \right\}.
\end{align*}
Since $H$ is of bounded variation, we have
\begin{align*}
\sum_{j=1}^{n-k}
\left|
H\left\{\frac{(j+k)/n-t}{b}\right\}
-
H\left(\frac{j/n-t}{b}\right)
\right| = O(\ell) \quad \text{and} \quad    |C_k(t)|
    =
    O\left\{
    \frac{(\mathcal{C}+\mathcal{S}\mathcal{J})^2\ell}{nb}
    \right\}.
\end{align*}
By the Riemann sum approximation, $\sum_{|k|<\ell}K(k/\ell)
=
\ell\{\kappa+O(1/\ell)\}$. Since $\bar{\mu}_n-\bar{\mu}
=O\{(\mathcal{C}+\mathcal{S}\mathcal{J})/n\}$ and
$\sup_{t\in\mathcal{I}}|\mathcal{I}_n(t)|=O(nb)$, uniformly for
$t\in\mathcal{I}$, we have
\begin{align*}
    \hat{\gamma}_0^{\mu}(t)
    =
    \frac{1}{nb}
    \sum_{i=1}^n
    H\left(\frac{i/n-t}{b}\right)
    (\mu_i-\bar{\mu}_n)^2
    =
    \vartheta_b(t)
    +
    O\left\{
    \frac{(\mathcal{C}+\mathcal{S}\mathcal{J})^2}{n}
    \right\}.
\end{align*}
Therefore, we obtain
\begin{align*}
    \hat{v}^{(\mu\mu)}(t)
    &=
    \ell\{\kappa+O(1/\ell)\}
    \left[
    \vartheta_b(t)
    +
    O\left\{
    \frac{(\mathcal{C}+\mathcal{S}\mathcal{J})^2}{n}
    \right\}
    \right]\\
    &\quad
    +
    O\left\{
    \frac{\mathcal{S}^2\ell^2}{nb}
    +
    \frac{\mathcal{C}^2\ell^3}{n^2}
    +
    \frac{(\mathcal{C}+\mathcal{S}\mathcal{J})^2\ell^2}{nb}
    \right\} \\
    &=
    \kappa\ell\vartheta_b(t)
    +
    O\left\{
    (\mathcal{C}+\mathcal{S}\mathcal{J})^2
    \left(
    1+\frac{\ell^2}{nb}
    \right)
    \right\}.
\end{align*}
The desired result follows by combining the cases $m>0$ and $m=0$.
Upon careful examination of the remainder terms, we conclude that
the result holds uniformly for $t\in\mathcal{I}$.

\subsection{Lemma \ref{lemma:order_of_var}}
\begin{lemma}\label{lemma:order_of_var}
Under the conditions of Lemma \ref{lemma:order_of_mean},
uniformly for $t\in\mathcal{I}$, we have
\begin{align*}
    \left\lVert \hat{v}^{(\mu Z)}(t) \right\rVert
    =
    O\left\{ \frac{\ell}{\sqrt{(nb)}} (\mathcal{C} + \mathcal{J}\mathcal{S}) \right\}\I{(m=0)} + O\left[ \frac{\ell}{\sqrt{(nb)}} \left\{ \frac{\mathcal{C}\ell}{n} + \mathcal{S} \left(\frac{\ell}{nb}\right)^{1/2} \right\} \right].
\end{align*}
\end{lemma}

\noindent\emph{Proof of Lemma \ref{lemma:order_of_var}.}
Recall that $D_{i,n}^{(Z)}=\sum_{j=0}^{m}d_j(Z_{i-jh,n}-\bar{Z}_n)$.
For $m=0$, write $D_{i,n}^{(c)}=c_i-\bar{c}_n$ and
$D_{i,n}^{(s)}=s_i-\bar{s}_n$, where
$\bar{c}_n=\sum_{i=1}^{n}c_i/n$ and $\bar{s}_n=\sum_{i=1}^{n}s_i/n$.
By \eqref{proof:thm_robust_1}, we have
\begin{align*}
    \hat{v}^{(\mu Z)}(t)
    &=\frac{1}{nb}\sum_{|k|<\ell}K(k/\ell)
    \sum_{i=mh+1}^{n-|k|}H\left\{\frac{(i+|k|)/n-t}{b}\right\}
    D_{i+|k|,n}^{(\mu)}D_{i,n}^{(Z)} \\
    &=\sum_{i=mh+1}^{n}(\alpha_{c,i}+\alpha_{s,i})D_{i,n}^{(Z)},
\end{align*}
where, for $a\in\{c,s\}$,
\[
    \alpha_{a,i}=\frac{1}{nb}
    \sum_{\substack{|k|<\ell\\i+|k|\leq n}}
    K(k/\ell)H\left\{\frac{(i+|k|)/n-t}{b}\right\}D_{i+|k|,n}^{(a)}.
\]
By Minkowski's inequality, we have
\begin{align}\label{eqt:lemma_order_var_1}
    \left\|\hat{v}^{(\mu Z)}(t)\right\|
    \leq\left\|\sum_{i=mh+1}^{n}\alpha_{c,i}D_{i,n}^{(Z)}\right\|
    +\left\|\sum_{i=mh+1}^{n}\alpha_{s,i}D_{i,n}^{(Z)}\right\|.
\end{align}
Since $\alpha_{a,i}=0$ for $i\notin\mathcal{I}_n(t)$ and
$|\mathcal{I}_n(t)|=O(nb)$, there are at most $O(nb)$ non-zero
elements in $\{\alpha_{a,i}\}_{i=mh+1}^{n}$ uniformly for $t\in\mathcal{I}$.
Let $D_{i,n}^{(\tilde{Z})}$ be $D_{i,n}^{(Z)}$ with $Z_{j,n}$ replaced by
$\tilde{Z}_j(j/n)$ for $j=1,\ldots,n$. For $m>0$,
$\max_{mh<i\leq n}|\alpha_{c,i}|=O\{\mathcal{C}mh\ell/(n^2b)\}$.
By Assumption \ref{ass:statApprox}, uniformly for $t\in\mathcal{I}$,
\[
    \left\|\sum_{i=mh+1}^{n}\alpha_{c,i}
        \left\{D_{i,n}^{(\tilde{Z})}-D_{i,n}^{(Z)}\right\}\right\|
    =O\left(\frac{\mathcal{C}mh\ell}{n^2}\right).
\]
By Lemma A1 of \cite{ZhangWu2011testing}, we have
\begin{align}\label{eqt:lemma_order_var_2}
    \left\|\sum_{i=mh+1}^{n}\alpha_{c,i}D_{i,n}^{(\tilde{Z})}\right\|
    &\leq\left\{nb\cdot O\left(\frac{\mathcal{C}mh\ell}{n^2b}\right)^2\right\}^{1/2}
    =O\left(\frac{\mathcal{C}mh\ell}{n^{3/2}b^{1/2}}\right).
\end{align}
Similarly, since $\mathcal{G}\gtrsim nb+\ell$ and $h=2\ell$,
there are at most $O(mh)$ non-zero elements in
$\{\alpha_{s,i}\}_{i=mh+1}^{n}$ uniformly for $t\in\mathcal{I}$,
as in the proof of Lemma \ref{lemma:order_of_mean}.
Since $\max_{mh<i\leq n}|\alpha_{s,i}|=O\{\ell\mathcal{S}/(nb)\}$,
by Assumption \ref{ass:statApprox}, uniformly for $t\in\mathcal{I}$,
\[
    \left\|\sum_{i=mh+1}^{n}\alpha_{s,i}
    \left\{D_{i,n}^{(\tilde{Z})}-D_{i,n}^{(Z)}\right\}\right\|
    =O\left(\frac{\ell^2\mathcal{S}}{n^2b}\right).
\]
Therefore, by Lemma A1 of \cite{ZhangWu2011testing},
\begin{align}\label{eqt:lemma_order_var_3}
    \left\|\sum_{i=mh+1}^{n}\alpha_{s,i}D_{i,n}^{(\tilde{Z})}\right\|
    &\leq\left\{O(mh)\cdot O\left(\frac{\ell\mathcal{S}}{nb}\right)^2\right\}^{1/2}
    =O\left(\frac{\mathcal{S}\ell m^{1/2}h^{1/2}}{nb}\right).
\end{align}
Recall $h=2\ell$. Putting (\ref{eqt:lemma_order_var_2}) and (\ref{eqt:lemma_order_var_3}) into (\ref{eqt:lemma_order_var_1}),
we have
\begin{align*}
    \left\lVert \hat{v}^{(\mu Z)}(t) \right\rVert
    =
    O\left[ \frac{\ell}{\sqrt{(nb)}} \left\{ \frac{\mathcal{C}\ell}{n} + \mathcal{S} \left(\frac{\ell}{nb}\right)^{1/2} \right\} \right].
\end{align*}

When $m=0$, $D_{i,n}^{(Z)}=Z_{i,n}-\bar{Z}_n$ and, uniformly for $t\in\mathcal{I}$,
\[
    \max_{1\leq i\leq n}|\alpha_{c,i}|=O\left(\frac{\mathcal{C}\ell}{nb}\right)
    \quad\text{and}\quad
    \max_{1\leq i\leq n}|\alpha_{s,i}|=O\left(\frac{\mathcal{J}\mathcal{S}\ell}{nb}\right).
\]
For $a\in\{c,s\}$, by the same argument as in
\eqref{eqt:lemma_order_var_2} and \eqref{eqt:lemma_order_var_3}, we have
\begin{align*}
    \left\|\sum_{i=1}^{n}\alpha_{a,i}D_{i,n}^{(Z)}\right\|
    &=\left\|\sum_{i=1}^{n}\left(\alpha_{a,i}
      -\frac{1}{n}\sum_{j=1}^{n}\alpha_{a,j}\right)Z_{i,n}\right\| \\
    &=O\left\{\left(\sum_{i=1}^{n}\alpha_{a,i}^2\right)^{1/2}\right\}
    =O\left(\sqrt{nb}\max_{1\leq i\leq n}|\alpha_{a,i}|\right).
\end{align*}
Hence, by \eqref{eqt:lemma_order_var_1},
\[
    \left\|\hat{v}^{(\mu Z)}(t)\right\|
    =O\left\{\frac{\ell}{\sqrt{nb}}(\mathcal{C}+\mathcal{J}\mathcal{S})\right\}.
\]
The desired result follows by combining the cases $m>0$ and $m=0$.
Upon careful examination of the remainder terms, we conclude that
the result holds uniformly for $t\in\mathcal{I}$.

{
\subsection{Lemma \ref{lemma:CK_robustness}}
\begin{lemma}\label{lemma:CK_robustness}
Suppose Assumptions \ref{ass:statApprox}--\ref{ass:smoothness_gamme}
hold and $\mu$ has the form \eqref{eqt:mu}.
Let $K\in\mathcal{K}_q$ and $H,\bar{H}\in\mathcal{H}_r$ for some
$q,r\in\mathbb{N}$. Assume that $\bar{H}^{(r)}$ is bounded.
Let $m\in\mathbb{N}$ and $h=2\ell$.
As in \eqref{proof:thm_robust_1}, write
\[
    \hat{v}_{\CK}(t)
    =\hat{v}_{\CK}^{(\mu\mu)}(t)+\hat{v}_{\CK}^{(\mu Z)}(t)
    +\hat{v}_{\CK}^{(Z\mu)}(t)+\hat{v}_{\CK}^{(ZZ)}(t),
\]
where, for $\alpha_1,\alpha_2\in\{\mu,Z\}$,
\begin{align*}
    \hat{v}_{\CK}^{(\alpha_1\alpha_2)}(t)
    &=\sum_{|k|<\ell}K_{\ell}(k/\ell)
    \sum_{i=mh+|k|+1}^{n}w(t,i)
    D_{i,n}^{(\alpha_1)}D_{i-|k|,n}^{(\alpha_2)}, \\
    w(t,i)&=\frac{H_b\{(t-i/n)/b\}}{nb}.
\end{align*}
If $1/\ell+b+\ell/(nb)\to0$ and
$\mathcal{G}\gtrsim nb+\ell$, then uniformly for $t\in\mathcal{I}'$, we have
\begin{align*}
    |\hat{v}_{\CK}^{(\mu\mu)}(t)|
    &=O\left[\ell\left\{
        \left(\frac{\mathcal{C}mh}{n}\right)^2
        +\frac{\mathcal{S}^2mh}{nb}
    \right\}\right], \\
    \left\|\hat{v}_{\CK}^{(\mu Z)}(t)\right\|
    &=O\left[\frac{\ell}{\sqrt{nb}}\left\{
        \frac{\mathcal{C}mh}{n}+\mathcal{S}\sqrt{\frac{mh}{nb}}
    \right\}\right].
\end{align*}
In particular, if $\mu\in\mathcal{M}_{q,r}$ with $q>1$,
$\ell\asymp n^{r/(2qr+r+q)}$ and $b\asymp n^{-q/(2qr+r+q)}$, then
uniformly for $t\in\mathcal{I}'$, we have
\[
    \left\|\hat{v}_{\CK}(t)-\hat{v}_{\CK}^{(ZZ)}(t)\right\|
    =o\left(\sqrt{\frac{\ell}{nb}}\right).
\]
\end{lemma}

\noindent\emph{Proof of Lemma \ref{lemma:CK_robustness}.}
We first derive a bound for $|\hat{v}_{\CK}^{(\mu\mu)}(t)|$.
As in the proof of Lemma \ref{lemma:order_of_mean}, write
$D_{i,n}^{(\mu)}=D_{i,n}^{(c)}+D_{i,n}^{(s)}$.
As in \eqref{eqt:v_mu_docomposition}, we have
\begin{equation}\label{proof:CK_mu_product}
    |\hat{v}_{\CK}^{(\mu\mu)}(t)|
    \leq\frac{1}{2}\sum_{|k|<\ell}|K_{\ell}(k/\ell)|
    \sum_{i=mh+|k|+1}^{n}|w(t,i)|
    \left\{|D_{i,n}^{(\mu)}|^2+|D_{i-|k|,n}^{(\mu)}|^2\right\}.
\end{equation}
By \eqref{eqt:convK}, we have
\begin{align*}
    \sum_{|k|<\ell}|K_{\ell}(k/\ell)|
    &\leq
    (1+\ell^{-q})\sum_{|k|<\ell}|K(k/\ell)|
    +\frac{|B|}{\ell^q}\sum_{|k|<\sqrt{\ell}}
    |k|^q|K(k/\sqrt{\ell})| \\
    &=O(\ell)+O\left\{\frac{(\sqrt{\ell})^{q+1}}{\ell^q}\right\}
    =O(\ell).
\end{align*}
Let $b^{\circ}=\sqrt{b}$. By \eqref{eqt:convH}, for $|k|<\ell$, we have
\begin{align}\label{proof:CK_mu_weights}
    &\sum_{i=mh+|k|+1}^{n}|w(t,i)|\,|D_{i-|k|,n}^{(\mu)}|^2 \nonumber\\
    &\quad\leq
    \left(1+\frac{b^r}{r!}\right)\frac{1}{nb}
    \sum_{i=mh+|k|+1}^{n}
    \left|H\left(\frac{t-i/n}{b}\right)\right|
    |D_{i-|k|,n}^{(\mu)}|^2 \nonumber\\
    &\qquad+
    \frac{|\sigma_r|}{r!}\frac{b^{(r+1)/2}}{nb}
    \sum_{i=mh+|k|+1}^{n}
    \left|\bar{H}^{(r)}\left(\frac{t-i/n}{b^{\circ}}\right)\right|
    |D_{i-|k|,n}^{(\mu)}|^2.
\end{align}
For the first term on the right-hand side of \eqref{proof:CK_mu_weights},
by the same arguments as in the derivation of
\eqref{eqt:D_s_bound} and \eqref{eqt:D_c_bound}, we have
\begin{equation}\label{proof:CK_mu_H}
    \frac{1}{nb}\sum_{i=mh+|k|+1}^{n}
    \left|H\left(\frac{t-i/n}{b}\right)\right|
    |D_{i-|k|,n}^{(\mu)}|^2
    =O\left\{\frac{\mathcal{S}^2mh}{nb}
        +\left(\frac{\mathcal{C}mh}{n}\right)^2\right\}.
\end{equation}
For the second term on the right-hand side of \eqref{proof:CK_mu_weights}, let
\[
    \mathcal{I}_n^{\circ}(t)
    =\left\{i\in\mathbb{Z}\cap[1,n]:
    \left|t-\frac{i}{n}\right|
    \leq\frac{b^{\circ}}{2}+\frac{\ell}{n}\right\}.
\]
If $|t-i/n|\leq b^{\circ}/2$, $|k|<\ell$ and
$mh+|k|+1\leq i\leq n$, then both $i$ and $i-|k|$ belong to
$\mathcal{I}_n^{\circ}(t)$.
Since $\mathcal{G}\gtrsim nb+\ell$, $h=2\ell$ and $b^{\circ}=\sqrt{b}$,
there are at most $O(mh/\sqrt{b})$ non-zero elements in
$\{D_{i,n}^{(s)}\}_{i\in\mathcal{I}_n^{\circ}(t),\,i>mh}$
uniformly for $t\in\mathcal{I}'$, as in the derivation of \eqref{eqt:D_s_bound}.
Since $|D_{i,n}^{(s)}|=O(\mathcal{S})$, we have
\[
    \sum_{\substack{i\in\mathcal{I}_n^{\circ}(t)\\i>mh}}|D_{i,n}^{(s)}|^2
    =O\left(\frac{\mathcal{S}^2mh}{\sqrt{b}}\right).
\]
Similarly, since $|\mathcal{I}_n^{\circ}(t)|\leq nb^{\circ}+2\ell+1
=O(n\sqrt{b})$ and $|D_{i,n}^{(c)}|=O(\mathcal{C}mh/n)$, we have
\[
    \sum_{\substack{i\in\mathcal{I}_n^{\circ}(t)\\i>mh}}|D_{i,n}^{(c)}|^2
    =O\left\{n\sqrt{b}\left(\frac{\mathcal{C}mh}{n}\right)^2\right\}.
\]
Hence, we have
\begin{align}\label{proof:CK_mu_Hr}
    &\frac{b^{(r+1)/2}}{nb}\sum_{i=mh+|k|+1}^{n}
    \left|\bar{H}^{(r)}\left(\frac{t-i/n}{b^{\circ}}\right)\right|
    |D_{i-|k|,n}^{(\mu)}|^2 \nonumber\\
    &\quad\leq
    \frac{2b^{(r+1)/2}|\bar{H}^{(r)}|_{\infty}}{nb}
    \sum_{\substack{i\in\mathcal{I}_n^{\circ}(t)\\i>mh}}
    \left\{|D_{i,n}^{(s)}|^2+|D_{i,n}^{(c)}|^2\right\} \nonumber\\
    &\quad=\frac{b^{(r+1)/2}}{nb}
    O\left\{\frac{\mathcal{S}^2mh}{\sqrt{b}}
        +n\sqrt{b}\left(\frac{\mathcal{C}mh}{n}\right)^2\right\}
    =O\left[b^{r/2}\left\{\frac{\mathcal{S}^2mh}{nb}
        +\left(\frac{\mathcal{C}mh}{n}\right)^2\right\}\right].
\end{align}
Substituting \eqref{proof:CK_mu_H} and
\eqref{proof:CK_mu_Hr} into \eqref{proof:CK_mu_weights} gives
\begin{equation}\label{proof:CK_mu_weighted_bound}
    \sum_{i=mh+|k|+1}^{n}|w(t,i)|\,|D_{i-|k|,n}^{(\mu)}|^2
    =O\left[(1+b^{r/2})\left\{
        \left(\frac{\mathcal{C}mh}{n}\right)^2
        +\frac{\mathcal{S}^2mh}{nb}
    \right\}\right].
\end{equation}
By \eqref{proof:CK_mu_weighted_bound} with $k=0$, we also have, for $|k|<\ell$,
\begin{align*}
    \sum_{i=mh+|k|+1}^{n}|w(t,i)|\,|D_{i,n}^{(\mu)}|^2
    &\leq\sum_{i=mh+1}^{n}|w(t,i)|\,|D_{i,n}^{(\mu)}|^2 \\
    &=O\left[(1+b^{r/2})\left\{
        \left(\frac{\mathcal{C}mh}{n}\right)^2
        +\frac{\mathcal{S}^2mh}{nb}
    \right\}\right].
\end{align*}
Hence, by \eqref{proof:CK_mu_product} and
$\sum_{|k|<\ell}|K_{\ell}(k/\ell)|=O(\ell)$, we obtain
\[
    |\hat{v}_{\CK}^{(\mu\mu)}(t)|
    =O\left[\ell\left\{
        \left(\frac{\mathcal{C}mh}{n}\right)^2
        +\frac{\mathcal{S}^2mh}{nb}
    \right\}\right].
\]

We now derive a bound for $\|\hat{v}_{\CK}^{(\mu Z)}(t)\|$.
By the same argument as in the derivation of
\eqref{eqt:lemma_order_var_2} and \eqref{eqt:lemma_order_var_3},
using $\max_i|w(t,i)|=O\{1/(nb)\}$, we have
\begin{align*}
    &\left\|\sum_{i=mh+|k|+1}^{n}w(t,i)
        D_{i,n}^{(\mu)}D_{i-|k|,n}^{(Z)}\right\| \\
    &\quad=O\left[\left\{
        \sum_{i=mh+|k|+1}^{n}w^2(t,i)|D_{i,n}^{(\mu)}|^2
    \right\}^{1/2}\right]
    =O\left[\frac{1}{\sqrt{nb}}\left\{
        \frac{\mathcal{C}mh}{n}+\mathcal{S}\sqrt{\frac{mh}{nb}}
    \right\}\right].
\end{align*}
Thus, by Minkowski's inequality,
\begin{align*}
    \left\|\hat{v}_{\CK}^{(\mu Z)}(t)\right\|
    &\leq
    \sum_{|k|<\ell}|K_{\ell}(k/\ell)|
    O\left[\frac{1}{\sqrt{nb}}\left\{
        \frac{\mathcal{C}mh}{n}+\mathcal{S}\sqrt{\frac{mh}{nb}}
    \right\}\right] \\
    &=O\left[\frac{\ell}{\sqrt{nb}}\left\{
        \frac{\mathcal{C}mh}{n}+\mathcal{S}\sqrt{\frac{mh}{nb}}
    \right\}\right].
\end{align*}
Similarly, we also have
$$\|\hat{v}_{\CK}^{(Z\mu)}(t)\|
=O\left[\frac{\ell}{\sqrt{nb}}\left\{
    \frac{\mathcal{C}mh}{n}+\mathcal{S}\sqrt{\frac{mh}{nb}}
\right\}\right].$$
All the above bounds hold uniformly for $t\in\mathcal{I}'$.

Finally, we derive a bound for
$\|\hat{v}_{\CK}(t)-\hat{v}_{\CK}^{(ZZ)}(t)\|$
when $\mu\in\mathcal{M}_{q,r}$ with $q>1$.
Since $h=2\ell$, $\ell\asymp n^{r/(2qr+r+q)}$ and
$b\asymp n^{-q/(2qr+r+q)}$, we have $\mathcal{G}\gtrsim nb+\ell$ and
\[
    \sqrt{nb\ell}\left\{
        \frac{\mathcal{C}mh}{n}+\mathcal{S}\sqrt{\frac{mh}{nb}}
    \right\}^2
    =O\left\{
        \frac{\mathcal{C}^2}{n^{(3qr-r+2q)/(2qr+r+q)}}
        +\frac{\mathcal{S}^2}{n^{r(q-1)/(2qr+r+q)}}
    \right\}=o(1),
\]
where the last equality follows from the definition of $\mathcal{M}_{q,r}$.
Since $\ell/(nb)\to0$, we also have
\[
    \ell\left\{\frac{\mathcal{C}mh}{n}
        +\mathcal{S}\sqrt{\frac{mh}{nb}}\right\}^2
    =o\left(\sqrt{\frac{\ell}{nb}}\right)=o(1).
\]
Hence, by the triangle inequality, uniformly for $t\in\mathcal{I}'$,
\[
    \sqrt{\frac{nb}{\ell}}
    \left\|\hat{v}_{\CK}(t)-\hat{v}_{\CK}^{(ZZ)}(t)\right\|
    \leq\sqrt{\frac{nb}{\ell}}
    \left\{|\hat{v}_{\CK}^{(\mu\mu)}(t)|
    +\left\|\hat{v}_{\CK}^{(\mu Z)}(t)+\hat{v}_{\CK}^{(Z\mu)}(t)\right\|\right\}
    =o(1).
\]
}

\subsection{Lemma \ref{lemma:L_n_concentration}}
{
\begin{lemma}\label{lemma:L_n_concentration}
Suppose the conditions of Proposition \ref{prop:diff_order}
hold, including \eqref{eqt:comparableMean}. Then, for each
$1\leq m\leq m_{\max}$,
\[
    L_{n,1}(m)-\E_{\mu}\{L_{n,1}(m)\}\inP 0.
\]
\end{lemma}

\noindent\emph{Proof of Lemma \ref{lemma:L_n_concentration}.}
The result is immediate for $m=1$. Fix $2\leq m\leq m_{\max}$.
We shall show that
$\|L_{n,1}(m)-\E_{\mu}\{L_{n,1}(m)\}\|_1\to0$.

We first write $L_{n,1}(m)-\E_{\mu}\{L_{n,1}(m)\}$ as the sum of two integrals.
Recall that $C_n(t)=\hat{v}_{(m)}(t)-\hat{v}_{(1)}(t)$ and define
\[
    G_n(t)=\sqrt{\frac{nb}{\ell}}[C_n(t)-\E_{\mu}\{C_n(t)\}]
    \quad\text{and}\quad
    \bar{G}_n(t)=\sqrt{\frac{nb}{\ell}}\E_{\mu}\{C_n(t)\}.
\]
Since $\ell\asymp n^{r/(2qr+r+q)}$ and $b\asymp n^{-q/(2qr+r+q)}$,
we have $\ell^{-q}+b^r\asymp\sqrt{\ell/(nb)}$ and $\ell^3b/n\to0$.
For $j\in\{1,m\}$, by Theorem \ref{thm:bias_var} and
the same calculations as in \eqref{proof:order_mean_bounds1}--\eqref{proof:order_mean_bounds2},
we have, uniformly for $t\in\mathcal{I}_{\max}$,
\begin{align*}
    \E_{\mu}\{\hat{v}_{(j)}(t)\}-v(t)
    &=\Bias_0\{\hat{v}_{(j)}(t)\}+\hat{v}_{(j)}^{(\mu\mu)}(t)
    =O\left(\sqrt{\frac{\ell}{nb}}\right),\\
    \hat{v}_{(j)}(t)-\E_{\mu}\{\hat{v}_{(j)}(t)\}
    &=\hat{v}_{(j)}^{(ZZ)}(t)-\E\{\hat{v}_{(j)}^{(ZZ)}(t)\}
    +\hat{v}_{(j)}^{(\mu Z)}(t)+\hat{v}_{(j)}^{(Z\mu)}(t),\\
    \left\|\hat{v}_{(j)}^{(\mu Z)}(t)+\hat{v}_{(j)}^{(Z\mu)}(t)\right\|
    &=o\left(\sqrt{\frac{\ell}{nb}}\right).
\end{align*}
Hence, by \eqref{proof:m_selector_cov_1} and Minkowski's inequality,
straightforward calculations show that
\begin{equation}\label{proof:Ln_conc_bias}
    \sup_{t\in\mathcal{I}_{\max}}|\bar{G}_n(t)|=O(1)
    \quad\text{and}\quad
    \sup_{t\in\mathcal{I}_{\max}}\|G_n(t)\|=O(1).
\end{equation}
Since $\E_{\mu}\{G_n(t)\}=0$, by Fubini's theorem, we have
\begin{align}
    &L_{n,1}(m)-\E_{\mu}\{L_{n,1}(m)\}\nonumber\\
    &\quad=\int_{\mathcal{I}_{\max}}\{G_n(t)+\bar{G}_n(t)\}^2\dd t
    -\int_{\mathcal{I}_{\max}}\E_{\mu}[\{G_n(t)+\bar{G}_n(t)\}^2]\dd t\nonumber\\
    &\quad=\int_{\mathcal{I}_{\max}}[G_n^2(t)-\E_{\mu}\{G_n^2(t)\}]\dd t
    +2\int_{\mathcal{I}_{\max}}\bar{G}_n(t)G_n(t)\dd t.
    \label{proof:Ln_conc_decomp}
\end{align}

We next approximate $G_n(t)$ in \eqref{proof:Ln_conc_decomp}
using the differencing kernel representation.
For $j\in\{1,m\}$, let $K_{\diff,(j)}$
and $b_{n,(j)}(i,i',t)$ denote $K_{\diff}$ and $b_n(i,i',t)$ in
\eqref{proof:thm_clt_weight} with differencing order $j$, respectively.
For $1\leq i<i'\leq n$, write
\[
    a_{i,i'}(t)=2\sqrt{\frac{nb}{\ell}}
    \{b_{n,(m)}(i,i',t)-b_{n,(1)}(i,i',t)\}.
\]
Define
\[
    \tilde{G}_{n,\diff}(t)=\sum_{1\leq i<i'\leq n}a_{i,i'}(t)
    [\tilde{Z}_i(t)\tilde{Z}_{i'}(t)-\E\{\tilde{Z}_i(t)\tilde{Z}_{i'}(t)\}].
\]
Since $\lambda=h/\ell=2$, Proposition 2.2(4) of \citet{chan2022optimal}
gives $K_{\diff,(j)}(k/\ell)=K(k/\ell)$ for $|k|<\ell$ and $j\in\{1,m\}$.
Note that $b_{n,(j)}(i,i',t)=b_{n,(j)}(i',i,t)$ and
$b_{n,(m)}(i,i,t)-b_{n,(1)}(i,i,t)=0$.
As in the proof of Theorem \ref{thm:clt_v}, applying
\eqref{eqt:stat_appro_v}, Proposition \ref{lemma:diff_kernel_approx}
and \eqref{eqt:diff-kernel-centering} for both differencing orders, we obtain
\begin{align}
    &\sup_{t\in\mathcal{I}_{\max}}\|G_n(t)-\tilde{G}_{n,\diff}(t)\|\nonumber\\
    &\quad\leq\sqrt{\frac{nb}{\ell}}\sum_{j\in\{1,m\}}
    \sup_{t\in\mathcal{I}_{\max}}
    \left\|\hat{v}_{(j)}^{(\mu Z)}(t)+\hat{v}_{(j)}^{(Z\mu)}(t)\right\|\nonumber\\
    &\qquad+\sqrt{\frac{nb}{\ell}}\left\{
    O\left(\frac{\ell^2}{n}\right)+o\left(\sqrt{\frac{\ell}{nb}}\right)
    +O\left(\frac{\ell}{nb}\right)\right\}=o(1).
    \label{proof:Ln_conc_diff}
\end{align}

Let $\tilde{G}_{n,\diff}^{[\chi]}(t)$ be defined as $\tilde{G}_{n,\diff}(t)$
with $\tilde{Z}_i(t)$ replaced by $\tilde{Z}_i^{[\chi]}(t)
=\E\{\tilde{Z}_i(t)\mid\mathcal{F}_{i-\chi,i}\}$ throughout.
By \eqref{proof:v_clt_1} for differencing orders $1$ and $m$, we have
\begin{align}
    \sup_{t\in\mathcal{I}_{\max}}
    \|\tilde{G}_{n,\diff}(t)-\tilde{G}_{n,\diff}^{[\chi]}(t)\|
    &=\sqrt{\frac{nb}{\ell}}
    O\left(\sqrt{\frac{\ell}{nb}}\Upsilon_{\chi,4}^{\tilde{Z}}\right)
    =O\left(\Upsilon_{\chi,4}^{\tilde{Z}}\right).
    \label{proof:Ln_conc_chi}
\end{align}
Since $\Upsilon_{\chi,4}^{\tilde{Z}}\to0$ as $\chi\to\infty$ by
Assumption \ref{ass:stability}, combining
\eqref{proof:Ln_conc_diff} and \eqref{proof:Ln_conc_chi} gives
\begin{align}
    \lim_{\chi\to\infty}\limsup_{n\to\infty}
    \sup_{t\in\mathcal{I}_{\max}}
    \|G_n(t)-\tilde{G}_{n,\diff}^{[\chi]}(t)\|=0.
    \label{proof:Ln_conc_trunc}
\end{align}

Now, for each fixed $\chi\in\mathbb{N}$, we shall show that
\begin{equation}\label{proof:Ln_conc_fourth}
    \sup_{t\in\mathcal{I}_{\max}}\|\tilde{G}_{n,\diff}^{[\chi]}(t)\|_4=O(1).
\end{equation}
By \eqref{proof:thm_clt_weight} and the fact that
$K_{\diff,(m)}(k/\ell)=K_{\diff,(1)}(k/\ell)$ for $|k|<\ell$,
$a_{i,i'}(t)\neq 0$  only if $\ell\leq i'-i\leq mh+\ell$
and $|i'-nt|\leq nb/2$.
For each $i'$, by Lemma 1(ii) of \citet{liu2010asymptotics}
and Assumption \ref{ass:stability}, we obtain, uniformly for
$t\in\mathcal{I}_{\max}$,
\begin{align}
    \left\|\sum_{1\leq i\leq i'-\ell}a_{i,i'}(t)\tilde{Z}_i^{[\chi]}(t)\right\|_4
    &=O\left[\left\{\sum_{1\leq i\leq i'-\ell}a_{i,i'}^2(t)\right\}^{1/2}\right].
    \label{proof:Ln_conc_burkholder}
\end{align}

Since $\tilde{Z}_i^{[\chi]}(t)$ is $\mathcal{F}_{i-\chi,i}$-measurable
and $\E\{\tilde{Z}_i^{[\chi]}(t)\}=0$, we have
\[
    \tilde{Z}_i^{[\chi]}(t)
    =\tilde{Z}_i^{[\chi]}(t)-\E\{\tilde{Z}_i^{[\chi]}(t)\mid\mathcal{F}_{i-\chi-1}\}
    =\sum_{l=0}^{\chi}\mathcal{P}_{i-l}\tilde{Z}_i^{[\chi]}(t).
\]
Note that, by Minkowski's inequality and Jensen's inequality,
\begin{equation}\label{proof:projection_l4}
    \|\mathcal{P}_i X\|_4
    \leq\|\E(X\mid\mathcal{F}_i)\|_4
    +\|\E(X\mid\mathcal{F}_{i-1})\|_4
    \leq 2\|X\|_4.
\end{equation}
Hence, by \eqref{proof:projection_l4}, Jensen's inequality and
Assumption \ref{ass:statApprox}(i),
$\|\mathcal{P}_{i-l}\tilde{Z}_i^{[\chi]}(t)\|_4
\leq2\|\tilde{Z}_i^{[\chi]}(t)\|_4
\leq2\|\tilde{Z}_i(t)\|_4<\infty$ uniformly for $t\in[0,1]$.
For $\ell>\chi$ and $i\leq i'-\ell$, $\tilde{Z}_i^{[\chi]}(t)$ and
$\tilde{Z}_{i'}^{[\chi]}(t)$ are independent. Hence,
\begin{align*}
    \tilde{G}_{n,\diff}^{[\chi]}(t)
    &=\sum_{i'=2}^n\tilde{Z}_{i'}^{[\chi]}(t)
    \sum_{1\leq i\leq i'-\ell}a_{i,i'}(t)\tilde{Z}_i^{[\chi]}(t)\\
    &=\sum_{l=0}^{\chi}\sum_{i'=2}^n
    \{\mathcal{P}_{i'-l}\tilde{Z}_{i'}^{[\chi]}(t)\}
    \sum_{1\leq i\leq i'-\ell}a_{i,i'}(t)\tilde{Z}_i^{[\chi]}(t).
\end{align*}
For $0\leq l\leq\chi$ and $i\leq i'-\ell$, since $\ell>\chi$, we have
$
    \mathcal{F}_{i-\chi,i}\subseteq\mathcal{F}_i
    \subseteq\mathcal{F}_{i'-\chi-1}\subseteq\mathcal{F}_{i'-l-1}.
$
Thus, $\sum_{1\leq i\leq i'-\ell}a_{i,i'}(t)\tilde{Z}_i^{[\chi]}(t)$
is $\mathcal{F}_{i'-\chi-1}$-measurable. Since $\tilde{Z}_{i'}^{[\chi]}(t)$
depends only on $\varepsilon_{i'-\chi},\ldots,\varepsilon_{i'}$,
$\mathcal{P}_{i'-l}\tilde{Z}_{i'}^{[\chi]}(t)$ depends only on
$\varepsilon_{i'-\chi},\ldots,\varepsilon_{i'-l}$ and is therefore
independent of $\sum_{1\leq i\leq i'-\ell}a_{i,i'}(t)\tilde{Z}_i^{[\chi]}(t)$.
Moreover,
\begin{align*}
    &\E\{\mathcal{P}_{i'-l}\tilde{Z}_{i'}^{[\chi]}(t)\mid\mathcal{F}_{i'-l-1}\}\\
    &\quad=\E\left[\E\{\tilde{Z}_{i'}^{[\chi]}(t)\mid\mathcal{F}_{i'-l}\}
    \mid\mathcal{F}_{i'-l-1}\right]
    -\E\{\tilde{Z}_{i'}^{[\chi]}(t)\mid\mathcal{F}_{i'-l-1}\}=0.
\end{align*}
Hence,
\begin{align*}
    &\E\left[\{\mathcal{P}_{i'-l}\tilde{Z}_{i'}^{[\chi]}(t)\}
    \sum_{1\leq i\leq i'-\ell}a_{i,i'}(t)\tilde{Z}_i^{[\chi]}(t)
    \mid\mathcal{F}_{i'-l-1}\right]\\
    &\quad=\left\{\sum_{1\leq i\leq i'-\ell}a_{i,i'}(t)\tilde{Z}_i^{[\chi]}(t)\right\}
    \E\{\mathcal{P}_{i'-l}\tilde{Z}_{i'}^{[\chi]}(t)\mid\mathcal{F}_{i'-l-1}\}=0.
\end{align*}
Thus, by Minkowski's inequality, Lemma 1 of \citet{wu2007a} and \eqref{proof:Ln_conc_burkholder}, we obtain
\begin{align*}
    &\|\tilde{G}_{n,\diff}^{[\chi]}(t)\|_4\\
    &\quad=O\left[\sum_{l=0}^{\chi}\left\{\sum_{i'=2}^n
    \|\mathcal{P}_{i'-l}\tilde{Z}_{i'}^{[\chi]}(t)\|_4^2
    \left\|\sum_{1\leq i\leq i'-\ell}a_{i,i'}(t)\tilde{Z}_i^{[\chi]}(t)\right\|_4^2
    \right\}^{1/2} \right]\\
    &\quad=O\left[(\chi+1)
    \left\{\sum_{i'=2}^n\sum_{1\leq i\leq i'-\ell}a_{i,i'}^2(t)\right\}^{1/2}\right]
    =O(1),
\end{align*}
where the last equality follows from \eqref{proof:thm_clt_weight}
since $|a_{i,i'}(t)|=O\{(nb\ell)^{-1/2}\}$ and there are at most
$O(nb)$ non-zero terms in the outer summation and $O(\ell)$ in each
inner summation. This proves \eqref{proof:Ln_conc_fourth}.

For fixed $\chi$, partition $\mathcal{I}_{\max}$ into consecutive
intervals $\mathcal{I}_k$ of length $b$, except possibly the last one.
Replacing $G_n(t)$ by $\tilde{G}_{n,\diff}^{[\chi]}(t)$ in both integrals
in \eqref{proof:Ln_conc_decomp}, we obtain the sum $\sum_k B_k^{[\chi]}$, where
\begin{align*}
    B_k^{[\chi]}
    &=\int_{\mathcal{I}_k}
    \Bigl(\{\tilde{G}_{n,\diff}^{[\chi]}(t)\}^2
    -\E[\{\tilde{G}_{n,\diff}^{[\chi]}(t)\}^2]\Bigr)\dd t
    +2\int_{\mathcal{I}_k}\bar{G}_n(t)\tilde{G}_{n,\diff}^{[\chi]}(t)\dd t.
\end{align*}
We now show that $\Var\{\sum_k B_k^{[\chi]}\}=o(1)$.
Note that $|\mathcal{I}_k|\leq b$ and $\|X-\E(X)\|\leq\|X\|$.
By Minkowski's inequality, \eqref{proof:Ln_conc_bias} and
\eqref{proof:Ln_conc_fourth}, we have
\begin{align}
    &\|B_k^{[\chi]}\|\nonumber\\
    &\quad\leq\int_{\mathcal{I}_k}
    \left\|\{\tilde{G}_{n,\diff}^{[\chi]}(t)\}^2
    -\E[\{\tilde{G}_{n,\diff}^{[\chi]}(t)\}^2]\right\|\dd t
    +2\int_{\mathcal{I}_k}|\bar{G}_n(t)|\|\tilde{G}_{n,\diff}^{[\chi]}(t)\|\dd t
    \nonumber\\
    &\quad\leq\int_{\mathcal{I}_k}\left\|\{\tilde{G}_{n,\diff}^{[\chi]}(t)\}^2\right\|\dd t
    +2\int_{\mathcal{I}_k}|\bar{G}_n(t)|\|\tilde{G}_{n,\diff}^{[\chi]}(t)\|\dd t
    \nonumber\\
    &\quad\leq b\sup_{t\in\mathcal{I}_{\max}}\|\tilde{G}_{n,\diff}^{[\chi]}(t)\|_4^2
    +2b\sup_{t\in\mathcal{I}_{\max}}|\bar{G}_n(t)|
    \sup_{t\in\mathcal{I}_{\max}}\|\tilde{G}_{n,\diff}^{[\chi]}(t)\|_4
    =O(b).
    \label{proof:Ln_conc_block_bound}
\end{align}
By construction and the $\chi$-dependence of
$\{\tilde{Z}_i^{[\chi]}(t)\}_{i\in\mathbb{Z}}$,
$B_k^{[\chi]}$ and $B_{k'}^{[\chi]}$ are independent whenever
$|k-k'|\geq3$ and $nb>mh+\ell+\chi$.
The latter condition holds for all sufficiently large $n$.
Since $\E\{B_k^{[\chi]}\}=0$,
by the Cauchy--Schwarz inequality and \eqref{proof:Ln_conc_block_bound},
\begin{align}
    \left\|\sum_k B_k^{[\chi]}\right\|^2
    &=\sum_{|k-k'|\leq2}\Cov\{B_k^{[\chi]},B_{k'}^{[\chi]}\}
    \leq\sum_{|k-k'|\leq2}\|B_k^{[\chi]}\|\|B_{k'}^{[\chi]}\|\nonumber\\
    &=O(b^{-1})O(b^2)=o(1).
    \label{proof:Ln_conc_block_var}
\end{align}

It remains to bound the difference between
$L_{n,1}(m)-\E_{\mu}\{L_{n,1}(m)\}$ and $\sum_k B_k^{[\chi]}$.
By the Cauchy--Schwarz inequality,
\begin{align*}
    \bigl\|G_n^2(t)-\{\tilde{G}_{n,\diff}^{[\chi]}(t)\}^2\bigr\|_1
    &=\bigl\|\{G_n(t)-\tilde{G}_{n,\diff}^{[\chi]}(t)\}
    \{G_n(t)+\tilde{G}_{n,\diff}^{[\chi]}(t)\}\bigr\|_1\\
    &\leq\|G_n(t)-\tilde{G}_{n,\diff}^{[\chi]}(t)\|
    \bigl\{\|G_n(t)\|+\|\tilde{G}_{n,\diff}^{[\chi]}(t)\|\bigr\}.
\end{align*}
By \eqref{proof:Ln_conc_bias} and \eqref{proof:Ln_conc_fourth},
for fixed $\chi$, we have
\[
    \int_{\mathcal{I}_{\max}}
    \bigl\{\|G_n(t)\|^2+\|\tilde{G}_{n,\diff}^{[\chi]}(t)\|^2
    +\bar{G}_n^2(t)\bigr\}\dd t=O(1).
\]
Hence, by \eqref{proof:Ln_conc_decomp}, Fubini's theorem and
$\|X-\E(X)\|_1\leq2\|X\|_1$, we have
\begin{align}
    &\left\|L_{n,1}(m)-\E_{\mu}\{L_{n,1}(m)\}-\sum_k B_k^{[\chi]}\right\|_1\nonumber\\
    &\quad\leq2\int_{\mathcal{I}_{\max}}
    \bigl\|G_n^2(t)-\{\tilde{G}_{n,\diff}^{[\chi]}(t)\}^2\bigr\|_1\dd t\nonumber\\
    &\qquad+2\int_{\mathcal{I}_{\max}}|\bar{G}_n(t)|
    \|G_n(t)-\tilde{G}_{n,\diff}^{[\chi]}(t)\|_1\dd t\nonumber\\
    &\quad\leq2\sup_{t\in\mathcal{I}_{\max}}\|G_n(t)-\tilde{G}_{n,\diff}^{[\chi]}(t)\|
    \sup_{t\in\mathcal{I}_{\max}}
    \bigl\{\|G_n(t)\|+\|\tilde{G}_{n,\diff}^{[\chi]}(t)\|+|\bar{G}_n(t)|\bigr\}.
    \label{proof:Ln_conc_error}
\end{align}
Since $\|\tilde{G}_{n,\diff}^{[\chi]}(t)\|\leq
\|G_n(t)\|+\|G_n(t)-\tilde{G}_{n,\diff}^{[\chi]}(t)\|$,
combining \eqref{proof:Ln_conc_bias}, \eqref{proof:Ln_conc_trunc},
\eqref{proof:Ln_conc_block_var} and \eqref{proof:Ln_conc_error}, we obtain
\begin{align*}
    &\limsup_{n\to\infty}\|L_{n,1}(m)-\E_{\mu}\{L_{n,1}(m)\}\|_1\\
    &\quad\leq\limsup_{\chi\to\infty}\limsup_{n\to\infty}
    \left[\left\|L_{n,1}(m)-\E_{\mu}\{L_{n,1}(m)\}-\sum_k B_k^{[\chi]}\right\|_1
    +\left\|\sum_k B_k^{[\chi]}\right\|\right]=0.
\end{align*}
Hence, for each $\varepsilon>0$, Markov's inequality gives
\begin{align*}
    \pr\left[\left|L_{n,1}(m)-\E_{\mu}\{L_{n,1}(m)\}\right|>\varepsilon\right]
    &\leq\frac{1}{\varepsilon}
    \left\|L_{n,1}(m)-\E_{\mu}\{L_{n,1}(m)\}\right\|_1\to0.
\end{align*}
Thus, $L_{n,1}(m)-\E_{\mu}\{L_{n,1}(m)\}\inP 0$.
}

\subsection{Lemma \ref{lemma:chi_approximation}}
\begin{lemma}\label{lemma:chi_approximation}
Suppose the same conditions as in Theorem \ref{thm:maximum_deviation}.
Let $\hat{v}_{\diff}^{[\chi]}(t)$ be defined as $\hat{v}_{\diff}^{(ZZ)}(t)$
in \eqref{eqt:diff_repre} with $Z_{i,n}$ replaced by
$\tilde{Z}_i^{[\chi]}(i/n)=\E\{\tilde{Z}_i(i/n)\mid\mathcal{F}_{i-\chi,i}\}$.
Then
\[
    \sqrt{\frac{nb}{\ell}}\max_{t\in\mathcal{T}}
    \left|\hat{v}_{\diff}^{(ZZ)}(t)-\E\{\hat{v}_{\diff}^{(ZZ)}(t)\}
    -\hat{v}_{\diff}^{[\chi]}(t)+\E\{\hat{v}_{\diff}^{[\chi]}(t)\}\right|
    =o_p\left(\frac{1}{\sqrt{\log T_n}}\right).
\]
\end{lemma}

\noindent\emph{Proof of Lemma \ref{lemma:chi_approximation}.}
By a straightforward modification of the derivation of
\eqref{proof:v_clt_1}, with $\tilde{Z}_i(t)$ replaced by
$\tilde{Z}_i(i/n)$ and including the diagonal terms, and by
Assumption \ref{ass:statApprox}(i)--(ii), we have,
uniformly for $t\in\mathcal{I}$,
\begin{align}\label{proof:chi_L2}
    &\left\|\hat{v}_{\diff}^{(ZZ)}(t)-\E\{\hat{v}_{\diff}^{(ZZ)}(t)\}
    -\hat{v}_{\diff}^{[\chi]}(t)+\E\{\hat{v}_{\diff}^{[\chi]}(t)\}\right\|
    \nonumber\\
    &\quad=O\left(\frac{\ell}{n}\right)
    +O\left(\sqrt{\frac{\ell}{nb}}\Upsilon_{\chi,4}^{\tilde{Z}}\right).
\end{align}
Hence, by the union bound, Markov's inequality and \eqref{proof:chi_L2},
for every $\epsilon>0$, we have
\begin{align*}
    &\pr\left[\sqrt{\frac{nb}{\ell}}\max_{t\in\mathcal{T}}
    \left|\hat{v}_{\diff}^{(ZZ)}(t)-\E\{\hat{v}_{\diff}^{(ZZ)}(t)\}
    -\hat{v}_{\diff}^{[\chi]}(t)+\E\{\hat{v}_{\diff}^{[\chi]}(t)\}\right|
    >\frac{\epsilon}{\sqrt{\log T_n}}\right]\\
    &\quad=O\left[T_n\log T_n\left\{\frac{\ell b}{n}
    +(\Upsilon_{\chi,4}^{\tilde{Z}})^2\right\}\right]=o(1),
\end{align*}
where the last equality follows from Assumptions
\ref{ass:dependence_con} and \ref{ass:grid_con}
since $\ell b/n=b^2\ell/(nb)$.

\subsection{Lemma \ref{lemma:diag_approximation}}
\begin{lemma}\label{lemma:diag_approximation}
Suppose the same conditions as in Theorem
\ref{thm:maximum_deviation}.
Let $d_n^{[\chi]}(t)$ be as defined in \eqref{proof:max_diag}. Then
\begin{align*}
    \max_{t\in\mathcal{T}}
    \frac{|d_n^{[\chi]}(t)|}{(nb\ell)^{1/2}}
    =
    o_p\{(\log T_n)^{-1/2}\}.
\end{align*}
\end{lemma}

\noindent\emph{Proof of Lemma \ref{lemma:diag_approximation}.}
As in the proof of Lemma \ref{lemma:uniform_lrv_chi}, applying Jensen's
inequality, we obtain
$\theta_{i,\zeta}^{\tilde{Z}^{[\chi]}}\leq\theta_{i,\zeta}^{\tilde{Z}}$
for $0\leq i\leq\chi$. Since $\theta_{i,\zeta}^{\tilde{Z}^{[\chi]}}=0$
for $i>\chi$, by Assumption \ref{ass:dependence_con}, we have
\[
    \Theta_{0,\zeta}^{\tilde{Z}^{[\chi]}}
    =\sum_{i=0}^{\chi}\theta_{i,\zeta}^{\tilde{Z}^{[\chi]}}
    \leq\sum_{i=0}^{\chi}\theta_{i,\zeta}^{\tilde{Z}}
    \leq\Theta_{0,\zeta}^{\tilde{Z}}<\infty.
\]
As in the derivation of \eqref{proof:lemma_var_diagonal}, applying
Lemma \ref{lemma:moment_quadratic} with moment order $\zeta/2$ and
$a_{i,j}=H\{(t-i/n)/b\}\I(i=j)$, we obtain, uniformly for $t\in\mathcal{I}$,
\[
    \|d_n^{[\chi]}(t)\|_{\zeta/2}
    \lesssim\sqrt{nb}|H|_{\infty}
    (\Theta_{0,\zeta}^{\tilde{Z}^{[\chi]}})^2
    =O(\sqrt{nb}).
\]
Hence, by Markov's inequality and the union bound, for every
$\epsilon>0$, we have
\begin{align*}
    &\pr\left\{\max_{t\in\mathcal{T}}
    \frac{|d_n^{[\chi]}(t)|}{(nb\ell)^{1/2}}
    >\frac{\epsilon}{\sqrt{\log T_n}}\right\}\\
    &\quad\leq\left(\frac{\log T_n}{\epsilon^2nb\ell}\right)^{\zeta/4}
    \sum_{t\in\mathcal{T}}\|d_n^{[\chi]}(t)\|_{\zeta/2}^{\zeta/2}
    =O\left\{T_n\left(\frac{\log T_n}{\ell}\right)^{\zeta/4}\right\}=o(1),
\end{align*}
where the last equality follows from Assumption \ref{ass:grid_con}.

\subsection{Lemma \ref{lemma:diff_m_dependent_truncation}}
\begin{lemma}\label{lemma:diff_m_dependent_truncation}
Suppose the same conditions as in Theorem \ref{thm:maximum_deviation}.
Let $\chi$ be as in Assumption \ref{ass:dependence_con} and let
$\alpha<1/4$ be sufficiently close to $1/4$.
Let $g_n^{[\chi]}(t)$ and $\bar{g}_n^{[\chi]}(t)$ be as defined in
\eqref{proof:max_g} and \eqref{proof:max_g_truncated}, respectively. Then
\begin{align*}
    \max_{t\in\mathcal{T}}
    \frac{|g_n^{[\chi]}(t)-\bar{g}_n^{[\chi]}(t)|}{(nb\ell)^{1/2}}
    =o_p\{(\log T_n)^{-1/2}\}.
\end{align*}
\end{lemma}

\noindent\emph{Proof of Lemma
\ref{lemma:diff_m_dependent_truncation}.}
Let $M_n=(nb\ell)^\alpha$ and $\Delta_i^{[\chi]}
=\tilde{Z}_i^{[\chi]}-\bar{Z}_i^{[\chi]}$.
By the definition of $\bar{Z}_i^{[\chi]}$,
\[
    \Delta_i^{[\chi]}
    =\tilde{Z}_i^{[\chi]}\I\{|\tilde{Z}_i^{[\chi]}|>M_n\}
    -\E\left[\tilde{Z}_i^{[\chi]}\I\{|\tilde{Z}_i^{[\chi]}|>M_n\}\right].
\]
By Jensen's inequality and Assumption \ref{ass:statApprox}(i),
$\|\tilde{Z}_i^{[\chi]}\|_{\zeta}+\|\bar{Z}_i^{[\chi]}\|_{\zeta}=O(1)$
uniformly for $1\leq i\leq n$. Hence, for $1\leq p\leq\zeta$,
\begin{align}
    \E|\Delta_i^{[\chi]}|^p
    &\leq 2^p\E\left[|\tilde{Z}_i^{[\chi]}|^p
    \I\{|\tilde{Z}_i^{[\chi]}|>M_n\}\right]\nonumber\\
    &\leq 2^p M_n^{p-\zeta}\E|\tilde{Z}_i^{[\chi]}|^\zeta
    =O(M_n^{p-\zeta}).
    \label{proof:lemma:truncation_1}
\end{align}

We consider $i-j>\chi$ and $1\leq i-j\leq\chi$ separately.
See also (A.14) in the truncation argument for Lemmas A.2--A.4 of
\citet{liu2010asymptotics} and (201) in the proof of Lemma 8.10 of
\citet{yang2022spectral}. Note that
\[
    \tilde{Z}_i^{[\chi]}\tilde{Z}_j^{[\chi]}
    -\bar{Z}_i^{[\chi]}\bar{Z}_j^{[\chi]}
    =\tilde{Z}_i^{[\chi]}\Delta_j^{[\chi]}
    +\Delta_i^{[\chi]}\bar{Z}_j^{[\chi]}.
\]
For $i-j>\chi$, by independence and \eqref{proof:lemma:truncation_1}
with $p=1$, we have
\begin{align}
    \E|\tilde{Z}_i^{[\chi]}\Delta_j^{[\chi]}|
    +\E|\Delta_i^{[\chi]}\bar{Z}_j^{[\chi]}|
    &=\E|\tilde{Z}_i^{[\chi]}|\E|\Delta_j^{[\chi]}|
    +\E|\Delta_i^{[\chi]}|\E|\bar{Z}_j^{[\chi]}|\nonumber\\
    &=O(M_n^{1-\zeta}).
    \label{proof:lemma:truncation_far}
\end{align}
For $1\leq i-j\leq\chi$, by H\"older's inequality and
\eqref{proof:lemma:truncation_1} with $p=\zeta/(\zeta-1)$, we obtain
\begin{align}
    \E|\tilde{Z}_i^{[\chi]}\Delta_j^{[\chi]}|
    +\E|\Delta_i^{[\chi]}\bar{Z}_j^{[\chi]}|
    &\leq\|\tilde{Z}_i^{[\chi]}\|_\zeta\|\Delta_j^{[\chi]}\|_p
    +\|\Delta_i^{[\chi]}\|_p\|\bar{Z}_j^{[\chi]}\|_\zeta\nonumber\\
    &=O(M_n^{2-\zeta}).
    \label{proof:lemma:truncation_near}
\end{align}
For $j<i$, $c_{n,i,j}(t)=0$ unless $|i-nt|\leq nb/2$ and
$i-j\leq mh+\ell$. Hence, by \eqref{proof:max_g}, \eqref{proof:max_g_truncated},
\eqref{proof:lemma:truncation_far}--\eqref{proof:lemma:truncation_near}
and $\E|X-\E(X)|\leq 2\E|X|$, we have, uniformly for $t\in\mathcal{I}$,
\begin{align*}
    &\E|g_n^{[\chi]}(t)-\bar{g}_n^{[\chi]}(t)|\\
    &\quad\leq 4\sum_{i=2}^n\sum_{j=1}^{i-1}|c_{n,i,j}(t)|
    \left(\E|\tilde{Z}_i^{[\chi]}\Delta_j^{[\chi]}|
    +\E|\Delta_i^{[\chi]}\bar{Z}_j^{[\chi]}|\right)\\
    &\quad=O\left\{\sum_{\substack{2\leq i\leq n\\|i-nt|\leq nb/2}}
    \left(
    \sum_{\substack{1\leq j<i\\\chi<i-j\leq mh+\ell}}M_n^{1-\zeta}
    +\sum_{\substack{1\leq j<i\\i-j\leq\chi}}M_n^{2-\zeta}
    \right)\right\}\\
    &\quad=O\left[(nb+1)\{(mh+\ell)M_n^{1-\zeta}+\chi M_n^{2-\zeta}\}\right]
    =O(nb\ell M_n^{1-\zeta})+O(nb\chi M_n^{2-\zeta}).
\end{align*}
Thus, by Markov's inequality and the union bound, for every $\epsilon>0$,
\begin{align*}
    &\pr\left\{\max_{t\in\mathcal{T}}
    \frac{|g_n^{[\chi]}(t)-\bar{g}_n^{[\chi]}(t)|}{\sqrt{nb\ell}}
    >\frac{\epsilon}{\sqrt{\log T_n}}\right\}\\
    &\quad\leq\frac{\sqrt{\log T_n}}{\epsilon\sqrt{nb\ell}}
    \sum_{t\in\mathcal{T}}\E|g_n^{[\chi]}(t)-\bar{g}_n^{[\chi]}(t)|\\
    &\quad=O\left[T_n\sqrt{\log T_n}\left\{
    (nb\ell)^{1/2-\alpha(\zeta-1)}
    +\chi\sqrt{\frac{nb}{\ell}}(nb\ell)^{-\alpha(\zeta-2)}
    \right\}\right]=o(1),
\end{align*}
where the last equality follows from Assumptions \ref{ass:grid_con}
and \ref{ass:bw_cond}, since we can choose $\alpha<1/4$ sufficiently
close to $1/4$ and $\gamma>0$ sufficiently small such that
\[
    \max\left\{
    T_n\sqrt{\log T_n}(nb\ell)^{1/2-\alpha(\zeta-1)},
    T_n\sqrt{\log T_n}\chi\sqrt{\frac{nb}{\ell}}(nb\ell)^{-\alpha(\zeta-2)}
    \right\}\to0.
\]

\subsection{Lemma \ref{lemma:big_small_blocks}}

\begin{lemma}\label{lemma:big_small_blocks}
Suppose the same conditions as in Theorem
\ref{thm:maximum_deviation}.
Then
\begin{align*}
\max_{t\in\mathcal{T}}
\left|
\frac{\sum_{j=1}^{k_n+1}V_j(t)}
{(nb\ell)^{1/2}}
\right|
&=
o_p\{(\log T_n)^{-1/2}\},
\\
\max_{t\in\mathcal{T}}
\left|
\frac{
\sum_{j=1}^{k_n}U_j(t)
-
\sum_{j=1}^{k_n}\hat{U}_j(t)
}{
(nb\ell)^{1/2}
}
\right|
&=
o_p\{(\log T_n)^{-1/2}\},
\end{align*}
where $U_j(t)$, $V_j(t)$ and $\hat{U}_j(t)$ are defined in
(\ref{eqt:def_U_V}) and (\ref{eqt:def_UHat}).
\end{lemma}

\noindent\emph{Proof of Lemma \ref{lemma:big_small_blocks}.}
We first prove the result for $V_j(t)$.
For $i>j$, we have
\begin{align*}
    c_{n,i,j}(t)
    =
    K_{\diff}\left(\frac{i-j}{\ell}\right)
    H\left(\frac{t-i/n}{b}\right)
    \I(i-j\leq mh+\ell).
\end{align*}
We write $c_{n,i,j}(t)=w_{n,i}(t)a_{n,i-j}$,
where
\begin{align*}
    w_{n,i}(t)
    =
    H\left(\frac{t-i/n}{b}\right) \quad \text{and} \quad
    a_{n,k}
    =
    K_{\diff}\left(\frac{k}{\ell}\right)
    \I(k\leq mh+\ell).
\end{align*}
Since $H$ and $K_{\diff}$ are bounded and $mh+\ell=O(\ell)$,
\begin{align}\label{proof:lemma_block_weight}
\sup_{i,t}|w_{n,i}(t)|\leq C, \quad
\max_r|a_{n,r}|&\leq C, \quad
\sum_{r=1}^n a_{n,r}^2=O(\ell).
\end{align}
Note that each $\bar{Y}_{i,t}$ depends only on the innovations with indices in $\{i-mh-\ell-\chi,\dots,i\} \cap\mathbb{Z}$.
Since $q_n=mh+\ell+\chi+1$ and $q_n=o(p_n)$, the complete
small-block sums are independent for all sufficiently large $n$.
The final incomplete block can only be dependent on the preceding
small block, so $\{V_j(t)\}_{j=1}^{k_n+1}$ is at most
$1$-dependent.
Let $Q>0$ and let $C_1,C_2>0$ be constants depending on $Q$ only.
Since $\E|\sum_{j=1}^{k_n+1}V_j(t)|^2
\leq 3\sum_{j=1}^{k_n+1}\E V_j^2(t)$ by $1$-dependence,
Lemma 2 of \cite{liu2010asymptotics} with $m=1$ gives
\begin{align}\label{proof:lemma_small_block_1}
    &\pr\left\{
    \left|
    \frac{\sum_{j=1}^{k_n+1}V_j(t)}
    {(nb\ell)^{1/2}}
    \right|
    \geq
    \frac{1}{\log\ell}
    \right\}
    \nonumber\\
    &\quad\leq
    C_1
    \left\{
    \frac{
    \sum_{j=1}^{k_n+1}\E V_j^2(t)
    }{
    nb\ell(\log\ell)^{-2}
    }
    \right\}^{Q}
    +
    C_1
    \sum_{j=1}^{k_n+1}
    \pr\left\{
    \frac{|V_j(t)|}{(nb\ell)^{1/2}}
    \geq
    \frac{C_2}{\log\ell}
    \right\}.
\end{align}
For $t\in[0,1]$, define $\bar{Z}_i^{[\chi]}(t)$ and $\Delta_i^{[\chi]}(t)$
as in Lemma \ref{lemma:diff_m_dependent_truncation} with
$\tilde{Z}_i^{[\chi]}(i/n)$ replaced by $\tilde{Z}_i^{[\chi]}(t)$.
As in the proof of Lemma \ref{lemma:diag_approximation} and the
derivation of \eqref{proof:lemma:truncation_1} with $p=4$, we have
\begin{align*}
    \Theta_{0,4}^{\bar{Z}^{[\chi]}}
    &\leq\Theta_{0,4}^{\tilde{Z}^{[\chi]}}
    +2(\chi+1)\sup_{t\in[0,1]}\|\Delta_0^{[\chi]}(t)\|_4\\
    &\leq\Theta_{0,4}^{\tilde{Z}}+O\{\chi(nb\ell)^{\alpha(1-\zeta/4)}\}=O(1)
\end{align*}
for $\gamma>0$ sufficiently small since $\zeta>4$.
For $1\leq j\leq k_n$, $V_j(t)$ involves at most $q_n+mh+\ell=O(q_n)$
consecutive observations. By Lemma D.5(iv) of \citet{ZhangWu2021convergence}
with weights
$2c_{n,i,s}(t)\I(i\in S_j)\I(s<i)$, we obtain
\begin{align*}
    \E V_j^2(t) =
    \left\|
    \sum_{i\in S_j}
    \{\bar{Y}_{i,t}-\E(\bar{Y}_{i,t})\}
    \right\|^2=O(q_n\ell)
\end{align*}
uniformly for $t\in\mathcal{I}$. Since $V_j(t)=0$ unless
$|i-nt|\leq nb/2$ for some $i\in S_j$, at most $O(nb/p_n+1)$
of the first $k_n$ terms are non-zero. The final incomplete block contains
at most $p_n+q_n=O(p_n)$ indices. Hence
\begin{align*}
\sum_{j=1}^{k_n+1}\E V_j^2(t)
&=
O\left\{
\left(\frac{nb}{p_n}+1\right)q_n\ell
+
p_n\ell
\right\}.
\end{align*}
Consequently,
\begin{align*}
\frac{
\sum_{j=1}^{k_n+1}\E V_j^2(t)
}{
nb\ell(\log\ell)^{-2}
}
&=
O\left\{
(\log\ell)^2
\left(
\frac{q_n}{p_n}
+
\frac{p_n}{nb}
\right)
\right\}.
\end{align*}
Since $p_n\asymp\ell^{1+\beta}$, $q_n=mh+\ell+\chi+1$, and $\chi=\lfloor(nb)^\gamma\rfloor$,
the polynomial rate conditions in Theorem
\ref{thm:maximum_deviation}, with $\beta$ and $\gamma$ chosen
sufficiently small, imply that the preceding quantity converges
to zero at a polynomial rate. Therefore, by choosing $Q$ large
enough,
\begin{align}
C_1
\left\{
\frac{
\sum_{j=1}^{k_n+1}\E V_j^2(t)
}{
nb\ell(\log\ell)^{-2}
}
\right\}^{Q}
=
O(n^{-c})
\label{proof:lemma_small_block_f1}
\end{align}
for any $c>0$.

We next handle the second term in
(\ref{proof:lemma_small_block_1}).
Note that $|\bar{Z}_i^{[\chi]}|\leq C(nb\ell)^\alpha$ almost surely by construction and $\sum_{r=1}^n a_{n,r}^2=O(\ell)$ by (\ref{proof:lemma_block_weight}).
Since $q_n+mh+\ell=O(nb)$ and
$\sup_{i,t}\sum_{s<i}c_{n,i,s}^2(t)=O(\ell)$ by \eqref{proof:lemma_block_weight},
we apply the same argument as in the proof of Proposition 3 of
\citet{liu2010asymptotics} with weights $2w_{n,i}(t)a_{n,i-s}$,
$M=C(nb\ell)^\alpha$, $m=\chi$, $k=q_n$, $x=C_2(nb\ell)^{1/2}/\log\ell$
and $y=(\log\ell)^2$. Summing the tail probabilities over $i$,
we obtain, for some $C_3>0$,
\begin{align}\label{proof:lemma_small_block_2}
    &\pr\left\{
    \frac{|V_j(t)|}{(nb\ell)^{1/2}}
    \geq
    \frac{C_2}{\log\ell}
    \right\}
    \nonumber\\
    &\quad\leq
    2\exp\{-(\log\ell)^2/4\}
    \nonumber\\
    &\qquad+
    O\left(
    (nb)^3(nb\ell)^{2\alpha}
    \left[
    \frac{
    (\log\ell)^6
    \chi^3
    \{(nb\ell)^{2\alpha}+q_n\}
    }{
    nb
    }
    \right]^Q
    \right)
    \nonumber\\
    &\qquad+
    O\left(
    (nb)^3(nb\ell)^{2\alpha}
    \sum_{i=1}^n
    \pr\left[
    |\bar{Z}_i^{[\chi]}|
    \geq
    \frac{
    C_3(nb\ell)^{1/2}
    }{
    (\log\ell)^3
    \chi^2
    \{(nb\ell)^\alpha+q_n^{1/2}\}
    }
    \right]
    \right).
\end{align}
Since $\alpha<1/4$, the polynomial bandwidth conditions allow
$\gamma>0$ to be chosen sufficiently small such that
\begin{align}
(nb\ell)^\alpha
=
o\left[
\frac{
(nb\ell)^{1/2}
}{
(\log\ell)^3
\chi^2
\{(nb\ell)^\alpha+q_n^{1/2}\}
}
\right].
\label{proof:lemma_small_block_tail}
\end{align}
Hence the last term in
(\ref{proof:lemma_small_block_2}) is zero for all sufficiently
large $n$. Similarly, by choosing $\gamma$ sufficiently small and
then $Q$ sufficiently large, the second term in
(\ref{proof:lemma_small_block_2}) is $O(n^{-c})$ for any
$c>0$. For the final incomplete small block, we use the same
calculation with $k=O(p_n)$ in place of $q_n$. Choosing $\beta$
and $\gamma$ sufficiently small gives the same $O(n^{-c})$ bound.
Together with (\ref{proof:lemma_small_block_f1}) and the union
bound, we obtain, for arbitrary $c>0$,
\begin{align*}
     \pr\left\{
    \max_{t\in\mathcal{T}}
    \left|
    \frac{\sum_{j=1}^{k_n+1}V_j(t)}
    {(nb\ell)^{1/2}}
    \right|
    \geq
    \frac{1}{\log\ell}
    \right\}\leq
    O(T_n n^{-c})
    =o(1),
\end{align*}
by taking $Q$ sufficiently large, since $T_n$ is at most
polynomial in $n$. Under the polynomial rate conditions,
$\log T_n=O(\log n)$ and $\log\ell\asymp\log n$. Therefore, $(\log\ell)^{-1} = o\{(\log T_n)^{-1/2}\}$
which proves
\[
\max_{t\in\mathcal{T}}
\left|
\frac{\sum_{j=1}^{k_n+1}V_j(t)}
{(nb\ell)^{1/2}}
\right|
=
o_p\{(\log T_n)^{-1/2}\}.
\]

It remains to consider the truncation of the large blocks. Since
\begin{align*}
    U_j(t)-\hat{U}_j(t)
    =
    U_j(t)
    \I\left\{
    |U_j(t)|
    >
    \frac{(nb\ell)^{1/2}}{(\log\ell)^4}
    \right\}-
    \E\left[
    U_j(t)
    \I\left\{
    |U_j(t)|
    >
    \frac{(nb\ell)^{1/2}}{(\log\ell)^4}
    \right\}
    \right],
\end{align*}
and $|B_j|=p_n=\lfloor\ell^{1+\beta}\rfloor$ for $1\leq j\leq k_n$,
the same argument as for (\ref{proof:lemma_small_block_2}),
with $q_n$ replaced by $p_n$ and the threshold
$(nb\ell)^{1/2}/\log\ell$ replaced by
$(nb\ell)^{1/2}/(\log\ell)^4$, gives
\[
\sup_{t\in\mathcal{T}}
\sup_{1\leq j\leq k_n}
\pr\left\{
|U_j(t)|
>
\frac{(nb\ell)^{1/2}}{(\log\ell)^4}
\right\}
=
O(n^{-c})
\]
for any $c>0$, by choosing $\beta$ and $\gamma$ sufficiently small
and $Q$ sufficiently large.
For each fixed $t$, only $O(nb/p_n+1)$ large blocks are active.
Hence, by the union bound and by taking $c$ sufficiently large,
\begin{align}\label{proof:lemma_large_block_union}
    \pr\left\{
    \max_{t\in\mathcal{T}}
    \max_{1\leq j\leq k_n}
    |U_j(t)|
    >
    \frac{(nb\ell)^{1/2}}{(\log\ell)^4}
    \right\}
    =o(1).
\end{align}
Moreover, since $|U_j(t)|\leq Cp_n\ell(nb\ell)^{2\alpha}$ almost surely, we have
\begin{align*}
    \E\left[
    |U_j(t)|
    \I\left\{
    |U_j(t)|
    >
    \frac{(nb\ell)^{1/2}}{(\log\ell)^4}
    \right\}
    \right]
    =
    O(n^{-c}).
\end{align*}
Therefore,
\begin{align}\label{proof:lemma_large_block_centering}
    \sqrt{\log T_n}
    \max_{t\in\mathcal{T}}
    \frac{
    \sum_{j=1}^{k_n}
    \left|
    \E\left[
    U_j(t)
    \I\left\{
    |U_j(t)|
    >
    (nb\ell)^{1/2}/(\log\ell)^4
    \right\}
    \right]
    \right|
    }{
    (nb\ell)^{1/2}
    }
    =o(1).
\end{align}
Combining
(\ref{proof:lemma_large_block_union}) and
(\ref{proof:lemma_large_block_centering})
proves the desired results.

\subsection{Lemma \ref{lemma:m_dependent_moment}}

\begin{lemma}\label{lemma:m_dependent_moment}
Suppose the same conditions as in Theorem
\ref{thm:maximum_deviation}.
Let $\chi$ be as in Assumption \ref{ass:dependence_con} and let
$\hat{v}_{\diff}^{[\chi]}(t)$ be as in Lemma \ref{lemma:chi_approximation}.
Define
\[
\rho_H(s)
=
\frac{1}{\lambda_H}
\int H(u)H(u+s)\dd u.
\]
Then, uniformly over $t_1,t_2\in\mathcal{I}$,
\begin{align}\label{proof:lemma_m_covariance_expansion}
&\Cov\left\{
\hat{v}_{\diff}^{[\chi]}(t_1),
\hat{v}_{\diff}^{[\chi]}(t_2)
\right\}
=
\frac{2\ell}{nb}
\lambda_K\lambda_H\Delta_m\,
v(t_1)
v(t_2)
\rho_H\left(\frac{t_2-t_1}{b}\right)
+
O\left\{
\frac{\ell}{nb(\log\ell)^2}
\right\}.
\end{align}
Consequently, we have the following results.
\begin{enumerate}
\item uniformly over $t\in\mathcal{I}$,
\[
\left|
\Var\{\hat{v}_{\diff}^{[\chi]}(t)\}
-
\frac{
2\ell v^2(t)
\lambda_K\lambda_H\Delta_m
}{
nb
}
\right|
=
O\left\{
\frac{\ell}{nb(\log\ell)^2}
\right\};
\]

\item uniformly over $t_1,t_2\in\mathcal{I}$ satisfying $|t_2-t_1|\geq b\{1-(\log\ell)^{-2}\}$,
we have
\[
\left|
\Cov\left\{
\hat{v}_{\diff}^{[\chi]}(t_1),
\hat{v}_{\diff}^{[\chi]}(t_2)
\right\}
\right|
=
O\left\{
\frac{\ell}{nb(\log\ell)^2}
\right\}.
\]
\end{enumerate}
\end{lemma}

\noindent\emph{Proof of Lemma
\ref{lemma:m_dependent_moment}.}
As in the proof of Lemma \ref{lemma:var_stat_appro}, define
\begin{align*}
    \bar{T}_n^{[\chi]}(t)
    &=
    \sum_{1\leq i<j\leq n}
    b_n(i,j,t)
    \tilde{Z}_i^{[\chi]}(i/n)
    \tilde{Z}_j^{[\chi]}(j/n),
    \\
    \bar{M}_n^{[\chi]}(t)
    &=
    \sum_{1\leq i<j\leq n}
    b_n(i,j,t)
    \tilde{\mathcal{D}}_i^{[\chi]}(i/n)
    \tilde{\mathcal{D}}_j^{[\chi]}(j/n),
\end{align*}
where $b_n(i,j,t)$ is defined in \eqref{proof:thm_clt_weight} and
$\tilde{\mathcal{D}}_i^{[\chi]}(t)=\sum_{l=0}^{\chi}
\mathcal{P}_i\tilde{Z}_{i+l}^{[\chi]}(t)$.
We first approximate $\hat{v}_{\diff}^{[\chi]}(t)-\E\{\hat{v}_{\diff}^{[\chi]}(t)\}$
by $2\bar{M}_n^{[\chi]}(t)$.

For $1\leq i\leq n$, let
\[
    \breve{\mathcal{D}}_i^{[\chi]}
    =\sum_{\substack{0\leq l\leq\chi\\i+l\leq n}}
    \mathcal{P}_i\tilde{Z}_{i+l}^{[\chi]}\left(\frac{i+l}{n}\right).
\]
For this approximation, we set $\tilde{Z}_i^{[\chi]}(i/n)=0$
for $i<1$ or $i>n$.
By a straightforward modification of the derivation of \eqref{proof:v_clt_2}
with $\tilde{Z}_i^{[\chi]}(t)$ replaced by $\tilde{Z}_i^{[\chi]}(i/n)$,
we have, uniformly for $t\in\mathcal{I}$,
\begin{align*}
    \left\|\bar{T}_n^{[\chi]}(t)-\E\{\bar{T}_n^{[\chi]}(t)\}
    -\sum_{1\leq i<j\leq n}b_n(i,j,t)
    \breve{\mathcal{D}}_i^{[\chi]}\breve{\mathcal{D}}_j^{[\chi]}\right\|
    &=O\{\chi^{5/2}\sqrt{nb}B_2(t)\}\\
    &=O\left(\frac{\chi^{5/2}}{\sqrt{nb}}\right),
\end{align*}
where $B_2(t)=O\{1/(nb)\}$ by \eqref{proof:thm_clt_boundvariation_1}.
For $1\leq i\leq n-\chi$, by \eqref{proof:projection_l4},
Jensen's inequality and Assumption \ref{ass:statApprox}(ii), we have
\begin{align*}
    &\left\|\breve{\mathcal{D}}_i^{[\chi]}
    -\tilde{\mathcal{D}}_i^{[\chi]}(i/n)\right\|_4\\
    &\quad\leq 2\sum_{l=0}^{\chi}
    \left\|\E\left[\left\{\tilde{Z}_{i+l}\left(\frac{i+l}{n}\right)
    -\tilde{Z}_{i+l}(i/n)\right\}
    \mid\mathcal{F}_{i+l-\chi,i+l}\right]\right\|_4\\
    &\quad\leq 2\sum_{l=0}^{\chi}
    \left\|\tilde{Z}_{i+l}\left(\frac{i+l}{n}\right)
    -\tilde{Z}_{i+l}(i/n)\right\|_4
    =\sum_{l=0}^{\chi}O(l/n)=O(\chi^2/n).
\end{align*}
By Theorem 1(i)--(ii) of \cite{wu2005nonlinear}, we have
$\|\mathcal{P}_i\tilde{Z}_{i+l}^{[\chi]}(t)\|_4
\leq\|\mathcal{P}_i\tilde{Z}_{i+l}(t)\|_4\leq\theta_{l,4}^{\tilde{Z}}$
for $0\leq l\leq\chi$ and $t\in[0,1]$.
Hence, by Minkowski's inequality and Assumption \ref{ass:stability},
for all $1\leq i\leq n$, we obtain
\[
    \|\breve{\mathcal{D}}_i^{[\chi]}\|_4
    +\|\tilde{\mathcal{D}}_i^{[\chi]}(i/n)\|_4
    \leq 2\sum_{l=0}^{\chi}\theta_{l,4}^{\tilde{Z}}
    \leq 2\Theta_{0,4}^{\tilde{Z}}<\infty.
\]
For $i<j$, if $i>n-\chi$ or $j>n-\chi$, then necessarily $j>n-\chi$.
Since $b_n(i,j,t)=0$ for $j-i>mh+\ell$, by \eqref{proof:thm_clt_weight},
\[
    \sum_{j=n-\chi+1}^n\sum_{i=1}^{j-1}b_n^2(i,j,t)
    =O(\chi\ell)O\left(\frac{1}{n^2b^2}\right)
    =O\left(\frac{\chi\ell}{n^2b^2}\right).
\]
Note that $\E\{\breve{\mathcal{D}}_i^{[\chi]}\mid\mathcal{F}_{i-1}\}
=\E\{\tilde{\mathcal{D}}_i^{[\chi]}(i/n)\mid\mathcal{F}_{i-1}\}=0$.
Hence, the summands in the outer sum over $j$ are martingale differences.
By the identity $ab-cd=(a-c)b+c(b-d)$, the Cauchy--Schwarz inequality
and Burkholder's inequality
as in \eqref{proof:lemma_var_mart_fourth}, we obtain
\begin{align*}
    &\left\|\sum_{1\leq i<j\leq n}b_n(i,j,t)
    \breve{\mathcal{D}}_i^{[\chi]}\breve{\mathcal{D}}_j^{[\chi]}
    -\bar{M}_n^{[\chi]}(t)\right\|^2\\
    &\quad=\sum_{j=2}^n\left\|\sum_{i=1}^{j-1}b_n(i,j,t)
    \left\{\breve{\mathcal{D}}_i^{[\chi]}\breve{\mathcal{D}}_j^{[\chi]}
    -\tilde{\mathcal{D}}_i^{[\chi]}(i/n)\tilde{\mathcal{D}}_j^{[\chi]}(j/n)\right\}\right\|^2\\
    &\quad\lesssim\sum_{1\leq i<j\leq n}b_n^2(i,j,t)
    \left\{\left\|\breve{\mathcal{D}}_i^{[\chi]}-\tilde{\mathcal{D}}_i^{[\chi]}(i/n)\right\|_4^2
    +\left\|\breve{\mathcal{D}}_j^{[\chi]}-\tilde{\mathcal{D}}_j^{[\chi]}(j/n)\right\|_4^2\right\}\\
    &\quad=O\left(\frac{\chi^4}{n^2}\right)
    \sum_{j=2}^{n-\chi}\sum_{i=1}^{j-1}b_n^2(i,j,t)
    +O\left(\frac{\chi\ell}{n^2b^2}\right)
    =O\left(\frac{\chi^4\ell}{n^3b}+\frac{\chi\ell}{n^2b^2}\right),
\end{align*}
where the last equality follows from \eqref{proof:lemma_var_coeff_III}.
Hence, by Minkowski's inequality and $\ell=o(nb)$, we obtain
\begin{align}\label{proof:lemma_m_martingale_approx}
    &\left\|\bar{T}_n^{[\chi]}(t)-\E\{\bar{T}_n^{[\chi]}(t)\}
    -\bar{M}_n^{[\chi]}(t)\right\|\nonumber\\
    &\quad=O\left(\frac{\chi^{5/2}}{\sqrt{nb}}\right)
    +O\left(\frac{\chi^2}{n}\sqrt{\frac{\ell}{nb}}\right)
    +O\left(\frac{\sqrt{\chi\ell}}{nb}\right)
    =O\left(\frac{\chi^{5/2}}{\sqrt{nb}}\right).
\end{align}
By \eqref{proof:max_off_diag}--\eqref{proof:max_diag} and the proof of
Lemma \ref{lemma:diag_approximation}, we have
\begin{align*}
    &\left\|\hat{v}_{\diff}^{[\chi]}(t)-\E\{\hat{v}_{\diff}^{[\chi]}(t)\}
    -2\left[\bar{T}_n^{[\chi]}(t)-\E\{\bar{T}_n^{[\chi]}(t)\}\right]\right\|\\
    &\quad=\frac{1}{nb}\|d_n^{[\chi]}(t)\|
    \leq\frac{1}{nb}\|d_n^{[\chi]}(t)\|_{\zeta/2}
    =O\left(\frac{1}{\sqrt{nb}}\right).
\end{align*}
Hence, by Minkowski's inequality and \eqref{proof:lemma_m_martingale_approx},
\begin{align}\label{proof:lemma_m_martingale_error}
    &\sup_{t\in\mathcal{I}}\left\|\hat{v}_{\diff}^{[\chi]}(t)
    -\E\{\hat{v}_{\diff}^{[\chi]}(t)\}-2\bar{M}_n^{[\chi]}(t)\right\|
    \nonumber\\
    &\quad=O\left(\frac{\chi^{5/2}}{\sqrt{nb}}\right)
    =O\left(\sqrt{\frac{\ell}{nb}}\frac{1}{(\log\ell)^2}\right),
\end{align}
since $\chi^5(\log\ell)^4=o(\ell)$ for $\gamma>0$ sufficiently small
by Assumptions \ref{ass:dependence_con} and \ref{ass:bw_cond}.

We next compute $\Cov\{\bar{M}_n^{[\chi]}(t_1),\bar{M}_n^{[\chi]}(t_2)\}$.
As in Lemma \ref{lemma:var_stat_appro}, we have
$\|\tilde{\mathcal{D}}_i^{[\chi]}(i/n)\|^2=\tilde{v}^{[\chi]}(i/n)$.
By a straightforward modification of
\eqref{proof:lemma_var_mart_decomp}--\eqref{proof:lemma_var_mart}
with weights $b_n(i,j,t_1)$ and $b_n(i,j,t_2)$, we obtain
\begin{align}\label{proof:lemma_m_covariance_1}
    &\Cov\{\bar{M}_n^{[\chi]}(t_1),\bar{M}_n^{[\chi]}(t_2)\}\nonumber\\
    &\quad=\sum_{1\leq i<j\leq n}b_n(i,j,t_1)b_n(i,j,t_2)
    \tilde{v}^{[\chi]}(i/n)\tilde{v}^{[\chi]}(j/n)
    +O\left(\frac{\chi}{nb}\right).
\end{align}
Taking $t_1=t_2=t$ in \eqref{proof:lemma_m_covariance_1} and using
\eqref{proof:lemma_var_coeff_III}, we have
$\|\bar{M}_n^{[\chi]}(t)\|=O\{\sqrt{\ell/(nb)}\}$.
Thus, by \eqref{proof:lemma_m_martingale_error},
$\|\hat{v}_{\diff}^{[\chi]}(t)-\E\{\hat{v}_{\diff}^{[\chi]}(t)\}\|
=O\{\sqrt{\ell/(nb)}\}$. By the Cauchy--Schwarz inequality,
\begin{align}\label{proof:lemma_m_covariance_transfer}
    &\left|\Cov\{\hat{v}_{\diff}^{[\chi]}(t_1),\hat{v}_{\diff}^{[\chi]}(t_2)\}
    -4\Cov\{\bar{M}_n^{[\chi]}(t_1),\bar{M}_n^{[\chi]}(t_2)\}\right|\nonumber\\
    &\quad\leq\left\|\hat{v}_{\diff}^{[\chi]}(t_1)
    -\E\{\hat{v}_{\diff}^{[\chi]}(t_1)\}-2\bar{M}_n^{[\chi]}(t_1)\right\|
    \left\|\hat{v}_{\diff}^{[\chi]}(t_2)-\E\{\hat{v}_{\diff}^{[\chi]}(t_2)\}\right\|\nonumber\\
    &\qquad+2\left\|\bar{M}_n^{[\chi]}(t_1)\right\|
    \left\|\hat{v}_{\diff}^{[\chi]}(t_2)-\E\{\hat{v}_{\diff}^{[\chi]}(t_2)\}
    -2\bar{M}_n^{[\chi]}(t_2)\right\|\nonumber\\
    &\quad=O\left\{\frac{\ell}{nb(\log\ell)^2}\right\}.
\end{align}

It remains to compute the sum in \eqref{proof:lemma_m_covariance_1}.
For $i<j$ with $b_n(i,j,t_1)b_n(i,j,t_2)\neq0$, we have
$j-i\leq mh+\ell$ and $|j/n-t_a|\leq b/2$ for $a=1,2$.
By \eqref{proof:uniform_lrv_chi} and Assumption \ref{ass:smoothness_gamme},
\begin{align*}
    |\tilde{v}^{[\chi]}(i/n)-v(t_1)|
    &\leq\sup_{t\in[0,1]}|\tilde{v}^{[\chi]}(t)-v(t)|+|v(i/n)-v(t_1)|\\
    &=O\left(\Upsilon_{\chi,4}^{\tilde{Z}}
    +\frac{\ell}{n}+b\right)=O\{(\log\ell)^{-2}\}
\end{align*}
by Assumptions \ref{ass:dependence_con} and \ref{ass:bw_cond}.
Similarly, $\tilde{v}^{[\chi]}(j/n)=v(t_2)+O\{(\log\ell)^{-2}\}$.
Moreover, by \eqref{proof:lemma_var_coeff_III},
\[
    \sum_{1\leq i<j\leq n}|b_n(i,j,t_1)b_n(i,j,t_2)|
    \leq\frac{1}{2}\sum_{a=1}^2\sum_{1\leq i<j\leq n}b_n^2(i,j,t_a)
    =O\left(\frac{\ell}{nb}\right).
\]
Hence, by \eqref{proof:lemma_m_covariance_1} and
\eqref{proof:lemma_m_covariance_transfer}, we obtain
\begin{align}\label{proof:lemma_m_covariance_2}
    &\Cov\{\hat{v}_{\diff}^{[\chi]}(t_1),\hat{v}_{\diff}^{[\chi]}(t_2)\}\nonumber\\
    &\quad=4v(t_1)v(t_2)\sum_{1\leq i<j\leq n}b_n(i,j,t_1)b_n(i,j,t_2)
    +O\left\{\frac{\ell}{nb(\log\ell)^2}\right\}.
\end{align}
Putting $k=j-i$ as in \eqref{proof:lemma_var_coeff_I}, we obtain
\begin{align*}
    &\sum_{1\leq i<j\leq n}b_n(i,j,t_1)b_n(i,j,t_2)\\
    &\quad=\frac{1}{(nb)^2}\sum_{j=2}^n
    H\left(\frac{t_1-j/n}{b}\right)H\left(\frac{t_2-j/n}{b}\right)
    \sum_{k=1}^{\min(j-1,mh+\ell)}K_{\diff}^2(k/\ell).
\end{align*}
As in \eqref{proof:lemma_var_endpoint_sum}, we have
\[
    \frac{1}{(nb)^2}\sum_{j=2}^{mh+\ell}
    \left|H\left(\frac{t_1-j/n}{b}\right)H\left(\frac{t_2-j/n}{b}\right)\right|
    \sum_{k=j}^{mh+\ell}K_{\diff}^2(k/\ell)
    =\frac{O(\ell)O(\ell)}{(nb)^2}=O\left(\frac{\ell^2}{n^2b^2}\right).
\]
Hence, by \eqref{proof:lemma_var_lag_sum} and the Riemann sum approximation,
uniformly for $t_1,t_2\in\mathcal{I}$, we have
\begin{align}\label{proof:lemma_m_covariance_discrete}
    &\sum_{1\leq i<j\leq n}b_n(i,j,t_1)b_n(i,j,t_2)\nonumber\\
    &\quad=\frac{\ell\lambda_K\Delta_m}{2(nb)^2}\sum_{j=2}^n
    H\left(\frac{t_1-j/n}{b}\right)H\left(\frac{t_2-j/n}{b}\right)
    +O\left(\frac{1}{nb}+\frac{\ell^2}{n^2b^2}\right)\nonumber\\
    &\quad=\frac{\ell\lambda_K\Delta_m}{2nb}
    \int H(u)H\left(u+\frac{t_2-t_1}{b}\right)\dd u
    +O\left(\frac{1}{nb}+\frac{\ell^2}{n^2b^2}\right),
\end{align}
where $H(u)H(u+s)$ has bounded variation in $u$ uniformly over $s\in\mathbb{R}$.
Since $1/\ell+\ell/(nb)=o\{(\log\ell)^{-2}\}$ by Assumption
\ref{ass:bw_cond}, substituting \eqref{proof:lemma_m_covariance_discrete}
into \eqref{proof:lemma_m_covariance_2} gives \eqref{proof:lemma_m_covariance_expansion}.

For (1), putting $t_1=t_2=t$ in
\eqref{proof:lemma_m_covariance_expansion} and using $\rho_H(0)=1$, we obtain
\[
    \Var\{\hat{v}_{\diff}^{[\chi]}(t)\}
    =\frac{2\ell v^2(t)\lambda_K\lambda_H\Delta_m}{nb}
    +O\left\{\frac{\ell}{nb(\log\ell)^2}\right\}.
\]

For (2), suppose $|t_2-t_1|\geq b\{1-(\log\ell)^{-2}\}$.
If $|t_2-t_1|\geq b$, then $\rho_H\{(t_2-t_1)/b\} = 0$.
Otherwise, the supports of $H(u)$ and
$H\{u+(t_2-t_1)/b\}$ overlap on an interval of length at most
$(\log\ell)^{-2}$. Since $H$ is bounded,
\[
    \left|
    \rho_H\left(\frac{t_2-t_1}{b}\right)
    \right|
    =
    O\{(\log\ell)^{-2}\}.
\]
Applying
(\ref{proof:lemma_m_covariance_expansion}), we have
\[
    \left|
    \Cov\left\{
    \hat{v}_{\diff}^{[\chi]}(t_1),
    \hat{v}_{\diff}^{[\chi]}(t_2)
    \right\}
    \right|
    =
    O\left\{
    \frac{\ell}{nb(\log\ell)^2}
    \right\}.
\]

\subsection{Lemma \ref{lemma:big_block_scb}}
\begin{lemma}\label{lemma:big_block_scb}
Suppose the same conditions as in Theorem \ref{thm:maximum_deviation}.
Then as $n\to\infty$, we have
\begin{align*}
    \pr\left\{ \max_{ t\in\mathcal{T}}  \frac{ | \sum_{j=1}^{k_n} \hat{U}_j(t) |^2}{2nb\ell v^2(t)\lambda_K\lambda_H\Delta_m} - 2\log T_n + \log (\pi \log T_n) \leq x  \right\}  \to e^{-e^{-x/2}}
\end{align*}
for all $x\in\mathbb{R}$,
where
$\hat{U}_j(t)$ is
defined in (\ref{eqt:def_UHat}).
\end{lemma}

\noindent\emph{Proof of Lemma \ref{lemma:big_block_scb}.}
We follow the proof of Lemma A.6 of \citet{liu2010asymptotics}.
In our locally stationary setting, we also need to account for the
dependence induced by local smoothing. In particular, the correlation
between $\sum_{j=1}^{k_n}\hat{U}_j(t_i)$ and
$\sum_{j=1}^{k_n}\hat{U}_j(t_{i+1})$ can approach one when
$(t_{i+1}-t_i)/b\to0$, as shown in \eqref{proof:lemma_max_dev_corr}.

Let $C,c>0$ be constants that may vary from line to line.
For fixed $d\in\mathbb{N}$ and $1\leq i_1<\cdots<i_d\leq T_n$, let
\[
    P_j=\left[
    \frac{\hat{U}_j(t_{i_r})}
    {\{2v^2(t_{i_r})\lambda_K\lambda_H\Delta_m\}^{1/2}}
    \right]_{r=1}^d,
    \qquad \mathbf{P}_n=\sum_{j=1}^{k_n}P_j.
\]
By construction, $P_1,\dots,P_{k_n}$ are independent and centered.
Using \eqref{eqt:def_UHat} and $\inf_{t\in[0,1]}v(t)>0$, we obtain
\[
    |P_j|_2=\left\{\sum_{r=1}^d
    \frac{\hat{U}_j^2(t_{i_r})}{2v^2(t_{i_r})\lambda_K\lambda_H\Delta_m}
    \right\}^{1/2}=O\left\{\frac{\sqrt{nb\ell}}{(\log\ell)^4}\right\}.
\]
By Fact 2.2 of \citet{uwe1997gaussian}, on a richer probability
space, there exist independent centered normal random vectors $N_j$ with
$\Cov(N_j)=\Cov(P_j)$, $1\leq j\leq k_n$, such that, for
$\mathbf{N}_n=\sum_{j=1}^{k_n}N_j$,
\begin{align}\label{proof:lemma_max_dev_tail_bound_1}
\pr\left\{
|\mathbf{P}_n-\mathbf{N}_n|_2
\geq
\frac{(nb\ell)^{1/2}}{\log\ell}
\right\}
=
O\left\{
e^{-c(\log\ell)^3}
\right\}.
\end{align}
Let $A_n=2\log T_n-\log(\pi\log T_n)$ and $y_n=(A_n+x)^{1/2}$. Define
\[
    A_t=\left[\frac{\left|\sum_{j=1}^{k_n}\hat{U}_j(t)\right|}{\{2v^2(t)\lambda_K\lambda_H\Delta_m\}^{1/2}}
    >y_n\sqrt{nb\ell}\right].
\]
\noindent\textit{Step 1. Marginal tail probabilities.}
We first compute $\Var\left\{\sum_{j=1}^{k_n}\hat{U}_j(t)\right\}$. By \eqref{eqt:def_UHat} and
independence, uniformly for $t\in\mathcal{T}$, we have
\begin{align*}
    \left\|\sum_{j=1}^{k_n}\{\hat{U}_j(t)-U_j(t)\}\right\|^2
    &\leq\sum_{j=1}^{k_n}\E\left[U_j^2(t)
    \I\left\{|U_j(t)|>\frac{\sqrt{nb\ell}}{(\log\ell)^4}\right\}\right]\\
    &\leq O\{k_np_n^2\ell^2(nb\ell)^{4\alpha}\}
    \max_{1\leq j\leq k_n}\pr\left\{|U_j(t)|>
    \frac{\sqrt{nb\ell}}{(\log\ell)^4}\right\}
    =O(n^{-c})
\end{align*}
for any fixed $c>0$, where we have used $|U_j(t)|=O\{p_n\ell(nb\ell)^{2\alpha}\}$
and the probability bound in the derivation of \eqref{proof:lemma_large_block_union}.
By \eqref{eqt:def_U_V} and the $1$-dependence of $\{V_j(t)\}$,
as in the proof of Lemma \ref{lemma:big_small_blocks}, we obtain
\begin{align}
    \left\|\sum_{j=1}^{k_n}\hat{U}_j(t)-\bar{g}_n^{[\chi]}(t)\right\|^2
    &\leq 2\left\|\sum_{j=1}^{k_n}\{\hat{U}_j(t)-U_j(t)\}\right\|^2
    +6\sum_{j=1}^{k_n+1}\E\{V_j^2(t)\}\nonumber\\
    &=O(n^{-c})+O\left\{\left(\frac{nb}{p_n}+1\right)q_n\ell+p_n\ell\right\}
    \nonumber\\
    &=O\left\{nb\ell\left(\frac{q_n}{p_n}+\frac{p_n}{nb}\right)\right\}.
    \label{proof:scb_block_l2}
\end{align}

We next compute $\|g_n^{[\chi]}(t)-\bar{g}_n^{[\chi]}(t)\|^2$.
Recall from the proof of Lemma \ref{lemma:diff_m_dependent_truncation} that
$M_n=(nb\ell)^\alpha$ and $\Delta_i^{[\chi]}=\tilde{Z}_i^{[\chi]}-\bar{Z}_i^{[\chi]}$.
Since
\[
    \tilde{Z}_i^{[\chi]}\tilde{Z}_j^{[\chi]}-\bar{Z}_i^{[\chi]}\bar{Z}_j^{[\chi]}
    =\tilde{Z}_i^{[\chi]}\Delta_j^{[\chi]}+\Delta_i^{[\chi]}\bar{Z}_j^{[\chi]},
\]
we first consider the terms involving $\tilde{Z}_i^{[\chi]}\Delta_j^{[\chi]}$.
Let
\[
    I_i(t)=\sum_{1\leq j<i-\chi}c_{n,i,j}(t)\Delta_j^{[\chi]},
    \qquad
    J_i(t)=\sum_{\substack{1\leq j<i\\i-j\leq\chi}}c_{n,i,j}(t)\Delta_j^{[\chi]}.
\]
For $|j-j'|>\chi$, $\E\{\Delta_j^{[\chi]}\Delta_{j'}^{[\chi]}\}=0$.
Expanding $\E\{I_i^2(t)\}$ and applying the Cauchy--Schwarz inequality, we have
\begin{align*}
    \|I_i(t)\|^2
    &\leq\sum_{\substack{1\leq j,j'<i-\chi\\|j-j'|\leq\chi}}
    |c_{n,i,j}(t)c_{n,i,j'}(t)|\|\Delta_j^{[\chi]}\|\|\Delta_{j'}^{[\chi]}\|\\
    &\leq(2\chi+1)\max_{1\leq j\leq n}\|\Delta_j^{[\chi]}\|^2
    \sum_{j=1}^{i-1}c_{n,i,j}^2(t)=O(\chi\ell M_n^{2-\zeta}),
\end{align*}
where we have used $2|ab|\leq a^2+b^2$, \eqref{proof:lemma:truncation_1}
with $p=2$ and \eqref{proof:lemma_block_weight}.
For $i'<i-\chi$, $I_i(t)\tilde{Z}_{i'}^{[\chi]}I_{i'}(t)$ is
$\mathcal{F}_{i-\chi-1}$-measurable. Hence, by independence,
\begin{align*}
    \E\{\tilde{Z}_i^{[\chi]}I_i(t)\tilde{Z}_{i'}^{[\chi]}I_{i'}(t)\}
    &=\E\{\tilde{Z}_i^{[\chi]}\}\E\{I_i(t)\tilde{Z}_{i'}^{[\chi]}I_{i'}(t)\}=0.
\end{align*}
For $j<i$, $c_{n,i,j}(t)=0$ if $|i-nt|>nb/2$. Hence,
\begin{align}
    \left\|\sum_{i=2}^n\tilde{Z}_i^{[\chi]}I_i(t)\right\|^2
    &\leq(2\chi+1)\sum_{\substack{2\leq i\leq n\\|i-nt|\leq nb/2}}
    \|\tilde{Z}_i^{[\chi]}\|^2\|I_i(t)\|^2\nonumber\\
    &=O(nb\ell\chi^2 M_n^{2-\zeta}).
    \label{proof:scb_trunc_far}
\end{align}
For $J_i(t)$, by H\"older's inequality and \eqref{proof:lemma:truncation_1}
with $p=4$, we have
\[
    \|\tilde{Z}_i^{[\chi]}J_i(t)\|
    \leq\sum_{\substack{1\leq j<i\\i-j\leq\chi}}
    |c_{n,i,j}(t)|\|\tilde{Z}_i^{[\chi]}\|_4\|\Delta_j^{[\chi]}\|_4
    =O(\chi).
\]
Note that $\tilde{Z}_i^{[\chi]}J_i(t)$ is $\mathcal{F}_{i-2\chi,i}$-measurable.
Thus, by $2\chi$-dependence,
\begin{align}
    &\left\|\sum_{i=2}^n\left[\tilde{Z}_i^{[\chi]}J_i(t)
    -\E\{\tilde{Z}_i^{[\chi]}J_i(t)\}\right]\right\|^2\nonumber\\
    &\quad\leq(4\chi+1)\sum_{\substack{2\leq i\leq n\\|i-nt|\leq nb/2}}
    \|\tilde{Z}_i^{[\chi]}J_i(t)\|^2=O(nb\chi^3).
    \label{proof:scb_trunc_near}
\end{align}
For the terms involving $\Delta_i^{[\chi]}\bar{Z}_j^{[\chi]}$, note that
\begin{align*}
    \left\|\Delta_i^{[\chi]}\sum_{1\leq j<i-\chi}c_{n,i,j}(t)\bar{Z}_j^{[\chi]}\right\|^2
    &=\|\Delta_i^{[\chi]}\|^2
    \left\|\sum_{1\leq j<i-\chi}c_{n,i,j}(t)\bar{Z}_j^{[\chi]}\right\|^2\\
    &=O(M_n^{2-\zeta})O(\chi\ell).
\end{align*}
Repeating the calculations in \eqref{proof:scb_trunc_far} and
\eqref{proof:scb_trunc_near} for these terms and subtracting
\eqref{proof:max_g_truncated} from \eqref{proof:max_g}, we obtain
\begin{align}
    \max_{t\in\mathcal{T}}\|g_n^{[\chi]}(t)-\bar{g}_n^{[\chi]}(t)\|^2
    =O(nb\ell\chi^2 M_n^{2-\zeta}+nb\chi^3).
    \label{proof:scb_trunc_l2}
\end{align}

By Assumptions \ref{ass:dependence_con} and \ref{ass:bw_cond},
$\chi=O(\ell^{1/5})$ for sufficiently small $\gamma>0$.
Using $nb\geq\ell$ for all sufficiently large $n$, we obtain
\begin{align*}
    \chi^2 M_n^{2-\zeta}&=O\{\ell^{2/5-2\alpha(\zeta-2)}\},
    &\frac{\chi^3}{\ell}&=O(\ell^{-2/5}),\\
    \frac{q_n}{p_n}&=O(\ell^{-\beta}),
    &\frac{p_n}{nb}&=O\{n^{(1+\beta)\iota_1+\iota_2-1}\}.
\end{align*}
Hence, by choosing $\alpha<1/4$ sufficiently close to $1/4$
and $\beta>0$ sufficiently small, we have, for some $0<c<\iota_1$,
\begin{equation}\label{proof:scb_four_rates}
    \chi^2 M_n^{2-\zeta}+\frac{\chi^3}{\ell}
    +\frac{q_n}{p_n}+\frac{p_n}{nb}=O(n^{-c}).
\end{equation}

By \eqref{proof:max_off_diag} and the proof of Lemma \ref{lemma:diag_approximation},
\begin{align*}
    &\left\|nb\left[\hat{v}_{\diff}^{[\chi]}(t)
    -\E\{\hat{v}_{\diff}^{[\chi]}(t)\}\right]-g_n^{[\chi]}(t)\right\|^2
    =\|d_n^{[\chi]}(t)\|^2\leq\|d_n^{[\chi]}(t)\|_{\zeta/2}^2=O(nb).
\end{align*}
By Minkowski's inequality and the Cauchy--Schwarz inequality,
we obtain
\begin{align}
    &\max_{t\in\mathcal{T}}\frac{1}{nb\ell}
    \left\|\sum_{j=1}^{k_n}\hat{U}_j(t)-nb\left[\hat{v}_{\diff}^{[\chi]}(t)
    -\E\{\hat{v}_{\diff}^{[\chi]}(t)\}\right]\right\|^2\nonumber\\
    &\quad\leq\frac{3}{nb\ell}\max_{t\in\mathcal{T}}\Bigg\{
    \left\|\sum_{j=1}^{k_n}\hat{U}_j(t)-\bar{g}_n^{[\chi]}(t)\right\|^2
    +\left\|\bar{g}_n^{[\chi]}(t)-g_n^{[\chi]}(t)\right\|^2
    +\left\|d_n^{[\chi]}(t)\right\|^2\Bigg\}\nonumber\\
    &\quad=O\left(\frac{q_n}{p_n}+\frac{p_n}{nb}
    +\chi^2 M_n^{2-\zeta}+\frac{\chi^3}{\ell}+\frac{1}{\ell}\right)
    =O(n^{-c}),
    \label{proof:scb_transfer_l2}
\end{align}
where we have used \eqref{proof:scb_block_l2}, \eqref{proof:scb_trunc_l2},
\eqref{proof:scb_four_rates}.
By Lemma \ref{lemma:m_dependent_moment}(1) and \eqref{proof:scb_transfer_l2},
uniformly for $t\in\mathcal{T}$, we have
\[
    nb\left\|\hat{v}_{\diff}^{[\chi]}(t)-\E\{\hat{v}_{\diff}^{[\chi]}(t)\}\right\|
    +\left\|\sum_{j=1}^{k_n}\hat{U}_j(t)\right\|=O(\sqrt{nb\ell}).
\]
As in the derivation of \eqref{proof:lemma_m_covariance_transfer}, by
the Cauchy--Schwarz inequality and \eqref{proof:scb_transfer_l2},
uniformly for $t_1,t_2\in\mathcal{T}$, we obtain
\begin{align}
    &\left|\Cov\left\{\sum_{j=1}^{k_n}\hat{U}_j(t_1),\sum_{j=1}^{k_n}\hat{U}_j(t_2)\right\}
    -(nb)^2\Cov\{\hat{v}_{\diff}^{[\chi]}(t_1),\hat{v}_{\diff}^{[\chi]}(t_2)\}\right|
    \nonumber\\*
    &\quad\leq\left|\Cov\left\{\sum_{j=1}^{k_n}\hat{U}_j(t_1)-nb\hat{v}_{\diff}^{[\chi]}(t_1),\sum_{j=1}^{k_n}\hat{U}_j(t_2)\right\}\right|
    \nonumber\\
    &\qquad+\left|\Cov\left\{nb\hat{v}_{\diff}^{[\chi]}(t_1),
    \sum_{j=1}^{k_n}\hat{U}_j(t_2)-nb\hat{v}_{\diff}^{[\chi]}(t_2)\right\}\right|\nonumber\\
    &\quad=O\{(nb\ell n^{-c})^{1/2}\}O\{(nb\ell)^{1/2}\}
    =O(nb\ell n^{-c/2}).
    \label{proof:scb_transfer_cov}
\end{align}
Taking $t_1=t_2=t$ in \eqref{proof:scb_transfer_cov} and
\eqref{proof:lemma_m_covariance_expansion}, we obtain
\begin{align}
    \max_{t\in\mathcal{T}}\left|\Var\left\{\sum_{j=1}^{k_n}\hat{U}_j(t)\right\}
    -2nb\ell v^2(t)\lambda_K\lambda_H\Delta_m\right|
    =O\left\{\frac{nb\ell}{(\log\ell)^2}\right\}.
    \label{proof:lemma_max_dev_variance}
\end{align}

For $d=1$ and $t=t_{i_1}$, write $N_{n,t}=\mathbf{N}_n$.
By \eqref{proof:lemma_max_dev_tail_bound_1}, we have
\begin{align}
    \pr(A_t)&\leq\pr\left\{|N_{n,t}|>
    \left(y_n-\frac{1}{\log\ell}\right)\sqrt{nb\ell}\right\}
    +O\{e^{-c(\log\ell)^3}\},\label{proof:lemma_max_dev_marginal_upper}\\
    \pr(A_t)&\geq\pr\left\{|N_{n,t}|>
    \left(y_n+\frac{1}{\log\ell}\right)\sqrt{nb\ell}\right\}
    -O\{e^{-c(\log\ell)^3}\}.\label{proof:lemma_max_dev_marginal_lower}
\end{align}
By \eqref{proof:lemma_max_dev_variance}, uniformly for $t\in\mathcal{T}$,
\[
    \Var(N_{n,t})=\frac{\Var\left\{\sum_{j=1}^{k_n}\hat{U}_j(t)\right\}}{2v^2(t)\lambda_K\lambda_H\Delta_m}
    =nb\ell[1+O\{(\log\ell)^{-2}\}].
\]
Note that $y_n\asymp\sqrt{\log T_n}$ and
$\log T_n=O(\log\ell)$. Thus,
\[
    \frac{\{y_n\pm(\log\ell)^{-1}\}\sqrt{nb\ell}}{\sqrt{\Var(N_{n,t})}}
    =y_n+O\{(\log\ell)^{-1}+y_n(\log\ell)^{-2}\}=y_n+o(y_n^{-1}).
\]
Hence, by \eqref{proof:lemma_max_dev_marginal_upper},
\eqref{proof:lemma_max_dev_marginal_lower} and Mills' ratio,
uniformly for $t\in\mathcal{T}$, we obtain
\begin{align}
    \pr(A_t)&=\{1+o(1)\}2\{1-\Phi(y_n)\}\nonumber\\
    &=\{1+o(1)\}\sqrt{\frac{2}{\pi}}y_n^{-1}\exp(-y_n^2/2)
    =\{1+o(1)\}\frac{e^{-x/2}}{T_n}.
    \label{proof:lemma_max_dev_marginal}
\end{align}
We next consider the joint probabilities of the events $A_t$.
See also \citet{berman1964limit} and \citet{xiao2014portmanteau}.

\medskip
\noindent\textit{Step 2. Joint probabilities for separated grid points.}
Let $\bar{b}=b+2(p_n+mh+\ell+\chi+1)/n$. Note that $\bar{b}/b\to1$.
By \eqref{eqt:def_U_V} and \eqref{eqt:def_UHat}, $\hat{U}_j(t)=0$
unless $|i-nt|\leq nb/2$ for some $i\in B_j$.
For $i,i'\in B_j$ with $|i-nt|\leq nb/2$ and $|i'-nt'|\leq nb/2$, we have
\[
    n|t-t'|\leq|nt-i|+|i-i'|+|i'-nt'|\leq nb+p_n<n\bar{b}.
\]
Hence, for sets of grid points separated by more than $\bar{b}$,
the corresponding sums $\sum_{j=1}^{k_n}\hat{U}_j(t)$ involve disjoint sets of big blocks
and are independent. Thus, by \eqref{proof:lemma_max_dev_marginal},
uniformly for $1\leq i_1<\cdots<i_d\leq T_n$ with
$t_{i_{r+1}}-t_{i_r}>\bar{b}$ for $1\leq r<d$, we have
\begin{align}
    \pr(A_{t_{i_1}}\cap\cdots\cap A_{t_{i_d}})
    =\prod_{r=1}^d\pr(A_{t_{i_r}})
    =\{1+o(1)\}\left(\frac{e^{-x/2}}{T_n}\right)^d.
    \label{proof:lemma_max_dev_bound}
\end{align}

\medskip
\noindent\textit{Step 3. Joint probabilities for nearby grid points.}
For the equally spaced grid $\mathcal{T}=\{t_1<\cdots<t_{T_n}\}$, let
\[
    s_n
    =
    \frac{t_{i+1}-t_i}{b}
    =
    \frac{1-2e_n}{b(T_n-1)}
    \quad \text{and} \quad
    D_n=\lfloor \bar{b} (T_n-1)/(1-2e_n)\rfloor.
\]
Note that $t_{i+k}-t_i\leq\bar{b}$ if and only if $k\leq D_n$.
By Assumption \ref{ass:grid_con} and $\bar{b}/b\to1$, we have
\begin{align}\label{proof:lemma_max_dev_grid}
    s_n\sqrt{\log T_n}\to\infty
    \quad \text{and} \quad D_n=o(\sqrt{\log T_n}).
\end{align}
By \eqref{proof:scb_transfer_cov} and \eqref{proof:lemma_m_covariance_expansion},
uniformly for $1\leq i,j\leq T_n$, we have
\begin{align*}
    \frac{1}{nb\ell}\Cov\left\{\sum_{s=1}^{k_n}\hat{U}_s(t_i),\sum_{s=1}^{k_n}\hat{U}_s(t_j)\right\}
    &=\frac{nb}{\ell}\Cov\{\hat{v}_{\diff}^{[\chi]}(t_i),\hat{v}_{\diff}^{[\chi]}(t_j)\}
    +O(n^{-c/2})\\
    &=2\lambda_K\lambda_H\Delta_m v(t_i)v(t_j)
    \rho_H\left(\frac{t_j-t_i}{b}\right)+O\{(\log\ell)^{-2}\}.
\end{align*}
Combining this with \eqref{proof:lemma_max_dev_variance},
we obtain, uniformly in $i,j$,
\begin{align}
    r_{i,j}
    &=\frac{\Cov\{\sum_{s=1}^{k_n}\hat{U}_s(t_i),\sum_{s=1}^{k_n}\hat{U}_s(t_j)\}}
    {[\Var\{\sum_{s=1}^{k_n}\hat{U}_s(t_i)\}\Var\{\sum_{s=1}^{k_n}\hat{U}_s(t_j)\}]^{1/2}}\nonumber\\
    &=\rho_H\left(\frac{t_j-t_i}{b}\right)+O\{(\log\ell)^{-2}\}
    =\rho_H\left(\frac{t_j-t_i}{b}\right)+o\{(\log T_n)^{-1}\},
    \label{proof:lemma_max_dev_corr}
\end{align}
where we have used $\inf_{t\in[0,1]}v(t)>0$ and $\log T_n=O(\log\ell)$.
We next expand $\rho_H(s)$ at $s=0$.
By the Lipschitz continuity of $H$,
$\{H(t+s)-H(t)\}/s\to H^{(1)}(t)$ as $s\to0$ for almost every $t$.
Since $H$ is supported on $[-1/2,1/2]$, for $0<|s|\leq 1/2$,
$|\{H(t+s)-H(t)\}/s|^2\leq C\I(|t|\leq 1)$.
Hence, by the dominated convergence theorem, we have
\begin{align}\label{proof:lemma_max_dev_rho}
    1-\rho_H(s)
    &=
    \frac{
    \int\{H(t+s)-H(t)\}^2\dd t}{2\lambda_H}
    \nonumber\\
    &=
    \frac{\lambda_{H^{(1)}}}{2\lambda_H}s^2+o(s^2),
    \quad s\to0,
\end{align}
where $\lambda_{H^{(1)}}=\int\{H^{(1)}(t)\}^2\dd t>0$.
By the Cauchy--Schwarz inequality,
\[
    |\rho_H(s)|=\frac{1}{\lambda_H}\left|\int H(t)H(t+s)\dd t\right|
    \leq\frac{1}{\lambda_H}
    \left\{\int H^2(t)\dd t\int H^2(t+s)\dd t\right\}^{1/2}=1.
\]
Equality requires $H(t+s)=H(t)$ almost everywhere or $H(t+s)=-H(t)$
almost everywhere. For $s\neq0$, either would imply that $|H|$ is periodic
with period $|s|$, which is impossible since $H$ is continuous,
compactly supported and $\int H(t)\dd t=1$. Thus, by continuity,
$\sup_{\epsilon\leq|s|\leq1}|\rho_H(s)|<1$ for each $0<\epsilon<1$.
By (\ref{proof:lemma_max_dev_grid}), $(\log T_n)^{-1}=o(s_n^2)$.
Hence, by
(\ref{proof:lemma_max_dev_corr}) and
(\ref{proof:lemma_max_dev_rho}),
for some sufficiently small fixed $\epsilon>0$,
\begin{align}\label{proof:lemma_max_dev_corr_bound}
1-|r_{i,i+k}|
\geq
\begin{cases}
c(ks_n)^2 & \text{if} \quad 0<ks_n\leq\epsilon, \\
c_\epsilon & \text{if} \quad \epsilon\leq ks_n\leq1,
\end{cases}
\end{align}
where $c_\epsilon>0$ is a fixed constant depending on $\epsilon$.

Let $G_1$ and $G_2$ be bivariate normal with standard normal marginals
and correlation coefficient $r$, i.e.,
\[
    \begin{bmatrix}G_1\\G_2\end{bmatrix}
    \sim\Normal_2\left(\begin{bmatrix}0\\0\end{bmatrix},
    \begin{bmatrix}1&r\\r&1\end{bmatrix}\right),\qquad |r|<1.
\]
For $\epsilon_1,\epsilon_2\in\{-1,1\}$, we have
\begin{align*}
    \{\epsilon_1G_1>y,\epsilon_2G_2>y\}
    &\subseteq\{\epsilon_1G_1+\epsilon_2G_2>2y\},\\
    \Var(\epsilon_1G_1+\epsilon_2G_2)&=2+2\epsilon_1\epsilon_2r\leq2(1+|r|).
\end{align*}
Hence, by the union bound and Mills' inequalities, for $y\geq1$,
\begin{align}
    \pr(|G_1|>y,|G_2|>y)
    &\leq4\left\{1-\Phi\left(y\sqrt{\frac{2}{1+|r|}}\right)\right\}\nonumber\\
    &\leq C\{1-\Phi(y)\}
    \exp\left\{-\frac{y^2(1-|r|)}{2(1+|r|)}\right\}.
    \label{proof:lemma_max_dev_normal_tail}
\end{align}

We now take $d=2$, $(i_1,i_2)=(i,i+k)$ and $r=r_{i,i+k}$.
For $j\in\{i,i+k\}$, let
\[
    z_{n,j}=
    \frac{(y_n-1/\log\ell)\{2nb\ell v^2(t_j)\lambda_K\lambda_H\Delta_m\}^{1/2}}
    {[\Var\{\sum_{s=1}^{k_n}\hat{U}_s(t_j)\}]^{1/2}}.
\]
By \eqref{proof:lemma_max_dev_variance}, $z_{n,j}=y_n+o(y_n^{-1})$
uniformly in $j$. Let $z_n=\min(z_{n,i},z_{n,i+k})=y_n+o(y_n^{-1})$.
As in the derivation of \eqref{proof:lemma_max_dev_marginal_upper},
by \eqref{proof:lemma_max_dev_tail_bound_1}, we have
\begin{align}
    \pr(A_{t_i}\cap A_{t_{i+k}})
    &\leq\pr(|G_1|>z_{n,i},|G_2|>z_{n,i+k})
    +O\{e^{-c(\log\ell)^3}\}\nonumber\\
    &\leq\pr(|G_1|>z_n,|G_2|>z_n)+O\{e^{-c(\log\ell)^3}\}.
    \label{proof:scb_pair_gaussian}
\end{align}
For $0<ks_n\leq1$, we apply \eqref{proof:lemma_max_dev_normal_tail}
with $y=z_n$ in \eqref{proof:scb_pair_gaussian}.
Using \eqref{proof:lemma_max_dev_corr_bound}, $1-\Phi(z_n)=O(T_n^{-1})$
and $z_n^2=y_n^2+o(1)$, we obtain, uniformly in $i,k$,
\begin{align}
    \pr(A_{t_i}\cap A_{t_{i+k}})
    \leq\frac{C}{T_n}\exp\{-c(y_ns_n)^2k^2\}+Ce^{-c(\log\ell)^3}.
    \label{proof:lemma_max_dev_pair}
\end{align}

For $ks_n>1$, $\rho_H(ks_n)=0$ since $H$ is supported on $[-1/2,1/2]$.
Hence, by \eqref{proof:lemma_max_dev_corr},
$|r|z_n^2=O\{\log T_n/(\log\ell)^2\}=o(1)$.
Using $u^2-2ruv+v^2\geq(1-|r|)(u^2+v^2)$ in the normal density gives
\begin{align*}
    \pr(|G_1|>z_n,|G_2|>z_n)
    &\leq\frac{1}{2\pi\sqrt{1-r^2}}
    \left[\int_{|u|>z_n}\exp\left\{-\frac{u^2}{2(1+|r|)}\right\}\dd u\right]^2\\
    &=\frac{4(1+|r|)}{\sqrt{1-r^2}}
    \left\{1-\Phi\left(\frac{z_n}{\sqrt{1+|r|}}\right)\right\}^2.
\end{align*}
Applying Mills' ratio at $z_n/\sqrt{1+|r|}=y_n+o(y_n^{-1})$ and
using \eqref{proof:scb_pair_gaussian}, we obtain, uniformly for $ks_n>1$,
\begin{align}
    \pr(A_{t_i}\cap A_{t_{i+k}})
    \leq O[\{1-\Phi(y_n)\}^2]+O\{e^{-c(\log\ell)^3}\}=O(T_n^{-2}).
    \label{proof:inter_prob_bound}
\end{align}

\medskip
\noindent\textit{Step 4. Contribution of nearby tuples.}
For each fixed $d\in\mathbb{N}$, let
\[
    L_d=\sum_{1\leq i_1<\cdots<i_d\leq T_n}
    \pr(A_{t_{i_1}}\cap\cdots\cap A_{t_{i_d}}).
\]
We shall show that
\begin{align}\label{proof:lemma_max_dev_Ld}
L_d
\to
\frac{e^{-dx/2}}{d!}.
\end{align}

For $d=1$, the result follows from \eqref{proof:lemma_max_dev_marginal}.
Suppose $d\geq2$. For fixed $1\leq r<d$, if $i_{r+1}-i_r\leq D_n$,
there are at most $T_n$ choices for $i_r$, $D_n$ choices for $i_{r+1}$
given $i_r$, and $T_n^{d-2}$ choices for the remaining indices. Hence,
\[
    0\leq\binom{T_n}{d}-
    \sum_{\substack{1\leq i_1<\cdots<i_d\leq T_n\\
    i_{r+1}-i_r>D_n,\ 1\leq r<d}}1
    \leq(d-1)T_nD_nT_n^{d-2}=o(T_n^d)
\]
by \eqref{proof:lemma_max_dev_grid}. Thus, by \eqref{proof:lemma_max_dev_bound},
\begin{align}
    &\sum_{\substack{1\leq i_1<\cdots<i_d\leq T_n\\
    i_{r+1}-i_r>D_n,\ 1\leq r<d}}
    \pr(A_{t_{i_1}}\cap\cdots\cap A_{t_{i_d}})\nonumber\\
    &\quad=\left\{\binom{T_n}{d}+o(T_n^d)\right\}
    \{1+o(1)\}\left(\frac{e^{-x/2}}{T_n}\right)^d
    \to\frac{e^{-dx/2}}{d!}.
    \label{proof:max_dev_indep}
\end{align}
It remains to show that tuples containing nearby points have
negligible contribution. For each fixed $a\geq2$, let
\begin{align*}
C_{n,a}
=
\sum_{\substack{
1\leq i_1<\cdots<i_a\leq T_n\\
t_{i_{r+1}}-t_{i_r}\leq \bar{b},\ 1\leq r<a
}}
\pr(
A_{t_{i_1}}\cap\cdots\cap A_{t_{i_a}}
).
\end{align*}
If $i_a-i_1=k$, then $k\leq(a-1)D_n$, and there are at most
\begin{align}\label{proof:tuble_num_1}
T_n\binom{k-1}{a-2}
\leq
T_nk^{a-2}
\end{align}
such tuples. Note that
\begin{align}\label{proof:inclusion}
    A_{t_{i_1}}\cap\cdots\cap A_{t_{i_a}}\subseteq A_{t_{i_1}}\cap A_{t_{i_a}}.
\end{align}
By \eqref{proof:tuble_num_1} and \eqref{proof:inclusion}, applying
\eqref{proof:lemma_max_dev_pair} for $ks_n\leq1$ and
\eqref{proof:inter_prob_bound} for $ks_n>1$, we obtain
\begin{align*}
    C_{n,a}
    &\leq T_n\sum_{k=1}^{(a-1)D_n} k^{a-2}
    \max_{1\leq i\leq T_n-k}\pr(A_{t_i}\cap A_{t_{i+k}})\\
    &\leq C\sum_{k=1}^{\infty}k^{a-2}\exp\{-c(y_ns_n)^2k^2\}
    +CT_n(1+D_n)^{a-1}e^{-c(\log\ell)^3}
    +C\frac{(1+D_n)^{a-1}}{T_n}.
\end{align*}
By \eqref{proof:lemma_max_dev_grid}, $y_ns_n\to\infty$. Hence, for all
sufficiently large $n$,
\[
    \sum_{k=1}^{\infty}k^{a-2}e^{-c(y_ns_n)^2k^2}
    \leq e^{-c(y_ns_n)^2/2}\sum_{k=1}^{\infty}k^{a-2}e^{-ck^2/2}=o(1).
\]
Since $D_n=o(\sqrt{\log T_n})$ and $\log T_n=O(\log\ell)$,
the last two terms are also $o(1)$. Thus,
\begin{align}
C_{n,a}\to0,
\quad a\geq2.
\label{proof:lemma_max_dev_near}
\end{align}

Let $C_{n,1}=\sum_{i=1}^{T_n}\pr(A_{t_i})=O(1)$ by
\eqref{proof:lemma_max_dev_marginal}.
We first illustrate the argument for $d=3$. The case $i_2-i_1>D_n$
and $i_3-i_2>D_n$ has already been treated in \eqref{proof:max_dev_indep}.
Suppose $i_2-i_1\leq D_n$ and $i_3-i_2>D_n$. By Step 2,
$A_{t_{i_3}}$ is independent of $A_{t_{i_1}}\cap A_{t_{i_2}}$. Hence,
\begin{align}
    &\sum_{\substack{1\leq i_1<i_2<i_3\leq T_n\\
    i_2-i_1\leq D_n,\ i_3-i_2>D_n}}
    \pr(A_{t_{i_1}}\cap A_{t_{i_2}}\cap A_{t_{i_3}})\nonumber\\
    &\quad=\sum_{\substack{1\leq i_1<i_2\leq T_n\\i_2-i_1\leq D_n}}
    \pr(A_{t_{i_1}}\cap A_{t_{i_2}})
    \sum_{i_3=i_2+D_n+1}^{T_n}\pr(A_{t_{i_3}})\nonumber\\
    &\quad\leq\sum_{\substack{1\leq i_1<i_2\leq T_n\\i_2-i_1\leq D_n}}
    \pr(A_{t_{i_1}}\cap A_{t_{i_2}})
    \sum_{i_3=1}^{T_n}\pr(A_{t_{i_3}})
    =C_{n,2}C_{n,1}.
    \label{proof:scb_gap_21}
\end{align}
Similarly, if $i_2-i_1>D_n$ and $i_3-i_2\leq D_n$, we have
\begin{equation}\label{proof:scb_gap_12}
    \sum_{\substack{1\leq i_1<i_2<i_3\leq T_n\\
    i_2-i_1>D_n,\ i_3-i_2\leq D_n}}
    \pr(A_{t_{i_1}}\cap A_{t_{i_2}}\cap A_{t_{i_3}})
    \leq C_{n,1}C_{n,2}.
\end{equation}
Finally, for $i_2-i_1\leq D_n$ and $i_3-i_2\leq D_n$, it follows
from the definition of $C_{n,3}$ that
\begin{equation}\label{proof:scb_gap_3}
    \sum_{\substack{1\leq i_1<i_2<i_3\leq T_n\\
    i_2-i_1\leq D_n,\ i_3-i_2\leq D_n}}
    \pr(A_{t_{i_1}}\cap A_{t_{i_2}}\cap A_{t_{i_3}})
    =C_{n,3}.
\end{equation}
Adding the three sums in \eqref{proof:scb_gap_21}--\eqref{proof:scb_gap_3}
and using \eqref{proof:lemma_max_dev_near}, we obtain
\begin{align*}
    &\sum_{\substack{1\leq i_1<i_2<i_3\leq T_n\\
    \min(i_2-i_1,i_3-i_2)\leq D_n}}
    \pr(A_{t_{i_1}}\cap A_{t_{i_2}}\cap A_{t_{i_3}})\\
    &\quad\leq C_{n,2}C_{n,1}+C_{n,1}C_{n,2}+C_{n,3}
    =2C_{n,1}C_{n,2}+C_{n,3}=o(1).
\end{align*}

For general $d$, split $i_1<\cdots<i_d$ into groups after each $i_r$
for which $i_{r+1}-i_r>D_n$. If at least one gap is at most $D_n$,
there are $h'\leq d-1$ groups. For fixed group sizes $a_1,\ldots,a_{h'}$,
we apply Step 2 and then drop the restrictions on the gaps between
groups as in the case $d=3$. Summing over all possible group sizes, we obtain
\begin{align*}
    \sum_{\substack{1\leq i_1<\cdots<i_d\leq T_n\\
    \min_{1\leq r<d}(i_{r+1}-i_r)\leq D_n}}
    \pr(A_{t_{i_1}}\cap\cdots\cap A_{t_{i_d}})
    &\leq\sum_{h'=1}^{d-1}
    \sum_{\substack{a_1+\cdots+a_{h'}=d\\a_1,\ldots,a_{h'}\geq1}}
    \prod_{r=1}^{h'}C_{n,a_r}=o(1),
\end{align*}
where the last equality follows from \eqref{proof:lemma_max_dev_near}
since $d$ is fixed and at least one $a_r\geq2$.
Combining this with \eqref{proof:max_dev_indep} proves
\eqref{proof:lemma_max_dev_Ld}.

\medskip
\noindent\textit{Step 5. Bonferroni argument.}
Let $A=\bigcup_{t\in\mathcal{T}}A_t$.
By Bonferroni's inequality and the inclusion-exclusion formula,
for every fixed positive integer $l$,
\begin{align*}
\sum_{d=1}^{2l}(-1)^{d-1}L_d
\leq
\pr(A)
\leq
\sum_{d=1}^{2l-1}(-1)^{d-1}L_d.
\end{align*}
By (\ref{proof:lemma_max_dev_Ld}), letting first $n\to\infty$
and then $l\to\infty$ gives
\[
\pr(A)
\to
1-\exp(-e^{-x/2}).
\]
Taking complements,
\begin{align*}
\pr\left\{
\max_{t\in\mathcal{T}}
\frac{
\left|\sum_{j=1}^{k_n}\hat{U}_j(t)\right|^2
}{
2nb\ell
v^2(t)
\lambda_K\lambda_H\Delta_m
}
-
2\log T_n
+
\log(\pi\log T_n)
\leq x
\right\}
\to
\exp(-e^{-x/2}).
\end{align*}

{
\subsection{Lemma \ref{lemma:CK_max_bias}}
\begin{lemma}\label{lemma:CK_max_bias}
Suppose the conditions of Corollary \ref{thm:maximum_deviation_CK}
hold with $\mu\equiv0$. Let $a_n=1+\ell^{-q}+b^r/r!$. Then
\begin{equation}\label{proof:CK_max_bias}
    \sqrt{\frac{nb\log T_n}{\ell}}\sup_{t\in\mathcal{I}'}
    |\E_0\{\hat{v}_{\CK}(t)\}-a_nv(t)|\to0.
\end{equation}
\end{lemma}

\noindent\emph{Proof of Lemma \ref{lemma:CK_max_bias}.}
Recall that $\ell^{\circ}=\sqrt{\ell}$ and $b^{\circ}=\sqrt{b}$.
We use the notation $\bar{v}_q(t)$ and $\bar{v}^{(r)}(t)$
from the proof of Theorem \ref{thm:bias_var_CK}.
To prove \eqref{proof:CK_max_bias}, we shall show that the remainder
terms in \eqref{eqt:bias_v}, \eqref{proof:CK_vq_consistency} and
\eqref{proof:CK_vr_consistency} are all
$o\{\sqrt{\ell/(nb\log T_n)}\}$ uniformly for $t\in\mathcal{I}'$.
By Assumption \ref{ass:smoothness_gamme} with $q+1$ and $r+1$,
\begin{equation}\label{proof:CK_max_sum}
    \sum_{k\in\mathbb{Z}}(1+|k|^{q+1})
    \sup_{t\in[0,1]}|\gamma_k^{(j)}(t)|<\infty,
    \qquad j=0,\ldots,r+1.
\end{equation}

We first consider the lag-truncation bias of $\hat{v}(t)$ in
\eqref{thm:v_diff_bias}.
Since $\lambda=h/\ell=2$, Proposition 2.2(4) of \citet{chan2022optimal}
gives $K_{\diff}(k/\ell)=K(k/\ell)$ for $|k|<\ell$.
Hence, since $K(u)=1+B|u|^q+o(|u|^{q+1})$ as $u\to0$, for each
fixed $k\in\mathbb{Z}$, we have
\[
    \ell^{q+1}\left|K_{\diff}(k/\ell)-1-B|k/\ell|^q\right|
    \sup_{t\in[0,1]}|\gamma_k(t)|\to0.
\]
Moreover, since $K(u)-1-B|u|^q=o(|u|^{q+1})$ as $u\to0$
and $K$ is bounded, we have
\[
    \sup_{0<|u|<1}\frac{\left|K(u)-1-B|u|^q\right|}{|u|^{q+1}}<\infty.
\]
Hence, by the boundedness of $K_{\diff}$, we obtain
\begin{align*}
    \left|K_{\diff}(k/\ell)-1-B|k/\ell|^q\right|
    &\lesssim
    \begin{cases}
        |k/\ell|^{q+1}, & |k|<\ell,\\
        1+|k/\ell|^q, & |k|\geq\ell
    \end{cases}\\
    &\lesssim |k/\ell|^{q+1}.
\end{align*}
Thus, for all $k\in\mathbb{Z}$,
\[
    \ell^{q+1}\left|K_{\diff}(k/\ell)-1-B|k/\ell|^q\right|
    \sup_{t\in[0,1]}|\gamma_k(t)|
    \lesssim |k|^{q+1}\sup_{t\in[0,1]}|\gamma_k(t)|.
\]
By \eqref{proof:CK_max_sum} with $j=0$, we have
\[
    \sum_{k\in\mathbb{Z}}|k|^{q+1}\sup_{t\in[0,1]}|\gamma_k(t)|
    \leq\sum_{k\in\mathbb{Z}}(1+|k|^{q+1})
    \sup_{t\in[0,1]}|\gamma_k(t)|<\infty.
\]
Hence, as in \eqref{proof:CK_vq_consistency_1},
the dominated convergence theorem gives
\begin{align*}
    &\ell^{q+1}\sup_{t\in\mathcal{I}'}
    \left|\sum_{k\in\mathbb{Z}}K_{\diff}(k/\ell)\gamma_k(t)
        -v(t)-\frac{Bv_q(t)}{\ell^q}\right|\\
    &\quad\leq\sum_{k\in\mathbb{Z}}\ell^{q+1}
        \left|K_{\diff}(k/\ell)-1-B|k/\ell|^q\right|
        \sup_{t\in[0,1]}|\gamma_k(t)|\to0.
\end{align*}
For the time-smoothing bias of $\hat{v}(t)$, by the Taylor expansion
of $\gamma_k(t+bu)$ about $t$ as in \eqref{eqt:gamma_talyor_expansion},
we have, for $|u|\leq1/2$ and $t\in\mathcal{I}'$,
\[
    \left|\gamma_k(t+bu)-\sum_{j=0}^{r}
        \frac{(bu)^j}{j!}\gamma_k^{(j)}(t)\right|
    \leq\frac{|bu|^{r+1}}{(r+1)!}
        \sup_{x\in[0,1]}|\gamma_k^{(r+1)}(x)|.
\]
Since $|K_{\diff}(k/\ell)-1|\lesssim |k/\ell|^q$, by
\eqref{proof:CK_max_sum} with $j=r,r+1$, \eqref{eqt:T1_1} and
\eqref{thm:v_diff_bias}, uniformly for $t\in\mathcal{I}'$, we obtain
\begin{align}\label{proof:CK_max_ordinary}
    \E_0\{\hat{v}(t)\}
    &=v(t)+\frac{Bv_q(t)}{\ell^q}
        +\frac{b^r\sigma_r v^{(r)}(t)}{r!}+o(\ell^{-q-1})\nonumber\\
    &\quad+O\left(b^{r+1}+\frac{b^r}{\ell^q}
        +\frac{\ell}{nb}+\frac{\ell^2}{n}\right).
\end{align}

We next bound $\ell^{-q}|\E_0\{\bar{v}_q(t)\}-v_q(t)|$.
Take $\lambda=h/\ell^{\circ}$ in
\eqref{proof:CK_vq_consistency_0}. Since
$|K_{\diff}(k/\ell^{\circ})-1|\lesssim |k|/\ell^{\circ}$, by
\eqref{proof:CK_max_sum} with $j=0$, we have
\begin{align*}
    &\sum_{k\in\mathbb{Z}}|k|^q|K_{\diff}(k/\ell^{\circ})-1|
        \sup_{t\in[0,1]}|\gamma_k(t)|
    +\sum_{|k|\geq\ell}|k|^q\sup_{t\in[0,1]}|\gamma_k(t)|\\
    &\quad\lesssim\left(\frac{1}{\ell^{\circ}}+\frac{1}{\ell}\right)
        \sum_{k\in\mathbb{Z}}|k|^{q+1}\sup_{t\in[0,1]}|\gamma_k(t)|
        =O(\ell^{-1/2}).
\end{align*}
Thus, by the same calculation as in
\eqref{proof:CK_vq_consistency_0}--\eqref{proof:CK_vq_consistency},
using \eqref{eqt:gamma_talyor_expansion} and \eqref{proof:CK_max_sum}
with $j=r$, we obtain
\begin{equation}\label{proof:CK_max_vq}
    \frac{1}{\ell^q}\sup_{t\in\mathcal{I}'}
    |\E_0\{\bar{v}_q(t)\}-v_q(t)|
    =O\left(\ell^{-q-1/2}+\frac{b^r}{\ell^q}
        +\frac{\ell}{nb}+\frac{\ell^2}{n}\right).
\end{equation}

Finally, we bound $b^r|\E_0\{\bar{v}^{(r)}(t)\}-v^{(r)}(t)|$.
By the mean value theorem and
\eqref{proof:CK_max_sum} with $j=r+1$, for $|u|\leq1/2$, we have
\begin{align*}
    &\sum_{k\in\mathbb{Z}}\sup_{t\in\mathcal{I}'}
    \left|\gamma_k^{(r)}(t-b^{\circ}u)-\gamma_k^{(r)}(t)\right|\\
    &\quad\leq b^{\circ}|u|\sum_{k\in\mathbb{Z}}
        \sup_{x\in[0,1]}|\gamma_k^{(r+1)}(x)|=O(\sqrt{b}).
\end{align*}
Thus, by the same calculation as in
\eqref{proof:CK_vr_consistency_0}--\eqref{proof:CK_vr_consistency},
using $|K_{\diff}(k/\ell)-1|\lesssim |k/\ell|^q$ with $\lambda=h/\ell$
and \eqref{proof:CK_max_sum} with $j=r$, we obtain
\begin{equation}\label{proof:CK_max_vr}
    b^r\sup_{t\in\mathcal{I}'}
    |\E_0\{\bar{v}^{(r)}(t)\}-v^{(r)}(t)|
    =O\left(b^{r+1/2}+\frac{b^r}{\ell^q}
        +\frac{\ell}{nb}+\frac{\ell^2}{n}\right).
\end{equation}

Combining \eqref{proof:CK_max_ordinary}--\eqref{proof:CK_max_vr}
with \eqref{proof:CK_R_bias} as in the derivation of
\eqref{proof:CK_bias_zero}, we obtain, uniformly for $t\in\mathcal{I}'$,
\begin{align*}
    \E_0\{\hat{v}_{\CK}(t)\}-a_nv(t)
    &=a_n[\E_0\{\hat{v}(t)\}-v(t)]
        -\frac{Bv_q(t)}{\ell^q}
        -\frac{b^r\sigma_r v^{(r)}(t)}{r!}\\
    &\quad+O\left(\ell^{-q-1/2}+b^{r+1/2}
        +\frac{b^r}{\ell^q}+\frac{\ell}{nb}+\frac{\ell^2}{n}\right)\\
    &=O\left(\ell^{-q-1/2}+b^{r+1/2}
        +\ell^{-2q}+b^{2r}+\frac{\ell}{nb}+\frac{\ell^2}{n}\right).
\end{align*}
Since $\ell\asymp n^{r/(2qr+r+q)}$ and $b\asymp n^{-q/(2qr+r+q)}$,
we have $\ell^{-q}\asymp b^r\asymp\sqrt{\ell/(nb)}$ and
$\sqrt{\ell^3b/n}\asymp n^{-\{r(q-1)+q\}/(2qr+r+q)}$.
Since $\log T_n=O(\log n)$ by Assumption \ref{ass:grid_con},
we obtain
\begin{align*}
    &\sqrt{\frac{nb\log T_n}{\ell}}\sup_{t\in\mathcal{I}'}
    |\E_0\{\hat{v}_{\CK}(t)\}-a_nv(t)| \\
    &\quad=O\left[\sqrt{\log T_n}\left\{
        \ell^{-1/2}+\sqrt{b}+\sqrt{\frac{\ell}{nb}}
        +\sqrt{\frac{\ell^3b}{n}}\right\}\right]=o(1),
\end{align*}
which proves \eqref{proof:CK_max_bias}.
}

{
\subsection{Lemma \ref{lemma:LRH_global_rate}}
\begin{lemma}\label{lemma:LRH_global_rate}
Suppose the conditions of Corollary \ref{thm:maximum_deviation_CK}
hold. Let $\bar{v}=\int_0^1 v(t)\dd t$. Then
\begin{equation}\label{proof:LRH_global_rate}
    \left\|\hat{v}_{\CK,(m)}-(1+\ell^{-q})\bar{v}\right\|
    =o\left(\sqrt{\frac{\ell}{nb\log T_n}}\right).
\end{equation}
\end{lemma}

\noindent\emph{Proof of Lemma \ref{lemma:LRH_global_rate}.}
If $\mu\equiv\mu_0$, then $D_{i,n}=D_{i,n}^{(Z)}$ for all $m\geq0$
by \eqref{eqt:diffStat}.

We first consider $\mu\equiv0$ with $m\geq0$.
Let $\bar{\gamma}_k=\int_0^1\gamma_k(t)\dd t$. By
\eqref{proof:CK_max_sum} with $j=0$, we have
\[
    \sum_{k\in\mathbb{Z}}(1+|k|^{q+1})|\bar{\gamma}_k|
    \leq\sum_{k\in\mathbb{Z}}(1+|k|^{q+1})
    \sup_{t\in[0,1]}|\gamma_k(t)|<\infty.
\]
Hence, $\bar{v}=\sum_{k\in\mathbb{Z}}\bar{\gamma}_k$.
By \eqref{eqt:convK}, $K_\ell$ is uniformly bounded and
supported on $[-1,1]$. By a straightforward modification of
\eqref{proof:thm_v_overall_1}--\eqref{proof:thm_v_overall_3}
with $K_\ell$ in place of $K$, we obtain
\begin{align*}
    \E_0\{\hat{v}_{\CK,(m)}\}
    &=\sum_{k\in\mathbb{Z}}\sum_{s=-m}^{m}
    \delta_s K_\ell\left(\frac{k+sh}{\ell}\right)\bar{\gamma}_k
    +O(\ell^2/n)\\
    &=\sum_{k\in\mathbb{Z}}K_\ell(k/\ell)\bar{\gamma}_k+\sum_{k\in\mathbb{Z}}\sum_{0<|s|\leq m}
    \delta_s K_\ell\left(\frac{k+sh}{\ell}\right)\bar{\gamma}_k
    +O(\ell^2/n),
\end{align*}
where the second equality follows from $\delta_0=1$.
For $s\neq0$ and $|k+sh|<\ell$, we have
$|k|\geq |s|h-|k+sh|\geq\ell$ since $h=2\ell$. Hence,
\begin{align*}
    &\left|\sum_{k\in\mathbb{Z}}\sum_{0<|s|\leq m}
    \delta_s K_\ell\left(\frac{k+sh}{\ell}\right)\bar{\gamma}_k\right|\\
    &\quad\leq O(1)\sum_{|k|\geq\ell}|\bar{\gamma}_k|
    \leq\frac{O(1)}{\ell^{q+1}}\sum_{|k|\geq\ell}
    |k|^{q+1}|\bar{\gamma}_k|=o(\ell^{-q-1}).
\end{align*}
Thus, we have
\[
    \E_0\{\hat{v}_{\CK,(m)}\}
    =\sum_{k\in\mathbb{Z}}K_\ell(k/\ell)\bar{\gamma}_k
    +o(\ell^{-q-1})+O(\ell^2/n).
\]

Recall that $\ell^{\circ}=\sqrt{\ell}$ and
$K(u)=1+B|u|^q+o(|u|^{q+1})$ as $u\to0$.
Since $\hat{v}_{\CK,(m)}$ does not involve kernel smoothing, by a
straightforward modification of the derivations of
\eqref{proof:CK_max_ordinary} and \eqref{proof:CK_max_vq}
with $\bar{\gamma}_k$ in place of $\gamma_k(t)$, we have
\begin{align*}
    \sum_{k\in\mathbb{Z}}K(k/\ell)\bar{\gamma}_k
    &=\bar{v}+\frac{B}{\ell^q}\sum_{k\in\mathbb{Z}}
    |k|^q\bar{\gamma}_k+o(\ell^{-q-1}),\\
    \sum_{k\in\mathbb{Z}}|k|^q K(k/\ell^{\circ})\bar{\gamma}_k
    &=\sum_{k\in\mathbb{Z}}|k|^q\bar{\gamma}_k+O(\ell^{-1/2}).
\end{align*}
Hence, by \eqref{eqt:convK}, we obtain
\begin{align}\label{proof:LRH_global_bias}
    &\E_0\{\hat{v}_{\CK,(m)}\}-(1+\ell^{-q})\bar{v}\nonumber\\
    &\quad=(1+\ell^{-q})\frac{B}{\ell^q}\sum_{k\in\mathbb{Z}}|k|^q\bar{\gamma}_k
    -\frac{B}{\ell^q}\sum_{k\in\mathbb{Z}}|k|^q\bar{\gamma}_k
    +O\left(\ell^{-q-1/2}+\frac{\ell^2}{n}\right)\nonumber\\
    &\quad=O\left(\ell^{-2q}+\ell^{-q-1/2}+\frac{\ell^2}{n}\right).
\end{align}
Similarly, by the same calculation as in \eqref{proof:thm_v_var_1}
with $K_\ell$ in place of $K$, we have
\begin{equation}\label{proof:LRH_global_sd}
    \Var_0^{1/2}\{\hat{v}_{\CK,(m)}\}
    =O\left(\sqrt{\frac{\ell}{n}}+\frac{\ell^2}{n}\right).
\end{equation}
Since $\ell\asymp n^{r/(2qr+r+q)}$ and $b\asymp n^{-q/(2qr+r+q)}$,
we have $\ell^{-q}\asymp\sqrt{\ell/(nb)}$ and
$\sqrt{\ell^3b/n}\asymp n^{-\{r(q-1)+q\}/(2qr+r+q)}$.
Since $\log T_n=O(\log n)$ by Assumption \ref{ass:grid_con},
combining \eqref{proof:LRH_global_bias} and \eqref{proof:LRH_global_sd}
gives
\begin{align}\label{proof:LRH_global_zero}
    &\sqrt{\frac{nb\log T_n}{\ell}}\left[
        \Var_0^{1/2}\{\hat{v}_{\CK,(m)}\}
        +\left|\E_0\{\hat{v}_{\CK,(m)}\}-(1+\ell^{-q})\bar{v}\right|
        \right]\nonumber\\
    &\quad=O\left[\sqrt{\log T_n}\left\{
        \ell^{-q}+\ell^{-1/2}+\sqrt{b}+\sqrt{\frac{\ell^3b}{n}}
        \right\}\right]=o(1).
\end{align}
Hence, \eqref{proof:LRH_global_rate} follows by the triangle inequality.

Now suppose $\mu$ is nonconstant.
By Assumption \ref{ass:mu_cond}, $m\geq1$ and
$\mathcal{G}\gtrsim nb+\ell$. Hence,
$\mathcal{J}\leq 1+n/\mathcal{G}=O(1/b)$.
By the same calculation as in \eqref{proof:thm_v_bias_2} and
Assumption \ref{ass:mu_cond_CK}, we obtain
\begin{align}\label{proof:LRH_global_bias_diff}
    &\sqrt{\frac{nb\log T_n}{\ell}}
    \left|\E_\mu\{\hat{v}_{\CK,(m)}\}-\E_0\{\hat{v}_{\CK,(m)}\}\right|\nonumber\\
    &\quad=O\left[\sqrt{nb\ell\log T_n}\left\{
        \left(\frac{\mathcal{C}mh}{n}\right)^2
        +\frac{\mathcal{S}^2mh\mathcal{J}}{n}\right\}\right]\nonumber\\
    &\quad=O\left[\sqrt{nb\ell\log T_n}\left\{
        \frac{\mathcal{C}mh}{n}+\mathcal{S}\sqrt{\frac{mh}{nb}}
        \right\}^2\right]=o(1).
\end{align}
Similarly, by the same calculation as in \eqref{proof:thm_v_var_2}
and Assumption
\ref{ass:mu_cond}, we have
\begin{align}\label{proof:LRH_global_sd_diff}
    &\sqrt{\frac{nb\log T_n}{\ell}}
    \left|\Var_\mu^{1/2}\{\hat{v}_{\CK,(m)}\}
         -\Var_0^{1/2}\{\hat{v}_{\CK,(m)}\}\right|\nonumber\\*
    &\quad=O\left[\sqrt{b\ell\log T_n}\left\{
        \frac{\mathcal{C}mh}{n}+\mathcal{S}\sqrt{\frac{mh\mathcal{J}}{n}}
        \right\}\right]\nonumber\\*
    &\quad=O\left[\sqrt{b\ell\log T_n}\left\{
        \frac{\mathcal{C}mh}{n}+\mathcal{S}\sqrt{\frac{mh}{nb}}
        \right\}\right]=o\left(\sqrt{\frac{b}{T_n}}\right).
\end{align}
Hence, by the triangle inequality and \eqref{proof:LRH_global_zero},
\eqref{proof:LRH_global_bias_diff} and \eqref{proof:LRH_global_sd_diff},
we obtain
\begin{align*}
    &\sqrt{\frac{nb\log T_n}{\ell}}
    \left\|\hat{v}_{\CK,(m)}-(1+\ell^{-q})\bar{v}\right\|\\
    &\quad\leq\sqrt{\frac{nb\log T_n}{\ell}}\left[
        \Var_\mu^{1/2}\{\hat{v}_{\CK,(m)}\}
        +\left|\E_\mu\{\hat{v}_{\CK,(m)}\}-(1+\ell^{-q})\bar{v}\right|
        \right]\\
    &\quad\leq\sqrt{\frac{nb\log T_n}{\ell}}\left[
        \Var_0^{1/2}\{\hat{v}_{\CK,(m)}\}
        +\left|\E_0\{\hat{v}_{\CK,(m)}\}-(1+\ell^{-q})\bar{v}\right|
        \right]+o(1)=o(1),
\end{align*}
which proves \eqref{proof:LRH_global_rate}.}

\subsection{Lemma \ref{lemma:quandratic_normal}}

\begin{lemma}\label{lemma:quandratic_normal}
Let $\{X_{i,n}\}$ be a mean-zero locally stationary time series satisfying
Assumptions \ref{ass:statApprox}--\ref{ass:stability} with
$X_{i,n}$ and $\tilde{X}_i(t)$ in place of $Z_{i,n}$ and $\tilde{Z}_i(t)$,
respectively. Let $m\in\mathbb{N}$ be fixed, $h=2\ell$ and
$K\in\mathcal{K}_q$ for some $q\in\mathbb{N}$. Let
\begin{align*}
    L_n
    =
    \sum_{1\leq i<j\leq n}
    \alpha_{j-i}'
    (X_{i,n}-\bar{X}_n)(X_{j,n}-\bar{X}_n),
\end{align*}
where
\begin{align*}
    \alpha_k'
    =
    \frac{1}{n\ell}
    \left\{
    K\left(\frac{k}{\ell}\right)
    -
    K_{\diff}\left(\frac{k}{\ell}\right)
    \right\}
    \I(|k|\leq \ell+mh).
\end{align*}
If $1/\ell+\ell/n\to0$, then, as $n\to\infty$,
\begin{align}\label{lemma:clt_Ln}
(n\ell)^{1/2}
\{L_n-\E(L_n)\}
\Rightarrow
\Normal\left\{
0,
\int_0^1 K^2(t)\dd t
(\Delta_m-\Delta_0)
\int_0^1 v^2(t)\dd t
\right\}.
\end{align}
\end{lemma}

\noindent\emph{Proof of Lemma \ref{lemma:quandratic_normal}.}
Let
\[
    Q_n=\sum_{1\leq i<j\leq n}\alpha_{j-i}'X_{i,n}X_{j,n}
    \quad\text{and}\quad
    \breve{L}_n=\sum_{1\leq i<j\leq n}\alpha_{j-i}'
    \tilde{X}_i(i/n)\tilde{X}_j(j/n).
\]
Expanding $L_n$, we have
\begin{align*}
    L_n-Q_n
    &=
    -\bar{X}_n
    \sum_{1\leq i<j\leq n}
    \alpha_{j-i}'(X_{i,n}+X_{j,n})
    +
    \bar{X}_n^2
    \sum_{1\leq i<j\leq n}\alpha_{j-i}'.
\end{align*}
As in the derivation of \eqref{proof:thm_v_overall_1}, by
Lemma A1 of \citet{ZhangWu2011testing} and Assumptions
\ref{ass:statApprox}--\ref{ass:stability}, we have
$\|\bar{X}_n\|_4=O(n^{-1/2})$ and, uniformly for $1\leq k\leq mh+\ell$,
\[
    \left\|\sum_{i=1}^{n-k}(X_{i,n}+X_{i+k,n})\right\|_4
    =O(\sqrt{n}).
\]
Putting $k=j-i$ and applying H\"older's inequality, we obtain
\begin{align}\label{proof:theta_CLT_centering}
    \|L_n-Q_n\|
    &\leq\sum_{k=1}^{mh+\ell}|\alpha_k'|
    \left\{\|\bar{X}_n\|_4
    \left\|\sum_{i=1}^{n-k}(X_{i,n}+X_{i+k,n})\right\|_4
    +(n-k)\|\bar{X}_n\|_4^2\right\}\nonumber\\
    &=O(\ell)O\{(n\ell)^{-1}\}O(1)=O(n^{-1}).
\end{align}
By the inequality
$|ab-AB|\leq |a||b-B|+|B||a-A|$,
H\"older's inequality, and Assumption \ref{ass:statApprox},
\begin{align*}
    \|Q_n-\breve{L}_n\|
    &\leq
    \sum_{1\leq i<j\leq n}
    |\alpha_{j-i}'|
    \|X_{i,n}\|_4
    \|X_{j,n}-\tilde{X}_{j}(j/n)\|_4
    \\
    &\quad+
    \sum_{1\leq i<j\leq n}
    |\alpha_{j-i}'|
    \|\tilde{X}_{j}(j/n)\|_4
    \|X_{i,n}-\tilde{X}_{i}(i/n)\|_4
    \\
    &=
    O(n^{-1}),
\end{align*}
since there are $O(n\ell)$ non-zero weights and
$|\alpha_k'|=O\{(n\ell)^{-1}\}$.
Hence, by \eqref{proof:theta_CLT_centering} and
$\|X-\E(X)\|\leq\|X\|$, we have
\begin{align}\label{proof:theta_CLT_stationary}
(n\ell)^{1/2}
\left\|
\{L_n-\E(L_n)\}
-
\{\breve{L}_n-\E(\breve{L}_n)\}
\right\|
=
O\left( \sqrt{\frac{\ell}{n}} \right)
=o(1).
\end{align}
Since $K$ and $K_{\diff}$ are bounded and of bounded variation,
the weights satisfy
\begin{align*}
    A_n'&=\left(\sum_{k=1}^{n-1}|\alpha_k'|^2\right)^{1/2}
    =O\left(\frac{1}{n\sqrt{\ell}}\right),\\
    \max_{1\leq k\leq n}|\alpha_k'|^2
    &+\sum_{k=1}^{n-1}(\alpha_k'-\alpha_{k-1}')^2
    =O\left(\frac{1}{n^2\ell^2}\right).
\end{align*}
For fixed $\chi\in\mathbb{N}$, let
$\tilde{X}_i^{[\chi]}(t)=\E\{\tilde{X}_i(t)\mid\mathcal{F}_{i-\chi,i}\}$,
$\tilde{\mathcal{D}}_i^{[\chi]}(t)=\sum_{l=0}^{\chi}
\mathcal{P}_i\tilde{X}_{i+l}^{[\chi]}(t)$ and
\begin{align*}
\breve{M}_n^{[\chi]}
=
\sum_{1\leq i<j\leq n}
\alpha_{j-i}'
\tilde{\mathcal{D}}^{[\chi]}_i(i/n)
\tilde{\mathcal{D}}^{[\chi]}_j(j/n).
\end{align*}
By a straightforward modification of the derivations of
\eqref{proof:v_clt_1} and \eqref{proof:lemma_m_martingale_approx}
with $b_n(i,j,t)$ replaced by $\alpha_{j-i}'$ for $1\leq i<j\leq n$,
we have
\begin{align*}
    &\sqrt{n\ell}\left\|\breve{L}_n-\E(\breve{L}_n)-\breve{M}_n^{[\chi]}\right\|\\
    &\quad=\sqrt{n\ell}\left\{O\left(\sqrt{n}A_n'\Upsilon_{\chi,4}^{\tilde{X}}\right)
    +O\left(\frac{\chi^{5/2}\sqrt{n}}{n\ell}\right)\right\}
    =O\left(\Upsilon_{\chi,4}^{\tilde{X}}\right)
    +O\left(\frac{\chi^{5/2}}{\sqrt{\ell}}\right).
\end{align*}
Hence, by Assumption \ref{ass:stability},
$\Upsilon_{\chi,4}^{\tilde{X}}\to0$ as $\chi\to\infty$ and
\begin{align}\label{proof:theta_CLT_martingale}
\lim_{\chi\to\infty}
\limsup_{n\to\infty}
(n\ell)^{1/2}
\left\|
\breve{L}_n-\E(\breve{L}_n)
-
\breve{M}_n^{[\chi]}
\right\|
=0.
\end{align}
We next verify the conditions of the martingale central limit theorem
for each fixed $\chi$. Let $\alpha_k=\sqrt{n\ell}\alpha_k'$ and
\[
    Y_{j,n}^{[\chi]}=\tilde{\mathcal{D}}_j^{[\chi]}(j/n)
    \sum_{i=1}^{j-1}\alpha_{j-i}\tilde{\mathcal{D}}_i^{[\chi]}(i/n),
    \qquad j=2,\ldots,n.
\]
Then $\sqrt{n\ell}\breve{M}_n^{[\chi]}=\sum_{j=2}^nY_{j,n}^{[\chi]}$
and $\E(Y_{j,n}^{[\chi]}\mid\mathcal{F}_{j-1})=0$.
Note that $\alpha_k=0$ for $|k|<\ell$ by Proposition 2.2(4) of
\citet{chan2022optimal}. For $\ell>\chi$, the sum over $i$ is
$\mathcal{F}_{j-\chi-1}$-measurable and hence independent of
$\tilde{\mathcal{D}}_j^{[\chi]}(j/n)$.
By Burkholder's inequality as in \eqref{proof:lemma_var_mart_fourth},
we have
\begin{align*}
    \|Y_{j,n}^{[\chi]}\|_4^2
    &=\|\tilde{\mathcal{D}}_j^{[\chi]}(j/n)\|_4^2
    \left\|\sum_{i=1}^{j-1}\alpha_{j-i}\tilde{\mathcal{D}}_i^{[\chi]}(i/n)\right\|_4^2\\
    &\lesssim\sum_{i=1}^{j-1}\alpha_{j-i}^2
    \|\tilde{\mathcal{D}}_i^{[\chi]}(i/n)\|_4^2
    =O(\ell)O\{(n\ell)^{-1}\}=O(n^{-1}).
\end{align*}
Thus, $\sum_{j=2}^n\|Y_{j,n}^{[\chi]}\|_4^4=O(n^{-1})=o(1)$,
which verifies the Lindeberg condition.

Let $\breve{\sigma}_{n,\chi}^2=\sum_{j=2}^n\E\{(Y_{j,n}^{[\chi]})^2\}$.
Note that $\E\{(Y_{j,n}^{[\chi]})^2\mid\mathcal{F}_{j-1}\}$ is
$\mathcal{F}_{j-mh-\ell-\chi,j-1}$-measurable.
By $(mh+\ell+\chi)$-dependence and Jensen's inequality, we have
\begin{align}\label{proof:theta_CLT_1}
    &\left\|\sum_{j=2}^n\E\{(Y_{j,n}^{[\chi]})^2\mid\mathcal{F}_{j-1}\}
    -\breve{\sigma}_{n,\chi}^2\right\|^2\nonumber\\
    &\quad\leq\{2(mh+\ell+\chi)+1\}\sum_{j=2}^n\|Y_{j,n}^{[\chi]}\|_4^4
    =O(\ell/n)=o(1).
\end{align}
We next compute $\breve{\sigma}_{n,\chi}^2$. By \eqref{proof:clt_v_chi},
$\tilde{v}^{[\chi]}(t)=\|\tilde{\mathcal{D}}_i^{[\chi]}(t)\|^2$.
For fixed $\chi$, $\tilde{v}^{[\chi]}(\cdot)$ is Lipschitz continuous
by Assumption \ref{ass:statApprox}(ii).
Putting $k=j-i$, we obtain
\begin{align}\label{proof:theta_CLT_2}
    \breve{\sigma}_{n,\chi}^2
    &=\sum_{1\leq i<j\leq n}\alpha_{j-i}^2
    \tilde{v}^{[\chi]}(i/n)\tilde{v}^{[\chi]}(j/n)\nonumber\\*
    &=\sum_{i=1}^{n-1}|\tilde{v}^{[\chi]}(i/n)|^2
    \sum_{k=1}^{\min(n-i,mh+\ell)}\alpha_k^2+O(\ell/n)\nonumber\\
    &=\sum_{i=1}^{n-1}|\tilde{v}^{[\chi]}(i/n)|^2
    \sum_{k=1}^{mh+\ell}\alpha_k^2+O(\ell/n),
\end{align}
where the last equality follows from
$\sum_{i=n-mh-\ell+1}^{n-1}\sum_{k=n-i+1}^{mh+\ell}\alpha_k^2
=O(\ell^2)O\{(n\ell)^{-1}\}=O(\ell/n)$.
As in the derivation of \eqref{proof:lemma_var_lag_sum}, by the Riemann
sum approximation and $\delta_0=1$, we have
\begin{align}\label{proof:theta_CLT_3}
    \sum_{k=1}^{mh+\ell}\alpha_k^2
    &=\frac{1}{n\ell}\sum_{k=1}^{mh+\ell}
    \{K(k/\ell)-K_{\diff}(k/\ell)\}^2\nonumber\\
    &=\frac{1}{n}\sum_{0<|s|\leq m}\delta_s^2\int_0^1 K^2(t)\dd t
    +O\{(n\ell)^{-1}\}\nonumber\\
    &=\frac{1}{n}(\Delta_m-\Delta_0)\int_0^1 K^2(t)\dd t+o(n^{-1}).
\end{align}
Substituting \eqref{proof:theta_CLT_3} into
\eqref{proof:theta_CLT_2} and applying the Riemann sum approximation, we obtain
\begin{align*}
    \breve{\sigma}_{n,\chi}^2
    &=
    \int_0^1K^2(t)\dd t
    (\Delta_m-\Delta_0)
    \frac{1}{n}
    \sum_{i=1}^{n-1}
    |\tilde{v}^{[\chi]}(i/n)|^2
    +o(1)\\
    &=
    \int_0^1K^2(t)\dd t
    (\Delta_m-\Delta_0)
    \int_0^1
    |\tilde{v}^{[\chi]}(t)|^2
    \dd t
    +o(1).
\end{align*}
Hence, by \eqref{proof:theta_CLT_1} and the martingale central limit
theorem, for each fixed $\chi$, we have
\begin{align*}
    (n\ell)^{1/2}\breve{M}_n^{[\chi]}
    \Rightarrow
    \Normal\left\{
    0,
    \int_0^1K^2(t)\dd t
    (\Delta_m-\Delta_0)
    \int_0^1|\tilde{v}^{[\chi]}(t)|^2\dd t
    \right\}.
\end{align*}
Finally, by Lemma \ref{lemma:uniform_lrv_chi},
$\tilde{v}^{[\chi]}(t)\to v(t)$ uniformly for $t\in[0,1]$ as $\chi\to\infty$.
Combining this with \eqref{proof:theta_CLT_stationary} and
\eqref{proof:theta_CLT_martingale} proves \eqref{lemma:clt_Ln}.

\section{Additional simulation experiments}\label{sec:inference_normalization}
\setcounter{table}{0}
\renewcommand{\theHtable}{\thesection.\arabic{table}}
In addition to noise models \ref{item:tvARMA11_N1}--\ref{item:tvBL_N3},
we consider two further noise models:
\begin{enumerate}[label={(N\arabic*)}, start=4]
\itemsep0em
    \item \label{item:tvTAR1_N4}
    $Z_{i,n} = \alpha_1(i/n)\max(0,Z_{i-1,n}) + \alpha_2(i/n)\max(0,-Z_{i-1,n})+\varepsilon_{i}$; and
    \item \label{item:tvNAR_N5}
    $Z_{i,n} =  Z'_{i,n} - \E (Z'_{i,n})$, where $Z'_{i,n} = \alpha(i/n) |Z'_{i-1,n} | + \sqrt{1- \alpha^2(i/n)} \varepsilon_i$,
\end{enumerate}
where
$\varepsilon_i \sim \Normal(0,1)$ independently.
Models \ref{item:tvTAR1_N4}--\ref{item:tvNAR_N5}
are a time-varying threshold AR model and
a non-linear heterogeneous AR model,
respectively.
Note that $Z_{i,n}$ in \ref{item:tvTAR1_N4} generally has a nonzero mean,
which can be absorbed into $\mu(\cdot)$.
The following additional mean structures are considered:
\begin{enumerate}[label={(M\arabic*)},start=5]
\itemsep0em
    \item \label{item:MC_power_mean_M7} a single change-point, $\mu(t)=\Xi\I(t>0.5)$;
    \item \label{item:MC_power_mean_M8} a level shift, $\mu(t)=5\Xi\{\I(t>0.5)-\I(t>0.6)\}$;
    \item \label{item:MC_power_mean_M9} a smooth trend, $\mu(t)=\Xi\sin(5\pi t)$; and
    \item \label{item:MC_power_mean_M10} a piecewise-smooth trend, $\mu(t)=\Xi\{\sin(5\pi t)+2\I(t>0.5)-2\I(t>0.6)\}$.
\end{enumerate}

Unless otherwise stated, the number of Monte Carlo rep  lications is $2^{11}$.

\subsection{Differencing order selector}
\begin{figure}
    \centering
    \includegraphics[width=0.95\linewidth]{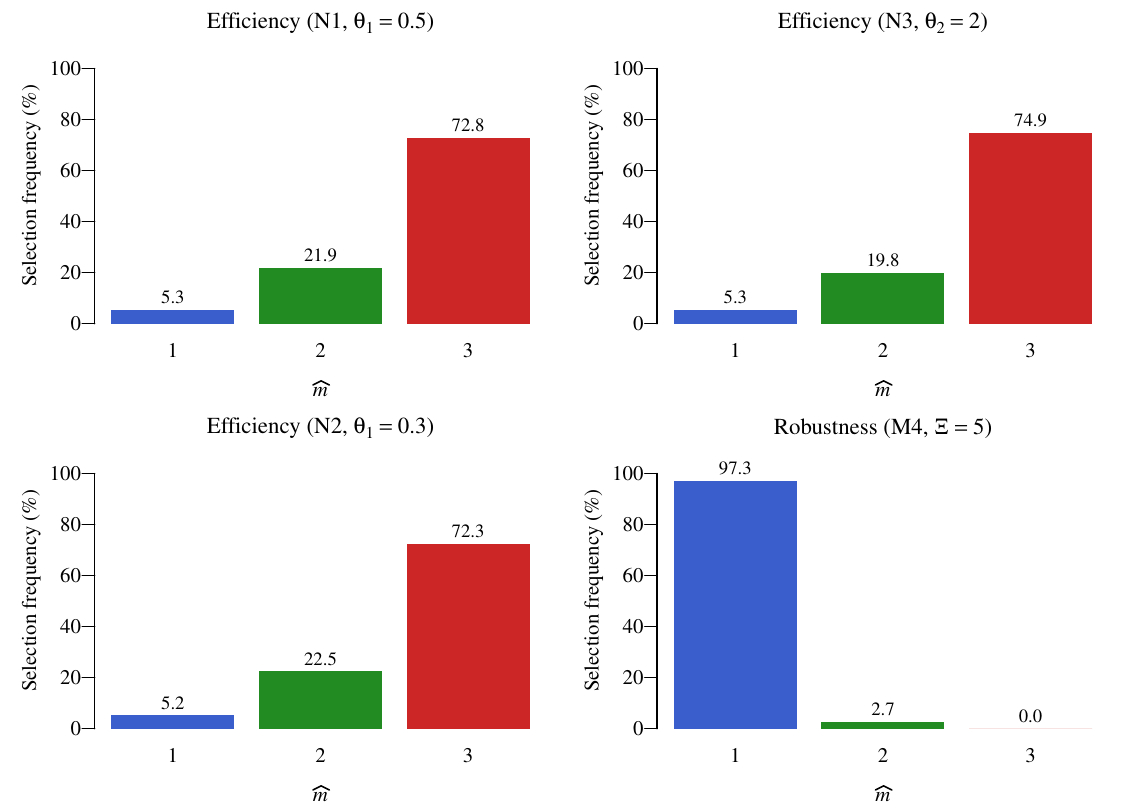}
    \caption{Selection frequencies for $m=1,2,3$ in the efficiency and
    robustness experiments of Section~\ref{sec:efficiency}.
    Each panel summarizes 2,048 replications at the indicated parameter value.}
    \label{fig:selected_order_distribution}
\end{figure}

We examine the selected differencing order $\hat{m}$ in the efficiency and
robustness experiments of Section \ref{sec:efficiency}.
Figure \ref{fig:selected_order_distribution} shows the empirical
distribution of the selected differencing order $\hat{m}$. The selector
chooses $m=3$ most often in the three efficiency settings, with frequencies
ranging from $72.3\%$ to $74.9\%$. In the robustness setting with $\Xi=5$,
the selector chooses $m=1$ in almost all replications.

{
\subsection{Robustness to smooth trends}\label{sec:smooth_trends}
In this section, we examine the robustness of difference-based and residual-based methods to smooth trends.
We repeat the robustness experiment in Section \ref{sec:efficiency}
with $\mu(t)=\Xi\exp(t)$ and $\mu(t)=\Xi\cos(\pi t)$, $\Xi\in\{0,\ldots,5\}$.
For comparison, we apply $\hat{v}_{(0)}^\star(t)$ to the residuals
$X_{i,n}-\hat{\mu}(i/n)$ and select $\ell$ and $b$ from them as in
Section \ref{sec:pilot_estimation}. We fit $\hat{\mu}$ by local linear
regression \citep{Fan1992design} with the Epanechnikov kernel, using the plug-in bandwidth of
\citet{RuppertSheatherWand1995an} or the generalized cross-validation
(GCV) bandwidth selector used in \citet{ZhouWu2010simultaneous} over
$\{0.05,0.06,\ldots,0.30\}$.

Figure \ref{fig:smooth_trends} shows that the difference-based and
residual-based estimators exhibit similar robustness to smooth trends.
However, the difference-based estimators are more efficient in all settings
considered. The performance of the residual-based estimators is sensitive
to the choice of bandwidth for estimating $\mu(t)$, with the GCV selector
outperforming the plug-in selector. A general theoretical comparison of
the efficiency of difference-based and residual-based estimators for
locally stationary time series is beyond the scope of this paper.

\begin{figure}[!htb]
    \centering
    \includegraphics[width=0.95\linewidth]{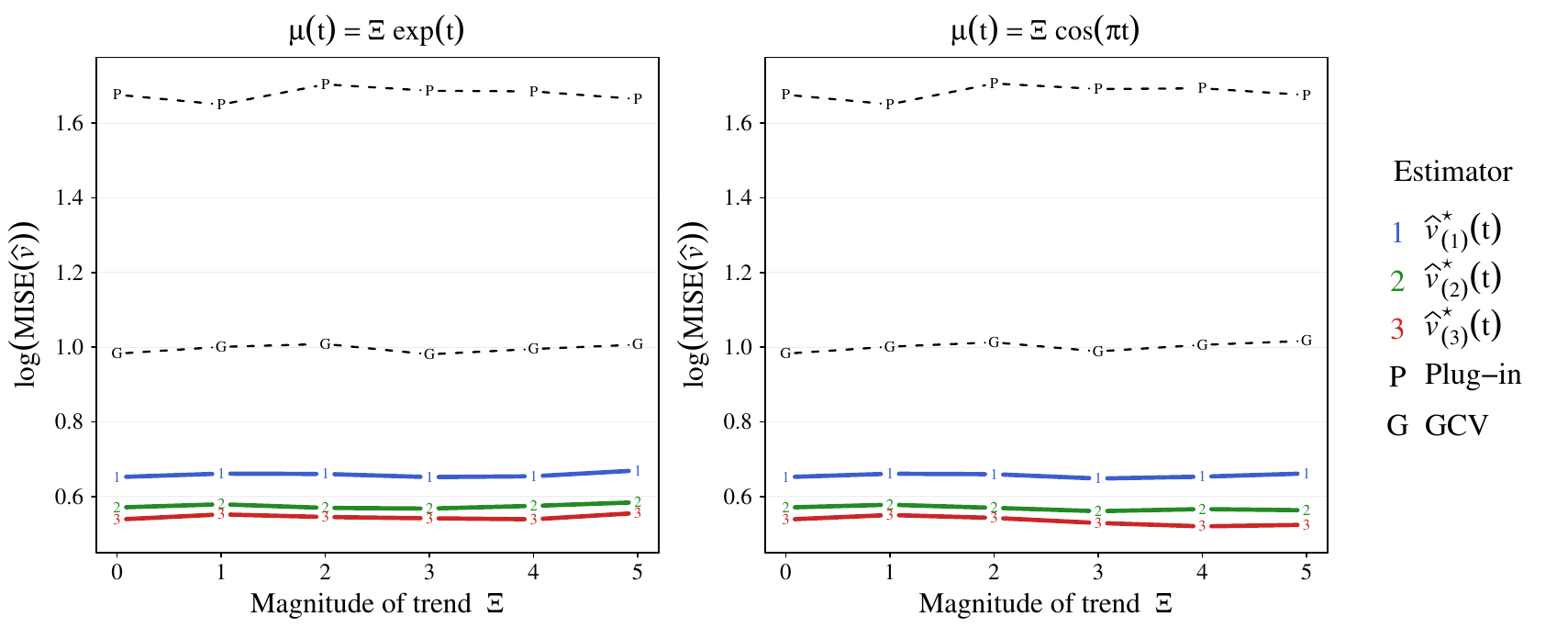}
    \caption{$\log\{\MISE(\hat{v})\}$ for two smooth trends under
    \ref{item:tvARMA11_N1} with $\theta_1=0.5$ and $n=400$.}
    \label{fig:smooth_trends}
\end{figure}
}

\subsection{Simultaneous confidence bands}\label{sec:SCB_MSexp}
The coverage probabilities of $\hat{I}^{\scb}_{1-\alpha}(t)$ for $\E_\mu\{\hat{v}(t)\}$ discussed in Section \ref{sec:ci_scbs} are evaluated for $m\in\{1,2,3,\hat{m}\}$.
We consider the following noise models:
\begin{itemize}
    \item \ref{item:tvARMA11_N1} with $\alpha(t) = t - 0.5$ and $\beta(t) = 0.5$;
    \item \ref{item:tvARMA22_N2} with $\alpha_1(t) = 0.1 + 0.4t$, $\alpha_2(t) = 0.1\sin(2\pi t)$, $\beta_1(t) = 0.3\cos(\pi t)$, and $\beta_2(t) = 0.5$;
    \item \ref{item:tvBL_N3} with $\alpha(t) = 0.2\exp(t)$ and $\beta(t) = 0.1\sin(2 \pi t)$;
    \item \ref{item:tvTAR1_N4} with $\alpha_1(t)=0.3\cos^2(2\pi t)$ and $\alpha_2(t)=0.3\sin(2\pi t)$; and
    \item \ref{item:tvNAR_N5} with $\alpha(t)=0.25\cos^2(2\pi t)$.
\end{itemize}
The mean structures \ref{item:mu0_M1} and \ref{item:cos_3CP_Xi_M5} with $\Xi=1$ are considered.
Table \ref{tab:coverage_scb} presents the simulated coverage probabilities
of $\hat{I}^{\scb}_{1-\alpha}(t)$.
Overall, $\hat{I}^{\scb}_{1-\alpha}(t)$ achieves coverage close to the
nominal levels across the linear and nonlinear processes considered.

\begin{table*}
\caption{Coverage probability ($\%$) of $\hat{I}^{\scb}_{1-\alpha}(t)$
for $m\in\{1,2,3,\hat{m}\}$ under \ref{item:tvARMA11_N1}--\ref{item:tvNAR_N5} and mean functions \ref{item:mu0_M1} and \ref{item:cos_3CP_Xi_M5} with $\Xi=1$ defined in Section \ref{sec:SCB_MSexp}.
The target is $\E\{\hat{v}(t)\}$ under the corresponding mean
function. The nominal coverage probabilities are $90\%$ and $95\%$,
and the numbers inside parentheses are the average half-widths.}
\footnotesize
\setlength{\tabcolsep}{0pt}
\begin{tabular*}{\linewidth}{@{\extracolsep{\fill}}c c cc cc cc cc@{}}
\toprule
& & \multicolumn{2}{c}{$\hat{v}_{(1)}^{\star}(t)$}
  & \multicolumn{2}{c}{$\hat{v}_{(2)}^{\star}(t)$}
  & \multicolumn{2}{c}{$\hat{v}_{(3)}^{\star}(t)$}
  & \multicolumn{2}{c}{$\hat{v}_{(\hat{m})}^{\star}(t)$} \\
Mean & Noise & $90\%$ & $95\%$ & $90\%$ & $95\%$ & $90\%$ & $95\%$ & $90\%$ & $95\%$ \\
\midrule
\ref{item:mu0_M1} & \ref{item:tvARMA11_N1} & $91.5(2.1)$ & $95.8(2.6)$ & $90.8(1.9)$ & $95.8(2.3)$ & $90.7(1.8)$ & $95.8(2.2)$ & $90.3(1.8)$ & $95.8(2.2)$ \\
 & \ref{item:tvARMA22_N2} & $91.0(3.7)$ & $95.7(4.6)$ & $90.7(3.3)$ & $95.5(4.1)$ & $90.7(3.0)$ & $95.8(3.8)$ & $90.5(3.1)$ & $95.5(3.9)$ \\
 & \ref{item:tvBL_N3} & $90.6(1.8)$ & $95.8(2.3)$ & $90.2(1.7)$ & $95.2(2.0)$ & $90.3(1.6)$ & $95.3(1.9)$ & $90.0(1.6)$ & $95.2(2.0)$ \\
 & \ref{item:tvTAR1_N4} & $89.2(1.1)$ & $94.5(1.4)$ & $89.0(1.0)$ & $95.1(1.2)$ & $89.1(0.9)$ & $95.5(1.2)$ & $89.0(1.0)$ & $95.0(1.2)$ \\
 & \ref{item:tvNAR_N5} & $88.7(0.9)$ & $94.3(1.1)$ & $88.3(0.8)$ & $94.6(1.0)$ & $88.2(0.8)$ & $94.7(1.0)$ & $88.5(0.8)$ & $94.7(1.0)$ \\
\midrule
\ref{item:cos_3CP_Xi_M5} & \ref{item:tvARMA11_N1} & $91.7(2.1)$ & $96.0(2.6)$ & $91.0(1.9)$ & $95.8(2.3)$ & $90.9(1.8)$ & $96.1(2.2)$ & $91.0(1.9)$ & $95.7(2.3)$ \\
 & \ref{item:tvARMA22_N2} & $91.3(3.7)$ & $96.1(4.6)$ & $90.1(3.3)$ & $95.7(4.2)$ & $90.8(3.1)$ & $95.8(3.9)$ & $89.9(3.2)$ & $95.8(4.0)$ \\
 & \ref{item:tvBL_N3} & $90.6(1.8)$ & $95.7(2.3)$ & $89.6(1.7)$ & $95.0(2.1)$ & $90.1(1.6)$ & $95.4(2.0)$ & $89.7(1.6)$ & $95.3(2.0)$ \\
 & \ref{item:tvTAR1_N4} & $89.9(1.1)$ & $95.2(1.3)$ & $89.6(1.0)$ & $95.5(1.2)$ & $89.9(1.0)$ & $95.8(1.2)$ & $90.5(1.0)$ & $95.7(1.2)$ \\
 & \ref{item:tvNAR_N5} & $87.6(0.9)$ & $94.3(1.1)$ & $88.7(0.8)$ & $94.8(1.0)$ & $88.8(0.8)$ & $94.7(1.0)$ & $88.9(0.8)$ & $94.7(1.0)$ \\
\bottomrule
\end{tabular*}
\label{tab:coverage_scb}
\end{table*}
\subsection{Difference-based normalization}
The proposed
$\hat{v}(\cdot)$
can be readily applied
to improve the performance of existing procedures that require
$v(\cdot)$ for normalization.
Two examples are given in Sections \ref{sec:scb_mu(t)}--\ref{sec:ks_test}

\subsubsection{Simultaneous confidence bands of trend}\label{sec:scb_mu(t)}
In the case where $\mu(t)$ is smooth,
simultaneous confidence bands help characterize the time-varying structure of $\mu(t)$.
Consider the local linear estimator for $\mu(t)$ with bandwidth $\breve{b} \in (0,1)$:
\begin{align*}
    \hat{\mu}_{\breve{b}}(t) = \sum_{i=1}^n \breve{w}(t,i) X_{i,n},
    \quad \text{where} \quad
    \breve{w}(t,i) = H\left( \frac{t-i/n}{\breve{b}} \right) \frac{S_2(t)-(t-i/n)S_1(t)}{S_2(t)S_0(t)-S_1^2(t)}
\end{align*}
and $S_j(t) = \sum_{i=1}^n \left(t - i/n\right)^j
H\{ (i/n - t)/\breve{b} \}$.
By \cite{ZhouWu2010simultaneous},
$  (1-\alpha)  $ bias-corrected simultaneous confidence bands for $ \mu(t) $ are given by
$
   \breve{I}_{1-\alpha}^{\scb} =  2\hat{\mu}_{\breve{b}/\sqrt{2}}(t) - \hat{\mu}_{\breve{b}}(t)  \pm \breve{q}_{1-\alpha} \sqrt{\hat{v}(t)}
$
for $t\in(0,1)$,
where the bandwidth $\breve{b}$ can be selected via generalized cross validation
and the quantile $\breve{q}_{1-\alpha}$ can be obtained through simulation; see \cite{WuZhao2007inference}.
Hence, the quality of $ \hat{v}(t) $ is crucial for the performance of $\breve{I}_{1-\alpha}^{\scb}$.

We examine its performance in finite samples.
The coverage probabilities of the $95\%$ SCBs for $\mu(t)$ are presented in Table~\ref{tab:coverage_prob}, where the noise process is generated from
\begin{itemize}
    \item \ref{item:tvNAR_N5} with $\alpha(t) = 0.5\sin^2(2\pi t)$ and $\mu(t) = \sin(2\pi t)$.
\end{itemize}
In general, the SCBs constructed using $\hat{v}_{(m)}^\star(t)$ (particularly for $m\in\{3,\hat{m}\}$) achieve coverage probabilities close to the nominal 95\% level across most bandwidths.
In contrast, $\hat{v}_{(0)}^\star(t)$ leads to overcoverage due to its
non-robustness to non-constant $\mu(t)$. The long-run variance function estimators of \citet{DetteWu2019detecting} and \citet{ZhangWu2011testing} lead to undercoverage as they are less efficient.

\begin{table*}
\centering
\caption{Coverage probability (\%) of the 95\% SCBs for $\mu(\cdot)$
constructed by different estimators of $v(t)$, including our proposals,
\cite{DetteWu2019detecting} (DW19) and \cite{ZhangWu2011testing} (ZW11).
The numbers inside parentheses are the average half-widths.}
\label{tab:coverage_prob}
\footnotesize
\setlength{\tabcolsep}{0pt}
\begin{tabular*}{\linewidth}{@{\extracolsep{\fill}}c c c c c c c c@{}}
\toprule
$\breve{b}$ & $\hat{v}_{(0)}^{\star}(t)$
            & $\hat{v}_{(1)}^{\star}(t)$
            & $\hat{v}_{(2)}^{\star}(t)$
            & $\hat{v}_{(3)}^{\star}(t)$
            & $\hat{v}_{(\hat{m})}^{\star}(t)$
            & DW19 & ZW11 \\
\midrule
0.05 & 99.9(2.8)  & 94.3(1.5) & 94.8(1.5) & 95.8(1.5) & 94.8(1.5) & 92.2(1.5) & 48.3(1.3) \\
0.06 & 100.0(2.6) & 94.0(1.4) & 94.6(1.4) & 95.7(1.4) & 94.6(1.4) & 91.7(1.3) & 47.5(1.2) \\
0.07 & 99.9(2.4)  & 94.1(1.3) & 95.3(1.3) & 96.3(1.3) & 95.3(1.3) & 92.3(1.3) & 46.6(1.1) \\
0.08 & 99.9(2.3)  & 94.2(1.2) & 95.3(1.2) & 96.3(1.3) & 95.6(1.2) & 92.7(1.2) & 46.8(1.0) \\
0.09 & 99.9(2.2)  & 94.1(1.2) & 95.2(1.2) & 96.3(1.2) & 95.3(1.2) & 92.6(1.1) & 46.7(1.0) \\
\bottomrule
\end{tabular*}
\end{table*}

\subsubsection{Change-point detection}\label{sec:ks_test}
We test
$H_0^{\cpt}: \mu_1 = \cdots = \mu_n$
against
$H_1^{\cpt}: \exists k\in(1,n] \cap\mathbb{Z}, \,
    \mu_1 = \cdots = \mu_{k-1} \neq \mu_k= \cdots = \mu_n$.
The celebrated Kolmogorov--Smirnov (KS) change point test statistic is
$
    T_{\kst} = \max_{k=1,\dots,n} | \sum_{i=1}^k ( X_{i,n} - \bar{X}_{n} ) |/\sqrt{n}.
$
By the invariance principle for locally stationary time series in, e.g.,
Theorem 2.9 of \cite{DahlhausRichterWu2019toward},
we have
$$
    T_{\kst} \Rightarrow \sup_{u\in[0,1]} \left| \int_0^u \sqrt{v(t)} \dd \mathbb{B}_t - u \int_0^1  \sqrt{v(t)} \dd \mathbb{B}_t  \right|
$$
under $H_0^{\cpt}$,
where $\{\mathbb{B}_t\}_{t\in[0,1]}$ is a standard Brownian motion;
see the proof of Proposition \ref{prop:KS_dist}.

Unlike the scenario under stationarity,
$v(t)$ cannot be factored out in the limiting null distribution.
So, any constant multiple of $T_{\kst}$ remains asymptotically non-pivotal.
Using $\hat{v}(t)$ and Gaussian approximation for locally stationary time series \citep{wu2011gaussian,mies2023sequential,bonnerjee2024gaussian},
the critical value of $T_{\kst}$ can be estimated by simulation \citep{ZhangWu2011testing}.
We show that $T_{\kst}$
equipped with the proposed $\hat{v}(t)$
controls the size accurately and has good power.

\begin{table}[!b]
\centering
\caption{Size and power ($\%$) of the KS test constructed by different
estimators of $v(t)$, including our proposals,
\cite{DetteWu2019detecting} (DW19) and \cite{ZhangWu2011testing} (ZW11).
The numbers inside parentheses are the rejection ratios.}
\label{tab:ks-power}
\footnotesize
\setlength{\tabcolsep}{0pt}
\begin{tabular*}{\linewidth}{@{\extracolsep{\fill}}l rrr rrr rrr@{}}
\toprule
& \multicolumn{3}{c}{$\theta=0.25$}
& \multicolumn{3}{c}{$\theta=0.50$}
& \multicolumn{3}{c}{$\theta=0.75$} \\
\cmidrule(lr){2-4}
\cmidrule(lr){5-7}
\cmidrule(lr){8-10}
$\Xi$ & $0$ & $0.25$ & $0.50$
      & $0$ & $0.25$ & $0.50$
      & $0$ & $0.25$ & $0.50$ \\
\midrule
$\hat{v}_{(0)}^{\star}$
& 3.8 & 30.6(8.0) & 48.6(12.8)
& 3.7 & 30.0(8.2) & 47.5(13.0)
& 4.3 & 30.7(7.1) & 47.3(10.9) \\
$\hat{v}_{(1)}^{\star}$
& 4.6 & 74.9(16.3) & 100.0(21.8)
& 4.8 & 72.5(15.0) & 100.0(20.7)
& 6.1 & 70.2(11.6) & 100.0(16.5) \\
$\hat{v}_{(2)}^{\star}$
& 4.7 & 71.7(15.1) & 100.0(21.1)
& 4.5 & 69.1(15.2) & 100.0(22.0)
& 5.7 & 65.3(11.5) & 100.0(17.7) \\
$\hat{v}_{(3)}^{\star}$
& 4.6 & 66.9(14.6) & 100.0(21.8)
& 4.5 & 65.3(14.4) & 100.0(22.0)
& 5.5 & 62.1(11.2) & 99.6(18.1) \\
$\hat{v}_{(\hat{m})}^{\star}$
& 4.6 & 73.1(15.8) & 100.0(21.6)
& 4.7 & 70.8(14.9) & 100.0(21.1)
& 5.7 & 67.7(11.9) & 100.0(17.7) \\
DW19
& 6.4 & 79.5(12.3) & 100.0(15.5)
& 6.7 & 79.7(11.9) & 100.0(14.9)
& 9.6 & 80.6(8.4) & 100.0(10.4) \\
ZW11
& 9.8 & 91.1(9.3) & 100.0(10.2)
& 10.7 & 91.0(8.5) & 100.0(9.4)
& 14.6 & 92.2(6.3) & 100.0(6.8) \\
\bottomrule
\end{tabular*}
\end{table}

We examine its performance in finite samples.
The size accuracy of $T_{\kst}$ under $\mu(t) \equiv 0$ at the 5\% nominal size is evaluated for noise process
\begin{itemize}
    \item \ref{item:tvNAR_N5} with $\alpha(t) = \theta\sin^2(2\pi t)$, where $\theta \in \{0.25,0.5,0.75\}$.
\end{itemize}
The mean structure \ref{item:MC_power_mean_M8} is used.
The power results are shown in Table \ref{tab:ks-power}.
The $T_{\kst}$ test using $\hat{v}_{(m)}^\star(t)$ maintains
more accurate size across dependence structures
due to its efficiency under the null.
In contrast, tests employing estimators from \cite{DetteWu2019detecting} and \cite{ZhangWu2011testing} are generally oversized, yielding a
seemingly higher power.
However, based on the rejection odds, i.e., the power divided by the size,
our proposed tests reveal better performance.
Moreover, the test that employs the non-robust estimator $\hat{v}_{(0)}^\star(t)$ fails to reject the null even for obvious changes in $\mu(t)$.

\subsection{Mean constancy test}\label{sec:size_power_got}

\begin{figure}
	\begin{center}
	 \includegraphics[width=\textwidth]{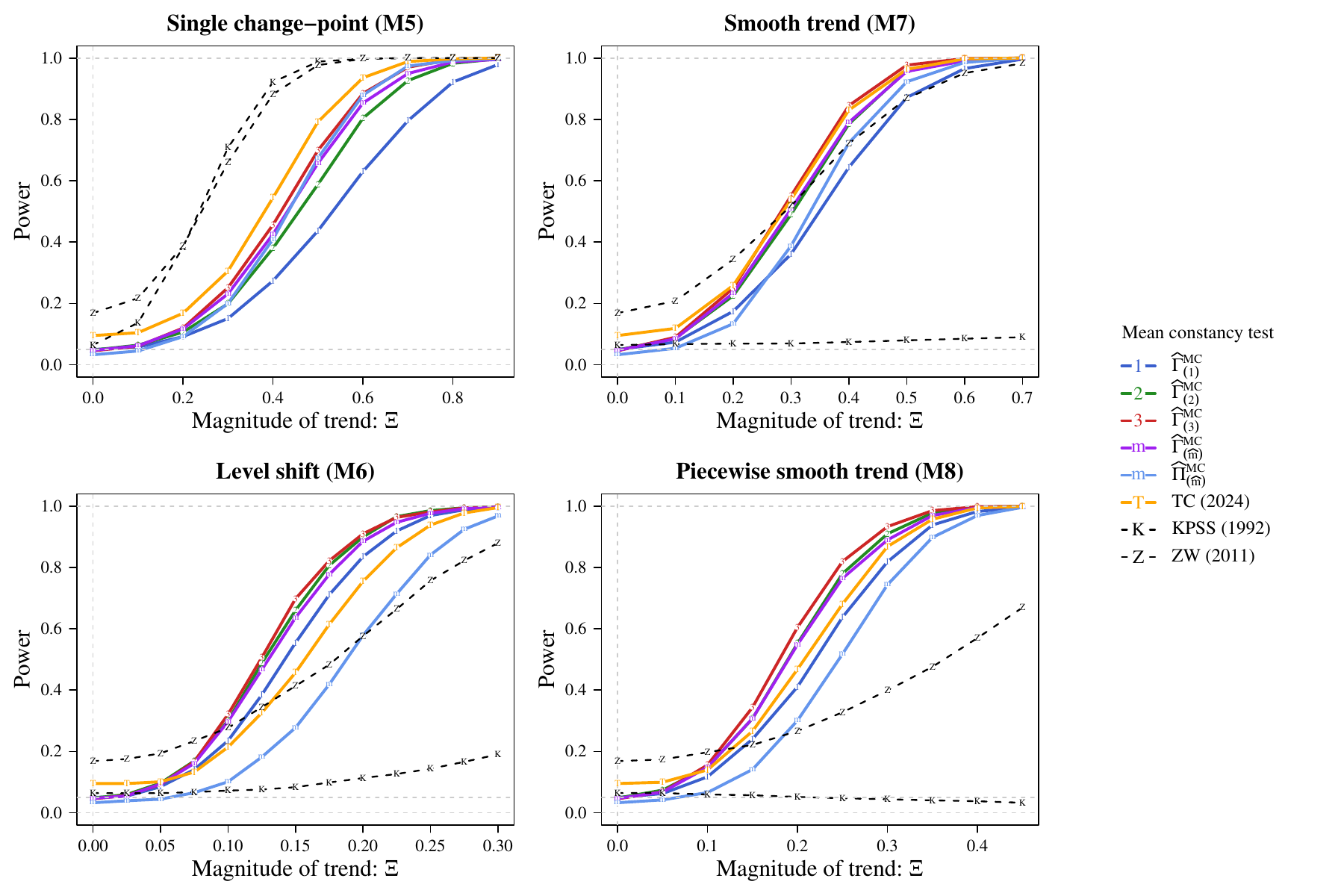}
	 \caption{The power curves of the following mean constancy tests:
     (i) proposed $\hat{\Gamma}^{\MC}_{(m)}$ for $m\in\{1,2,3,\hat{m}\}$,
     (ii) proposed $\hat{\Pi}_{(\hat{m})}^{\MC}$,
     (iii) \cite{to2024mean} (TC (2024)),
     (iv) \cite{kpss1992testing} (KPSS (1992)), and
     (v) \cite{ZhangWu2011testing} (ZW (2011)).
     The mean functions \ref{item:MC_power_mean_M7}--\ref{item:MC_power_mean_M10} are used.
}
	 \label{fig:size_power}
	\end{center}
\end{figure}
We compare the following mean constancy tests:
\begin{itemize}
    \item the proposed test $\hat{\Gamma}_{(m)}^{\MC}$ with
          $m\in\{1,2,3,\hat{m}\}$;
    \item the proposed test $\hat{\Pi}_{(\hat{m})}^{\MC}$;
    \item the difference-based test $T_{\textsc{tc}}$ of
          \citet{to2024mean}, with differencing order $\hat{m}$;
    \item the parametric trend test $T_{\textsc{zw}}$ of
          \citet{ZhangWu2011testing}; and
    \item the KPSS test $T_{\textsc{kpss}}$ of \citet{kpss1992testing}.
\end{itemize}

The noise is generated from \ref{item:tvNAR_N5}
with $\alpha(t)=1.5t-0.75$.
The mean functions \ref{item:MC_power_mean_M7}--\ref{item:MC_power_mean_M10} are considered.
Figure \ref{fig:size_power} displays the power curves at the nominal significance level $\alpha=0.05$.
The tests $T_{\textsc{zw}}$ and $T_{\textsc{kpss}}$ outperform our proposed tests in detecting a single change-point in $\mu(\cdot)$.
However, under trends \ref{item:MC_power_mean_M8}--\ref{item:MC_power_mean_M10}, our tests exhibit greater power than $T_{\textsc{zw}}$ and $T_{\textsc{kpss}}$, while the power of $T_{\textsc{kpss}}$ is not monotonic.
$T_{\textsc{kpss}}$ exhibits slight size inflation under nonstationarity, as it was designed for stationary time series.
Although $T_{\textsc{zw}}$ accommodates nonstationary processes and maintains monotonic power, its size accuracy deteriorates, likely due to the inefficiency of its long-run variance function estimator; see Section \ref{sec:efficiency}.
Our proposed tests maintain accurate size control.
The test $T_{\textsc{tc}}$, which uses an estimator of a constant long-run variance as its normalizer, exhibits size inflation, as discussed in Section \ref{sec:anticonser}.

Similar to the results for the long-run homogeneity test, the power of $\hat{\Gamma}_{(m)}^{\MC}$ increases with $m$, and $\hat{\Gamma}_{(\hat{m})}^{\MC}$ achieves power close to that of $\hat{\Gamma}_{(3)}^{\MC}$.
Overall, the integrated-type test $\hat{\Pi}_{(m)}^{\MC}$ (including $T_{\textnormal{TC}}$) and the maximum-type test $\hat{\Gamma}_{(m)}^{\MC}$ are comparable under \ref{item:MC_power_mean_M7} and \ref{item:MC_power_mean_M9}, where $\mu(\cdot)$ exhibits either a single change-point or an oscillatory structure.
The maximum-type test $\hat{\Gamma}_{(m)}^{\MC}$ is more powerful than $\hat{\Pi}_{(m)}^{\MC}$ under \ref{item:MC_power_mean_M8} and \ref{item:MC_power_mean_M10}, where $\mu(\cdot)$ exhibits multiple change-points.
We note that combining $\hat{\Gamma}_{(m)}^{\MC}$ and $\hat{\Pi}_{(m)}^{\MC}$ could potentially yield a more powerful test.

\section{Implementation}\label{sec:implementation}

\subsection{Rough centering procedure}\label{sec:rcp}
The finite-sample mean-robustness of $\hat{v}_p^{(g)}(t)$ can be enhanced through the rough centering procedure (RCP) from \cite{chan2022optimal}, which involves (i) removing the $N' < \infty$ most obvious change-points and (ii) detrending via segmented linear regression with knots at the detected change-points.
We briefly describe the procedure here and refer readers to Section 6.1 of that paper for details.

Let
$
    M' = M \left\{ \sum_{i=2}^n (X_{i,n} - X_{i-1,n})^2 / (2n) \right\}^{1/2}
$
for some constant $ M \in \mathbb{R}^+ $, and let $ (\hat{\beta}_{j,0}, \hat{\beta}_{j,1}) $ denote the estimated coefficients from the segmented linear regression.
For fixed $N'\in\mathbb{N}_0$, let $t_1<\cdots<t_{N'}$ denote the detected
change-point times and set $t_0=1$ and $t_{N'+1}=n+1$.
The trend prewhitened data can be denoted as $X_{i,n}^\dagger = X_{i,n}-s_i^\dagger-c_i^\dagger$, where
\begin{align*}
    s_i^\dagger &= \sum_{\substack{1\leq j\leq N'\\t_j\leq i}} \max\left\{ -M', \min\left( X_{t_j,n} - X_{t_j-1,n}, M' \right) \right\}, \\
    c_i^\dagger &= \sum_{j=0}^{N'} \left\{ \hat{\beta}_{j,0} + \hat{\beta}_{j,1}(i - t_j) \right\}\I\left( t_j \leq i \leq t_{j+1}-1 \right).
\end{align*}
Denote the roughly centered dataset by $\mathbb{X}_n^\dagger = \{ X_{1,n}^\dagger,\dots,X_{n,n}^\dagger \}$.
For notational simplicity, we write
\begin{align*}
    \hat{v}_p^{(g)}(t;\mathbb{X}_n)
    &=\hat{v}_p^{(g)}(t;\mathbb{X}_n,K,\bar{H}^{(g)},\ell,b,\mathbb{d}_m),\\
    \hat{v}_p^{(g)}(t;\mathbb{X}_n^\dagger)
    &=\hat{v}_p^{(g)}(t;\mathbb{X}_n^\dagger,K,\bar{H}^{(g)},\ell,b,\mathbb{d}_m).
\end{align*}
We show that the RCP would not affect the asymptotic properties of $\hat{v}_p^{(g)}(t)$ even under local stationarity.
Recall under $\ell \asymp n^{r/\{2qr+r(1+2p)+q(1+2g)\}}$ and
$b \asymp n^{-q/\{2qr+r(1+2p)+q(1+2g)\}}$,
$\hat{v}_p^{(g)}(t)$ is robust to the following class of mean functions:
\begin{align*}
    \mathcal{M}_{q,r}^{(p,g)}
    &=
    \Big\{
    \mu(\cdot):
    \mathcal{C}^2 \ll n^{\frac{3qr-r+3pr+2q+3gq}{2qr+r(1+2p)+q(1+2g)}}, \,
    \mathcal{S}^2 \ll n^{\frac{rq-r+pr+gq}{2qr+r(1+2p)+q(1+2g)}}, \\
    &\qquad
    \mathcal{G} \gtrsim n^{\frac{2qr+r(1+2p)+2gq}{2qr+r(1+2p)+q(1+2g)}}
    \Big\}.
\end{align*}
\begin{corollary}\label{thm:rcp}
Suppose that the same conditions as in Corollary \ref{coro:v_p_theory} hold. If $p,g\in\mathbb{N}_0$, $m,q,r\in\mathbb{N}$ with $q>1$ and $r$ even, $\ell \asymp n^{r/\{2qr+r(1+2p)+q(1+2g)\}}$, and $b \asymp n^{-q/\{2qr+r(1+2p)+q(1+2g)\}}$, then, for $t\in\mathcal{I}$ and  $\mu\in\mathcal{M}_{q,r}^{(p,g)}$, we have
\begin{align*}
\MSE\{ \hat{v}_p^{(g)}(t;\mathbb{X}_n); v_p^{(g)}(t) \}
\sim
\MSE\{ \hat{v}_p^{(g)}(t;\mathbb{X}_n^\dagger); v_p^{(g)}(t) \}.
\end{align*}
\end{corollary}

\subsection{Optimal bandwidths}\label{sec:pilot_estimation}

Corollary~\ref{coro:optimal_bw} applies to even $r$. For practical
implementation of $\hat{v}(t)$, we set $r=2$ and assume that
$v^{(2)}(t)$ exists, as is common in nonparametric regression.
We describe the pilot estimators of $v(t)$, $v_q(t)$, and $v^{(2)}(t)$.
Write $\check{v}_p^{(g)}(t)$ for the pilot estimator of $v_p^{(g)}(t)$,
where $(p,g)\in\{(0,0),(q,0),(0,2)\}$. We compute
\[
    \check{v}_p^{(g)}(t)
    =
    \hat{v}_p^{(g)}
    (t;\mathbb{X}_n^{\dagger},K,\bar{H}^{(g)},
          \ell_{p,g},b_{p,g},\mathbb{d}_1^\star),
\]
where $\mathbb{X}_n^{\dagger}$ denotes the data after rough centering.
The pilot bandwidths are
\[
    \ell_{p,g}=\lceil 2n^{2/(12+4p+4g)}\rceil
    \quad \text{and} \quad
    b_{p,g}=n^{-2/(12+4p+4g)}.
\]
We use $K(t)=(1-t^2)\I(|t|\leq 1)$,
$H(t)=1.5(1-4t^2)\I(|t|\leq 1/2)$, and the second-derivative
kernel $\bar{H}^{(2)}(t)=52.5(-80t^4+24t^2-1)\I(|t|\leq 1/2)$.
For $g=2$, $\bar{H}$ is the triweight kernel in Table \ref{tab:smoothing_kernels}.
For all three pilot estimators, we set $m=1$, with
$\mathbb{d}_1^\star=(d_0,d_1)=(2^{-1/2},-2^{-1/2})$, and use the
differencing lag $h_{p,g}=2\ell_{p,g}$.

For each pilot estimator, let $e_n^{(p,g)}=mh_{p,g}/(2n)+b_{p,g}/2$.
To reduce boundary effects, we evaluate the pilot estimates on the
common interior interval
$\check{\mathcal{I}}=[\check{e}_n,1-\check{e}_n]$, where
$\check{e}_n=\max\{e_n^{(0,0)},e_n^{(q,0)},e_n^{(0,2)}\}$.
Write $\check{v}=\check{v}_0^{(0)}$, $\check{v}_q=\check{v}_q^{(0)}$,
and $\check{v}^{(2)}=\check{v}_0^{(2)}$.
For each $p,q,r$,
we estimate $V_{pqr}$
by
\[
    \check{V}_{pqr}
    =
    \frac{1}{n}\sum_{i/n\in\check{\mathcal{I}}}
    \{\check{v}_q(i/n)\}^{p}
    \{\check{v}^{(r)}(i/n)\}^{2-p}.
\]
Substituting these estimates into the bandwidth formulas in
Corollary \ref{coro:optimal_bw} gives the plug-in bandwidths
$\hat{\ell}$ and $\hat{b}$.

{
To stabilize selection near degeneracy, we set
\begin{align*}
    \hat{\ell}^{\star}
    &=\max\left[\min\left\{\lceil\hat{\ell}\rceil,\lceil n^{r/(2qr+r+q)}\log{n}\rceil\right\},
    \lceil n^{r/(2qr+r+q)}/\log{n}\rceil,2\right], \\
    \hat{b}^{\star}
    &=\min\left[\max\left\{\hat{b},n^{-q/(2qr+r+q)}/\log{n}\right\},
    n^{-q/(2qr+r+q)}\log{n},0.5\right].
\end{align*}
Since $\log{n}\to\infty$, truncation preserves the asymptotic optimality of the plug-in bandwidths in the nondegenerate case. In degenerate cases, the bounds ensure that the selected bandwidths satisfy the rate conditions for consistency of $\hat{v}(t)$.

Similarly, we set
\[
    \ell_{\CK}^{\star}=\max\{\lceil (C_{\CK}n)^{r/(2qr+r+q)}\rceil,5\}
    \quad\text{and}\quad
    b_{\CK}^{\star}=\min\{R_{\CK}(C_{\CK}n)^{-q/(2qr+r+q)},0.5\}.
\]
Since the asymptotic theory requires $\ell\to\infty$, we use $5$ as a
finite-sample lower bound. This is the smallest integer for which the
pilot estimator $\hat{v}_{q}(t)$ used for bias correction can include
$\hat{\gamma}_{k}(t)$ at both lag pairs $k=\pm1$ and $k=\pm2$, since
the weights $K(k/\sqrt{\ell})$ are applied only for
$|k|<\sqrt{\ell}$.
}

\subsection{Symmetrization and transformation}
Let $\mathbb{X}_{n,\textsf{rev}}=(X_{n,n},\ldots,X_{1,n})$
denote the reversed data sequence.
To ensure symmetry under time reversal, i.e.,
$\hat{v}(t;\mathbb{X}_n)=\hat{v}(1-t;\mathbb{X}_{n,\textsf{rev}})$ for a reversible process $\mathbb{X}_n$,
we symmetrize $\hat{v}(t)$ as
$\{\hat{v}(t;\mathbb{X}_n)+\hat{v}(1-t;\mathbb{X}_{n,\textsf{rev}})\}/2$.
Hence, the suggested estimator is
\begin{align*}
    \hat{v}^{\star}_{(\hat{m})}(t)
    &=\frac{1}{2}\Bigl\{
    \hat{v}_{(\hat{m})}(t;\mathbb{X}_{n}^\dagger,K,H,\hat{\ell}^{\star},\hat{b}^{\star},\mathbb{d}_{\hat{m}}^{\star})\\
    &\qquad+
    \hat{v}_{(\hat{m})}(1-t;\mathbb{X}_{n,\textsf{rev}}^\dagger,K,H,\hat{\ell}^{\star},\hat{b}^{\star},\mathbb{d}_{\hat{m}}^{\star})
    \Bigr\}.
\end{align*}
Similarly, the symmetrized doubly converging kernel estimator is
\begin{align*}
    \hat{v}^{\star}_{\CK,(\hat{m})}(t)
    &=\frac{1}{2}\Bigl\{
    \hat{v}_{\CK,(\hat{m})}(t;\mathbb{X}_n^\dagger,K,H,\bar{H}^{(r)},\ell^{\star}_{\CK},b^{\star}_{\CK},\mathbb{d}_{\hat{m}}^{\star})\\
    &\qquad+
    \hat{v}_{\CK,(\hat{m})}(1-t;\mathbb{X}_{n,\textsf{rev}}^\dagger,K,H,\bar{H}^{(r)},\ell^{\star}_{\CK},b^{\star}_{\CK},\mathbb{d}_{\hat{m}}^{\star})
    \Bigr\}.
\end{align*}

\subsection{Finite-sample adjustment}\label{rem:simulationQuantile}
The convergence rate to the Gumbel limit in
Theorem~\ref{thm:maximum_deviation} is of logarithmic order, so
convergence can be slow in finite samples. To improve the finite-sample
performance of \eqref{eqt:SCB}, we propose a simulation-assisted procedure.

\begin{enumerate}
    \item[Step 1.] Obtain $\hat{\ell}^\star$, $\hat{b}^\star$,
    $\hat{m}$, and $\hat{v}_{(\hat{m})}^\star(t)$ from the observed data.

    \item[Step 2.] Let $\mathbb{X}_n^\circ=\{X_1^\circ,\ldots,X_n^\circ\}$,
    where the $X_i^\circ$ are independent $\Normal(0,1)$ innovations.
    Compute $\hat{v}^\circ(t)=\hat{v}^{\star}_{(\hat{m})}(t)$ using
    $\mathbb{X}_n^\circ$ and the bandwidths from Step~1. Repeat this
    procedure independently $N$ times to obtain
    $\hat{v}_1^\circ(t),\ldots,\hat{v}_N^\circ(t)$.

    \item[Step 3.] Compute
    $
        S_j^\circ
        =\max_{t\in\mathcal{T}}
        |1-\bar{v}^\circ(t)/\hat{v}_j^\circ(t)|,
    $
    where $\bar{v}^\circ(t)=N^{-1}\sum_{j=1}^N\hat{v}_j^\circ(t)$.
    \item[Step 4.] Sort the simulated statistics in ascending order,
    $S_{(1)}^\circ\leq\cdots\leq S_{(N)}^\circ$.
    Motivated by \citet{wilks1942statistical}, we use a higher
    order statistic to reduce the probability of underestimating
    the critical value due to Monte Carlo uncertainty.
    Specifically, set $\rho_{1-\alpha}=S_{(k)}^\circ$,
    where $k=1+F^{-1}(0.95)$ and $F^{-1}$ is the quantile function of
    the $\Bin(N,1-\alpha)$ distribution. Choose $N$ large enough that
    $k\leq N$.

    \item[Step 5.] Output the $(1-\alpha)$ SCBs
    $\hat{v}(t)\pm\rho_{1-\alpha}\hat{v}(t)$ for $t\in\mathcal{T}$.

\end{enumerate}
{
This calibration is justified by the asymptotic pivotality of
$1-\E\{\hat{v}(t)\}/\hat{v}(t)$.
Using the same kernels $K$ and $H$, bandwidths $\ell$ and $b$,
differencing order $m$ and grid $\mathcal{T}$, the simulated
estimates reproduce, to first order, the correlations between
$\hat{v}(t_i)$ and $\hat{v}(t_j)$ for $t_i,t_j\in\mathcal{T}$.
Specifically, by Theorem~\ref{thm:maximum_deviation}, as $n,N\to\infty$,
\begin{align*}
    \pr\left[
    \max_{t\in\mathcal{T}}
    \left|
    \frac{\hat{v}(t)-\E\{\hat{v}(t)\}}{\hat{v}(t)}
    \right|
    >
    \rho_{1-\alpha}
    \right]
    \to \alpha.
\end{align*}
Similar simulation-assisted approaches have been considered, for example, in \cite{WuZhao2007inference}, \cite{ZhangWu2011testing}, \cite{Zhang2016testing}, and \cite{yang2022spectral}.
The inference procedure proposed in this paper can be improved by a similar simulation-assisted calibration approach.
}

{
\subsection{Kernel choices and constants}\label{sec:kernel_choices}
Tables \ref{tab:lag_kernels} and \ref{tab:smoothing_kernels} list common choices of $K$ and $H$, respectively, and the corresponding constants defined in Section \ref{sec:mse}.
We write $x^+=\max(x,0)$.
For the lugsail kernel in Table \ref{tab:lag_kernels},
\begin{equation}\label{eqt:lugsail_lambda}
    \lambda_K
    =\frac{(1+c^2/a)\lambda_{K_0}-2c\int_{\mathbb{R}}K_0(t)K_0(at)\,\dd t}{(1-c)^2}.
\end{equation}

\setcounter{table}{0}
\renewcommand{\theHtable}{\thesection.\arabic{table}}
\begin{table}[!t]
\centering
\caption{Some commonly used lag truncation kernels. The last three columns give the characteristic exponent $q$, the coefficient $B$ and $\lambda_K=\int_{\mathbb{R}}K^2(t)\,\dd t$.
For the lugsail kernel, $K_0$ has characteristic exponent $q_0$ and coefficient $B_0$. We take $a\geq 1$, $0\leq c<1$ and $ca^{q_0}\neq 1$.}
\label{tab:lag_kernels}
\footnotesize
\renewcommand{\arraystretch}{1.39}
\setlength{\tabcolsep}{1.5pt}
\begin{tabular*}{\linewidth}{@{\extracolsep{\fill}}lcccc@{}}
\toprule
Lag truncation kernel & Definition & $q$ & $B$ & $\lambda_K$\\
\midrule
Bartlett \citep{NeweysWest1987A} & $K(t)=(1-|t|)^+$ & $1$ & $-1$ & $2/3$\\
Tukey--Hanning \citep{Andrews1991heteroskedasticity} & $K(t)=\{1+\cos(\pi t)\}\I(|t|\leq 1)/2$ & $2$ & $-\pi^2/4$ & $3/4$\\
Parzen \citep{gallant1987nonlinear} & $K(t)=\begin{cases}
    1-6t^2+6|t|^3, & |t|\leq 1/2,\\
    2\{(1-|t|)^+\}^3, & |t|>1/2
\end{cases}$ & $2$ & $-6$ & $151/280$\\
Lugsail \citep{VatsFlegal2018} & $K(t)=\frac{K_0(t)-cK_0(at)}{1-c}$ & $q_0$ & $\frac{1-ca^{q_0}}{1-c}B_0$ & \eqref{eqt:lugsail_lambda}\\[2pt]
Polynomial \citep{parzen1957on} & $K(t)=(1-|t|^q)^+$ & $q\in\mathbb{N}$ & $-1$ & $\frac{4q^2}{(q+1)(2q+1)}$\\[2pt]
\bottomrule
\end{tabular*}
\end{table}

\begin{table}[!t]
\centering
\caption{Some commonly used smoothing kernels rescaled to $[-1/2,1/2]$. The last three columns give the kernel order $r$, the moment $\sigma_r=\int_{\mathbb{R}}t^r H(t)\,\dd t$ and $\lambda_H=\int_{\mathbb{R}}H^2(t)\,\dd t$.}
\label{tab:smoothing_kernels}
\footnotesize
\renewcommand{\arraystretch}{1.55}
\setlength{\tabcolsep}{1.5pt}
\begin{tabular*}{\linewidth}{@{\extracolsep{\fill}}lcccc@{}}
\toprule
Smoothing kernel & Definition & $r$ & $\sigma_r$ & $\lambda_H$\\
\midrule
Triangular \citep{izenman2008modern} & $H(t)=2(1-2|t|)^+$ & $2$ & $1/24$ & $4/3$\\
Epanechnikov \citep{epanechnikov1969nonparametric} & $H(t)=\frac{3}{2}(1-4t^2)^+$ & $2$ & $1/20$ & $6/5$\\
Biweight \citep{izenman2008modern} & $H(t)=\frac{15}{8}\{(1-4t^2)^+\}^2$ & $2$ & $1/28$ & $10/7$\\
Triweight \citep{izenman2008modern} & $H(t)=\frac{35}{16}\{(1-4t^2)^+\}^3$ & $2$ & $1/36$ & $700/429$\\
Tricube \citep{cleveland1979robust} & $H(t)=\frac{140}{81}\{(1-8|t|^3)^+\}^3$ & $2$ & $35/972$ & $350/247$\\
Cosine \citep{izenman2008modern} & $H(t)=\frac{\pi}{2}\cos(\pi t)\I(|t|\leq 1/2)$ & $2$ & $\frac{1}{4}-\frac{2}{\pi^2}$ & $\pi^2/8$\\
\addlinespace[3pt]
\raisebox{-0.45\baselineskip}{\shortstack[l]{Optimal\\\citep{gasser1985kernels}}} & $H(t)=\frac{15}{16}(1-4t^2)^+(3-28t^2)$ & $4$ & $-1/336$ & $5/2$\\
\addlinespace[3pt]
\raisebox{-0.45\baselineskip}{\shortstack[l]{Optimal\\\citep{gasser1985kernels}}} & $H(t)=\frac{105}{128}(1-4t^2)^+(5-120t^2+528t^4)$ & $6$ & $5/27456$ & $1575/416$\\
\addlinespace[2pt]
\bottomrule
\end{tabular*}
\end{table}
}

\subsection{Other choices of smoother}\label{lemma:equiv_pc_nw_ll}
In this section, we discuss the choice of weight function $w(t,i)$. Recall that the Priestley--Chao, Nadaraya--Watson, and locally linear regression weight functions are defined respectively as:
\begin{align*}
w_{\PC}(t,i) &= \frac{1}{nb}H\left(\frac{t-i/n}{b}\right), \\
w_{\NW}(t,i) &= \frac{H\left\{ (t-i/n)/b \right\}}{\sum_{j=1}^n H\left\{ (t-j/n)/b \right\}}, \\
w_{\LL}(t,i) &= H\left(\frac{t-i/n }{b}\right) \frac{S_2(t) - (t - i/n)S_1(t)}{S_2(t)S_0(t) - S_1^2(t)},
\end{align*}
where $S_j(t) = \sum_{i=1}^n \left(t - i/n\right)^j H\left\{(t-i/n)/b\right\}$ for $j = 0, 1, 2$.
For $H \in \mathcal{H}_r$ with $r \geq 2$ and $t \in [b,1-b]$, we have $S_0 = nb + O(1)$, $S_1 = O(b)$ and $S_2 = nb^3 \sigma_2 +O(b^2)$.
If $\sigma_2\neq 0$, then $S_2(t)S_0(t)-S_1^2(t)\sim n^2b^4\sigma_2$ as $nb\to\infty$.
It follows that
\begin{align*}
w_{\NW}(t,i) &= w_{\PC}(t,i)+O\left( \frac{1}{n^2b^2} \right) & \text{for } r\geq 2, \\
w_{\LL}(t,i) &= w_{\PC}(t,i)+O\left( \frac{1}{n^2b^2} \right) & \text{if } \sigma_2\neq 0.
\end{align*}
Thus, the results for $\hat{v}(t)$ with $w_{\NW}$ also hold with
$w_{\PC}$ and, when $\sigma_2\neq 0$, with $w_{\LL}$.
Nevertheless, the boundary behavior of $\hat{v}(t)$ remains a topic for future study.
We recommend $w_{\NW}(t,i)$ for its computational efficiency.

\phantomsection
\addcontentsline{toc}{section}{References}
\bibliographystyle{rss}
\bibliography{myRef}
\end{document}

%% file: myFrontMatters.tex
\title{\textbf{\paperTitle}}
\if1\showName
    \author[1]{Yi Ho Ngan\thanks{Ngan is currently affiliated with the Department of Statistics at Columbia University. The contact email at Columbia is \href{mailto:yn2512@columbia.edu}{\textcolor{magenta}{\nolinkurl{yn2512@columbia.edu}}}.}\thanks{Email: \href{mailto:yihongan@link.cuhk.edu.hk}{\textcolor{magenta}{\nolinkurl{yihongan@link.cuhk.edu.hk}}}}}
    \author[1]{Kin Wai Chan\thanks{Email: \href{mailto:kinwaichan@sta.cuhk.edu.hk}{\textcolor{magenta}{\nolinkurl{kinwaichan@sta.cuhk.edu.hk}}}}}
    \affil[1]{Department of Statistics and Data Science, The Chinese University of Hong Kong.}
\else
    \author[]{}
\fi
\date{December 30, 2026}
\maketitle